\documentclass[11pt,reqno]{amsart}
\usepackage{amssymb}
\newcommand{\set}[1]{\left\{#1\right\}}
\usepackage{graphicx}
\allowdisplaybreaks[4]
\numberwithin{equation}{section}
\usepackage[letterpaper,textwidth=6in,vmargin=1in,centering]{geometry}
\usepackage{microtype}
\usepackage[numbers,sort&compress]{natbib}
\usepackage[colorlinks,linkcolor=blue,citecolor=blue,urlcolor=black,bookmarksdepth=2]{hyperref}
\newcommand\R{\mathbb R}
\renewcommand{\d}{\mathrm{d}}
\renewcommand\S{\mathbb S}
\newcommand{\fr}{\frac}

\newtheorem{Thm}{Theorem}[section]
\newtheorem{Lem}[Thm]{Lemma}
\newtheorem{Cor}[Thm]{Corollary}
\newtheorem{Prop}[Thm]{Proposition}
\newtheorem{Def}[Thm]{Definition}
\newtheorem{Rem}[Thm]{Remark}

\title[Nonradial entire solutions with dead cores]{%
  Nonradial entire solutions with dead cores for a critical competitive elliptic system in \(\mathbb R^N\) }

\author[Z.~Gao, Q.~Guo, C.~Zhang]{Zijuan Gao, Qing Guo, Chengxiang Zhang}

\address[]{School of Mathematical Sciences,
  Beijing Normal University, Beijing 100875, P. R. China}
\email{\href{mailto:gaozijuan3012@163.com}{gaozijuan3012@163.com}}

\address[]{College of Science, Minzu University of China, Beijing 100081, China}
\email{\href{mailto:guoqing0117@163.com}{guoqing0117@163.com}}

\address[]{Laboratory of Mathematics and Complex Systems (Ministry of Education),
  School of Mathematical Sciences,
  Beijing Normal University, Beijing 100875, P. R. China}
\email{\href{mailto:zcx@bnu.edu.cn}{zcx@bnu.edu.cn}}

\hypersetup{pdfauthor={Zijuan Gao, Qing Guo, Chengxiang Zhang},
 pdftitle={Nonradial entire solutions with dead cores for a critical competitive elliptic system in R\string^N}}

\date{December 23, 2026}


\begin{document}
\begin{abstract}
We construct nonnegative, nonradial entire solutions of finite
energy to a Sobolev-critical competitive elliptic system in
\(\R^N\), \(N\ge5\), for arbitrary positive self-interaction
coefficients and any fixed negative coupling constant.
For every sufficiently large integer \(k\), one component approaches a
single bubble centred at the origin, while the other develops peaks
of common scale \(\varepsilon\) at the vertices of a regular \(k\)-gon.
The first component vanishes near each vertex, and the second
vanishes outside a shrinking tube around the unit circle.
These dead cores reduce the order of the coupling term in the scale
equation from \(\varepsilon^{(N-2)/2}k^{2/(N-2)}\) for the uncorrected
bubble profiles to \(\varepsilon^{(N-2)/2}\log k\).
Balancing this positive term against the interaction among the
small bubbles yields
\[
 \varepsilon\asymp
 k^{-\frac{2(N-2)}{N-4}}(\log k)^{\frac2{N-4}}.
\]
For the normalized system, we compute the leading coefficient
in the asymptotic formula for \(\varepsilon\) and identify a compactly supported profile
transverse to the circle that governs the first correction
to the scale equation.
\end{abstract}

\maketitle
\markboth{\MakeUppercase{\shortauthors}}{\shorttitle}

\setcounter{tocdepth}{1}
\begingroup
\setlength{\baselineskip}{11pt}
\tableofcontents
\endgroup

\section{Introduction}\label{sec:1}

We study nonnegative finite-energy solutions of the competitive system
\begin{equation}\label{eq:1.1}
\left\{\begin{aligned}
 -\Delta u =&\; \mu_1 u^{2^{*}-1} + \beta u^{\fr{2^{*}}{2}-1}v^{\fr{2^{*}}{2}}
 && \text{in } \R^N,\\
 -\Delta v =&\; \mu_2 v^{2^{*}-1} + \beta u^{\fr{2^{*}}{2}}v^{\fr{2^{*}}{2}-1}
 && \text{in } \R^N,\\
 u,v&\ge0,\qquad u,v\in C_0(\R^N)\cap D^{1,2}(\R^N).
\end{aligned}\right.
\end{equation}
Here \(N\ge5\), \(2^*=2N/(N-2)\), \(\mu_1,\mu_2>0\) and \(\beta<0\).
The stationary Gross--Pitaevskii equations for binary Bose--Einstein
condensates motivate \eqref{eq:1.1}. Repulsion between the two species
can induce spatial separation \cite{Hall1998,Timmermans1998}.
In this Sobolev-critical model, the coefficients \(\mu_1,\mu_2\)
describe attractive self-interactions, whereas the negative coupling
penalizes spatial overlap.

When one component vanishes identically, a constant rescaling of
the other reduces \eqref{eq:1.1} to the scalar critical equation
\(-\Delta U=U^{2^*-1}\) in \(\R^N\). By the classification theorem of
Caffarelli, Gidas and Spruck \cite{CGS1989}, every positive solution is
a bubble of the form
\begin{equation}\label{eq:bubble}
U_{\mu,\xi}(y) = c_N
\left(\fr{\mu}{\mu^2 + |y - \xi|^2}\right)^{\fr{N-2}{2}},
\quad c_N=[N(N-2)]^{(N-2)/4},\quad \mu >0,\ \xi \in \mathbb{R}^N .
\end{equation}
Each bubble has scale \(\mu\) and is radially symmetric about
\(\xi\). Consequently, any nonradial finite-energy solution of \(-\Delta U=|U|^{2^*-2}U\)
must change sign.

Ding \cite{Ding1986} exploited conformal invariance to establish the
existence of infinitely many such solutions.
In the family constructed by
del Pino, Musso, Pacard and Pistoia \cite{delpino2011large},
a positive bubble at the origin is surrounded, to leading order,
by small negative bubbles at the vertices of a regular polygon.
Other configurations exhibit concentration along
great circles and Clifford tori \cite{delpino2013torus} or
on two circles \cite{MM2021,LS2026}.

In a competitive system, the central bubble and the surrounding
peaks may occur in distinct nonnegative components. A basic question
is then how strongly the competition separates their supports.
For Dirichlet systems with lower-order terms, Chen and Zou
\cite{CZ2012,CZ2015} studied the behaviour of least-energy solutions
in the strong competition limit. In the whole space, Clapp and Pistoia
\cite{CP2018} used conformal symmetries to construct fully nontrivial
solutions and analysed their phase separation. Clapp and Szulkin
\cite{CS2019} developed a variational framework for systems with
several components. Under cyclic symmetry, Clapp, Faya and Salda\~na
\cite{CFS2024} obtained pinwheel solutions in which an isometry maps
each component to the next. The strong competition limit also relates
optimal partitions to nodal solutions of the Yamabe equation on the
sphere \cite{CSS2021} and on closed manifolds satisfying suitable
geometric hypotheses \cite{CPT2025}.

A second line of work concerns the selection of concentration
points and scales by the geometry of a bounded domain. In dimensions
three and four, Pistoia and Soave \cite{PS2018} constructed solutions
whose components concentrate at distinct shrinking holes. In dimension
four, a single shrinking hole can support concentration at several
scales \cite{PST2020}. For Brezis--Nirenberg systems on fixed domains,
the Robin function selects the concentration points in the constructions
of Pistoia and Tavares \cite{PT2017} in dimension four and of Guo and
Zhang \cite{GZBN2026} in higher dimensions.
When two holes shrink, their radii and the regular part of the
Green function jointly determine the leading concentration scales \cite{GGZHoles2026}.

In both higher-dimensional constructions, each component vanishes
near the peak of the other even at fixed coupling.
Such a region is called a \emph{dead core}. This local separation is
compatible with overlap elsewhere. Guo and Zhang \cite{GZSub2026}
also obtained dead cores for Schr\"odinger systems with subcritical
self-interactions and sublinear coupling.
In the strong competition regime, Tavares, Verzini and Yu
\cite{TVY2026} established a criterion for dead-core formation under
local nonvanishing and boundedness assumptions.

For polygonal configurations in the whole space, one may vary
either the number \(k\) of vertices or the coupling strength.
In dimension three, Guo, Li and Wei \cite{guo2014entire} proposed a
construction with \(k\to\infty\) and fixed \(\beta<0\).
Fern\'andez, Medina and Pistoia \cite[p.~1429]{FMP} identified a gap
in the linear inversion argument and constructed solutions for fixed
\(k\) as \(\beta\to-\infty\).
With \(k\) still fixed, the weak competition limit
\(\beta\to0^-\) has been studied for \(N\ge5\) \cite{CDMP2026}
and \(N=4\) \cite{CMP}.
In the latter case, Chen, Medina and Pistoia asked whether
their construction extends to arbitrarily large \(k\) at fixed coupling.

On a four-dimensional annulus, we obtained a positive radial background
and a regular polygon of peaks for fixed, sufficiently small
\(|\beta|\) \cite{GGZAnnulus}.
In \(\R^N\), \(N\ge5\), we also constructed solutions concentrating
on two distinct circles selected by local maxima of the radial
coefficients \cite{GGZ2025}.

In \eqref{eq:1.1}, neither a boundary nor a spatially varying
coefficient singles out a radius. Since a common dilation preserves
both the system and the ratio of the concentration scales, we may
fix the central bubble at unit scale. The question is then how
the width of the surrounding peaks depends on \(k\) when \(\beta<0\)
is fixed.

For an integer \(k\ge3\) and \(0<\varepsilon<1\), let
\begin{equation}\label{eq:polygon}
x^{j} = \sqrt{1 - \varepsilon^{2}}
\Bigl(\cos \fr{2(j - 1)\pi}{k},\sin \fr{2(j - 1)\pi}{k},0\Bigr)
\in \mathbb{R}^{2}\times \mathbb{R}^{N-2},\qquad j = 1,\ldots ,k.
\end{equation}
Using the bubbles \(U_{\mu,\xi}\) from \eqref{eq:bubble}, we set
\begin{equation}\label{eq:approx}
u_{*} = U_{1,0},\qquad v_{*} = \sum_{j = 1}^{k}U_{\varepsilon ,x^{j}} .
\end{equation}
As \(\varepsilon\to0\), the centres \(x^j\) approach the unit circle
\(M=\{(y',0)\in\R^2\times\R^{N-2}:|y'|=1\}\).
For \(D\subseteq\R^N\setminus\{0\}\), we write
\(D^*=\{y/|y|^2:y\in D\}\) for its image under inversion in the unit sphere.

\begin{Thm}\label{thm:1}
Fix \(N\ge5\), \(\mu_1,\mu_2>0\) and \(\beta<0\).
There exist \(0<L_-<L_+\), \(C>0\) and
\(k_0\in\mathbb N\), depending only on \(N,\mu_1,\mu_2,\beta\), such that
for every integer \(k\ge k_0\), system \eqref{eq:1.1} has a nonnegative solution
\[
 (u_k,v_k)=
 \big(\mu_1^{-\fr{N-2}4}(u_*+\psi_k),\,
       \mu_2^{-\fr{N-2}4}(v_*+\phi_k)\big)
 \in\big(C_0(\R^N)\cap D^{1,2}(\R^N)\big)^2 .
\]
Both components are nontrivial, and \(v_k\) is nonradial.
The profiles in \eqref{eq:polygon}--\eqref{eq:approx}
have a scale \(\varepsilon=\varepsilon_k\) satisfying
\begin{equation}\label{high:scale}
 L_- k^{-\frac{2(N-2)}{N-4}}(\log k)^{\frac2{N-4}}
 \le \varepsilon_k\le
 L_+ k^{-\frac{2(N-2)}{N-4}}(\log k)^{\frac2{N-4}} .
\end{equation}
The corrections \((\psi_k,\phi_k)\in H\times H\), with \(H\) as in
Section~\ref{subsec:sym}, satisfy
\[
 \|\nabla\psi_k\|_2+\|\nabla\phi_k\|_2\le Ck^{-\gamma}(\log k)^N,\qquad
 \gamma=\begin{cases}
  \dfrac{204}{175},&N=5,\\[3pt]
  \dfrac{24}{N(N-4)(N+2)},&N\ge6 .
 \end{cases}
\]
For some \(c_*>0\) and \(C_0\ge4\) depending only on the same data, set
\(r_u=c_*\varepsilon_k^{N/(2(N-2))}\) and
\(\varrho_k=C_0(k\varepsilon_k^{(N-2)/2})^{(N-4)/(N^2-5N+8)}\).
Then
\begin{equation}\label{high:geometry}
u_k\equiv 0\ \text{in }\ \bigcup_{j=1}^k
     \big[B_{r_u}(x^j)\cup (B_{r_u}(x^j))^*\big],\quad
 v_k\equiv 0\ \text{on }\ \{y\in\R^N:\operatorname{dist}(y,M)\ge\varrho_k\}.
\end{equation}
\end{Thm}

For \(\mu_1=\mu_2=1\) and \(\beta=-1\), Corollary~\ref{cor:normalized-scale}
refines \eqref{high:scale} to the asymptotic formula
\[
 \varepsilon_k\sim
 \left[\fr{N(2\pi)^{N-2}}{2^{N/2-1}(N-4)\zeta(N-2)}\right]^{\fr2{N-4}}
 k^{-\fr{2(N-2)}{N-4}}(\log k)^{\fr2{N-4}},
\]
where \(\zeta\) is the Riemann zeta function.

For \(N\ge5\), the coupling involves the sublinear power
\(2/(N-2)\) and fails to be differentiable where one component
vanishes and the other is positive. Although the correction
to the central bubble tends to zero in the energy norm, it must
cancel the bubble near every vertex. We combine minimization with
comparison estimates to establish \eqref{high:geometry}.
In each dead core, the equation for the remaining component is scalar.
This allows us to solve the inner problems at their respective scales
and match the resulting solutions to the outer solution uniformly
in \(k\).

The scale law \eqref{high:scale} reflects the balance
between the mutual interaction of the small bubbles and their
coupling to the central bubble. If the dead cores are disregarded,
the projection of the coupling term onto the dilation mode of a
single small bubble satisfies
\[
\int_{\R^N} u_*^{\frac N{N-2}}v_*^{\frac2{N-2}}
Y_{N+1,\varepsilon}\,dy
\asymp \varepsilon^{\frac N2-1}k^{\frac2{N-2}}.
\]
The algebraic factor \(k^{2/(N-2)}\) arises from the cumulative
contribution of the bubble tails at distances of order one from
the circle. The support condition on the second component excludes
this region. Moreover, the dead core of the first component around
each vertex contains the entire region where the corresponding
dilation mode is negative. For \(\varepsilon=\varepsilon_k\),
radial integration over the annulus of overlap around the vertex
yields a positive leading term of order
\[
\varepsilon^{\frac N2-1}\log k
=o\!\left(\varepsilon^{\frac N2-1}k^{\frac2{N-2}}\right).
\]

Within the tube, the tails of many bubbles overlap at distances
from \(M\) greater than the vertex spacing.
For the normalized system, a compactly supported profile in the
directions normal to the circle captures their combined effect
and determines the first correction to the leading logarithm in
\(k^{N-2}\varepsilon_k^{(N-4)/2}\). Its order,
\((\log k)^{2/(N^2-5N+8)}\), lies strictly between those of
\(\log\log k\) and \(\log k\).

Section~\ref{sec:2} fixes the symmetries and scales.
In Sections~\ref{sec:3} and~\ref{sec:4} we solve the outer problem,
locate the dead cores and construct the projected solution.
Sections~\ref{sec:5} and~\ref{sec:6} establish the sign and
support properties of the coupling integrand and derive the asymptotic
expansion of the projection. We obtain the reduced equation in
Section~\ref{sec:7} and prove Theorem~\ref{thm:1} in Section~\ref{sec:8},
first for the normalized system and then for general coefficients.
Appendices~\ref{app:exp}--\ref{sec15} contain the exponent comparisons,
the linear theory and the estimates for the inner problems and the
matching procedure.

\smallskip
\noindent\textit{Notation.} We write \(B_r=B_r(0)\) and \(S^{N-1}=\partial B_1\).
We denote the indicator of \(E\) by \(\mathbf1_E\) and set
\(h_\pm=\max\{\pm h,0\}\). The letters \(c\) and \(C\) denote positive constants
that may change from line to line. Unless otherwise indicated, they are
independent of \(k\), \(\varepsilon\) and the spatial variables.
Subscripts indicate dependence on parameters.
For \(a,b\ge0\), we write \(a\lesssim b\) if \(a\le Cb\) and \(a\asymp b\)
if \(cb\le a\le Cb\). For \(a,b>0\), we write \(a\ll b\) or \(b\gg a\)
if \(a/b\to0\), and \(a\sim b\) if \(a/b\to1\) in the limit under consideration.

\section{Preliminaries}\label{sec:2}

\subsection{Symmetries and function spaces}\label{subsec:sym}

\leavevmode Throughout Sections~\ref{sec:2}--\ref{sec:7} and the appendices we work with
the normalized system, that is, \eqref{eq:1.1} with
\begin{equation}\label{eq:1.1.}
 \mu_1=\mu_2=1,\qquad\beta=-1,\qquad
 u,v\in C_0(\R^N)\cap D^{1,2}(\R^N).
\end{equation}
For signed functions we use the following extension of the normalized system
\begin{equation}\label{eq:1.1-equiv}
\left\{\begin{aligned}
-\Delta u=&\; |u|^{2^{*}-2}u-|u|^{\fr{2^{*}}{2}-2}u\,|v|^{\fr{2^{*}}{2}}
 &&\text{in }\R^N,\\
-\Delta v=&\; |v|^{2^{*}-2}v-|u|^{\fr{2^{*}}{2}}|v|^{\fr{2^{*}}{2}-2}v
 &&\text{in }\R^N.
\end{aligned}\right.
\end{equation}

Set \(|s|^{q-1}s=0\) at \(s=0\) for \(q>0\).
For open \(D\subseteq\R^N\), write
\[
 D^{1,2}(D)=\{w\in L^{2^*}(D):\nabla w\in L^2(D)\},\qquad
 D^{1,2}_0(D)=\overline{C_c^\infty(D)}^{\|\nabla\cdot\|_{L^2(D)}}.
\]
We use \(C_0(\R^N)\) for continuous functions vanishing at infinity
and \(\|h\|_q=\|h\|_{L^q(\R^N)}\) unless another domain is specified.

We use the following three transformations, acting componentwise on
pairs of functions.

\noindent\textbf{(Rotation).} Write \(y=(y',y'')\in\R^2\times\R^{N-2}\)
and identify \(\R^2\) with \(\mathbb C\).
\begin{equation}\label{C1}
 T_1(\eta)(y',y'')=\eta\bigl(e^{2\pi\sqrt{-1}/k}y',y''\bigr).
\end{equation}

\noindent\textbf{(Reflection).} For a fixed \(\ell\in\set{2,\dots,N}\),
\begin{equation}\label{C2}
T_{2,\ell}(\eta)(y_1,\dots,y_\ell,\dots,y_N)
=\eta(y_1,\dots,-y_\ell,\dots,y_N).
\end{equation}

\noindent\textbf{(Kelvin transformation).} Let \(J(y)=y/|y|^2\) for \(y\ne0\).
The Kelvin transform associated with this inversion is
\begin{equation}\label{C3}
 T_3(\eta)(y)=|y|^{2-N}\eta\big(J(y)\big),\qquad y\ne0.
\end{equation}

Rotations and reflections preserve \eqref{eq:1.1-equiv}.
For the Kelvin transform, this invariance follows from the critical
homogeneity of the nonlinearities.

\begin{Lem}\label{lem:kelvin-covariance}
The map \(T_3\) is an isometric involution on \(D^{1,2}(\R^N)\).
Let \(\mathcal F(u,v)\) denote the left-hand side of \eqref{eq:1.1-equiv}
minus its right-hand side. Then, in the weak sense,
\begin{equation}\label{eq:kelvin-covariance}
 \mathcal F(T_3u,T_3v)(y)=|y|^{-4}T_3\mathcal F(u,v)(y),
 \qquad y\neq0 .
\end{equation}
In particular, if \(T_3u=u\), \(T_3v=v\) and \(\mathcal F(u,v)=P\), then
\begin{equation}\label{eq:kelvin-consistency}
 T_3P=|y|^4P .
\end{equation}
If \(T_3u=u\), then \(u(y)=|y|^{2-N}u(J(y))\) also holds
in the trace sense on every Lipschitz boundary invariant under \(J\).
\end{Lem}

\begin{proof}
Differentiating \(x=J(y)\), we find
\[
\begin{aligned}
 \partial_{y_i}x_j=&\; |y|^{-2}\delta_{ij}-2|y|^{-4}y_i y_j,
 &|\det(\partial_{y_i}x_j)|=&\; |y|^{-2N},\\
 \nabla_y x_i\cdot\nabla_y x_j=&\; |y|^{-4}\delta_{ij},
 &\Delta_y x_j=&\; -2(N-2)y_j|y|^{-4}.
\end{aligned}
\]
Since \(\Delta_y |y|^{2-N}=0\) and
\[
 2\nabla_y |y|^{2-N}\cdot\nabla_y x_j
 =2(N-2)y_j|y|^{-N-2}=-|y|^{2-N}\Delta_y x_j ,
\]
the first-order terms in the transformed Laplacian cancel. For \(h\in C_c^\infty(\R^N\setminus\{0\})\), differentiation and
a change of variables show that
\begin{equation}\label{eq:kelvin-dirichlet}
-\Delta(T_3h)= |y|^{-4}T_3(-\Delta h),\quad
 \int_{\R^N}|\nabla T_3h|^2
 = \int_{\R^N}|y|^{-2N}(-h\Delta h)(x)\,dy
 =\int_{\R^N}|\nabla h|^2.
\end{equation}
For \(h\in C_c^\infty(\R^N)\) and \(\eta\in C_c^\infty(B_2)\)
equal to one on \(B_1\),
\begin{equation}\label{eq:kelvin-cutoff}
 \|\nabla(h\eta(\cdot/r))\|_2^2
 \le C r^N\|\nabla h\|_\infty^2+C r^{N-2}\|h\|_\infty^2\to0\qquad(r\downarrow0).
\end{equation}
Hence \(C_c^\infty(\R^N\setminus\{0\})\) is dense in \(D^{1,2}(\R^N)\).
By \eqref{eq:kelvin-dirichlet} and \(J^2=\mathrm{id}\), \(T_3\)
extends to an isometric involution. Each nonlinear term in
\eqref{eq:1.1-equiv} has degree \(2^*-1\), so that
\[
 (2-N)(2^*-1)=(2-N)\left(\fr{N}{N-2}+\fr2{N-2}\right)=-N-2.
\]
By Sobolev embedding and H\"older's inequality, the nonlinearities belong to
\(L^{2N/(N+2)}(\R^N)\). For every smooth compactly supported test pair \(h\),
we polarize \eqref{eq:kelvin-dirichlet} for the linear terms and change variables
in the nonlinear terms. This yields
\[
 \langle\mathcal F(T_3u,T_3v),h\rangle
 =\langle\mathcal F(u,v),T_3h\rangle .
\]
This proves \eqref{eq:kelvin-covariance} by duality. For an invariant
pair we obtain \(\langle P,h\rangle=\langle P,T_3h\rangle\), which is
\eqref{eq:kelvin-consistency} away from the origin. If a function represents the source,
the identity holds almost everywhere.
\par
For smooth functions, restriction to a \(J\)-invariant Lipschitz boundary
commutes with \(T_3\).
On compact annuli, \(J\) is bi-Lipschitz and the Kelvin weight is smooth.
Local \(H^1\) approximation and continuity of the trace thus extend the
commutation relation to \(u\). Taking traces in \(T_3u=u\) yields the asserted
identity almost everywhere on the boundary.
\end{proof}

We denote
\[
G:=\bigl\langle T_1,\ T_{2,\ell}\ (\ell=2,\dots,N),\ T_3\bigr\rangle,
\qquad
G_1:=\bigl\langle T_1,\ T_{2,\ell}\bigr\rangle,
\qquad
G_2:=\bigl\langle T_{2,\ell},\ T_3\bigr\rangle .
\]
In both subgroups the reflections range over all \(\ell=2,\ldots,N\).
Since \(G\) is finite and acts by Dirichlet isometries, the average
\(\Pi_G\eta=|G|^{-1}\sum_{T\in G}T\eta\) is the orthogonal projection
onto the \(G\)-invariant subspace.

We set
\[
H:=\set{\eta\in D^{1,2}(\mathbb R^N)\mid \eta\text{ is }G\text{-invariant}} .
\]
Notice that \(H\subset\mathcal H_1\), where
\[
\mathcal H_1:=\set{\eta\in D^{1,2}(\mathbb R^N)\mid \eta\text{ is }G_1\text{-invariant}} .
\]

\subsection{The linearization at one bubble and its kernel}

The scalar linearized operator at \(U_{\varepsilon,x^1}\), with \(x^1\) as in \eqref{eq:polygon}
for \(0<\varepsilon<1\) and \(x^1=0\) for \(\varepsilon=1\), is
\[
L_{1,\varepsilon}\phi:=-\Delta\phi-(2^{*}-1)U_{\varepsilon,x^1}^{2^{*}-2}\phi .
\]

\begin{Lem}\label{lem2.4}
The kernel of \(L_{1,\varepsilon}\) in \(D^{1,2}(\R^N)\) is spanned by
\begin{equation}\label{eq:Y-kernel}
Y_{i,\varepsilon}:=\left.\partial_{y_i}U_{\mu,\xi}\right|_{(\mu,\xi)=(\varepsilon,x^1)}
\quad (1\le i\le N),\qquad
Y_{N+1,\varepsilon}:=\left.\partial_\mu U_{\mu,\xi}\right|_{(\mu,\xi)=(\varepsilon,x^1)} .
\end{equation}
For every \(\varepsilon\in(0,1]\), \(T_3\) fixes \(Y_{i,\varepsilon}\) for
\(i=2,\dots,N\), and
\[
\begin{pmatrix}
T_3Y_{1,\varepsilon}\\[2pt]
T_3Y_{N+1,\varepsilon}
\end{pmatrix}
=
\begin{pmatrix}
2\varepsilon^2-1 & 2\varepsilon\sqrt{1-\varepsilon^2}\\[2pt]
2\varepsilon\sqrt{1-\varepsilon^2} & 1-2\varepsilon^2
\end{pmatrix}
\begin{pmatrix}
Y_{1,\varepsilon}\\[2pt]
Y_{N+1,\varepsilon}
\end{pmatrix}.
\]
In particular \(T_3\) preserves \(\mathrm{span}\set{Y_{1,\varepsilon},Y_{N+1,\varepsilon}}\).
\end{Lem}

\begin{proof}
Translation and dilation reduce the kernel equation to the one at \(U_{1,0}\).
For a kernel element \(h\) at \(u_*=U_{1,0}\), integration by parts and the equation for \(u_*\) imply
\[
 \int_{\R^N} |\nabla h|^2
 =\int_{\R^N}u_*^2|\nabla(h/u_*)|^2+\int_{\R^N}u_*^{2^*-2}h^2.
\]
The round metric in stereographic coordinates is
\(4(1+|y|^2)^{-2}\,\d y^2\). Identifying \(h/u_*\) with its pullback to
\(\S^N\), we have
\[
\begin{aligned}
 \int_{\R^N}u_*^2|\nabla(h/u_*)|^2
 =&\;\fr{c_N^2}{2^{N-2}}\int_{\S^N}|\nabla_{\S^N}(h/u_*)|^2,\\
 \int_{\R^N}u_*^{2^*-2}h^2
 =&\;\fr{c_N^2N(N-2)}{2^N}\int_{\S^N}|h/u_*|^2 .
\end{aligned}
\]
The Dirichlet and weighted mass identities extend from \(C_c^\infty(\R^N)\) by density, so
\(h/u_*\in H^1(\S^N)\). Smooth tests vanishing near the omitted pole
are dense in \(H^1(\S^N)\) by the cutoff estimate
\eqref{eq:kelvin-cutoff} in local coordinates. Polarization and the
spherical harmonic expansion now show that each nonzero component of
degree \(\ell\) satisfies
\[
 1+\fr{4\ell(\ell+N-1)}{N(N-2)}=2^*-1
 \iff (\ell-1)(\ell+N)=0
 \iff \ell=1\qquad(\ell=0,1,\ldots).
\]
The eigenspace of degree one has dimension \(N+1\). Direct differentiation of \eqref{eq:bubble} yields
\begin{equation}\label{eq:bubble-derivatives}
 \nabla U_{\mu,\xi}(y)
 = -\fr{(N-2)(y-\xi)}{\mu^2+|y-\xi|^2}U_{\mu,\xi}(y),\qquad
 -\Delta U_{\mu,\xi}(y)
 =U_{\mu,\xi}(y)^{2^*-1}.
\end{equation}
Differentiating the equation in \eqref{eq:bubble-derivatives}
shows that the \(N+1\) functions in \eqref{eq:Y-kernel} belong to the kernel.
The translation modes are odd in their respective coordinates about \(x^1\),
whereas the scaling mode is even. Hence the modes are independent.

By \eqref{C3} and \eqref{eq:bubble},
\begin{equation}\label{eq:Kelvin-bubble-family}
T_3U_{\mu,\xi}=U_{\mu',\xi'},
\qquad
\mu'=\fr{\mu}{\mu^2+|\xi|^2},\quad
\xi'=\fr{\xi}{\mu^2+|\xi|^2}.
\end{equation}
Since \(\varepsilon^2+|x^j|^2=1\), the parameter map fixes
\((\varepsilon,x^j)\) for each \(j\). In particular,
\begin{equation}\label{eq:kelvin-bubble}
U_{\varepsilon,x^j}\big(J(y)\big)
=|y|^{N-2}U_{\varepsilon,x^j}(y),\qquad y\neq0,\quad j=1,\dots,k .
\end{equation}
The chain rule applied to \eqref{eq:Kelvin-bubble-family} at \((\varepsilon,x^1)\), with
\(\partial_{\xi_j}U_{\mu,\xi}=-\partial_{y_j}U_{\mu,\xi}\), shows that
\[
\begin{aligned}
 T_3Y_{j,\varepsilon}=&\; \sum_{i=1}^N (\delta_{ji}-2x_j^1x_{i}^1)Y_{i,\varepsilon}
+2\varepsilon x_j^1Y_{N+1,\varepsilon},
\qquad j=1,\dots,N,\\
 T_3Y_{N+1,\varepsilon}=&\; 2\varepsilon\sum_{i=1}^N x_{i}^1Y_{i,\varepsilon}
+(1-2\varepsilon^2)Y_{N+1,\varepsilon}.
\end{aligned}
\]
Substituting \(x^1=(\sqrt{1-\varepsilon^2},0,\ldots,0)\) recovers the stated action of \(T_3\).
\end{proof}

\begin{Lem}
For \(y\in\mathbb R^N\),
\begin{equation}\label{eq:Y-explicit}
Y_{N+1,\varepsilon}(y)
=\fr{N-2}{2\varepsilon}U_{\varepsilon,x^1}(y)
\fr{|y-x^1|^2-\varepsilon^2}{|y-x^1|^2+\varepsilon^2}.
\end{equation}
Consequently
\begin{equation}\label{eq:Y-sign}
Y_{N+1,\varepsilon}(y)<0\iff |y-x^1|<\varepsilon ,
\qquad
Y_{N+1,\varepsilon}(y)>0\iff |y-x^1|>\varepsilon ,
\end{equation}
and for \(y\ne x^1\),
\begin{equation}\label{eq:Y-global-bound}
\bigl|Y_{N+1,\varepsilon}(y)\bigr|
\le \fr{N-2}{2\varepsilon}U_{\varepsilon,x^1}(y)
\le C\,\varepsilon^{\fr{N-4}{2}}|y-x^1|^{2-N}.
\end{equation}
Finally, for \(|y-x^1|\ge 2\varepsilon\),
\begin{equation}\label{eq:Y-far}
Y_{N+1,\varepsilon}(y)
=c_N\fr{N-2}2\,\varepsilon^{(N-4)/2}|y-x^1|^{2-N}
\bigl(1+O(\varepsilon^2/|y-x^1|^2)\bigr),
\end{equation}
while \(Y_{N+1,\varepsilon}(x^1)=-c_N\fr{N-2}2\,\varepsilon^{-N/2}\).
\end{Lem}

\begin{proof}
The logarithmic derivative of \eqref{eq:bubble} at fixed \(\xi=x^1\) is
\[
 \fr{\partial_\varepsilon U_{\varepsilon,\xi}}{U_{\varepsilon,\xi}}
 =\fr{N-2}2\left(\fr1\varepsilon-\fr{2\varepsilon}{\varepsilon^2+|y-\xi|^2}\right)
 =\fr{N-2}{2\varepsilon}\fr{|y-\xi|^2-\varepsilon^2}{|y-\xi|^2+\varepsilon^2}.
\]
This proves \eqref{eq:Y-explicit}--\eqref{eq:Y-global-bound} and the value
at the centre. For \(|y-x^1|\ge2\varepsilon\), \eqref{eq:Y-far} follows from
\[
 \left(1-\fr{\varepsilon^2}{|y-x^1|^2}\right)
 \left(1+\fr{\varepsilon^2}{|y-x^1|^2}\right)^{-N/2}
 =1+O\bigl(\varepsilon^2/|y-x^1|^2\bigr).
 \qedhere
\]
\end{proof}

\subsection{Scales and geometric regions}\label{subsec:geometry}

\begin{Lem}\label{lem:parameters}
Let \(N\ge5\), set \(t_{\rm loc}=2(N-2)/(N-4)\) and choose
\begin{equation}\label{eq:projected-endpoints}
 \alpha=
 \begin{cases}
  12/25,&N=5,\\
  \dfrac{2(N^2-10)}{N(N-4)(N+4)},&N\ge6,
 \end{cases}
 \qquad
 t_1=t_{\rm loc}-\fr{\alpha}{N-4},\qquad t_2=t_{\rm loc}+2 .
\end{equation}
For \(k\ge3\) and \(k^{-t_2}\le\varepsilon\le k^{-t_1}\), write
\begin{equation}\label{eq:eps-range}
 \varepsilon=k^{-t},\qquad
 t=t(k,\varepsilon)=-\fr{\log\varepsilon}{\log k}\in[t_1,t_2],\qquad
 \bar\tau=\fr1{t_1}.
\end{equation}
Then the exponent in Theorem~\ref{thm:1} is
\(\gamma=\fr{4(N-2)}{N(N-4)}-\fr{2\alpha(N+4)}{N+2}\), and
\[
 \fr2N<\alpha<\fr12,\qquad 0<\gamma<\fr{N\alpha}2,\qquad
 2+\gamma<t_1<t_{\rm loc}<t_2,\qquad
 \bar\tau<\min\set{\fr12,\fr{N-4}4}.
\]
Moreover, for any fixed \(0<L_-\le L_+<\infty\) and all sufficiently
large \(k\),
\[
 k^{-t_2}<L k^{-t_{\rm loc}}(\log k)^{2/(N-4)}<k^{-t_1}
 \qquad (L_-\le L\le L_+).
\]
\end{Lem}

\begin{proof}
For \(N=5\), \(\gamma=204/175<6/5=N\alpha/2\) and \(t_1=138/25\).
For \(N\ge6\), the two exponents simplify to
\[
 \fr2N<\alpha=\fr2N+\fr{12}{N(N-4)(N+4)}\le\fr{13}{30},
 \qquad 0<\gamma=\fr{24}{N(N-4)(N+2)}\le\fr14<\fr{N\alpha}2.
\]
In particular, \((N-4)\gamma=24/[N(N+2)]\le1/2\) for \(N\ge6\). Thus in both cases,
\[
 (N-4)(t_1-2-\gamma)=4-\alpha-(N-4)\gamma
 >4-\fr12-\fr{204}{175}>0,\qquad
 \fr{N-4}4-\bar\tau=\fr{2(N-4)-\alpha}{4t_1}>0 .
\]
For \(t_1\le t\le t_2\), \((N-4)(t_{\rm loc}-t)\le\alpha\). Hence
\begin{equation}\label{eq:t-loc}
 k^{N-2}\varepsilon^{(N-4)/2}
 =k^{\fr{N-4}2(t_{\rm loc}-t)}\le k^{\alpha/2},
 \qquad
 k^{N-2-2\alpha}\varepsilon^{(N-4)/2}\le k^{-3\alpha/2}.
\end{equation}
Since \(\alpha<1/2\) and \(t_1>2+\gamma\),
\[
 \alpha-\fr{t}{t_{\rm loc}}
 \le-\fr{2(N-2)-(2N-3)\alpha}{2(N-2)}<0,\qquad
 2-t\le 2-t_1<-\gamma .
\]
Consequently,
\begin{equation}\label{eq:covering}
 \varepsilon k^\alpha\log k
 =\varepsilon^{N/(2(N-2))} k^{\alpha-t/t_{\rm loc}}\log k
 =o\big(\varepsilon^{N/(2(N-2))}\big),
 \qquad k^2\varepsilon=o(k^{-\gamma})
\end{equation}
uniformly for \(t\in[t_1,t_2]\). Finally, for \(L_-\le L\le L_+\),
\[
 t\big(k,Lk^{-t_{\rm loc}}(\log k)^{2/(N-4)}\big)
 =t_{\rm loc}-\fr{2\log\log k}{(N-4)\log k}
              -\fr{\log L}{\log k}
 \longrightarrow t_{\rm loc}\in(t_1,t_2)
\]
uniformly in \(L\). Since \(t\mapsto k^{-t}\) is strictly decreasing, the asserted inequalities follow.
\end{proof}

Unless otherwise stated, all \(o(1)\) estimates
are uniform for \(t\in[t_1,t_2]\).

For the unit circle \(M\) introduced in Section~\ref{sec:1}
and \(0<\sigma<1\), set
\[
\Omega_\sigma=\set{y\in\mathbb R^N\mid \operatorname{dist}(y,M)\le\sigma}
=\set{y=(y',y'')\mid (|y'|-1)^2+|y''|^2\le\sigma^2}.
\]
Write \(\varrho(y)=\operatorname{dist}(y,M)\).
Since \(J^2=\mathrm{id}\), the union of each tube with its Kelvin image is
invariant under inversion.
Fix \(\sigma_0>0\) small and set
\[
P_1:=(\Omega_{\sigma_0}\cup\Omega_{\sigma_0}^{*})^{c}.
\]
Choose \(\sigma>0\) with \(0<3\sigma<\sigma_0\) and set
\[
P_2:=(\Omega_{3\sigma}\cup\Omega_{3\sigma}^{*})^{c},\quad
P_3:=(\Omega_{2\sigma}\cup\Omega_{2\sigma}^{*})^{c},\quad
P_4:=(\Omega_{\sigma}\cup\Omega_{\sigma}^{*})^{c}.
\]
Thus \(P_1\subset P_2\subset P_3\subset P_4\).

To localize the second component near the vertices, set
\begin{equation}\label{eq:ri}
r_1:=\varepsilon k^{\alpha},\qquad
r_2:=\tfrac14\varepsilon k^{\alpha}\log k,\qquad
r_3:=\tfrac34\varepsilon k^{\alpha}\log k,\qquad
r_4:=\varepsilon k^{\alpha}\log k ,
\end{equation}
and define
\begin{equation}\label{eq:Qij}
Q_{i,j}:=B_{r_i}(x^j)\cup\bigl(B_{r_i}(x^j)\bigr)^{*},
\qquad
Q_i:=\bigcup_{j=1}^{k}Q_{i,j},\quad i=1,2,3,4 .
\end{equation}
With \(x^{k+1}=x^1\), consecutive vertices have distance
\begin{equation}\label{eq:dk}
d_k:=|x^{j+1}-x^j|=2\sqrt{1-\varepsilon^2}\,\sin\fr{\pi}{k}\asymp k^{-1}.
\end{equation}

\begin{Lem}\label{lem:inversion-geometry}
For \(y\ne0\) and sufficiently small \(\sigma>0\),
\begin{equation}\label{eq:distance-inversion}
 \varrho(y/|y|^2)=\varrho(y)/|y|,\qquad
 \big||y|-1\big|\le\varrho(y),
\end{equation}
\begin{equation}\label{eq:Omega-Kelvin-nested}
\Omega_{\sigma-C\sigma^2}\subset\Omega_\sigma^{*}\subset\Omega_{\sigma+C\sigma^2}.
\end{equation}
For \(\varepsilon\le r=o(1)\), there is \(C=C(N)>0\) such that
\begin{equation}\label{eq:ball-Kelvin-nested}
B_{r-Cr^2}(x^j)\subset\bigl(B_r(x^j)\bigr)^{*}\subset B_{r+Cr^2}(x^j).
\end{equation}
For large \(k\), the sets \(Q_i\) are nested and invariant under \(J\),
the \(Q_{4,j}\) are pairwise disjoint, and
\begin{equation}\label{eq:outer-shell-separation}
 \sup_{Q_1}\varrho\le r_1+Cr_1^2+\varepsilon^2=o(\sqrt\varepsilon)<\sigma_0/4.
\end{equation}
\end{Lem}

\begin{proof}
Both relations in \eqref{eq:distance-inversion} follow from
\(\varrho(y)^2=|y|^2-2|y'|+1\).
For \(0<\sigma<1/2\), the inequalities
\(\varrho\le\sigma/(1+\sigma)\Rightarrow\varrho\le\sigma(1-\varrho)\le\sigma|y|\)
and \(\varrho\le\sigma|y|\Rightarrow\varrho\le\sigma(1+\varrho)\) imply
\(\Omega_{\sigma/(1+\sigma)}\subset\Omega_\sigma^*
\subset\Omega_{\sigma/(1-\sigma)}\).
Expanding \(\sigma/(1\pm\sigma)\) establishes \eqref{eq:Omega-Kelvin-nested}.

For \(|y|>0\), we complete the square to obtain
\begin{equation}\label{eq:inverted-ball}
\begin{aligned}
 \left|\fr{y}{|y|^2}-x^j\right|^2<r^2
 \iff&\; (1-\varepsilon^2-r^2)|y|^2-2x^j\cdot y+1<0\\
 \iff&\; \left|y-\fr{x^j}{1-\varepsilon^2-r^2}\right|
          <\fr{r}{1-\varepsilon^2-r^2}.
\end{aligned}
\end{equation}
The centre moves by \(O(\varepsilon^2+r^2)=O(r^2)\), and the radius
is \(r+O(r^3)\).
This proves \eqref{eq:ball-Kelvin-nested}.

Since \(J^2=\mathrm{id}\) and \(r_1<r_2<r_3<r_4\) for \(\log k>4\),
invariance and nesting follow directly from \eqref{eq:Qij}. Moreover,
\(\operatorname{dist}(x^j,M)=1-\sqrt{1-\varepsilon^2}\le\varepsilon^2\).
Combining this bound with \eqref{eq:ball-Kelvin-nested} and \eqref{eq:covering}
yields \eqref{eq:outer-shell-separation}, so \(Q_1\subset\Omega_{\sigma_0/4}\).
By \eqref{eq:projected-endpoints}, \(t\ge t_1>2\) and \(\alpha<1/2\).
Hence, by \eqref{eq:ball-Kelvin-nested} and \eqref{eq:dk},
\[
 \fr{2(r_4+Cr_4^2)}{d_k}\le Ckr_4=Ck^{1+\alpha-t}\log k\le Ck^{-1/2}\log k=o(1),
\]
so the \(Q_{4,j}\) are pairwise disjoint for large \(k\).
\end{proof}

\subsection{Rescaled variables and summation estimates}\label{subsec:summation}

Write \(y=\varepsilon x\), \(\widetilde D=\varepsilon^{-1}D\) for any
region \(D\), and \(\widetilde x^j=x^j/\varepsilon\). Set
\[
\widetilde U_{\varepsilon,j}(x)=c_N(1+|x-\widetilde x^{j}|^2)^{-\fr{N-2}{2}}.
\]

By \eqref{eq:bubble}, the critical rescaling is
\[
 \widetilde v_*(x)=\varepsilon^{\fr{N-2}2}v_*(\varepsilon x)
 =\sum_{j=1}^k\widetilde U_{\varepsilon,j}(x),\qquad
 \Delta_x\widetilde v_*(x)=\varepsilon^{\fr{N+2}2}(\Delta v_*)(\varepsilon x).
\]

The rescaled centres lie on the circle of radius
\(\sqrt{1-\varepsilon^2}/\varepsilon\) and, by \(\sin s\ge2s/\pi\) for \(0\le s\le\pi/2\),
\begin{equation}\label{eq:center-distance}
|\widetilde x^{1}-\widetilde x^{1+j}|
=\fr{2\sqrt{1-\varepsilon^2}}{\varepsilon}\sin\fr{\pi j}{k}
\ge\fr{4\sqrt{1-\varepsilon^2}}{k\varepsilon}\,j,
\qquad 1\le j\le\fr k2 .
\end{equation}

\begin{Lem}\label{lemB1}
Let \(a,b\ge0\) and \(0\le s\le b\).
If \(x^i\ne x^j\) and \(|y-x^i|\le|y-x^j|\), then
\[
\fr{1}{(1+|y-x^i|)^{a}(1+|y-x^j|)^{b}}
\le
\fr{2^{s}}{(1+|x^i-x^j|)^{s}}
\fr{1}{(1+|y-x^i|)^{a+b-s}}.
\]
\end{Lem}

\begin{proof}
Since \(1+|y-x^j|\ge1+|y-x^i|\) and
\(2(1+|y-x^j|)\ge1+|x^i-x^j|\) by the triangle inequality,
\[
 (1+|y-x^j|)^b\ge
 (1+|y-x^i|)^{b-s}\left(\fr{1+|x^i-x^j|}2\right)^s
\]
(cf.\ \cite[Lemma~A.1]{GGZ2025} and~\cite{wei2010infinitely}).
\end{proof}

\begin{Lem}
Let \(\bar\tau\) be defined by \eqref{eq:eps-range} and let
\(t\in[t_1,t_2]\), \(\varepsilon=k^{-t}\). Then for every \(\tau\ge\bar\tau\) and
every \(x\in\mathbb R^N\),
\begin{equation}\label{key3t}
\sum_{i=1}^{k}\fr{1}{(1+|x-\widetilde x^{i}|)^{\tau}}
\le 1+2^{\tau}\sum_{i=2}^{k}\fr{1}{|\widetilde x^{1}-\widetilde x^{i}|^{\tau}}
\le C_\tau .
\end{equation}
If \(\tau>1\) and \(|x-\widetilde x^{1}|=\min_j|x-\widetilde x^{j}|\), then
\begin{equation}\label{key3r}
\sum_{i=2}^{k}\fr{1}{(1+|x-\widetilde x^{i}|)^{\tau}}
\le 2^{\tau}\sum_{i=2}^{k}\fr{1}{|\widetilde x^{1}-\widetilde x^{i}|^{\tau}}
\le C_\tau(k\varepsilon)^{\tau}.
\end{equation}
The constants in \eqref{key3t} and \eqref{key3r} are uniform in \(k,t,x\) for each fixed \(\tau\).
\end{Lem}

\begin{proof}
After a rotation, we may assume that \(\widetilde x^1\) is nearest to \(x\). Then
\(2|x-\widetilde x^i|\ge|\widetilde x^1-\widetilde x^i|\)
for \(i\ne1\), which proves the first inequalities in \eqref{key3t} and \eqref{key3r}.
At cyclic distance \(j\) from the first vertex, the indices are
\(1+j\) and \(k+1-j\) for \(1\le j\le k/2\). They coincide only
when \(2j=k\). By \eqref{eq:center-distance} and integral comparison,
\[
\sum_{i=2}^{k}\fr{1}{|\widetilde x^{1}-\widetilde x^{i}|^{\tau}}
\le
2\Bigl(\fr{k\varepsilon}{4\sqrt{1-\varepsilon^2}}\Bigr)^{\tau}
\sum_{1\le j\le k/2}\fr{1}{j^{\tau}}
\le\begin{cases}
 C_\tau k^{1-t\tau}\le C_\tau,&\tau<1,\\
 Ck\varepsilon\log k=o(1),&\tau=1,\\
 C_\tau(k\varepsilon)^\tau,&\tau>1.
 \end{cases}
\]
Here \(t\tau\ge t_1\bar\tau=1\). Since \(t_1>2\),
\(k\varepsilon\log k\le k^{1-t_1}\log k=o(1)\).
In particular, \(k\varepsilon^{\bar\tau}\le1\) throughout
\eqref{eq:eps-range}. The corresponding choice of reciprocal scale in
\cite[p.~3]{GGZ2025} is \(\mu=k^{1/\tau_1}\), so \(k\mu^{-\tau_1}=1\).
\end{proof}

\begin{Cor}
For fixed \(\tau>1\), with \(\zeta(\tau)=\sum_{j=1}^\infty j^{-\tau}\), the sharper asymptotic formula is
\begin{equation}\label{eq:zeta}
\sum_{i=2}^{k}\fr{1}{|\widetilde x^{1}-\widetilde x^{i}|^{\tau}}
=\fr{2\zeta(\tau)}{(2\pi)^{\tau}}(k\varepsilon)^{\tau}(1+o(1)) .
\end{equation}
In the original variables, \eqref{eq:zeta} becomes
\begin{equation}\label{eq:zeta-original}
\sum_{i=2}^{k}\fr{1}{|x^{i}-x^{1}|^{\tau}}
=\fr{2\zeta(\tau)}{(2\pi)^{\tau}}\,k^{\tau}(1+o(1)),
\qquad \tau>1.
\end{equation}
\end{Cor}

\begin{proof}
For \(1\le j\le k/2\), \(k\sin(\pi j/k)\ge2j\).
Pairing \(j\) with \(k-j\), we apply dominated convergence to obtain
\[
 k^{-\tau}\sum_{j=1}^{k-1}\sin^{-\tau}\!\fr{\pi j}{k}
 =2\sum_{1\le j<k/2}\left(k\sin\fr{\pi j}{k}\right)^{-\tau}
  +\mathbf1_{\{2\mid k\}} k^{-\tau}
 \longrightarrow 2\pi^{-\tau}\zeta(\tau).
\]
Since \((1-\varepsilon^2)^{-\tau/2}=1+O_\tau(k^{-2t_1})\),
the distance formula \eqref{eq:center-distance} converts this limit into \eqref{eq:zeta}.
Multiplication by \(\varepsilon^{-\tau}\) then recovers \eqref{eq:zeta-original}.
\end{proof}

\begin{Cor}
Let \(\bar\tau\) be as in \eqref{eq:eps-range}. For \(\tau\ge\bar\tau\) and
\(\theta>1\), we have
\begin{equation}\label{tau1a}
\Bigl(\sum_{i=i_0}^{k}\fr{1}{(1+|x-\widetilde x^i|)^{\tau}}\Bigr)^{\theta}
\le
C\sum_{i=i_0}^{k}\fr{1}{(1+|x-\widetilde x^i|)^{\tau\theta-(\theta-1)\bar\tau}},
\end{equation}
for every \(1\le i_0\le k\).
\end{Cor}

\begin{proof}
Applying H\"older's inequality with exponents \(\theta\) and \(\theta/(\theta-1)\), we find
\[
\Bigl(\sum_{i=i_0}^{k}\fr{1}{(1+|x-\widetilde x^i|)^{\tau}}\Bigr)^{\theta}
\le
\sum_{i=i_0}^{k}\fr{1}{(1+|x-\widetilde x^i|)^{\tau\theta-(\theta-1)\bar\tau}}
\Bigl(\sum_{i=i_0}^{k}\fr{1}{(1+|x-\widetilde x^i|)^{\bar\tau}}\Bigr)^{\theta-1}.
\]
The sum with exponent \(\bar\tau\) is bounded by \eqref{key3t}.
\end{proof}

For \(\tau>0\) define
\begin{equation*}
\varpi_{\tau}(x):=\sum_{j=1}^{k}\fr{1}{(1+|x-\widetilde x^j|)^{\tau}} .
\end{equation*}
For \(i_0=1\), \eqref{tau1a} takes the form
\begin{equation}\label{varpi2}
\varpi_{\tau}^{\theta}\le C\,\varpi_{\tau\theta-(\theta-1)\bar\tau},
\qquad \tau\ge\bar\tau,\ \theta>1.
\end{equation}
Note that \(\varpi_\tau\) is decreasing in \(\tau\). Moreover, for
\(x\in\mathbb R^N\setminus\widetilde Q_1\) and \(0<\tau'<\tau\),
\begin{equation}\label{varpi1}
\varpi_{\tau}\le k^{\alpha(\tau'-\tau)}\varpi_{\tau'},
\end{equation}
because \(1+|x-\widetilde x^j|\ge k^{\alpha}\) on \(\widetilde Q_1^{c}\).

\begin{Lem}\label{lemB5}
There is \(C>0\), independent of \(k\), \(t\) and \(\varepsilon\), such that for
\(N\ge5\)
\begin{equation}\label{eq:lemB5}
\left|
\widetilde v_{*}^{\,2^{*}-1}
-\sum_{i=1}^{k}\widetilde U_{\varepsilon,i}^{2^{*}-1}
\right|
\le
C(k\varepsilon)^{\fr N2}
\sum_{j=1}^{k}\fr{1}{(1+|x-\widetilde x^j|)^{\fr N2+2}} .
\end{equation}
\end{Lem}

\begin{proof}
Relabel the centres so that \(\widetilde x^1\) is nearest to \(x\).
For \(1<\tau\le N-2\), use \((1+r)^2\le2(1+r^2)\) for \(r\ge0\),
Lemma~\ref{lemB1} with \((a,b,s)=(0,N-2,\tau)\) and \eqref{eq:zeta} to deduce
\begin{equation}\label{eq:A2-weiyan}
 \sum_{j\ne1}\widetilde U_{\varepsilon,j}(x)
 \le \fr{C\sum_{j\ne1}|\widetilde x^j-\widetilde x^1|^{-\tau}}
           {(1+|x-\widetilde x^1|)^{N-2-\tau}}
 \le \fr{C(k\varepsilon)^\tau}
           {(1+|x-\widetilde x^1|)^{N-2-\tau}} .
\end{equation}

Since \(2(2^*-1)\le14/3<N\), both
\(\tau=N/2\) and \(\tau=N/[2(2^*-1)]\)
are admissible. For \(a,b\ge0\) we have
\(b^{2^*-1}\le(a+b)^{2^*-1}-a^{2^*-1}
\le C(a^{2^*-2}b+b^{2^*-1})\). For the interaction of the nearest bubble with the others, apply
\eqref{eq:A2-weiyan} with the first exponent for the linear term and the second for the power \(2^*-1\). Thus
\begin{equation}\label{eq:A2-algebra}
\begin{aligned}
 0\le \widetilde v_*^{\,2^*-1}
       -\sum_{i=1}^k\widetilde U_{\varepsilon,i}^{2^*-1}
 \le&\; C\bigg[
 (1+|x-\widetilde x^1|)^{-4}\sum_{j\ne1}\widetilde U_{\varepsilon,j}
 +\Big(\sum_{j\ne1}\widetilde U_{\varepsilon,j}\Big)^{2^*-1}\bigg]\\
 \le&\; C(k\varepsilon)^{N/2}(1+|x-\widetilde x^1|)^{-N/2-2},
\end{aligned}
\end{equation}
which implies \eqref{eq:lemB5}.
\end{proof}

\section{The outer problem and a priori estimates}\label{sec:3}

\subsection{The outer problem and preliminary estimates}

With \(\gamma\) as in Lemma~\ref{lem:parameters}, define the set of admissible
boundary data
\begin{equation}\label{eq:Lambda-k}
\Lambda_k=
\set{
(\psi_0,\phi_0)\in H\times H
\;\middle|\;
\begin{aligned}
\|\nabla\psi_0\|_{L^2(P_1)}
+\|\psi_0\|_{L^\infty(\partial P_1)}
\le&\; k^{-\gamma}(\log k)^N,\\
\|\nabla\phi_0\|_{L^2(Q_1)}
+\|\phi_0\|_{L^\infty(\partial Q_1)}
\le&\; k^{-\gamma}(\log k)^N
\end{aligned}
}.
\end{equation}
We solve
\begin{equation}\label{eq15}
\left\{\begin{aligned}
-\Delta u =&\; |u|^{2^{*}-2}u- |v|^{\fr{2^{*}}{2}}|u|^{\fr{2^{*}}{2}-2}u,
 && \text{in }\mathbb R^N\setminus P_1,\\[2mm]
-\Delta v =&\; |v|^{2^{*}-2}v- |u|^{\fr{2^{*}}{2}}|v|^{\fr{2^{*}}{2}-2}v,
 && \text{in }\mathbb R^N\setminus Q_1,
\end{aligned}\right.
\end{equation}
with
\begin{equation}\label{boundary}
u=\psi_0+u_*\quad\text{in }P_1,
\qquad
v=\phi_0+v_*\quad\text{in }Q_1,
\end{equation}
under the smallness conditions
\begin{equation}\label{u}
(2^{*}-1)\|u\|^{2^*-2}_{L^{2^*}(\mathbb R^N\setminus P_1)}<\fr{\mathcal S}{4},
\qquad
(2^{*}-1)\|v\|^{2^*-2}_{L^{2^*}(\mathbb R^N\setminus Q_1)}<\fr{\mathcal S}{4}.
\end{equation}
Here \(\mathcal S\) is the optimal Sobolev constant in
\begin{equation}\label{So}
\mathcal S\,\|u\|_{L^{2^*}(\mathbb R^N)}^{2}
\le \|\nabla u\|_{L^2(\mathbb R^N)}^{2},
\qquad u\in D^{1,2}(\mathbb R^N).
\end{equation}

For complements we use the interior as the domain of the equation
and of the associated Dirichlet space.
Boundary inequalities concern traces, and pointwise bounds for weak
solutions hold almost everywhere.

\begin{Lem}\textup{(cf.~\cite[Lemma 2.5]{GGZ2025})}
Let \(\Omega\subset\mathbb R^N\) be an open set with Lipschitz boundary and let
\(\varphi\in L^{N/2}(\Omega)\) satisfy \(\|\varphi\|_{L^{N/2}(\Omega)}<\mathcal S\).
Let \(v_1\in D_{\rm loc}^{1,2}(\Omega)\cap C(\overline\Omega)\),
\(v_1\ge0\), and \(v_2\in D^{1,2}(\Omega)\cap C(\overline\Omega)\). If
\[
-\Delta(v_2-v_1)-\varphi(v_2-v_1)\le0\quad\text{in }\Omega
\]
in the weak sense and \(v_2\le v_1\) on \(\partial\Omega\), then
\(v_2\le v_1\) in \(\Omega\).
\end{Lem}

\begin{proof}
Let \(w=v_2-v_1\), and choose \(0\le\eta_R\le1\) equal to one on \(B_R\),
supported in \(B_{2R}\), with \(|\nabla\eta_R|\le C/R\).
For \(\delta>0\), the test function \(\eta_R^2(w-\delta)_+\) is compactly
supported in \(\Omega\).
Testing and using \eqref{So}, we obtain
\[
 \mathcal S\|\eta_R(w-\delta)_+\|_{2^*}^2
 \le \int_\Omega\varphi w(w-\delta)_+\eta_R^2
      +\int_\Omega(w-\delta)_+^2|\nabla\eta_R|^2 .
\]
Since \(0\le(w-\delta)_+\le w_+\le |v_2|\), we may pass to the limit as
\(\delta\downarrow0\) by dominated convergence. Applying H\"older's inequality, we deduce
\[
 (\mathcal S-\|\varphi\|_{L^{N/2}(\Omega)})
 \|\eta_R w_+\|_{L^{2^*}(\Omega)}^2
 \le\int_\Omega w_+^2|\nabla\eta_R|^2
 \le C\|v_2\|_{L^{2^*}(\Omega\setminus B_R)}^2\longrightarrow0.
\]
Thus \(w_+=0\).
\end{proof}

We first estimate the contribution of the bubbles outside \(Q_1\).

\begin{Lem}\label{lem:outer-count}
Set \(\widetilde{d}(x)=\min_i|x-\widetilde x^i|\) in rescaled coordinates.
For \(\tau>1\), uniformly in \(x\in\R^N\) and \(t\in[t_1,t_2]\),
\begin{equation}\label{eq:outer-count}
 \varpi_\tau(x)\asymp\fr{1+\min\{k,k\varepsilon(1+\widetilde{d}(x))\}}{(1+\widetilde{d}(x))^\tau}.
\end{equation}
Moreover,
\begin{equation}\label{eq:outer-small}
\begin{aligned}
 \int_{Q_1^c}|v_*|^{2^*}\le C \int_{\widetilde Q_1^c}\varpi_{N-2}^{2^*}
 \le&\; C k^{1-\alpha N}+C k^{2^*}(k\varepsilon)^N=o(1),\\
 \int_{Q_1^c}|\nabla v_*|^2
 \le C \int_{\widetilde Q_1^c}\varpi_{N-1}^{2}
 \le&\; C k^{1-\alpha(N-2)}+C k^2(k\varepsilon)^{N-2}=o(1).
\end{aligned}
\end{equation}
\end{Lem}

\begin{proof}
If \(\widetilde x^i\) is at cyclic distance \(j\)
from a nearest vertex, the triangle inequality and \eqref{eq:center-distance} imply
\[
 \max\{\widetilde{d}(x),c j/(k\varepsilon)\}\le|x-\widetilde x^i|\le \widetilde{d}(x)+2\pi j/(k\varepsilon).
\]
Summing over \(j\) and using integral comparison, we find
\[
\begin{aligned}
 (1+\widetilde d)^\tau\varpi_\tau(x)
 \asymp&\; \sum_{0\le j\le k/2}\left(1+\fr j{k\varepsilon(1+\widetilde d)}\right)^{-\tau}\\
 \asymp&\; 1+\int_0^{k/2}\left(1+\fr r{k\varepsilon(1+\widetilde d)}\right)^{-\tau}dr\\
 =&\; 1+\fr{k\varepsilon(1+\widetilde d)}{\tau-1}
 \left[1-\left(1+\fr1{2\varepsilon(1+\widetilde d)}\right)^{1-\tau}\right]\\
 \asymp&\; 1+\min\{k,k\varepsilon(1+\widetilde d)\},
\end{aligned}
\]
where the last comparison uses \(1-(1+r)^{1-\tau}\asymp\min\{r,1\}\) for \(r\ge0\).
If \(\widetilde{d}\le(k\varepsilon)^{-1}\), then \eqref{eq:outer-count} implies
\(\varpi_\tau\le C(1+\widetilde{d})^{-\tau}\).
When \(\widetilde{d}>(k\varepsilon)^{-1}\), we instead use
\(\varpi_\tau^p\le k^{p-1}\varpi_{p\tau}\) for \(p\ge1\).
For \((p,\tau)\in\{(2^*,N-2),(2,N-1)\}\), we have \(p\tau>N\) and
\(\widetilde d\ge k^\alpha\) on \(\widetilde Q_1^c\). Integrating in polar
coordinates about each centre, we obtain
\[
\begin{aligned}
 \int_{\widetilde Q_1^c}\varpi_\tau^p
 \le&\; C k\int_{k^\alpha}^\infty r^{N-1-p\tau}\,dr
    +C k^p\int_{(k\varepsilon)^{-1}}^\infty r^{N-1-p\tau}\,dr\\
 \le&\; C k^{1-\alpha(p\tau-N)}+Ck^p(k\varepsilon)^{p\tau-N}.
\end{aligned}
\]
Since \(\widetilde v_*\le C\varpi_{N-2}\) and
\(|\nabla_x\widetilde v_*|\le C\varpi_{N-1}\), we recover the bounds in the original variables by scale invariance. This proves
\eqref{eq:outer-small}.
For \(\alpha>2/N\) and \(t\ge t_1>2\), the four terms in \eqref{eq:outer-small}
all decay, as \(\alpha(N-2)>1\) and \(2^*<N\).
\end{proof}

\begin{Lem}\label{lem:threshold}
Let \(\Omega\subset\mathbb R^N\) be open and let
\(z\in D^{1,2}_0(\Omega)\) satisfy
\begin{equation}\label{eq:threshold-identity}
\int_\Omega|\nabla z|^{2}\le\int_\Omega|z|^{2^*}.
\end{equation}
Then either \(z=0\) a.e.\ in \(\Omega\), or
\[
\|z\|_{L^{2^*}(\Omega)}\ge\mathcal S^{\fr{N-2}{4}} .
\]
\end{Lem}

\begin{proof}
For \(z\ne0\), \eqref{So} and \eqref{eq:threshold-identity} imply
\(\mathcal S\le\|z\|_{L^{2^*}(\Omega)}^{4/(N-2)}\), as claimed.
\end{proof}

\begin{Lem}\label{cos}
For sufficiently small \(\sigma>0\) and \(0\le\varrho(y)\le3\sigma/2\),
in particular on \(\Omega_\sigma\cup\Omega_\sigma^*\),
\[
-\Delta\left[\cos\left(\fr{\varrho}{\sigma}\right)\right]
\ge\fr{1}{2\sigma^2}\cos\left(\fr{\varrho}{\sigma}\right).
\]
\end{Lem}

\begin{proof}
On \(\Omega_\sigma\cup\Omega_\sigma^{*}\) one has
\(0\le\varrho\le\sigma/(1-\sigma)\le3\sigma/2\), and \(\cos(\varrho/\sigma)\) is \(C^2\)
across \(M\) because \(\varrho^2=(|y'|-1)^2+|y''|^2\) is smooth there. For
\(0<\varrho\le3\sigma/2\), we have
\begin{equation}\label{eq:tube-rho-lap}
|\nabla\varrho|^2= 1,\quad
 \Delta\varrho= \fr1\varrho\left(N-2+\fr{|y'|-1}{|y'|}\right)
 \ge\fr1\varrho\left(N-2-\fr{\varrho}{1-\varrho}\right)>0 .
\end{equation}
Since \(0<\varrho/\sigma\le3/2<\pi/2\),
\[
-\Delta\cos\Bigl(\fr{\varrho}{\sigma}\Bigr)
=\fr{1}{\sigma^2}\cos\Bigl(\fr{\varrho}{\sigma}\Bigr)
+\fr{1}{\sigma}\sin\Bigl(\fr{\varrho}{\sigma}\Bigr)\Delta\varrho
\ge\fr{1}{\sigma^2}\cos\Bigl(\fr{\varrho}{\sigma}\Bigr) .
\]
The lower bound for \(-\Delta\cos(\varrho/\sigma)\) extends to \(M\) by continuity.
\end{proof}

\begin{Lem}
For \(\bar\tau\) as in \eqref{eq:eps-range} and all sufficiently large \(k\),
\begin{equation}\label{10'}
-\Delta\varpi_{N-2}
\ge
C k^{\alpha\left(1-\fr{4\bar\tau}{N-2}\right)}
\varpi_{N-2}^{2^*-1}
\qquad\text{in }\mathbb R^N\setminus\widetilde Q_1 .
\end{equation}
Moreover, for each fixed \(\tau\in[\fr N2-1+\bar\tau,N-2)\), we have
\begin{equation}\label{10}
-\Delta\varpi_{\tau}
\ge
C k^{\alpha\left(4-\fr{4\tau}{N-2}\right)}
\varpi_{N-2}^{2^*-2}\varpi_{\tau}
+\frac12\tau(N-2-\tau)\varpi_{\tau+2}
\end{equation}
in \(\mathbb R^N\setminus\widetilde Q_1\), and
\begin{equation}\label{11}
-\Delta\varpi_{\tau}
\ge
\fr{c}{\sigma_0^2}\varepsilon^2\varpi_{\tau}
+\frac12\tau(N-2-\tau)\varpi_{\tau+2}
\end{equation}
in \(\mathbb R^N\setminus(\widetilde P_1\cup\widetilde Q_1)\).
\end{Lem}

\begin{proof}
For \(0<\tau\le N-2\) and \(x\ne0\), the radial Laplacian satisfies
\begin{equation}\label{Delta1}
-\Delta(1+|x|)^{-\tau}
=\tau(1+|x|)^{-\tau-2}
\left(\fr{N-1}{|x|}+N-2-\tau\right).
\end{equation}
On \(\widetilde Q_1^c\), \eqref{Delta1}, \eqref{varpi2} and \eqref{varpi1} imply
\[
\begin{aligned}
 -\Delta\varpi_{N-2}
 =&\; (N-1)(N-2)\sum_{i=1}^k
 \fr{1}{|x-\widetilde x^i|(1+|x-\widetilde x^i|)^N}\\
 \ge&\; (N-1)(N-2)\varpi_{N+1}
 \ge c k^{\alpha(1-4\bar\tau/(N-2))}\varpi_{N-2}^{2^*-1}.
\end{aligned}
\]
For the last inequality we used \eqref{varpi2} in the form \(\varpi_{N-2}^{2^*-1}\le C\varpi_{N+2-4\bar\tau/(N-2)}\)
and the bound \(\bar\tau=1/t_1<1/2<(N-2)/4\) from Lemma~\ref{lem:parameters}. This proves \eqref{10'}.

For \(\tau\in[\fr N2-1+\bar\tau,N-2)\), \eqref{Delta1} implies
\(-\Delta\varpi_\tau\ge\tau(N-2-\tau)\varpi_{\tau+2}\). Since \(\tau\ge(N-2)/2+\bar\tau\),
\eqref{varpi1} and \eqref{varpi2} imply
\[
 k^{\alpha(4-4\tau/(N-2))}\varpi_{N-2}^{2^*-2}\varpi_\tau
 \le\varpi_\tau^{2^*-1}
 \le C\varpi_{\tau+4(\tau-\bar\tau)/(N-2)}
 \le C\varpi_{\tau+2}.
\]
Reserving half of the lower bound for \(-\Delta\varpi_\tau\) proves \eqref{10}.

For \(y=\varepsilon x\in(P_1\cup Q_1)^c\), the angular spacing in \eqref{eq:polygon} implies
\[
 \min_{1\le j\le k}\left|\left(\fr{y'}{|y'|},0\right)
 -\fr{x^j}{\sqrt{1-\varepsilon^2}}\right|
 \le 2\sin\fr{\pi}{2k}\le\fr{\pi}{k}.
\]
Hence
\[
\varepsilon(1+\widetilde{d}(x))
 \le \varepsilon+\varrho(y)+\fr{\pi}{k}+1-\sqrt{1-\varepsilon^2}
 \le \varepsilon+\fr{\sigma_0}{1-\sigma_0}+\fr{\pi}{k}+\varepsilon^2\le C\sigma_0 .
\]
Thus, by \eqref{eq:outer-count},
\[
 \fr{\varpi_{\tau+2}}{\varpi_\tau}\ge c(1+\widetilde{d})^{-2}
 \ge c\varepsilon^2/\sigma_0^2 .
\]
Now \eqref{11} follows from \eqref{Delta1}.
\end{proof}

\begin{Lem}\label{lem1}
Let \((u,v)\in D^{1,2}(\R^N)^2\) satisfy \eqref{boundary} and \eqref{u}
for data in \eqref{eq:Lambda-k}. Assume that, in the weak sense,
\begin{equation}\label{subsolution}
\left\{\begin{aligned}
 -\Delta|u|\le&\; |u|^{2^{*}-1} &&\text{in }\mathbb R^N\setminus P_1,\\
 -\Delta|v|\le&\; |v|^{2^{*}-1} &&\text{in }\mathbb R^N\setminus Q_1 .
\end{aligned}\right.
\end{equation}
In particular, \eqref{subsolution} holds for every weak solution of \eqref{eq15}.
For sufficiently small fixed \(\sigma_0\) and sufficiently large \(k\), there are constants \(A,B>0\), independent of \(\sigma_0\), \(k\), \(t\) and
\((\psi_0,\phi_0)\), such that
\begin{equation}\label{eq:lem1}
|u(y)|\le A\quad\text{a.e. on }P_1^c,
\qquad
|v(y)|\le B\sum_{i=1}^{k}\fr{\varepsilon^{\fr{N-2}{2}}}{(\varepsilon+|y-x^i|)^{N-2}}
\quad\text{a.e. on }Q_1^c .
\end{equation}
\end{Lem}

\begin{proof}
Since \((2^*-1)2N/(N+2)=2^*\), H\"older's inequality places
the right-hand sides of \eqref{eq15} in \(L^{2N/(N+2)}\).
The coupling terms are nonpositive after multiplication by the signs of \(u\) and \(v\), respectively.
Kato's inequality therefore implies \eqref{subsolution}.

By \eqref{eq:Lambda-k}, both boundary perturbations are \(o(1)\).
Since \(u_*\) is bounded, we can fix \(A>0\) such that
\(|u|\le u_*+|\psi_0|\le A\cos(8/7)\) on \(\partial P_1\) for all large
\(k\). Choose \(\sigma_0\le1/8\) so small that Lemma~\ref{cos} applies and
\(A^{2^*-2}\le1/(2\sigma_0^2)\). On \(\partial P_1\),
\(\varrho\le\sigma_0/(1-\sigma_0)\le8\sigma_0/7\), so
\(A\cos(\varrho/\sigma_0)\ge A\cos(8/7)\ge|u|\).
By Lemma~\ref{cos}, in \(P_1^c\),
\begin{equation}\label{eq:outer-cosine-super}
 -\Delta\big[A\cos(\varrho/\sigma_0)\big]
 \ge\fr{A}{2\sigma_0^2}\cos(\varrho/\sigma_0)
 \ge\big[A\cos(\varrho/\sigma_0)\big]^{2^*-1}.
\end{equation}
Set \(z=(|u|-A\cos(\varrho/\sigma_0))_{+}\in D^{1,2}_0(P_1^c)\).
Subtract \eqref{eq:outer-cosine-super} from the first inequality in \eqref{subsolution} and test with \(z\).
By the mean value theorem on \(\{z>0\}\) and \eqref{u},
\[
\mathcal S\|z\|_{L^{2^*}}^{2}
 \le \int_{P_1^c}|\nabla z|^2
 \le (2^*-1)\int_{P_1^c}|u|^{2^*-2}z^2
 \le (2^*-1)\|u\|_{L^{2^*}(P_1^c)}^{2^*-2}\|z\|_{L^{2^*}}^2
 \le\tfrac14\mathcal S\|z\|_{L^{2^*}}^2 .
\]
Hence \(|u|\le A\cos(\varrho/\sigma_0)\le A\).

For the second component, set
\(\mathcal V(y)=B\varepsilon^{-(N-2)/2}\varpi_{N-2}(y/\varepsilon)\).
On \(\partial Q_1\), by \eqref{eq:ball-Kelvin-nested} and
\eqref{eq:outer-count},
\[
 v_*\asymp\mathcal V/B\asymp\varepsilon^{-(N-2)/2}k^{-\alpha(N-2)}
 =k^{(N-2)(t/2-\alpha)}\to\infty,
\]
where the divergence follows from \(t/2-\alpha>1/2\).
Choose \(B\) fixed with \(\mathcal V\ge|v|\) there. By \eqref{10'},
for all large \(k\) we have
\[
\begin{aligned}
 (-\Delta_y\mathcal V)(\varepsilon x)=&\; B\varepsilon^{-(N+2)/2}(-\Delta_x\varpi_{N-2})(x)\\
 \ge&\;
 c B^{2-2^*} k^{\alpha(1-4\bar\tau/(N-2))}
 \mathcal V^{2^*-1}(\varepsilon x)\ge\mathcal V^{2^*-1}(\varepsilon x)
 \quad\text{for }\varepsilon x\in Q_1^c .
\end{aligned}
\]
For fixed \(k,\varepsilon\),
\(\mathcal V+|y||\nabla\mathcal V|=O_{k,\varepsilon}(|y|^{2-N})\)
at infinity. Thus \(z=(|v|-\mathcal V)_{+}\) has finite energy and zero trace.
Since \(0\le z\le |v|\), we have
\[
 R^{-2}\int_{B_{2R}\setminus B_R}z^2
 \le C\|v\|_{L^{2^*}(\R^N\setminus B_R)}^2\to0 .
\]
Using cutoffs at infinity and the trace theorem on bounded
Lipschitz domains, we conclude that \(z\in D^{1,2}_0(Q_1^c)\).
Testing the second inequality in \eqref{subsolution} with \(z\)
and using the supersolution inequality for \(\mathcal V\), we obtain
\[
 \int_{Q_1^c}|\nabla z|^2\le (2^*-1)\|v\|_{L^{2^*}(Q_1^c)}^{2^*-2}\|z\|_{L^{2^*}}^2
 \le\tfrac14\mathcal S\|z\|_{L^{2^*}}^2 .
\]
Hence \(z=0\), proving \eqref{eq:lem1}.
\end{proof}

\subsection{Solvability of the outer problem}

\begin{Prop}\label{prop:outer-solvability}
For sufficiently small fixed \(\sigma_0\), large \(k\) and each datum in
\eqref{eq:Lambda-k}, \eqref{eq15}--\eqref{u} admit a unique weak solution
\((u,v)\in H\times H\). Moreover,
\begin{equation}\label{eq:outer-critical-bounds}
 \|u\|_{L^{2^*}(P_1^c)}^{2^*-2}\le C\sigma_0^{2(N-1)/N},\qquad
 \|v\|_{L^{2^*}(Q_1^c)}^{2^*-2}
 \le C\|v_*\|_{L^{2^*}(Q_1^c)}^{2^*-2}=o(1)
\end{equation}
uniformly for \(t\in[t_1,t_2]\) and all data in \(\Lambda_k\).
\end{Prop}
\begin{proof}
\textit{Step 1. Construction of a trial pair.}
Replace \(\phi_0\) off \(Q_1\) by a reflection and cutoff in
\(\bigcup_j B_{3r_1}(x^j)\). By \eqref{eq:inverted-ball},
\[
 \fr1{r_1}\left|\fr{x^j}{1-\varepsilon^2-r_1^2}-x^j\right|=O(r_1),
 \qquad \fr1{1-\varepsilon^2-r_1^2}=1+O(r_1^2).
\]
In coordinates centred at \(x^j\) and scaled by \(r_1\), the two
spheres have radial graphs \(1\) and \(1+O(r_1)\), the latter
with tangential derivative \(O(r_1)\) by \eqref{eq:inverted-ball}.
Their maximum is uniformly Lipschitz and bounded away from zero.
Radial reflection across this maximum is therefore uniformly
bi-Lipschitz in a collar of fixed rescaled width.
Apply the divergence theorem to \((y-x^j)|\phi_0|^2\) on \(Q_{1,j}\)
and use Young's inequality on the cross term. Then
\[
 \fr N2\int_{Q_{1,j}}|\phi_0|^2
 \le Cr_1\int_{\partial Q_{1,j}}|\phi_0|^2
       +Cr_1^2\int_{Q_{1,j}}|\nabla\phi_0|^2 .
\]
We rescale the reflection estimate and sum over \(j\) to conclude that
\begin{equation}\label{eq:trial-Q1-extension}
\begin{aligned}
 \int_{Q_1^c}|\nabla\phi_0|^2
 \le&\; C\int_{Q_1}(|\nabla\phi_0|^2+r_1^{-2}|\phi_0|^2)
 \le C\int_{Q_1}|\nabla\phi_0|^2+Cr_1^{-1}\int_{\partial Q_1}|\phi_0|^2\\
 \le&\; C\int_{Q_1}|\nabla\phi_0|^2+
 Ckr_1^{N-2}\|\phi_0\|_{L^\infty(\partial Q_1)}^2=o(1).
\end{aligned}
\end{equation}
By \eqref{eq:distance-inversion}, along each unit normal ray from \(M\),
\[
 \partial P_1=\{y:\varrho(y)=\max\{\sigma_0,\sigma_0|y|\}\},\qquad
 \partial_{\varrho}(\varrho-\sigma_0|y|)\ge1-\sigma_0>0.
\]
Reflect \(\psi_0|_{P_1}\) across this Lipschitz graph and cut off the
extension for \(\varrho<\sigma_0/2\). The reflected radii are at most
\(2\sigma_0/(1-\sigma_0)-\sigma_0/2<2\sigma_0\) for \(\sigma_0\le1/8\).
Along each normal ray, the volume density is comparable to
\(\sigma_0^{N-2}\) on \(\sigma_0/2\le\varrho\le2\sigma_0\).
Applying the Cauchy--Schwarz inequality along each ray and integrating, we find
\[
 \int_{P_1\cap\Omega_{2\sigma_0}}|\psi_0|^2
 \le C\sigma_0^{N-1}\|\psi_0\|_{L^\infty(\partial P_1)}^2
      +C\sigma_0^2\int_{P_1\cap\Omega_{2\sigma_0}}|\nabla\psi_0|^2 .
\]
Consequently,
\begin{equation}\label{eq:trial-P1-extension}
\begin{aligned}
 \int_{\R^N}|\nabla\psi_0|^2
 \le&\; C\int_{P_1}|\nabla\psi_0|^2+C\sigma_0^{-2}
 \int_{P_1\cap\Omega_{2\sigma_0}}|\psi_0|^2\\
 \le&\; C_{\sigma_0}\left(\int_{P_1}|\nabla\psi_0|^2+
 \|\psi_0\|_{L^\infty(\partial P_1)}^2\right)=o(1).
\end{aligned}
\end{equation}
By \eqref{eq:trial-Q1-extension}, \eqref{eq:trial-P1-extension} and
\eqref{So}, both extensions are \(o(1)\) in \(L^{2^*}\).
Use \(v=v_*+\phi_0\) and \(u=\eta u_*+\psi_0\), with \(0\le\eta\le1,\ |\nabla\eta|\le C/r_1\),
\(\eta=0\) on \(\bigcup_jB_{2r_1}(x^j)\) and \(\eta=1\)
off \(\bigcup_j B_{3r_1}(x^j)\subset\Omega_{\sigma_0/2}\).
Then \eqref{boundary} holds and \(u=0\) in \(Q_1\). By the gradient bound on the cutoff and integration in normal coordinates,
\begin{equation}\label{eq:trial-cutoff}
\begin{aligned}
 \int_{\R^N} u_*^2|\nabla\eta|^2\le&\; Ckr_1^{N-2}\le Ck^{1-(t_1-\alpha)(N-2)}=o(1),\\
 |P_1^c|\le&\; |\Omega_{\sigma_0/(1-\sigma_0)}|
 =\fr{2\pi|S^{N-2}|}{N-1}
       \left(\fr{\sigma_0}{1-\sigma_0}\right)^{N-1}
 \le C\sigma_0^{N-1}.
\end{aligned}
\end{equation}
Using \eqref{eq:outer-small} and
\eqref{eq:trial-Q1-extension}--\eqref{eq:trial-cutoff}, we obtain
\begin{equation}\label{eq:trial-energy}
\begin{aligned}
 \int_{P_1^c} (|\nabla u|^2+|u|^{2^*})
 +\int_{Q_1^c} (|\nabla v|^2+|v|^{2^*})\le&\; C\sigma_0^{N-1}+o(1),\\
 \int_{\R^N}|uv|^{N/(N-2)}
 \le&\; \Big(\int_{\R^N}|u|^{2^*}\int_{Q_1^c}|v|^{2^*}\Big)^{1/2}=o(1).
\end{aligned}
\end{equation}

\smallskip
\noindent\textit{Step 2. Energy on the boundary of the ball.}
Consider the functional
\[
 \int_{P_1^c}\Big(\tfrac12|\nabla u|^2-\tfrac1{2^*}|u|^{2^*}\Big)
 +\int_{Q_1^c}\Big(\tfrac12|\nabla v|^2-\tfrac1{2^*}|v|^{2^*}\Big)
 +\frac{2}{2^*}\int_{\R^N} |uv|^{N/(N-2)}
\]
on the closed Dirichlet ball of radius \(R\) about the trial pair \((u,v)\), with
increments \((h,g)\in D_0^{1,2}(P_1^c)\times D_0^{1,2}(Q_1^c)\)
extended by zero, without imposing symmetry. By the Lipschitz trace theorem and cutoff
at infinity, these are precisely the finite-energy increments preserving \eqref{boundary}.
By \eqref{So} and \eqref{eq:trial-energy}, on the ball
\[
 \|u+h\|_{L^{2^*}(P_1^c)}+\|v+g\|_{L^{2^*}(Q_1^c)}
 \le C\sigma_0^{(N-1)/2^*}+o(1)+\sqrt{2/\mathcal S}\,R .
\]
For \(R\) small, then \(\sigma_0\) small and \(k\) large, \eqref{u} holds with
\(CR^{2^*}\le R^2/16\) and \(C\sigma_0^{N-1}+o(1)<R^2/16\).
On \(\int_{\R^N}(|\nabla h|^2+|\nabla g|^2)=R^2\), the coupling energy is nonnegative.
Using \(|a+b|^2\ge|b|^2/2-|a|^2\) and \eqref{So}, we bound the energy at
\((u+h,v+g)\) from below by
\begin{equation}\label{eq:trial-boundary}
 R^2/4-CR^{2^*}-C\sigma_0^{N-1}-o(1)
 \ge R^2/8>C\sigma_0^{N-1}+o(1),
\end{equation}
which exceeds the trial energy by \eqref{eq:trial-energy}.

\smallskip
\noindent\textit{Step 3. Strict convexity and existence.}
Let \((u\pm h,v\pm g)\) be any two pairs satisfying \eqref{boundary} and \eqref{u}.
Their segment \((u+sh,v+sg)\), \(|s|\le1\), satisfies both conditions by convexity of the two \(L^{2^*}\) norms.
By \eqref{So} and \eqref{u},
\begin{equation}\label{eq:trial-hessian}
 \int_{P_1^c}\!\left(|\nabla h|^2-(2^*-1)|u+sh|^{2^*-2}h^2\right)
 \ge\|\nabla h\|_2^2-\fr{\mathcal S}4\|h\|_{2^*}^2
 \ge\tfrac34\int_{P_1^c}|\nabla h|^2 ,
\end{equation}
and likewise for \(v,g\) on \(Q_1^c\).
For the mixed term, expand the product of the two endpoint averages and apply
convexity of \(|s|^{N/(N-2)}\) to each average. Thus
\[
\begin{aligned}
 & \fr{|(u+h)(v+g)|^{\fr N{N-2}}+|(u-h)(v-g)|^{\fr N{N-2}}}2-|uv|^{\fr N{N-2}}\\
 \ge&\; \underbrace{\fr{|u+h|^{\fr N{N-2}}-|u-h|^{\fr N{N-2}}}2}_{\mathfrak d_u(h)}
     \,\underbrace{\fr{|v+g|^{\fr N{N-2}}-|v-g|^{\fr N{N-2}}}2}_{\mathfrak d_v(g)} .
\end{aligned}
\]
Since \(h=0\) on \(P_1\) and \(1/N+1/2^*=1/2\),
we may integrate along the segment and apply Minkowski's and H\"older's inequalities
with \eqref{u} and \eqref{So} to obtain
\begin{equation}\label{eq:mixed-difference}
\left\|\mathfrak d_u(h)\right\|_2
 \le \fr{N}{2(N-2)}\int_{-1}^1
     \|u+sh\|_{L^{2^*}(P_1^c)}^{\fr2{N-2}}\|h\|_{2^*}\,ds
 \le \fr N{N-2}\fr{\|\nabla h\|_2}{2\sqrt{2^*-1}}.
\end{equation}
By symmetry, the estimate in \eqref{eq:mixed-difference} also holds for \(\mathfrak d_v(g)\). By Cauchy--Schwarz, the mixed contribution
to the average endpoint energy minus the midpoint energy is at least
\begin{equation}\label{eq:mixed-energy}
\begin{aligned} -\fr2{2^*}\|\mathfrak d_u(h)\|_2\|\mathfrak d_v(g)\|_2\ge&\; -\fr2{2^*}\left(\fr N{N-2}\right)^2
 \fr{\|\nabla h\|_2\|\nabla g\|_2}{4(2^*-1)}\\
 \ge&\; -\fr{N}{8(N+2)}\int_{\R^N}(|\nabla h|^2+|\nabla g|^2).\end{aligned}
\end{equation}
For the scalar terms, apply Taylor's formula with integral remainder to the energy along the segment.
The weight \((1-|s|)/2\) on \([-1,1]\) has integral \(1/2\).
Thus \eqref{eq:trial-hessian} and \eqref{eq:mixed-energy} bound the total difference from below by
\[
 \left(\fr3{8}-\fr{N}{8(N+2)}\right)
              \int_{\R^N} (|\nabla h|^2+|\nabla g|^2)
 =\fr{N+3}{4(N+2)}\int_{\R^N} (|\nabla h|^2+|\nabla g|^2)>0
\]
for \((h,g)\ne(0,0)\).
Continuity extends the strict midpoint inequality to strict convexity.
The sublevel sets are convex and norm closed in the closed ball,
hence weakly closed. Weak compactness of the ball ensures existence of a minimizer,
which lies in the interior by \eqref{eq:trial-boundary}.

\smallskip
\noindent\textit{Step 4. The Euler--Lagrange equations and uniqueness.}
By H\"older's inequality, multiplication is a continuous bilinear map from
\(L^{2^*}\times L^{2^*}\) to \(L^{N/(N-2)}\).
Since \(N/(N-2)>1\), the energy is \(C^1\), with
\begin{equation}\label{eq:mixed-first-variation}
 \left.\fr{d}{ds}\right|_{s=0}\fr{2}{2^*}
       \int_{\R^N} |(u+sh)(v+sg)|^{\fr N{N-2}}
 =\int_{\R^N} |uv|^{\fr{4-N}{N-2}}uv\,(vh+ug),
\end{equation}
where the integrand vanishes on \(\{uv=0\}\).
At the minimizer, the variation with \(g=0\) satisfies
\[
 \int_{P_1^c}\nabla u\cdot\nabla h
 =\int_{P_1^c}\left(|u|^{2^*-2}u-|v|^{N/(N-2)}|u|^{(4-N)/(N-2)}u\right)h .
\]
The variation with \(h=0\) recovers the second equation in \eqref{eq15}.
Conversely, every solution of \eqref{eq15} is stationary by density.
Thus strict convexity implies uniqueness under \eqref{boundary} and \eqref{u}.

The transformations \eqref{C1}--\eqref{C3} preserve
\eqref{boundary} and \eqref{u}. Indeed, by \eqref{eq:kelvin-dirichlet},
inversion and zero extension of \(h\),
\[
 \int_{P_1^c}\nabla (T_3u)\cdot\nabla h
 =\int_{P_1^c}\nabla u\cdot\nabla(T_3h),\qquad
 \int_{P_1^c}|T_3u|^{2^*}=\int_{P_1^c}|u|^{2^*}.
\]
On \(Q_1^c\), \eqref{eq:kelvin-dirichlet} and inversion yield the corresponding identities for \(v,g\).
By \eqref{eq:kelvin-covariance}, \eqref{eq:kelvin-cutoff} and uniqueness,
\[
 (Tu,Tv)=(u,v)\quad(T\in G),\qquad (u,v)\in H\times H.
\]

Finally, combining \eqref{eq:lem1}, \eqref{eq:trial-cutoff}
and \eqref{eq:outer-small}, we conclude that \eqref{eq:outer-critical-bounds} holds.
\end{proof}

\subsection{The main pointwise estimates}

\begingroup
\medmuskip=2mu \thickmuskip=3mu
\begin{Lem}\label{lem8}
Let \((\psi_0,\phi_0)\in\Lambda_k\), let \((u,v)\in H\times H\) be the weak solution of
\eqref{eq15} satisfying \eqref{boundary} and \eqref{u}, and set
\(\psi=u-u_*\), \(\phi=v-v_*\). Under \eqref{eq:eps-range}, write
\begin{equation}\label{eq:lem8}
 \Sigma_\tau(y):=\varpi_\tau(y/\varepsilon),\qquad
 \beta_*:=(N-2)/2+\bar\tau .
\end{equation}

Uniformly in \(k\) and \(t\),
\begin{align}
 |\psi(y)|\le&\; C\|\psi\|_{L^\infty(\partial P_1)}
   +C\varepsilon^{2-N/2}\Sigma_{N-2-2\bar\tau/(N-2)}(y),
       &&y\in P_1^c, \label{eq:outer-psi-global}\\
 |\phi(y)|\le&\; C\|\phi\|_{L^\infty(\partial Q_1)}
      k^{\alpha(N-2)}\Sigma_{N-2}(y)+Ck^2\varepsilon,
       &&y\in(P_1\cup Q_1)^c. \label{eq:outer-phi-global}
\end{align}

\end{Lem}
\endgroup

\begin{proof}
By \eqref{eq15} and \eqref{boundary},
\begin{equation}\label{eq17}
\left\{\begin{aligned}
-\Delta\psi
=&\; |u|^{2^*-2}u-u_*^{2^*-1}
-|v|^{\fr{2^*}{2}}|u|^{\fr{2^*}{2}-2}u
&&\text{in }\mathbb R^N\setminus P_1,\\[1mm]
-\Delta\phi
=&\; |v|^{2^*-2}v-\displaystyle\sum_{i=1}^kU_{\varepsilon,x^i}^{2^*-1}
-|u|^{\fr{2^*}{2}}|v|^{\fr{2^*}{2}-2}v
&&\text{in }\mathbb R^N\setminus Q_1,\\[1mm]
\psi=&\; \psi_0\ \text{ in }P_1,\qquad \phi=\phi_0\ \text{ in }Q_1.
\end{aligned}\right.
\end{equation}

\smallskip
\noindent\textit{Step 1. Decay of \(\psi\).}
On \((P_1\cup Q_1)^c\), \eqref{eq:lem1} and the bound \eqref{varpi2} with \(\theta=N/(N-2)\) imply
\begin{equation}\label{3.9}
 |v|^{N/(N-2)}|u|^{2/(N-2)}
 \le C\varepsilon^{-N/2}\Sigma_{N-2}^{N/(N-2)}
 \le C\varepsilon^{-N/2}\Sigma_{N-2\bar\tau/(N-2)} .
\end{equation}
Apply Kato's inequality and the mean value theorem to the first equation in
\eqref{eq17}. By \eqref{eq:lem1} and \eqref{3.9},
\begin{equation}\label{eq:psi-sub}
-\Delta|\psi|
\le
C|\psi|
+C\varepsilon^{-\fr N2}
\Sigma_{N-\frac{2\bar\tau}{N-2}}(y)
\qquad\text{in }\mathbb R^N\setminus(P_1\cup Q_1).
\end{equation}

Use the barrier
\[
 \omega_1(y)=\frac{\|\psi\|_{L^\infty(\partial P_1)}}{\cos(8/7)}
 \cos(\varrho(y)/\sigma_0)+ C\varepsilon^{2-N/2}\Sigma_{N-2-2\bar\tau/(N-2)}(y).
\]
For \(C\) sufficiently large, by \eqref{eq:ball-Kelvin-nested} and \eqref{eq:projected-endpoints},
\[
 \inf_{Q_1}\omega_1
 \ge c\varepsilon^{2-N/2}\inf_{Q_1}\Sigma_{N-2}
 \ge c k^{t_1(N-4)/2-\alpha(N-2)}
 =c k^{(N-2)(1-\alpha)-\alpha/2}\to\infty .
\]
On \(\partial P_1\), \(\varrho\le8\sigma_0/7\).
By \eqref{eq:lem1}, \(|\psi|\le |u|+u_*\le C\) on \(Q_1\).
Thus \(\omega_1\ge|\psi|\) on \(\partial(P_1\cup Q_1)\) and throughout \(Q_1\).
Since \(\bar\tau<1/2\),
\[
 N-2-\fr{2\bar\tau}{N-2}-\beta_*
 =\fr{N-2}2-\fr{N\bar\tau}{N-2}
 >\fr{(N-1)(N-4)}{2(N-2)}>0 .
\]
Thus the exponent of the weight in \(\omega_1\)
lies in \([\beta_*,N-2)\). Apply
\eqref{11} to this weight with \(\Delta_y=\varepsilon^{-2}\Delta_x\)
and Lemma~\ref{cos} to the cosine. Then
\begin{equation}\label{e2}
 -\Delta_y\omega_1\ge c\sigma_0^{-2}\omega_1+
  C\varepsilon^{-N/2}\Sigma_{N-2\bar\tau/(N-2)}.
\end{equation}
For small \(\sigma_0\), we test the difference of \eqref{eq:psi-sub} and \eqref{e2} with
\(z=(|\psi|-\omega_1)_{+}\in D^{1,2}_0((P_1\cup Q_1)^c)\) and apply \eqref{So} and \eqref{eq:trial-cutoff}. Thus
\[
\int_{(P_1\cup Q_1)^c}|\nabla z|^2
 \le C\int_{(P_1\cup Q_1)^c} z^2
 \le C|P_1^c|^{2/N}\|z\|_{2^*}^2
 \le C\sigma_0^{2(N-1)/N}\int_{(P_1\cup Q_1)^c}|\nabla z|^2 .
\]
This proves \eqref{eq:outer-psi-global}.
The weighted term decays away from the vertices. In fact, if
\(\min_j|y-x^j|\ge c\sqrt\varepsilon\), then \eqref{key3r} and
\(k\sqrt\varepsilon=o(1)\) imply
\begin{equation}\label{eq:outer-sum-far}
 \varepsilon^{2-N/2}\Sigma_{N-2-2\bar\tau/(N-2)}(y)
 \le C\varepsilon^{2-N/2}\varepsilon^{(N-2)/2-\bar\tau/(N-2)}=C\varepsilon^{1-\bar\tau/(N-2)} .
\end{equation}

\smallskip
\noindent\textit{Step 2. Decay of \(\phi\).}
Under the rescaling
\((\widetilde u,\widetilde v,\widetilde\phi)(x)=\varepsilon^{(N-2)/2}(u,v,\phi)(\varepsilon x)\)
of Section~\ref{subsec:summation}, the second equation of \eqref{eq17} becomes
\begin{equation}\label{v}
-\Delta\widetilde\phi
=|\widetilde v|^{2^*-2}\widetilde v
-\sum_{i=1}^k\widetilde U_{\varepsilon,i}^{2^*-1}
-|\widetilde u|^{\fr{2^*}{2}}
|\widetilde v|^{\fr{2^*}{2}-2}\widetilde v
\end{equation}
in \(\widetilde Q_1^c\). By \eqref{eq:lem1},
\(|\widetilde u|\le C\varepsilon^{(N-2)/2}\) on \(\widetilde P_1^c\)
and, on \(\widetilde Q_1^c\),
\begin{equation}\label{eq:v-tilde-sharp}
|\widetilde v(x)|\le C\varpi_{N-2}(x).
\end{equation}

Set \(\Lambda=\pi/(k\varepsilon)\) and number the centres so that
\(\widetilde{d}(x)=|x-\widetilde x^1|\).
For \(\widetilde{d}\le\Lambda/4\), by \eqref{key3r},
\(\sum_{i\ne1}\widetilde U_{\varepsilon,i}\le C(k\varepsilon)^{N-2}
\le C\widetilde U_{\varepsilon,1}\).
Thus \((\sum_{i\ne1}\widetilde U_{\varepsilon,i})^{2^*-1}\le
 C(1+\widetilde d)^{-4}\sum_{i\ne1}\widetilde U_{\varepsilon,i}\).
For \(\widetilde{d}\ge\Lambda/4\), \eqref{eq:outer-count} implies
\(\widetilde v_*\le Ck\varepsilon \widetilde{d}^{3-N}\).
In the second region,
\begin{equation}\label{eq:scaled-far-power}
 (k\varepsilon\widetilde d^{\,3-N})^{2^*-1}
 =(k\varepsilon)^{N-2}\widetilde d^{-4}
 (k\varepsilon\widetilde d)^{-(N^2-5N+2)/(N-2)}.
\end{equation}
Combining \eqref{eq:A2-algebra} for \(\widetilde d<\Lambda/4\)
with \eqref{eq:scaled-far-power} for \(\widetilde d\ge\Lambda/4\), we find on \(\widetilde Q_1^c\) that
\[
 0\le \widetilde v_*^{2^*-1}
       -\sum_i\widetilde U_{\varepsilon,i}^{2^*-1}
 \le C(k\varepsilon)^{N-2}\widetilde{d}^{-4}
 \begin{cases}
 1, &k^\alpha\le \widetilde{d}<\Lambda/4,\\
 (k\varepsilon \widetilde{d})^{-\fr{N^2-5N+2}{N-2}}, &\widetilde{d}\ge\Lambda/4
 \end{cases}.
\]
The piecewise factor is bounded because \((N-3)(2^*-1)-4=(N^2-5N+2)/(N-2)>0\) and
\(k\varepsilon \widetilde{d}\ge\pi/4\) in the second region.
By \eqref{eq:v-tilde-sharp}, \(\widetilde v_*\le C\varpi_{N-2}\)
and the mean value theorem,
\[
 \big||\widetilde v|^{2^*-2}\widetilde v-\widetilde v_*^{2^*-1}\big|
 \le (2^*-1)(|\widetilde v|+\widetilde v_*)^{2^*-2}
             |\widetilde\phi|
 \le C\varpi_{N-2}^{2^*-2}|\widetilde\phi|.
\]
On the common exterior, we apply Kato's inequality to \eqref{v}
and use \(|\widetilde u|\le C\varepsilon^{(N-2)/2}\) and
\(\widetilde d^{-4}\le C\varpi_4\) to deduce
\begin{equation}\label{eqss.}
 -\Delta_x|\widetilde\phi|
 \le C\varpi_{N-2}^{2^*-2}|\widetilde\phi|
    +C(k\varepsilon)^{N-2}\varpi_4
    +C\varepsilon^{N/2}\varpi_{N-2}^{2/(N-2)} .
\end{equation}

Let \(\chi\in C^\infty([0,\infty))\)
satisfy \(0\le\chi\le1\), \(\chi\equiv1\) on \([0,\fr14]\) and
\(\chi\equiv0\) on \([\fr12,\infty)\), and define
\[
\Theta(x):=\sum_{i=1}^k
\chi\Bigl(\fr{|x-\widetilde x^i|}{\Lambda}\Bigr)
\log\Bigl(1+\fr{\Lambda^2}{|x-\widetilde x^i|^2}\Bigr).
\]

By \eqref{eq:dk},
\(d_k/\varepsilon=2\Lambda\sqrt{1-\varepsilon^2}
 \sin(\pi/k)/(\pi/k)>\Lambda\) for large \(k\), so the cutoff balls
are disjoint.

On each cutoff ball, \(\widetilde d\) is the distance to its centre.
In the transition region \(\Lambda/4\le \widetilde d\le\Lambda/2\),
\(\Theta\) has bounded derivatives with respect to
\(\widetilde d/\Lambda\). The radial formula inside each ball and the transition estimate imply that on
\(\mathbb R^N\setminus\widetilde Q_1\),
\begin{equation}\label{eq:Theta-lap}
\begin{aligned}
-\Delta\Theta
=&\;
\fr{2\Lambda^2\bigl((N-4)\widetilde d^2+(N-2)\Lambda^2\bigr)}
{\widetilde d^2(\widetilde d^2+\Lambda^2)^2}
\mathbf1_{\set{\widetilde d<\Lambda/4}}
+O(\Lambda^{-2})\mathbf1_{\set{\Lambda/4\le\widetilde d\le\Lambda/2}}\\
\ge&\;
c\,\fr{\mathbf 1_{\set{\widetilde{d}<\Lambda/4}}}{\widetilde{d}^2}
-C\Lambda^{-2}\mathbf 1_{\set{\Lambda/4\le \widetilde{d}\le\Lambda/2}}
.
\end{aligned}
\end{equation}

For this comparison let \(0<\sigma\le2\sigma_0\) vary subject to
\begin{equation}\label{eq:outer-shell-size}
 \sigma^{N-2}\ge
 \varepsilon^{(N-4)/2}(1+k\sigma)^{(N-4)/(N-2)} .
\end{equation}
By \eqref{eq:outer-shell-separation} and \eqref{eq:outer-shell-size},
\[
 \sup_{Q_1}\varrho=o(\sqrt\varepsilon),
 \qquad \sigma\ge\varepsilon^{(N-4)/(2(N-2))}\gg\sqrt\varepsilon .
\]
Thus \(\overline Q_1\) lies inside \(\{\varrho<\sigma\}\cap\operatorname{int}(P_1^c)\).
The boundary of \(\{\varrho<\sigma\}\cap\operatorname{int}(P_1^c)\)
is the minimum of the graph \(\varrho=\sigma\) and the Lipschitz graph
of \(\partial P_1\).
On \(\{\varrho(\varepsilon x)<\sigma\}\setminus
(\widetilde P_1\cup\widetilde Q_1)\) we evaluate
\(\varrho\) at \(\varepsilon x\)
and choose positive constants \(a_1,\ldots,a_5\)
independent of \(k,t,\sigma\) in the barrier
\begin{equation}\label{eq:outer-barrier}
\medmuskip=2mu \thickmuskip=3mu
\begin{aligned}
 \omega_2=&\;
 \underbrace{a_1\varepsilon^{(N-2)/2}\|\phi\|_{L^\infty(\partial Q_1)}
         k^{\alpha(N-2)}\varpi_{N-2}}_{\omega_{2,1}}
 +\underbrace{a_2(k\varepsilon)^{N-2}\varpi_2}_{\omega_{2,2}}
 +\underbrace{a_3\varepsilon^{N/2}\Theta}_{\omega_{2,3}}\\
 &\qquad +\underbrace{a_4\varepsilon^{N/2}\big[(k\sigma)^{\frac2{N-2}}
       -(k\varrho)^{\frac2{N-2}}\big]}_{\omega_{2,4}}
 +\underbrace{a_5\varepsilon^{N/2}\big[(1+k\sigma)^{\frac2{N-2}}
 +\log k\big](1+\varpi_{1/2})}_{\omega_{2,5}}.
\end{aligned}
\end{equation}
By \eqref{eq:ball-Kelvin-nested}, on \(\partial\widetilde Q_1\)
we have \(\widetilde{d}=k^\alpha+O(k^{2\alpha}\varepsilon)=k^\alpha+o(1)\) and
\(k^{\alpha(N-2)}\varpi_{N-2}\ge(k^\alpha/(1+\widetilde{d}))^{N-2}=1+o(1)\). Hence \(\omega_{2,1}\ge|\widetilde\phi|\) for sufficiently large \(a_1\).
On the remaining boundary either \(\varrho=\sigma\) or
\(\sigma_0\le\varrho\le\sigma\le2\sigma_0\) by the definition of \(P_1\).
Thus \(\varepsilon \widetilde{d}\ge\varrho-\varepsilon^2\ge\sigma/3\).
Since \(s^{2-N}(1+ks)\) decreases for \(s>0\), we infer from \eqref{eq:lem1},
\eqref{eq:outer-count} and \eqref{eq:outer-shell-size} that
\[
 |\widetilde\phi|\le|\widetilde v|+\widetilde v_*\le C\varepsilon^{N-2}\sigma^{2-N}(1+k\sigma)
 \le C\varepsilon^{N/2}(1+k\sigma)^{2/(N-2)}\le\omega_{2,5}\quad\text{for large }a_5.
\]
For fixed \(k\), the formula for \(\omega_{2,4}\)
extends to the full tube. As \(r\downarrow0\), integration in tubular coordinates shows that
\[
\begin{aligned}
 \int_{\varrho<r}|\nabla_x\omega_{2,4}|^2\,dx
 \le&\; C_k\int_0^r s^{N-4+4/(N-2)}\,ds\le C_kr^{N-3+4/(N-2)},\\
 \int_{\varrho=r}|\nabla_x\omega_{2,4}|\,dS
 \le&\; C_k r^{N-2}r^{2/(N-2)-1}= C_k r^{N-3+2/(N-2)}\to0 .
\end{aligned}
\]
The vanishing flux allows us to use \eqref{eq:tube-rho-lap}
across \(\{\varrho=0\}\) in the weak sense.
The local square integrability of the singular factor in \(\Delta_x\omega_{2,4}\)
follows from the radial integral
\[
 \int_0^r s^{N-2}\left(s^{2/(N-2)-2}\right)^2\,ds
 =\frac{r^{N-5+4/(N-2)}}{N-5+4/(N-2)}<\infty .
\]
By
\eqref{eq:outer-count} and \(\varrho\le\varepsilon(\widetilde d+\varepsilon)\), we have
\[
\begin{aligned}
 -\fr{\Delta_x\omega_{2,4}}{a_4\varepsilon^{N/2}}
 =&\; \fr{2\varepsilon^2 k^{2/(N-2)}}{N-2}\varrho^{2/(N-2)-2}
   \left(\fr2{N-2}+N-3+\fr{|\varepsilon x'|-1}{|\varepsilon x'|}\right)\\
 \ge&\; c\varepsilon^2 k^{2/(N-2)}\varrho^{2/(N-2)-2},\\
 \varpi_{N-2}^{2/(N-2)}
 \le&\; C\begin{cases}
 \widetilde{d}^{-2},&\widetilde{d}<\Lambda/4,\\
 (k\varepsilon)^{2/(N-2)} \widetilde{d}^{2/(N-2)-2}
 \le C\varepsilon^2 k^{2/(N-2)}\varrho^{2/(N-2)-2},
      &\widetilde{d}\ge\Lambda/4 .
 \end{cases}
\end{aligned}
\]
By \eqref{eq:Theta-lap}, we can choose
\(a_3\) so that
\(-\Delta\omega_{2,3}\) dominates the last source in
\eqref{eqss.} for \(\widetilde d<\Lambda/4\).
For \(\Lambda/4\le \widetilde{d}\le\Lambda/2\),
\(\varrho\le\varepsilon\Lambda\), so
\[
 \varepsilon^2 k^{2/(N-2)}\varrho^{2/(N-2)-2}
 \ge (k\varepsilon\Lambda)^{2/(N-2)}\Lambda^{-2}
 =\pi^{2/(N-2)}\Lambda^{-2}.
\]
We then choose \(a_4\) large enough to absorb the cutoff error and control the last term of \eqref{eqss.} for
\(\widetilde d\ge\Lambda/4\). For the term proportional to \(\varpi_4\) in \eqref{eqss.}, we choose
\(a_2\) using
\(-\Delta\varpi_2\ge2(N-4)\varpi_4\) from \eqref{Delta1}.

For the potential term, we combine
\eqref{eq:center-distance}, \eqref{eq:outer-count}, \eqref{key3r},
\eqref{eq:t-loc} and \eqref{Delta1}. Since \(\widetilde{d}\ge k^\alpha\)
and \(k\varepsilon=o(k^{-\alpha})\), we obtain
\begin{equation}\label{eq:outer-potential-bounds}
\begin{aligned}
 \varpi_{N-2}^{2^*-2}\le&\; C \widetilde{d}^{-4(N-3)/(N-2)}
   \le C k^{-\alpha(3N-14)/(2(N-2))}\widetilde{d}^{-5/2},\\
 -\Delta\varpi_{1/2}\ge&\; c \widetilde{d}^{-5/2},\qquad \varpi_2\le k^{-2\alpha}+C(k\varepsilon)^2\le C k^{-2\alpha},\\
 \varpi_{1/2}\le&\; Ck^{-\alpha/2}
     +C\sum_{j=1}^{k}\left(\fr{k\varepsilon}j\right)^{1/2}
 \le C(k^{-\alpha/2}+k\sqrt\varepsilon)=o(1),\\
 \fr{\omega_{2,3}}{a_3\varepsilon^{N/2}}\le&\; \log(1+\Lambda^2 k^{-2\alpha})\le C\log k,\\
 \fr{\omega_{2,2}}{a_2\varepsilon^{N/2}}
 \le&\; C k^{N-2-2\alpha}\varepsilon^{(N-4)/2}\le C k^{-3\alpha/2},\qquad 0\le\fr{\omega_{2,4}}{a_4\varepsilon^{N/2}}\le(k\sigma)^{2/(N-2)}.
\end{aligned}
\end{equation}
By \eqref{eq:outer-barrier} and \eqref{eq:outer-potential-bounds},
\(\sum_{j=2}^5\omega_{2,j}\le C\omega_{2,5}\).
Using \eqref{10'} for \(\omega_{2,1}\) and
\eqref{eq:outer-potential-bounds} for \(\omega_{2,5}\), we obtain
\[
\begin{aligned}
 \varpi_{N-2}^{2^*-2}\omega_{2,1}
 \le&\; C k^{-\alpha(1-4\bar\tau/(N-2))}(-\Delta\omega_{2,1}),\\
 \varpi_{N-2}^{2^*-2}\sum_{j=2}^5\omega_{2,j}
 \le&\; C k^{-\alpha(3N-14)/(2(N-2))}(-\Delta\omega_{2,5}).
\end{aligned}
\]
Since \(4\bar\tau<N-2\) and \(3N>14\), both powers of \(k\) tend to zero.
We can thus absorb the potential term. For large \(k\), the barrier in \eqref{eq:outer-barrier} satisfies
\begin{equation}\label{e2.}
 -\Delta_x\omega_2
 \ge C\varpi_{N-2}^{2^*-2}\omega_2+
  C(k\varepsilon)^{N-2}\varpi_4+C\varepsilon^{N/2}\varpi_{N-2}^{2/(N-2)} .
\end{equation}
In \eqref{eq:outer-barrier}, \(\omega_{2,1}\) dominates
\(|\widetilde\phi|\) on \(\partial\widetilde Q_1\) and \(\omega_{2,5}\) does so on the remaining boundary. Thus \(z=(|\widetilde\phi|-\omega_2)_{+}\) has zero trace.
Extend it by zero and test the difference of \eqref{eqss.} and \eqref{e2.}
with \(z\). By \eqref{So} and \eqref{eq:outer-small},
\[
 \mathcal S\|z\|_{L^{2^*}}^2\le\int_{\R^N}|\nabla z|^2
 \le C\|\varpi_{N-2}\|_{L^{2^*}(\widetilde Q_1^c)}^{2^*-2}
       \|z\|_{L^{2^*}}^2=o(1)\|z\|_{L^{2^*}}^2.
\]
Consequently, for \(y=\varepsilon x\) in this region,
\begin{equation}\label{eq:outer-phi-sharp}
 |\phi|\le C\|\phi\|_{L^\infty(\partial Q_1)}
       k^{\alpha(N-2)}\Sigma_{N-2}
    +C\varepsilon\big[\log k+(1+k\sigma)^{2/(N-2)}\big].
\end{equation}
To cover all of \((P_1\cup Q_1)^c\), take
\(\sigma=2\sigma_0\). For fixed \(\sigma_0\), we verify \eqref{eq:outer-shell-size}
for large \(k\) by estimating
\[
 \fr{\varepsilon^{(N-4)/2}(1+2k\sigma_0)^{(N-4)/(N-2)}}{(2\sigma_0)^{N-2}}
 \le C_{\sigma_0}(k^{1/(N-2)}\sqrt\varepsilon)^{N-4}
 \le C_{\sigma_0}(k\sqrt\varepsilon)^{N-4}=o(1).
\]
As \(\varrho\le\sigma_0/(1-\sigma_0)<2\sigma_0\) on \(P_1^c\)
and \(\log k+(1+2k\sigma_0)^{2/(N-2)}\le Ck^2\),
\eqref{eq:outer-phi-sharp} implies \eqref{eq:outer-phi-global}.
\end{proof}

\subsection{Dead cores and estimates in the tube}

We first show that \(v\) vanishes outside a shrinking tube about
\(M\). We use a supersolution that vanishes at the outer boundary of a shell.

\begin{Lem}\label{lem:tubular-dead-core}
Let \(\sigma>0\), \(0<p<1\), and
let \(\varrho\) be continuous on \(\R^N\). Assume
\(\varrho\in C^2(\set{\sigma/2<\varrho<\sigma})\) satisfies
\[
|\nabla\varrho|=1,
\qquad
\Delta\varrho\ge-C_0
\quad\text{in }\set{\sigma/2<\varrho<\sigma},
\]
that \(\partial\set{\varrho>\sigma/2}=\set{\varrho=\sigma/2}\) is Lipschitz,
and that \(|\set{\sigma/2<\varrho<\sigma}|<\infty\). Suppose that
\(v\in D^{1,2}(\set{\varrho>\sigma/2})\), \(v\ge0\), is a weak subsolution of
\[
-\Delta v+a(x)v^{p}\le
\mathbf1_{\{\varrho\ge\sigma\}}\varphi v
\quad\text{in }\set{\varrho>\sigma/2},
\]
where \(\|\varphi\|_{L^{N/2}}<\mathcal S\), \(C_0\ge0\), \(a(x)\ge0\)
and \(a(x)\ge a_0>0\) on \(\set{\sigma/2<\varrho<\sigma}\).
Assume further that \(M\ge0\) and
\(v\le M\le M_0\) on \(\set{\varrho=\sigma/2}\) in the trace sense. Then there
is \(C_1=C_1(p,C_0,M_0)>0\) such that if
\begin{equation}\label{eq:tubular-condition}
\sigma\ge C_1\sqrt{\fr{M^{1-p}}{a_0}}+C_1\fr{M^{1-p}}{a_0},
\end{equation}
then, with \(m=\fr{2}{1-p}\),
\begin{equation}\label{eq:tubular-barrier}
v(x)\le
M\Bigl(\fr{2}{\sigma}\bigl(\sigma-\varrho(x)\bigr)_+\Bigr)^{m}
\qquad\text{a.e. in }\set{\varrho>\sigma/2}.
\end{equation}
In particular \(v=0\) a.e.\ in \(\set{\varrho\ge\sigma}\).
\end{Lem}

\begin{proof}
Let \(\Phi\) denote the right-hand side of \eqref{eq:tubular-barrier}.
As \(v\ge0\), the subsolution inequality
still holds after replacing \(a\) by \(a_0\mathbf1_{\set{\sigma/2<\varrho<\sigma}}\).
For \(0<h<\sigma/2\), the barrier obtained by replacing
\((\sigma-\varrho)_+\) with \((\sigma-h-\varrho)_+\) in \(\Phi\)
is \(C^2\) on \(\{\varrho>\sigma/2\}\). Indeed, \(m>2\) and
the shifted barrier vanishes in a neighbourhood of \(\{\varrho\ge\sigma\}\).
On the shell we use \(mp=m-2\) and \(\Delta\varrho\ge-C_0\) to estimate
\begin{equation}\label{eq:tubular-barrier-laplacian}
\begin{aligned}
 -\Delta\Phi+a_0\Phi^p
 =&\; \Bigl(\fr{2(\sigma-\varrho)}\sigma\Bigr)^{m-2}
 \biggl[a_0M^p+\fr{4mM}{\sigma^2}\bigl((\sigma-\varrho)\Delta\varrho-(m-1)\bigr)\biggr]\\
 \ge&\; \Bigl(\fr{2(\sigma-\varrho)}\sigma\Bigr)^{m-2}\biggl[
 a_0M^{p}
 -M \Bigl(\fr{4m(m-1)}{\sigma^2}+\fr{2mC_0}{\sigma}\Bigr)
 \biggr]\ge0
\end{aligned}
\end{equation}
by \eqref{eq:tubular-condition} with
\(C_1\ge\max\{\sqrt{8m(m-1)},4mC_0\}\).
Since \(0<\sigma-h-\varrho\le\sigma/2\) on \(\{\sigma/2<\varrho<\sigma-h\}\),
we can repeat the calculation in \eqref{eq:tubular-barrier-laplacian} with \(\sigma-\varrho\) replaced by
\(\sigma-h-\varrho\). Each shifted barrier is thus a supersolution throughout
\(\{\varrho>\sigma/2\}\).
The shell has finite measure and \(|\nabla\varrho|=1\) there.
By dominated convergence, the shifted barriers converge in \(H^1\)
and their \(p\)-th powers in \(L^2\). The weak inequality thus passes to the limit and takes the form
\[
 -\Delta\Phi+a_0\mathbf1_{\{\sigma/2<\varrho<\sigma\}}\Phi^p
 \ge0\qquad\text{in }\{\varrho>\sigma/2\}.
\]
On \(\{\varrho=\sigma/2\}\) we have \(\Phi=M\ge v\) in the trace sense.

Set \(z=(v-\Phi)_{+}\), extended by zero across \(\{\varrho=\sigma/2\}\).
Since \(0\le z\le v\) on \(\{\varrho>\sigma/2\}\), we can estimate the cutoff error by H\"older's inequality, obtaining
\[
 R^{-2}\int_{B_{2R}\setminus B_R} z^2
 \le C\|v\|_{L^{2^*}(\{\varrho>\sigma/2\}\setminus B_R)}^2\to0 .
\]
The zero trace and the decay of the cutoff error imply
\(z\in D^{1,2}_0(\{\varrho>\sigma/2\})\). The shell has finite measure
and \(p+1<2^*\), so by \eqref{So} the absorption term is continuous
on this space as a functional of the test function. We may thus test
the difference with \(z\) by nonnegative approximation. Using \((v^p-\Phi^p)z\ge0\) and \(v=z\) on \(\{\varrho\ge\sigma\}\), we deduce
\[
 \mathcal S\|z\|_{L^{2^*}}^2
 \le \int_{\R^N}|\nabla z|^2
 \le\int_{\{\varrho\ge\sigma\}}|\varphi|z^2
 \le\|\varphi\|_{L^{N/2}}\|z\|_{L^{2^*}}^2.
\]
Hence \(z=0\), proving \eqref{eq:tubular-barrier}. Since
\(\Phi=0\) for \(\varrho\ge\sigma\) and \(v\ge0\), the subsolution vanishes there as well.
\end{proof}

\begin{Prop}[Tubular dead-core estimate for \(v\)]\label{prop:tubular-dead-core-v}
Let \((u,v)\) be as in Lemma~\ref{lem8}. Set
\begin{equation}\label{eq:delta-k}
\delta_k:=C_0\max\left\{
\varepsilon k^{\alpha},\
k^{\fr{N-4}{(N-2)^2}}\varepsilon^{\fr{N-4}{2(N-2)}}
\right\},
\end{equation}
with \(C_0\ge4\) sufficiently large.

For all sufficiently large \(k\),
\begin{equation}\label{eq:outer-radius}
 \varrho_k=C_0\max\left\{
 \varepsilon^{\fr{N-4}{2(N-2)}},
 (k\varepsilon^{\fr{N-2}{2}})^{\fr{N-4}{N^2-5N+8}}\right\},
 \qquad v=0\quad\text{for }\varrho\ge\varrho_k .
\end{equation}

Consequently, for \(\delta_k\le\sigma<1\), \(v=0\) in
\((\Omega_\sigma\cup\Omega_\sigma^*)^c\), in particular in \(P_1\).
\end{Prop}

\begin{proof}
By \eqref{eq:projected-endpoints}, \(k\varepsilon^{(N-2)/2}\le k^{3-N}=o(1)\).
Hence \(\delta_k=o(1)\) by \eqref{eq:delta-k}. The radii in \eqref{eq:outer-radius} and \eqref{eq:ri} satisfy
\[
 \fr{r_4}{\sqrt\varepsilon}=o(1),\quad
 \fr{\sqrt\varepsilon}{\varrho_k}\le C\varepsilon^{1/(N-2)},\quad
 \fr{\varrho_k}{\delta_k}\le
 k^{-\fr{N-4}{(N-2)^2}}+
 (k\varepsilon^{(N-2)/2})^{\fr{(N-4)^2}{(N^2-5N+8)(N-2)^2}}=o(1).
\]
We verify the hypotheses of Lemma~\ref{lem:tubular-dead-core}
at \(\sigma=\varrho_k\) for the exponent \(2/(N-2)\).
By \eqref{eq:outer-shell-separation} and \eqref{eq:outer-radius},
\(\sup_{Q_1}\varrho=o(\sqrt\varepsilon)=o(\sigma)\).
On \(\sigma/2<\varrho<\sigma\) we have
\(\min_j|y-x^j|\ge\sigma/2-\varepsilon^2\gg\sqrt\varepsilon\).
As \(\sigma=o(\sigma_0)\), this shell lies in \((P_1\cup Q_1)^c\).
By \eqref{eq:outer-psi-global}, \eqref{eq:outer-sum-far},
\eqref{eq:lem1} and \eqref{eq:outer-count},
\begin{equation}\label{eq:outer-shell-components}
u\ge u_*-C\big[k^{-\gamma}(\log k)^N+
 \varepsilon^{1-\bar\tau/(N-2)}\big]\ge c,\qquad
 |v|\le \underbrace{C\varepsilon^{(N-2)/2}\sigma^{2-N}(1+k\sigma)}_{M(\sigma)}.
\end{equation}
The bound for \(|v|\) in \eqref{eq:outer-shell-components} holds in trace on \(\{\varrho=\sigma/2\}\).
By the choice of \(\sigma\) in \eqref{eq:outer-radius},
\begin{equation}\label{eq:outer-shell-ratio}
\begin{aligned}
 \fr{M(\sigma)^{(N-4)/(N-2)}}{\sigma^2}
 \asymp&\;
 \fr{\varepsilon^{(N-4)/2}(1+k\sigma)^{(N-4)/(N-2)}}{\sigma^{N-2}}\\
 \le&\; C\left(\fr{\varepsilon^{(N-4)/2}}{\sigma^{N-2}}
     +\fr{k^{(N-4)/(N-2)}\varepsilon^{(N-4)/2}}
       {\sigma^{(N^2-5N+8)/(N-2)}}\right)\\
 \le&\; C\left(C_0^{2-N}+C_0^{-\fr{N^2-5N+8}{N-2}}\right).
\end{aligned}
\end{equation}
Thus we can choose \(C_0\) large enough for \eqref{eq:outer-shell-size}.
Then \(M(\sigma)^{(N-4)/(N-2)}=O(\sigma^2)=o(1)\), so on the shell
\[
 |u|^{N/(N-2)}-|v|^{N/(N-2)}
 \ge c^{N/(N-2)}-M(\sigma)^{N/(N-2)}\ge a_0>0 .
\]
The level \(\varrho=\sigma/2\) is smooth. By \eqref{eq:tube-rho-lap},
\(|\nabla\varrho|=1\) and \(\Delta\varrho\ge0\) on the shell.
Since \(M(\sigma)\le1\) for large \(k\), we may take \(M_0=1\)
and use the lower bound zero for \(\Delta\varrho\) in Lemma~\ref{lem:tubular-dead-core}.
Thus \(C_1\) is independent of the multiplier \(C_0\). For
\(\sigma\le1\), \eqref{eq:outer-shell-ratio} implies
\[
 \frac{C_1}{\sigma}
 \left[\sqrt{\frac{M(\sigma)^{1-p}}{a_0}}
       +\frac{M(\sigma)^{1-p}}{a_0}\right]
 \le C\left(C_0^{(2-N)/2}
       +C_0^{-(N^2-5N+8)/(2(N-2))}\right),
 \quad p=\fr2{N-2}.
\]
Choose \(C_0\) large enough that
\(C(C_0^{(2-N)/2}+C_0^{-(N^2-5N+8)/(2(N-2))})\le1\),
then take \(k\) large enough for \eqref{eq:outer-shell-components}.
This proves \eqref{eq:tubular-condition}.
Since \(\tfrac N{N-2}+\tfrac2{N-2}=2^*-1\), Kato's inequality implies
\[
 -\Delta |v|+a_0\mathbf1_{\{\sigma/2<\varrho<\sigma\}}|v|^{2/(N-2)}
 \le\mathbf1_{\{\varrho\ge\sigma\}}|v|^{2^*-2}|v|
 \qquad\text{in }\{\varrho>\sigma/2\}.
\]
In view of \(\{\varrho\ge\sigma\}\subset Q_1^c\), \eqref{u} implies
\[
 \|\mathbf1_{\{\varrho\ge\sigma\}}|v|^{2^*-2}\|_{L^{N/2}}
 \le\|v\|_{L^{2^*}(Q_1^c)}^{2^*-2}<\mathcal S .
\]
Lemma~\ref{lem:tubular-dead-core} proves \eqref{eq:outer-radius}.
As \(\varrho_k=o(\delta_k)\), the conclusion follows from
\((\Omega_\sigma\cup\Omega_\sigma^*)^c\subset\{\varrho\ge\varrho_k\}\)
whenever \(\delta_k\le\sigma<1\).
\end{proof}

We now turn to \(u\). Near each vertex the lower bound for
\(|v|\) forces \(u\) to vanish on a ball whose radius is independent
of the vertex.

\begin{Lem}\label{lem:dead-core-adapted}
Let \((u,v)\) be as in Lemma~\ref{lem8}. There is \(c_*>0\)
such that, with \(r_u:=c_*\varepsilon^{N/(2(N-2))}\), for every
\(j=1,\dots,k\),
\begin{equation}\label{eq:micro-u-dead-core}
u\equiv0\qquad\text{in }B_{r_u}(x^j).
\end{equation}
\end{Lem}

\begin{proof}
Fix \(0<c_*\le1\). By \eqref{eq:covering} and \eqref{eq:dk},
\[
 \fr{r_4}{r_u}=c_*^{-1}k^{\alpha-t(N-4)/(2(N-2))}\log k=o(1),\qquad
 \fr{r_u}{d_k}\le C k^{1-t_1N/[2(N-2)]}=o(1).
\]
Thus \(B_{2r_u}(x^j)\subset P_1^c\) and, by \eqref{eq:ball-Kelvin-nested},
\(r_u<|y-x^j|<2r_u\) implies \(y\notin Q_1\).
On this shell, \(\varepsilon\le r_u\) for large \(k\) and
\(\Sigma_{N-2}\asymp\varepsilon^{(N-2)/2}v_*\).
By \eqref{eq:bubble}, \eqref{eq:outer-phi-global}, \eqref{boundary} and \eqref{eq:Lambda-k},
\[
\begin{aligned}
 v_*(y)\ge&\; c_N\Big(\fr{\varepsilon}{5r_u^2}\Big)^{(N-2)/2}
       =c_N5^{-(N-2)/2}c_*^{2-N}\varepsilon^{-1},\\
 \fr{|\phi|}{v_*}
 \le&\; Ck^{-\gamma}(\log k)^N(\sqrt\varepsilon\,k^\alpha)^{N-2}
        +C c_*^{N-2} k^2\varepsilon^2=o(1).
\end{aligned}
\]
Hence \(v\ge v_*/2\). Combining this lower bound with \(|u|\le A\) from \eqref{eq:lem1},
we infer
\[
 r_u^2\left(|v|^{N/(N-2)}-|u|^{N/(N-2)}\right)
 \ge c r_u^{2} c_*^{-N}\varepsilon^{-N/(N-2)}=c c_*^{2-N},
\]
where \(c>0\) is independent of \(c_*\).
Set \(y=x^j+r_u x\). By Kato's inequality in \(B_2\) and \eqref{u},
\[
\begin{aligned}
 -\Delta_{x}|u(y)|+c c_*^{2-N}\mathbf1_{\{1<|x|<2\}}|u(y)|^{2/(N-2)}
 \le&\; r_u^2\mathbf1_{B_1}|u(y)|^{2^*-1},\\
 \big\|r_u^2|u(x^j+r_u x)|^{2^*-2}\big\|_{L^{N/2}(B_1)}
 =&\; \|u\|_{L^{2^*}(B_{r_u}(x^j))}^{2^*-2}<\mathcal S .
\end{aligned}
\]
By \eqref{eq:lem1}, \(|u(x^j+r_u x)|\le A\) in trace on \(\partial B_2\).
Apply Lemma~\ref{lem:tubular-dead-core} to \(|u(x^j+r_u x)|\) with
\(\sigma=2\), \(\varrho(x)=3-|x|\), \(M=M_0=A\) and \(a_0=c c_*^{2-N}\).
On the shell \(1<|x|<2\), this function satisfies
\(|\nabla\varrho|=1\) and \(\Delta\varrho=-(N-1)/|x|\ge-(N-1)\).
The right-hand side of \eqref{eq:tubular-condition} is bounded by
\(C(c_{*}^{(N-2)/2}+c_*^{N-2})\le2\) for \(c_*\) sufficiently small.
With this choice of \(c_*\) and \(k\) sufficiently large, the lemma implies that
\(u(x^j+r_u x)=0\) on \(\{\varrho\ge2\}=\overline B_1\), proving \eqref{eq:micro-u-dead-core}.
\end{proof}

\begin{Lem}\label{deadcore}
Under the assumptions of Lemma~\ref{lem8}, for large \(k\),
\begin{equation}\label{eq:deadcore}
u=0\quad\text{in }Q_4,
\qquad
v=0\quad\text{in }P_4 .
\end{equation}
\end{Lem}

\begin{proof}
For fixed \(0<\sigma<\sigma_0/3\), \(\varrho_k<\sigma\) eventually. By
\eqref{eq:outer-radius}, \eqref{eq:ball-Kelvin-nested}, \eqref{eq:covering}
and \eqref{eq:micro-u-dead-core},
\[
 P_4\subset\{\varrho\ge\sigma\}\subset\{v=0\},\qquad
 Q_{4,j}\subset B_{r_4+Cr_4^2}(x^j)\subset B_{r_u}(x^j)\subset\{u=0\}.
\]
By inversion, \(u=0\) also on \((B_{r_u}(x^j))^*\).
\end{proof}

\begin{Lem}\label{lem:dead-core-geometry}
Under the assumptions of Lemma~\ref{lem8}, let \(r_u\) be as in
Lemma~\ref{lem:dead-core-adapted}, and let
\(\delta_k,\varrho_k\) be as in \eqref{eq:delta-k} and
\eqref{eq:outer-radius}. For all sufficiently large \(k\),
\begin{equation}\label{eq:dead-core-geometry}
v\equiv0\quad\text{in }D_v:=(\Omega_{\varrho_k}\cup\Omega_{\varrho_k}^{*})^{c},
\qquad
u\equiv0\quad\text{in }B_{r_u}(x^j),\quad j=1,\dots,k,
\end{equation}
and \(\varepsilon\ll r_u\ll d_k\). Moreover,
\[
\Omega_{\delta_k}\cup\Omega_{\delta_k}^{*}
\subset\{y:1-\delta_k\le|y|\le 1/(1-\delta_k)\},
\]
while \(\operatorname{supp}v\subset\{y:1-\delta_k<|y|<1/(1-\delta_k)\}\).
\end{Lem}

\begin{proof}
By \eqref{eq:outer-radius}, \(\operatorname{supp}v\) lies in the closed
tube \(\{\varrho\le\varrho_k\}\), where
\[
 \big||y|-1\big|\le\varrho(y)\le\varrho_k=o(\delta_k).
\]
On \(\Omega_{\delta_k}\), we have \(\big||y|-1\big|\le\varrho(y)\) by the reverse triangle inequality. Consequently,
\(1-\delta_k\le|y|\le 1+\delta_k<1/(1-\delta_k)\).
The asserted annulus is invariant under inversion.
The remaining claims follow from \eqref{eq:micro-u-dead-core},
\(r_u/\varepsilon=c_*\varepsilon^{-(N-4)/(2(N-2))}\to\infty\)
and \(r_u/d_k\to0\).
\end{proof}

\begin{Lem}\label{lem:uniform-tube}
Under the assumptions of Lemma~\ref{lem8}, let \(\varrho_k,\delta_k\)
be as in \eqref{eq:outer-radius} and \eqref{eq:delta-k}.
The bound \eqref{eq:outer-phi-sharp} holds in
\(\{\varrho<\sigma\}\setminus Q_1\) for every
\(\varrho_k\le\sigma\le\delta_k\). In particular, uniformly in
\(t\in[t_1,t_2]\),
\begin{equation}\label{eq:phi-at-radius}
 |\phi(y)|\le Ck^{-1/2}(\log k)^N v_*(y)
 +C\varepsilon\big[\log k+(1+k\varrho_k)^{2/(N-2)}\big]
\end{equation}
for \(y\in\{\varrho<\varrho_k\}\setminus Q_1\).
On \(\{\varrho=\delta_k\}\),
\[
 |\phi|=v_*\le C k^{2/(N-2)}\varepsilon=o(k^2\varepsilon).
\]
\end{Lem}

\begin{proof}
The proof of Proposition~\ref{prop:tubular-dead-core-v} establishes
\eqref{eq:outer-shell-size} at \(\sigma=\varrho_k\). For \(\sigma\ge\varrho_k\),
\[
 \sigma\fr{d}{d\sigma}\log\left(
 \fr{\sigma^{N-2}}{(1+k\sigma)^{(N-4)/(N-2)}}\right)
 =N-2-\fr{N-4}{N-2}\fr{k\sigma}{1+k\sigma}>0,
\]
so \eqref{eq:outer-shell-size} holds throughout \([\varrho_k,\delta_k]\).
Since \(\delta_k=o(\sigma_0)\), the tube lies in \(P_1^c\).
Thus \eqref{eq:outer-phi-sharp} applies.

Using \((1+s)^2\ge1+s^2\) for \(s\ge0\), we deduce from \eqref{eq:bubble},
\eqref{eq:approx} and \eqref{eq:lem8} that
\[
 \Sigma_{N-2}(y)
 \le \sum_{j=1}^k
      \left(1+\fr{|y-x^j|^2}{\varepsilon^2}\right)^{-(N-2)/2}
 = c_N^{-1}\varepsilon^{(N-2)/2}v_*(y).
\]
By \eqref{eq:Lambda-k} and \eqref{boundary}, the first term in
\eqref{eq:outer-phi-sharp} is controlled by
\[
\begin{aligned}
 \|\phi\|_{L^\infty(\partial Q_1)}k^{\alpha(N-2)}\Sigma_{N-2}(y)
 \le&\; C k^{-\gamma-(t/2-\alpha)(N-2)}(\log k)^N v_*(y)\\
 \le&\; C k^{-1/2}(\log k)^N v_*(y),
\end{aligned}
\]
where \(t/2-\alpha\ge t_1/2-\alpha>1/2\) by
Lemma~\ref{lem:parameters}. Setting \(\sigma=\varrho_k\), we recover
\eqref{eq:phi-at-radius}.

On \(\{\varrho=\delta_k\}\), we have \(v=0\) by \eqref{eq:outer-radius}, and
\(\min_j|y-x^j|\ge\delta_k-\varepsilon^2\ge\delta_k/2\).
It follows from \eqref{eq:bubble}, \eqref{eq:approx} and \eqref{eq:delta-k} that
\[
 |\phi|=v_*\le C k\varepsilon^{(N-2)/2}\delta_k^{2-N}
 \le Ck^{1-\fr{N-4}{N-2}}\varepsilon^{\fr{N-2}2-\fr{N-4}2}
 =C k^{2/(N-2)}\varepsilon.
 \qedhere
\]
\end{proof}

\begin{Rem}\label{rem:tailfree}
Since \(d_k\asymp k^{-1}\) by \eqref{eq:dk}, the product
\(k\varrho_k\) measures the tube radius relative to the vertex spacing.
Substituting \(\varepsilon=k^{-t}\) in \eqref{eq:outer-radius}, we obtain
\begin{equation}\label{eq:tube-spacing}
 k\varrho_k=C_0
 \begin{cases}
 k^{\fr{(N-2)(N-4)}{2(N^2-5N+8)}(t_{\rm loc}-t)},& t\le t_{\rm loc},\\[2pt]
 k^{1-t/t_{\rm loc}},& t\ge t_{\rm loc}.
 \end{cases}
\end{equation}
For \(t\ge t_{\rm loc}\), we have \(k\varrho_k\le C_0\), so
the additive error in \eqref{eq:phi-at-radius} is \(O(\varepsilon\log k)\).
For fixed \(t<t_{\rm loc}\), the tube radius exceeds the vertex spacing
by a factor tending to infinity. The error in \eqref{eq:phi-at-radius} is then
\(O\big(\varepsilon(k\varrho_k)^{2/(N-2)}\big)\).
\end{Rem}

\section{The gluing scheme}\label{sec:4}

We adapt the gluing scheme of \cite{delpino2011large,delpino2013torus,GGZ2025}
with \(\bar\tau=1/t_1\). As in \cite{GGZHoles2026}, we match nonlinear
inner and outer solutions. Here the matching estimates must be uniform
in the number of vertices. Throughout this section, powers of
\(T_1\) denote rotations as in \eqref{C1}. Appendices~\ref{app:linear}--\ref{sec15} establish the linear estimates, solve
the inner problems and match the solutions.

We first determine which linear combinations of the projection
sources satisfy the Kelvin identity \eqref{eq:kelvin-consistency}.
For \(\varepsilon\) as in \eqref{eq:eps-range}, set
\begin{equation}\label{eq:Z-def}
Z_{1,\varepsilon}:=\mathbf 1_{Q_{1,1}}U_{\varepsilon,x^1}^{2^{*}-2}Y_{1,\varepsilon},
\qquad
Z_{N+1,\varepsilon}:=\mathbf 1_{Q_{1,1}}U_{\varepsilon,x^1}^{2^{*}-2}Y_{N+1,\varepsilon}.
\end{equation}
Since \(J(Q_{1,1})=Q_{1,1}\) and \((N-2)(2^*-2)=4\),
substituting \eqref{eq:kelvin-bubble} into \eqref{eq:Z-def} yields
\begin{equation}\label{eq:Z-transform}
 |y|^{-4}T_3Z_{i,\varepsilon}
 =\mathbf 1_{Q_{1,1}}U_{\varepsilon,x^1}^{2^*-2}T_3Y_{i,\varepsilon},
 \qquad i=1,N+1 .
\end{equation}
Consider the sum
\(\sum_{j=1}^kT_1^{1-j}(c_1Z_{1,\varepsilon}+c_2Z_{N+1,\varepsilon})\).
By \eqref{C1} and Lemma~\ref{lem:inversion-geometry}, only \(j=1\)
contributes on \(B_{r_1}(x^1)\) for large \(k\).
On this ball, \eqref{eq:bubble-derivatives} and \eqref{eq:Y-explicit}
show that the two nonzero sources have opposite parity in \(y_1-x_1^1\).
They are therefore linearly independent. Since \(T_3\) commutes with
\(T_1\), Lemma~\ref{lem2.4} and \eqref{eq:Z-transform} show that
the sum satisfies \eqref{eq:kelvin-consistency} precisely when
\[
 \begin{pmatrix}
 2\varepsilon^2-1 & 2\varepsilon\sqrt{1-\varepsilon^2}\\
 2\varepsilon\sqrt{1-\varepsilon^2} & 1-2\varepsilon^2
 \end{pmatrix}
 \binom{c_1}{c_2}=\binom{c_1}{c_2}.
\]
For \(0<\varepsilon<1\), both rows reduce to
\begin{equation}\label{eq:c1c2}
c_1\sqrt{1-\varepsilon^{2}}=\varepsilon c_2 .
\end{equation}

\begin{Prop}[Gluing]\label{prop:gluing}
Fix \(N\ge5\) and take \(\alpha,t_1,t_2\) as in \eqref{eq:projected-endpoints}. Let
\(t\in[t_1,t_2]\) and \(\varepsilon=k^{-t}\) vary as in \eqref{eq:eps-range}.
For every \(k\) sufficiently large and every such \(\varepsilon\) there exists a pair
\[
(u,v)=(u_*+\psi,v_*+\phi)\in
 \big(H\cap C_0(\R^N)\big)^2
\]
such that the following hold.

\begin{itemize}
\item[(G1)] The pair \((u,v)\) satisfies the first equation of
\eqref{eq:1.1-equiv} and the projected second equation
\begin{equation}\label{eq:projected}
 -\Delta v= |v|^{2^*-2}v-|u|^{\fr{2^*}2}|v|^{\fr{2^*}2-2}v
+c_1\sum_{j=1}^kT_1^{1-j}Z_{1,\varepsilon}
+c_2\sum_{j=1}^kT_1^{1-j}Z_{N+1,\varepsilon},
\end{equation}
in \(\mathbb R^N\), with \(c_1,c_2\in\R\).
Both projection terms are supported in \(\overline{Q_1}\).
The first equation needs no projection
by invertibility of \(L_1\) on the \(G\)-invariant subspace of
\(D^{1,2}_0(P_3)\) in Proposition~\ref{pro2.1}.
\item[(G2)] \(u,v\ge0\) in \(\mathbb R^N\) and \(v>0\)
on \(\overline{Q_1}\), including when the projection coefficients are nonzero.
\item[(G3)] Both moments of \(\phi\) in \eqref{in2eq15-Q3} vanish.
We also have
\begin{equation}\label{eq:orth}
\int_{\mathbb R^N}
\bigl(-\Delta\phi-(2^{*}-1)U_{\varepsilon,x^1}^{2^{*}-2}\phi\bigr)
Y_{N+1,\varepsilon}=0
\end{equation}
and the coefficients satisfy \eqref{eq:c1c2}.
In particular \(c_1=0\) if and only if \(c_2=0\), and in that case \((u,v)\)
solves the normalized system \eqref{eq:1.1-equiv}.
\item[(G4)] \((\psi,\phi)\in\Lambda_k\) and
\[
\|\nabla\psi\|_{L^2(\mathbb R^N)}
+\|\nabla\phi\|_{L^2(\mathbb R^N)}
\le Ck^{-\gamma}(\log k)^N .
\]
Moreover,
\begin{equation}\label{eq:glued-dirichlet}
 \int_{\R^N}|\nabla\phi|^2
 \le C\left[k(k\varepsilon)^{N-2}
           +k^{\fr N{N-2}}\varepsilon^{\fr N2}\log k\right].
\end{equation}

\item[(G5)] The map \(\varepsilon\mapsto (c_1(\varepsilon),c_2(\varepsilon))\)
is continuous on \([k^{-t_2},k^{-t_1}]\) for each sufficiently large \(k\).
\item[(G6)] The estimates of Lemmas~\ref{lem1}, \ref{lem8} and
\ref{lem:dead-core-geometry} hold for \((u,v)\),
with \eqref{eq:outer-psi-global}, \eqref{eq:outer-phi-global}
and \eqref{eq:outer-radius}.
In addition,
\[
 |\phi(y)|\le C\min\{k^2\varepsilon,v_*(y)\}
 \qquad \text{for }y\in\mathbb R^N.
\]
\end{itemize}
\end{Prop}

\begin{proof}
\textit{Step 1. Matching.}
Fix \(\sigma_0\) sufficiently small for
Proposition~\ref{prop:outer-solvability} and Lemma~\ref{lem9}.
Next choose \(\sigma\) as in Lemma~\ref{lem13} and then take \(k\) large.
Let \(S\) be the outer solution operator of Proposition~\ref{prop:outer-solvability}
and \(T\) the inner solution operator of Propositions~\ref{prop:inner-P3}
and~\ref{prop:inner-Q3-splitted}. By Lemmas~\ref{lem:matching-complete},
\ref{lem:matching-self} and~\ref{lem13}, \(S\circ T\) is a contraction
on the complete metric space \((S\Lambda_k,d)\).
Denote its fixed point by \((\psi_0,\phi_0)\) and set
\[
 (u,v)=(u_*+\psi_0,v_*+\phi_0),\qquad
         (\psi,\phi)=T(\psi_0,\phi_0).
\]
By Lemma~\ref{lem13}, the inner corrections satisfy
\eqref{eq:matching-fixed-Q1}. Since \(S(\psi,\phi)=(\psi_0,\phi_0)\),
the outer solution \((u,v)\) satisfies \eqref{boundary} with data \((\psi,\phi)\), so
\[
 \left\{\begin{aligned}
 u-u_*=&\; \psi &&\text{in }P_1,\\
 v-v_*=&\; \phi &&\text{in }Q_1.
 \end{aligned}\right.
\]
By \eqref{in1eq15-P3} and \eqref{in2eq15-Q3},
\(u-u_*=\psi\) on \(\partial P_3\) and \(v-v_*=\phi\) on \(\partial Q_3\).
Set \(w=u_*+\psi-u\) and \(z=v_*+\phi-v\) on
the respective overlaps. The two traces of each difference vanish.
By the Lipschitz graph descriptions in Step~1 of the proof of
Proposition~\ref{prop:outer-solvability}, applied at both radii,
the overlaps are bounded Lipschitz sets. Thus
\[
 w\in D^{1,2}_0(P_3\setminus\overline{P_1}),\qquad
 z\in H^1_0(Q_3\setminus\overline{Q_1}).
\]
By \eqref{eq:deadcore}, \(v=0\) on the first overlap and \(u=0\)
on the second. By \eqref{C1} and \eqref{eq:Z-def}, the projection
sources are supported in \(\overline{Q_1}\).
Subtract the equations \eqref{eq15} for the outer pair \((u,v)\) from
\eqref{in1eq15-P3} and \eqref{in2eq15-Q3}. The differences satisfy
\begin{equation}\label{eq:overlap-system}
 \left\{\begin{aligned}
 -\Delta w =&\; |u+w|^{2^*-2}(u+w)-|u|^{2^*-2}u
 &&\text{in }P_3\setminus\overline{P_1},\\
 -\Delta z =&\; |v+z|^{2^*-2}(v+z)-|v|^{2^*-2}v
 &&\text{in }Q_3\setminus\overline{Q_1}.
 \end{aligned}\right.
\end{equation}

Apply \eqref{eq:Lq-diff-psi} with zero comparison
datum. Since \(1/2^*-(N-4)/(2N)=1/N\) and
\(|P_1^c|\le C\sigma_0^{N-1}\) by \eqref{eq:trial-cutoff},
we may apply H\"older's inequality and then use
\eqref{eq:matching-outer-traces}, \eqref{eq:Lambda-k} and
\eqref{eq:covering} to obtain
\[
\begin{aligned}
 \|\psi\|_{L^{2^*}(P_3\setminus P_1)}
 \le&\; |P_3\setminus P_1|^{1/N}\|\psi\|_{L^{2N/(N-4)}(P_3)}
 \le C\sigma_0^{(N-1)/N}\sigma^{(N-1)(N-4)/(2N)}
 \|\psi\|_{L^\infty(\partial P_3)}\\
 \le&\; C_{\sigma}\left[k^{-\gamma}(\log k)^N+
 k\varepsilon^{N/2-2\bar\tau/(N-2)}\right]=o(1).
\end{aligned}
\]
By \eqref{eq:ball-Kelvin-nested},
\(\min_j|y-x^j|\le2r_3\) on \(Q_3\). Combining
\eqref{eq:bubble} and \eqref{eq:ri} with
\eqref{eq:matching-outer-traces}, \eqref{eq:matching-fixed-Q1} and
\eqref{eq:inner-Q3-sup-corrected}, we obtain
\[
\begin{aligned}
 \inf_{Q_3}v_*\ge&\; c\varepsilon^{(N-2)/2}r_3^{2-N}
 \ge c(\sqrt\varepsilon\,k^\alpha\log k)^{2-N}\to\infty,\\
 \|\phi\|_{L^\infty(\partial Q_3)}\le&\;
 C(\log k)^{2-N}\|\phi\|_{L^\infty(\partial Q_1)}+Ck^2\varepsilon
 \le Ck^2\varepsilon,\\
 \|\phi\|_{L^\infty(Q_3)}+\varepsilon^{-N/2}(|c_1|+|c_2|)
 \le&\; C\big[(k^2\varepsilon)^{(N-2)/2}+k^2\varepsilon\big]=o(1).
\end{aligned}
\]
Thus both second components are bounded by \(Cv_*\)
on the second overlap by \eqref{eq:lem1}. On the first, the outer
component is bounded by \(A\). Test \eqref{eq:overlap-system}
with \(w,z\), respectively, and apply the mean value theorem, H\"older's inequality and
\eqref{So}. Using \eqref{eq:outer-small}, we find
\[
\begin{aligned}
 \int_{P_3\setminus\overline{P_1}}|\nabla w|^2
 \le&\; C\int_{P_3\setminus\overline{P_1}}(A+u_*+|\psi|)^{2^*-2}w^2
 \le C\big(\sigma_0^{2(N-1)/N}+o(1)\big)
 \int_{P_3\setminus\overline{P_1}}|\nabla w|^2,\\
 \int_{Q_3\setminus\overline{Q_1}}|\nabla z|^2
 \le&\; C\int_{Q_3\setminus\overline{Q_1}}v_*^{2^*-2}z^2
 \le C\|v_*\|_{L^{2^*}(Q_1^c)}^{2^*-2}\|z\|_{2^*}^2
 \le o(1)\int_{Q_3\setminus\overline{Q_1}}|\nabla z|^2 .
\end{aligned}
\]
The constant multiplying \(\sigma_0^{2(N-1)/N}\) is independent of
\(\sigma_0\) by Lemma~\ref{lem1}. Thus both coefficients are less than one
for sufficiently small \(\sigma_0\) and large \(k\), and \(w=z=0\).
The outer pair therefore solves the inner equations on \(P_3,Q_3\), where
the coupling terms vanish by \eqref{eq:deadcore}. Since
\(\overline{P_1}\subset P_3\) and \(\overline{Q_1}\subset Q_3\), we can combine the weak equations using a partition
of unity to establish (G1). We now write \(\psi=u-u_*,\ \phi=v-v_*\) on \(\R^N\).

\smallskip
\noindent\textit{Step 2. Orthogonality and the projection coefficients.}
By \eqref{C1}, \(T_1^{1-j}Z_{i,\varepsilon}\) vanishes off
\(\overline{Q_{1,j}}\). For \(i=1,N+1\), by rotation invariance and the moment conditions in \eqref{in2eq15-Q3},
\begin{equation}\label{eq:gluing-moments}
 \int_{\R^N}\phi\sum_{j=1}^k T_1^{1-j} Z_{i,\varepsilon}
 =\sum_{j=1}^k\int_{Q_{1,j}}\phi\,T_1^{1-j}Z_{i,\varepsilon}
 =k\int_{Q_{1,1}}\phi Z_{i,\varepsilon}=0.
\end{equation}
Differentiate \eqref{eq:bubble-derivatives} in \(\mu\) at
\((\varepsilon,x^1)\) and test the resulting equation for the mode
\(Y_{N+1,\varepsilon}\) in \eqref{eq:Y-kernel} with \(\phi\). We obtain
\[
 \int_{\R^N}\nabla\phi\cdot\nabla Y_{N+1,\varepsilon}
 =(2^*-1)\int_{\R^N}U_{\varepsilon,x^1}^{2^*-2}\phi Y_{N+1,\varepsilon}.
\]
By (G1) and \eqref{eq:bubble-derivatives},
\(-\Delta\phi\in L^{2N/(N+2)}(\R^N)\), so this identity is equivalent to
\eqref{eq:orth} by weak duality.
Since \(T_3u=u\) and \(T_3v=v\), Lemma~\ref{lem:kelvin-covariance}
implies \eqref{eq:kelvin-consistency} for the projection in \eqref{eq:projected}.
Consequently, the coefficients satisfy \eqref{eq:c1c2}, proving (G3).

\smallskip
\noindent\textit{Step 3. Pointwise estimates.}
The matched pair inherits \eqref{eq:outer-psi-global},
\eqref{eq:outer-phi-global}, \eqref{eq:outer-radius} and
\eqref{eq:dead-core-geometry} from the outer solution.
For \(y\notin Q_1\), \(\min_j|y-x^j|\ge r_1\) and
\(k^\alpha\varepsilon=r_1\). We isolate the contribution of the nearest vertex in
\eqref{eq:lem8} and apply \eqref{key3r} to the remaining sum. We find
\[
 k^{\alpha(N-2)}\Sigma_{N-2}(y)
 \le k^{\alpha(N-2)}\big[(1+k^\alpha)^{2-N}+C(k\varepsilon)^{N-2}\big]
 \le C\big[1+(kr_1)^{N-2}\big].
\]
Since \(kr_1=k^{1+\alpha-t}=o(1)\) by Lemma~\ref{lem:parameters},
\eqref{eq:outer-phi-global} and \eqref{eq:matching-fixed-Q1} yield
\[
\begin{aligned}
\|\phi\|_{L^\infty((P_1\cup Q_1)^c)}
 \le&\; C\|\phi\|_{L^\infty(\partial Q_1)}
 \big[1+(kr_1)^{N-2}\big]
 +Ck^2\varepsilon
 \le Ck^2\varepsilon,\\
 \|\phi\|_{L^\infty(Q_1)}\le&\; Ck^2\varepsilon .
\end{aligned}
\]
On \(P_1\), \(\min_j|y-x^j|\ge\sigma_0-\varepsilon^2\).
By \eqref{eq:deadcore}, \eqref{eq:lem1} and \eqref{eq:ball-Kelvin-nested},
\begin{equation}\label{eq:glued-relative-Q1}
\begin{aligned}
 |\phi|=&\; v_*\le Ck\varepsilon^{(N-2)/2}\le Ck^2\varepsilon &&\text{on }P_1,\\
 |\phi|\le&\; |v|+v_*\le Cv_* &&\text{on }Q_1^c,\\
 \fr{|\phi|}{v_*}
 \le&\; C k^2\varepsilon\,(\sqrt\varepsilon\,k^\alpha)^{N-2}
 \le Ck^{2-t_1-(t_1/2-\alpha)(N-2)}=o(1)
 &&\text{on }\overline{Q_1}.
\end{aligned}
\end{equation}
Consequently \(v\ge v_*/2\) a.e.\ in \(Q_1\) and in trace on
\(\partial Q_1\). This proves the estimates in (G6).

\smallskip
\noindent\textit{Step 4. Dirichlet bounds.}
By \eqref{eq:outer-radius},
\(\operatorname{supp}v\subset\{\varrho\le\varrho_k\}\subset P_1^c\).
There \(|u|+|\psi|\le Cu_*\) by \eqref{eq:lem1} and \(u_*\ge c\),
while \(|v|+|\phi|\le Cv_*\) by (G6).
By convexity, \(v_*^{N/(N-2)}\le k^{2/(N-2)}\sum_j U_{\varepsilon,x^j}^{N/(N-2)}\).
Using \eqref{eq:bubble}, \(u_*(y)\le C(1+|y-x^j|)^{2-N}\) and
\(\log(1/\varepsilon)\le t_2\log k\), we integrate radially about each vertex to obtain
\begin{equation}\label{eq:gluing-mixed}
\begin{aligned}
 & \int_{\R^N} |uv|^{\fr2{N-2}}\big(|v\psi|+|u\phi|\big)\\
 \le&\; C\int_{\R^N}(u_*v_*)^{\fr N{N-2}}\\
 \le&\; C k^{\fr N{N-2}}\varepsilon^{N/2}\left(\int_0^\varepsilon\!\frac{r^{N-1}}{\varepsilon^N}\,\d r
 +\int_\varepsilon^1\!\frac{\d r}r+\int_1^\infty\!\frac{\d r}{r^{N+1}}\right)\\
 =&\; Ck^{\fr N{N-2}}\varepsilon^{N/2}\left(\fr2N+\log\fr1\varepsilon\right)
 \le Ck^{\fr N{N-2}}\varepsilon^{N/2}\log k .
\end{aligned}
\end{equation}
Under \(y=\varepsilon x\), the power \(2^*-1\) contributes
\(\varepsilon^{-(N+2)/2}\), which cancels the factor
\(\varepsilon^{(N+2)/2}\) from the norm. Integrating
\eqref{eq:A2-algebra} over the \(k\) sectors determined by the nearest vertex, we find
\begin{equation}\label{eq:gluing-interaction}
\begin{aligned}
 & \left\|v_*^{2^*-1}-\sum_i U_{\varepsilon,x^i}^{2^*-1}
 \right\|_{L^{\fr{2N}{N+2}}(\R^N)}\\
 \le&\; C(k\varepsilon)^{N/2}
 \left(k\int_0^\infty\fr{r^{N-1}\,dr}{(1+r)^{(N/2+2)2N/(N+2)}}\right)^{\fr{N+2}{2N}}
 \le C k^{\fr{N+2}{2N}}(k\varepsilon)^{N/2}.
\end{aligned}
\end{equation}
Since \((N/2+2)2N/(N+2)-N=2N/(N+2)>0\), the radial integral converges at infinity.

For \(y\in Q_{1,j}\), we have
\(|y-x^j|\le2r_1\) by \eqref{eq:ball-Kelvin-nested}. Thus \eqref{key3r} implies
\[
 \fr{v_*-U_{\varepsilon,x^j}}{U_{\varepsilon,x^j}}
 \le C(k\varepsilon)^{N-2}(1+2k^\alpha)^{N-2}=o(1),
 \qquad v_*^{2^*-2}\le C\varepsilon^2(\varepsilon^2+|y-x^j|^2)^{-2}.
\]
Since \(N>4\), the radial integral converges at the origin. For the first bound we use \eqref{eq:matching-fixed-Q1}.
For the second we combine \eqref{So} with \eqref{eq:outer-small}.
\begin{equation}\label{eq:gluing-potential}
\begin{aligned}
 \int_{Q_1}v_*^{2^*-2}\phi^2
 \le&\; Ck(k^2\varepsilon)^2\varepsilon^2\int_0^{2r_1}r^{N-5}\,dr
 \le Ck\varepsilon^{N/2}(k^2\varepsilon)^2
    (\sqrt\varepsilon\,k^\alpha)^{N-4}=o(k\varepsilon^{N/2}),\\
 \int_{Q_1^c}v_*^{2^*-2}\phi^2
 \le&\; \mathcal S^{-1}\|v_*\|_{L^{2^*}(Q_1^c)}^{2^*-2}
               \int_{\R^N}|\nabla\phi|^2=o(1)\int_{\R^N}|\nabla\phi|^2 .
\end{aligned}
\end{equation}
Subtract \(-\Delta v_*=\sum_i U_{\varepsilon,x^i}^{2^*-1}\),
which follows from \eqref{eq:approx} and \eqref{eq:bubble-derivatives},
from \eqref{eq:projected} and test with \(\phi\).
The projection terms vanish by \eqref{eq:gluing-moments}.
Since \(|v|\le Cv_*\) by (G6), the mean value theorem implies
\[
 \big||v|^{2^*-2}v-v_*^{2^*-1}\big|\,|\phi|
 \le (2^*-1)\max\{|v|,v_*\}^{2^*-2}\phi^2\le Cv_*^{2^*-2}\phi^2.
\]
By \eqref{So} and Young's inequality,
\begin{equation}\label{eq:gluing-young}
 C k^{\fr{N+2}{2N}}(k\varepsilon)^{N/2}\|\phi\|_{2^*}
 \le \tfrac14\|\nabla\phi\|_2^2
 +C k(k\varepsilon)^{N-2}k^{2/N}(k\varepsilon)^2.
\end{equation}
Since \(k^{2/N}(k\varepsilon)^2\le k^{2/N-2}=o(1)\), we apply
\eqref{eq:gluing-young} to the interaction term in \eqref{eq:gluing-interaction}
and use \eqref{eq:gluing-mixed} and \eqref{eq:gluing-potential} to obtain
\[
\begin{aligned}
 \int_{\R^N}|\nabla\phi|^2
 \le&\; C\int_{\R^N} v_*^{2^*-2}\phi^2+
 Ck^{\fr{N+2}{2N}}(k\varepsilon)^{N/2}\|\phi\|_{L^{2^*}}
      +Ck^{\fr N{N-2}}\varepsilon^{N/2}\log k\\
 \le&\; \big(\tfrac14+o(1)\big)\int_{\R^N}|\nabla\phi|^2
       +Ck(k\varepsilon)^{N-2}
       +Ck^{\fr N{N-2}}\varepsilon^{N/2}\log k .
\end{aligned}
\]
Absorbing the gradient term on the right proves
\eqref{eq:glued-dirichlet}.

For the first component, inversion maps \(P_1\setminus B_1\) onto \(P_1\cap B_1\)
up to null sets and preserves the \(L^{2^*}\) norm by \eqref{C3}.
Applying \eqref{So} to the zero extension of
\((|\psi|-\|\psi\|_{L^\infty(\partial P_1)})_{+}\) from \(P_1\)
and using \eqref{eq:matching-fixed-Q1}, we find
\[
\|\psi\|_{L^{2^*}(P_1)}
 = 2^{1/2^*}\|\psi\|_{L^{2^*}(P_1\cap B_1)}
 \le C\big(\|\nabla\psi\|_{L^2(P_1)}+
               \|\psi\|_{L^\infty(\partial P_1)}\big)=o(k^{-\gamma}).
\]
On \(P_1^c\), by \eqref{eq:lem1} and \eqref{So},
\[
 \int_{P_1^c} (|u|+u_*)^{2^*-2}\psi^2
 \le C|P_1^c|^{2/N}\|\psi\|_{2^*}^2
 \le C\sigma_0^{2(N-1)/N}\int_{\R^N}|\nabla\psi|^2.
\]
On \(P_1\), we estimate the same integrand using H\"older's inequality and \eqref{eq:approx}. Thus
\[
 \int_{P_1} (|u|+u_*)^{2^*-2}\psi^2
 \le C\big(\|u_*\|_{2^*}^{2^*-2}+\|\psi\|_{L^{2^*}(P_1)}^{2^*-2}\big)
 \|\psi\|_{L^{2^*}(P_1)}^2.
\]
Test the difference between the first equation of \eqref{eq:1.1-equiv} and
\(-\Delta u_*=u_*^{2^*-1}\) with \(\psi\). By \eqref{eq:gluing-mixed},
\[
 \int_{\R^N}|\nabla\psi|^2
 \le C\big(1+\|\psi\|_{L^{2^*}(P_1)}^{2^*-2}\big)
          \|\psi\|_{L^{2^*}(P_1)}^2
 +C\sigma_0^{2(N-1)/N}\int_{\R^N}|\nabla\psi|^2
       + Ck^{\fr N{N-2}}\varepsilon^{N/2}\log k .
\]
By \eqref{eq:projected-endpoints} and the proof of Lemma~\ref{lem:parameters},
\(t_1-2-2/(N-4)=(2-\alpha)/(N-4)>0\) and
\(2\gamma\le408/175<10/3\le N-N/(N-2)\). Hence
\[
 k(k\varepsilon)^{N-2}+k^{\fr N{N-2}}\varepsilon^{N/2}\log k
 \le k^{1-N-4/(N-4)}+k^{\fr N{N-2}-N}\log k=o(k^{-2\gamma}).
\]
Absorbing the \(\sigma_0^{2(N-1)/N}\) term and invoking \eqref{eq:glued-dirichlet}
proves the gradient bound.
For the restrictions in \eqref{eq:Lambda-k}, we use \eqref{eq:matching-fixed-Q1}
with \eqref{eq:ri} and \eqref{eq:covering}. Since \(N/2-2\bar\tau/(N-2)>2\) and \(t_1-\alpha>3/2\),
\[
\begin{aligned}
 & \|\nabla\psi\|_{L^2(P_1)}+\|\psi\|_{L^\infty(\partial P_1)}
  +\|\nabla\phi\|_{L^2(Q_1)}+\|\phi\|_{L^\infty(\partial Q_1)}\\
 \le&\; C_{\sigma} k\varepsilon^{N/2-2\bar\tau/(N-2)}
 +C(1+\sqrt k\,r_3^{(N-2)/2})k^2\varepsilon
 =o(k^{-\gamma}).
\end{aligned}
\]
This proves (G4).

\smallskip
\noindent\textit{Step 5. Regularity and nonnegativity.}
Fix \(k\) and let \(\varepsilon\in[k^{-t_2},k^{-t_1}]\).
By \eqref{eq:Lq-diff-psi}, \eqref{eq:lem1}, \eqref{eq:inner-Q3-sup-corrected},
\eqref{eq:matching-outer-traces} and \eqref{eq:matching-fixed-Q1}, uniformly in \(\varepsilon\),
\begin{equation}\label{eq:gluing-fixed-k}
 |c_1|+|c_2|+\|v\|_{L^\infty}+\|u\|_{L^{2N/(N-4)}}\le C(k),\qquad
 \||u|^{2^*-2}\|_{L^{\fr{N(N-2)}{2(N-4)}}}
 =\|u\|_{L^{2N/(N-4)}}^{4/(N-2)} .
\end{equation}
By Kato's inequality and the first equation in \eqref{eq:1.1-equiv},
\[
 -\Delta|u|\le |u|^{2^*-2}|u|,\qquad
 \fr{N(N-2)}{2(N-4)}=\fr N2+\fr N{N-4}>\fr N2.
\]
Thus \eqref{eq:local-potential-bound} on \(B_{4R}\)
bounds \(u\) on \(B_{2R}\). Since \(\varepsilon\ge k^{-t_2}>0\),
\eqref{eq:Z-def} also bounds the projection terms in \eqref{eq:projected}.
For \(q>N\) and \(R\ge2\),
\begin{equation}\label{eq:gluing-interior}
 \|u\|_{L^\infty(B_{2R})}\le C_{k,R}\|u\|_{L^{2^*}(B_{4R})},
 \qquad \|u\|_{W^{2,q}(B_R)}+\|v\|_{W^{2,q}(B_R)}\le C_{k,R,q}
\end{equation}
by interior estimates in (G1). Differentiating \eqref{C3}
and using \(\|DJ(y)\|=|y|^{-2}\), we obtain, for \(h=u,v\),
\[
 |\nabla h(y)|
 \le (N-2)|y|^{1-N}|h(J(y))|+|y|^{-N}|\nabla h(J(y))|.
\]
By \eqref{eq:gluing-interior}, Sobolev embedding on \(B_1\) and radial integration,
\begin{equation}\label{eq:gluing-tail}
 \begin{gathered}
 \sup_{|y|\ge R}|y|^{N-2}\big(|u(y)|+|v(y)|
 +|y|(|\nabla u(y)|+|\nabla v(y)|)\big)
 \le C_k,\\
 \int_{|y|\ge R}(|\nabla u|^2+|\nabla v|^2)\le C_k\int_R^\infty r^{1-N}\,dr=\fr{C_k}{N-2}R^{2-N}.
 \end{gathered}
\end{equation}
By \eqref{eq:gluing-interior}--\eqref{eq:gluing-tail}, \(u,v\in C_0(\R^N)\).
By continuity, \eqref{eq:glued-relative-Q1} implies \(v\ge v_*/2\) on \(\overline{Q_1}\).
Hence \eqref{C1} and \eqref{eq:Z-def} imply that for \(i=1,N+1\) and \(1\le j\le k\),
\(\int_{\R^N}v_-T_1^{1-j}Z_{i,\varepsilon}=0\).
Since \(u_*,v_*>0\), we have \(u_-\le |\psi|\) and \(v_-\le |\phi|\). By (G4) and \eqref{So},
\[
 \|u_-\|_{L^{2^*}}+\|v_-\|_{L^{2^*}}
 \le C(\|\nabla\psi\|_{L^2}+\|\nabla\phi\|_{L^2})=o(1).
\]
Testing (G1) with \((-u_-,0)\) and \((0,-v_-)\) yields
\begin{equation}\label{eq:gluing-negative-parts}
\left\{\begin{aligned}
 \int_{\R^N}|\nabla u_-|^2
 +\int_{\R^N}u_-^{\fr N{N-2}}|v|^{\fr N{N-2}}
 =&\; \int_{\R^N}u_-^{2^*},\\
 \int_{\R^N}|\nabla v_-|^2
 +\int_{\R^N}|u|^{\fr N{N-2}}v_-^{\fr N{N-2}}
 =&\; \int_{\R^N}v_-^{2^*}.
\end{aligned}\right.
\end{equation}
By \eqref{eq:gluing-negative-parts}, each negative part satisfies
\eqref{eq:threshold-identity} on \(\mathbb R^N\).
Since \(\|u_-\|_{2^*}+\|v_-\|_{2^*}=o(1)<\mathcal S^{(N-2)/4}\),
Lemma~\ref{lem:threshold} forces \(u_-=v_-=0\).

\smallskip
\noindent\textit{Step 6. Continuity of the projection coefficients.}
For fixed \(k\), let \(\varepsilon_n\to\varepsilon_0\) in the closed interval.
By \eqref{eq:gluing-fixed-k}, \eqref{eq:gluing-interior} and the compact embedding
\(W^{2,q}(B_R)\hookrightarrow C^1(\overline{B_R})\) for \(q>N\),
a subsequence of the coefficients converges and the corresponding fields
converge in \(C^1_{\rm loc}\). By \eqref{eq:gluing-tail}, the convergence is also strong in
\(D^{1,2}(\R^N)\) and hence in \(L^{2^*}(\R^N)\) by \eqref{So}.
The corrections converge in all three spaces by \eqref{eq:approx},
\eqref{eq:bubble-derivatives} and the uniform bound
\(\sum_j|\nabla U_{\varepsilon,x^j}(y)|\le C_k|y|^{1-N}\) for \(|y|\ge2\).
Since \(H\) is closed, the limits retain all symmetries.

Write \(Q_i(\varepsilon)\) for the set in \eqref{eq:Qij} at scale \(\varepsilon\).
By \eqref{eq:polygon}, \eqref{eq:ri} and \eqref{eq:inverted-ball}, both
balls defining \(Q_{i,j}\) contain \(x^j\), and their centres and radii vary
continuously. Their radial graphs about \(x^j\) converge uniformly, as does
their maximum. The fields converge locally uniformly, so the traces converge uniformly
in these coordinates. Away from the limiting boundaries the
indicators converge pointwise. Invoking \eqref{eq:Z-def} and applying the dominated
convergence theorem, we find that for \(1\le q<\infty\),
\[
\|\mathbf1_{Q_i(\varepsilon_n)}-\mathbf1_{Q_i(\varepsilon_0)}\|_{L^1(\R^N)}\to 0
 \quad(1\le i\le4),\quad
 \|Z_{i,\varepsilon_n}-Z_{i,\varepsilon_0}\|_{L^q}\to 0
 \quad(i=1,N+1).
\]
By \(L^1\) convergence of the indicators of \(Q_1(\varepsilon_n)\) and local \(C^1\) convergence, the
Dirichlet integrals of \(\phi\) over the moving domains \(Q_1(\varepsilon_n)\) converge to the corresponding integral over \(Q_1(\varepsilon_0)\).
The nonlinearities converge locally uniformly by continuity, including
at zeros of the components. We pass to the limit against compactly supported smooth
test functions to recover (G1) at \(\varepsilon_0\). The moments in \eqref{in2eq15-Q3}
and the bounds in \eqref{eq:Lambda-k} pass to the limit as well.
For small \(\sigma_0\) and large \(k\), \eqref{eq:outer-critical-bounds}
bounds both left-hand sides of \eqref{u} by \(\mathcal S/8\).
Strong \(L^{2^*}\) convergence and convergence of the indicators preserve
this strict margin.
Since \(P_4\) is fixed
and every compact subset of \(Q_4(\varepsilon_0)\) eventually lies in
\(Q_4(\varepsilon_n)\), the limit satisfies \eqref{eq:deadcore}. At \(\varepsilon_0\), (G1) therefore reduces to
\eqref{in1eq15-P3} and \eqref{in2eq15-Q3} on \(P_3,Q_3\), and to
\eqref{eq15} on the outer domains. Denote the limiting corrections by
\((\psi,\phi)\). By outer uniqueness in
Proposition~\ref{prop:outer-solvability},
\[
 S(\psi,\phi)=(\psi,\phi)\in S\Lambda_k
 \subset\mathcal D_{1,\varepsilon_0}\times\mathcal D_{2,\varepsilon_0},
\]
where the inclusion follows from \eqref{out1u} and \eqref{out1v}
as in the proof of Lemma~\ref{lem:matching-self}.

The traces of the first correction on \(\partial P_3\) converge in \(H^{1/2}\) and
\(L^\infty\) by \(C^1\) convergence on a fixed collar and the trace theorem.
The uniform convergence on a fixed ball containing all the \(Q_3(\varepsilon_n)\)
and the convergence of the radial graphs preserve
\eqref{eq:inner-Q3-sup-corrected}, including its boundary norm.
By \eqref{eq:psi*-diff} and \eqref{eq:psi*-Lq-diff} the harmonic
extensions converge in the gradient norm and in \(L^{2N/(N-4)}(P_3)\).
Let \(\psi_0\) be the trace of the limiting correction \(\psi\) on \(\partial P_3\).
By strong gradient convergence, Fatou's lemma and \eqref{eq:psi1-estimate},
\begin{equation}\label{eq:gluing-limit-correction}
 \|\nabla(\psi-\psi_0^*)\|_{L^2(P_3)}+\|\psi-\psi_0^*\|_{L^{2N/(N-4)}(P_3)}
 \le C\big(\|\psi_0\|_{L^\infty(\partial P_3)}
        +\|\psi_0\|_{H^{1/2}(\partial P_3)}\big).
\end{equation}
For each \(\varepsilon_n\), apply \eqref{out1u} to the outer
pair at its fixed point and bound its trace on \(\partial P_1\) by
\eqref{eq:matching-fixed-Q1}. We then pass to the limit in the trace norms
on \(\partial P_3\) and use \eqref{eq:covering} to conclude that
\[
 \|\psi_0\|_{L^\infty(\partial P_3)}
 +\|\psi_0\|_{H^{1/2}(\partial P_3)}
 \le C_\sigma k\varepsilon_0^{N/2-2\bar\tau/(N-2)}
 \le C_\sigma k\varepsilon_0^2=o(1)
\]
as \(k\to\infty\), uniformly in \(\varepsilon_0\) in \eqref{eq:eps-range}.
Hence \eqref{eq:smallness-P3} holds for all sufficiently large \(k\).
The zero trace and symmetries, together with
\eqref{eq:gluing-limit-correction} and \eqref{eq:smallness-P3}, place
\(\psi-\psi_0^*\) in the contraction ball in \(X_1\) of Proposition~\ref{prop:inner-P3}.
Uniqueness in Propositions~\ref{prop:inner-P3} and
\ref{prop:inner-Q3-splitted} now identifies the limiting corrections on
\(P_3,Q_3\) with the inner solutions for the limiting traces. Hence
\begin{equation}\label{eq:limiting-fixed-point}
 (S\circ T)(\psi,\phi)=S(\psi,\phi)=(\psi,\phi).
\end{equation}
By \eqref{eq:limiting-fixed-point} and Lemma~\ref{lem13},
every subsequential limit equals the unique fixed point at \(\varepsilon_0\).
The linear independence of the two sources in \eqref{eq:Z-def}
on \(B_{r_1}(x^1)\) then determines both limiting coefficients uniquely.
Since every subsequence has a further subsequence with this same limit,
(G5) follows.
Finally, by \eqref{eq:inner-Q3-sup-corrected},
\eqref{eq:matching-outer-traces} and \eqref{eq:matching-fixed-Q1},
\[
 \sup_{k^{-t_2}\le\varepsilon\le k^{-t_1}}(|c_1|+|c_2|)
 \le Ck^{-Nt_1/2}\big[k^{(2-t_1)(N-2)/2}+k^{2-t_1}\big]\to0 .
\]
Thus the oscillation on each entire parameter interval tends to
zero as \(k\to\infty\). On the finitely many remaining intervals,
uniform continuity follows from compactness.
\end{proof}

\section{Sign and localization of the coupling integrand}\label{sec:5}

For the projected pair of Proposition~\ref{prop:gluing}, set
\begin{equation}\label{eq:C-def}
\mathcal C:=\int_{\mathbb R^N}
|u|^{\fr{N}{N-2}}|v|^{\fr{4-N}{N-2}}v\,Y_{N+1,\varepsilon}\,dy .
\end{equation}
In the original coordinates write
\(d(y)=\min_j|y-x^j|=\varepsilon\widetilde d(y/\varepsilon)\), with
\(\widetilde d\) as in Lemma~\ref{lem:outer-count}.

\begin{Lem}\label{lem:coupling-nonneg}
The integral in \eqref{eq:C-def} converges absolutely, and
\begin{equation*}
|u|^{\fr{N}{N-2}}|v|^{\fr{4-N}{N-2}}v\,Y_{N+1,\varepsilon}\ge0
\qquad\text{a.e. in }\mathbb R^N .
\end{equation*}
Moreover,
\begin{equation}\label{eq:restricted-coupling}
 \mathcal C
 =\int_{\{\varrho<\varrho_k,\ d\ge r_u\}}
       u^{\fr N{N-2}}v^{\fr2{N-2}}Y_{N+1,\varepsilon}\,dy\ge0 .
\end{equation}
\end{Lem}

\begin{proof}
By H\"older's inequality and \eqref{So},
\[
 \int_{\R^N}|u|^{\fr N{N-2}}|v|^{\fr2{N-2}}|Y_{N+1,\varepsilon}|
 \le\|u\|_{2^*}^{\fr N{N-2}}\|v\|_{2^*}^{\fr2{N-2}}\|Y_{N+1,\varepsilon}\|_{2^*}<\infty .
\]
By \eqref{eq:ri}, \eqref{eq:Qij} and \eqref{eq:deadcore},
\(B_\varepsilon(x^1)\subset Q_1\subset Q_4\subset\{u=0\}\), so
the integrand vanishes on \(Q_1\).
On \(Q_1^c\), (G2) and \eqref{eq:Y-sign} imply that
\(|v|^{(4-N)/(N-2)}vY_{N+1,\varepsilon}
 =v^{2/(N-2)}Y_{N+1,\varepsilon}\ge0\).
By \eqref{eq:outer-radius} and \eqref{eq:micro-u-dead-core},
the integrand vanishes on \(\{\varrho\ge\varrho_k\}\cup\{d<r_u\}\).
This proves \eqref{eq:restricted-coupling}.
\end{proof}

To estimate the integral in \eqref{eq:restricted-coupling},
we need a lower bound for \(v\) near each vertex and an upper bound
on the distance from its support to the set of vertices.

\begin{Lem}
Let \(\varrho_k\) be defined by \eqref{eq:outer-radius}.
For sufficiently small \(c_0>0\) and all sufficiently large \(k\),
\begin{equation}\label{eq:vertex-lower}
 v(y)\ge c\,v_*(y)\qquad
 \text{if }d(y)\le c_0\varrho_k,\quad y\notin Q_1 .
\end{equation}

\end{Lem}

\begin{proof}
For \(r_1\le d(y)=o(1)\), we have
\(1+\widetilde d(y/\varepsilon)=1+d(y)/\varepsilon\asymp d(y)/\varepsilon\)
and \(k\varepsilon(1+\widetilde d(y/\varepsilon))=o(k)\).
For \(\tau=N-2\), \eqref{eq:outer-count} reduces to
\begin{equation}\label{eq:vertex-profile}
 v_*(y)\asymp\varepsilon^{-\fr{N-2}2}\Sigma_{N-2}(y)
 \asymp\varepsilon^{\fr{N-2}2}d^{2-N}(1+kd).
\end{equation}
For \(s>0\), choose \(x^j\) nearest to \(y\). By \eqref{eq:center-distance},
\[
 |x^i-y|\le2s\ \Longrightarrow\ |x^i-x^j|\le4s
 \ \Longrightarrow\ \min\{|i-j|,k-|i-j|\}\le Cks.
\]
Thus \(\sum_{|x^i-y|\le2s}1\le C(1+ks)\).
We apply \eqref{eq:center-distance} at radii \(2^\ell s\) and
integrate \eqref{eq:bubble} over the corresponding shells. This yields
\[
\begin{aligned}
 \varepsilon^{-\fr{N-2}2}\int_{B_s(y)}v_*
 \le&\; C(1+ks)\int_0^{3s}\rho\,d\rho
       +Cs^N\sum_{\ell\ge1}(2^\ell s)^{2-N}(1+k2^\ell s)\\
 \le&\; Cs^2\left[1+ks+
   \sum_{\ell\ge1}\big(2^{(2-N)\ell}+ks\,2^{(3-N)\ell}\big)\right]
 \le Cs^2(1+ks).
\end{aligned}
\]
By H\"older and \(N(N-4)+4=(N-2)^2\),
\begin{equation}\label{eq:vertex-mean}
 \int_{B_s(y)}v_*^{\fr2{N-2}}
 \le |B_s(y)|^{\fr{N-4}{N-2}}
       \left(\int_{B_s(y)}v_*\right)^{\fr2{N-2}}
 \le C\varepsilon s^{N-2}(1+ks)^{\fr2{N-2}} .
\end{equation}

Let \(y\notin\overline{Q_1}\), \(d(y)\le\varrho_k/8\).
For \(z\in B_{\varrho_k}(y)\),
\(\varrho(z)\le\varrho_k+d+\varepsilon^2<\sigma_0\).
By (G1), (G2) and \eqref{eq:lem1},
\[
 -\Delta v\ge-Cu^{N/(N-2)}v^{2/(N-2)}
    \ge-Cv_*^{2/(N-2)}
 \quad\text{in } B_{\varrho_k}(y)\setminus\overline{Q_1}.
\]
On \(\partial Q_1\), \(|z-x^i|\ge r_1\gg\varepsilon\).
Combining \eqref{eq:glued-relative-Q1}, \eqref{eq:gluing-interior}
and \eqref{eq:bubble}, we obtain the boundary estimate
\begin{equation}\label{eq:vertex-boundary}
 v(z)\ge v_*(z)/2\ge
 c\varepsilon^{(N-2)/2}\sum_i|z-x^i|^{2-N}.
\end{equation}
For \(|y-x^i|\le2d\) and \(z\in\partial B_{\varrho_k}(y)\),
\(|z-x^i|\ge\varrho_k-2d\ge3\varrho_k/4\).
On \(B_{\varrho_k}(y)\setminus\overline{Q_1}\) consider the comparison function
\[
 w(z)= c\underbrace{\varepsilon^{\fr{N-2}2}
 \sum_{|y-x^i|\le2d}
 \left(|z-x^i|^{2-N}-(\varrho_k/2)^{2-N}\right)}_{\mathcal H_y(z)}
 -C\underbrace{\int_{B_{\varrho_k}(y)}
 |z-x|^{2-N}v_*(x)^{\fr2{N-2}}\,dx}_{\mathcal P_y(z)} .
\]
\(\mathcal H_y\) is harmonic off
\(\overline{Q_1}\). Taking the first coefficient small and the second
large ensures that \(w\le v\) on the boundary and
\[
 -\Delta w=-C(N-2)|S^{N-1}|v_*^{2/(N-2)}\le-\Delta v .
\]
For every \(\delta>0\), \((w-v-\delta)_{+}\) has compact support in this
domain by continuity. Testing the differential inequality with this function shows that
\(\int_{B_{\varrho_k}(y)\setminus\overline{Q_1}}|\nabla(w-v-\delta)_{+}|^2\le0\).
It follows that \(w\le v+\delta\) for every \(\delta>0\), hence \(w\le v\).
To bound \(\mathcal H_y(y)\), choose \(x^j\) nearest to \(y\). By \eqref{eq:dk},
\(|y-x^{j+\ell}|\le d+2\pi|\ell|/k\le2d\) for
\(|\ell|\le kd/(2\pi)\), with indices taken cyclically.
These indices are distinct for \(d=o(1)\) and
\(\sum_{|\ell|\le kd/(2\pi)}1\ge\max\{1,kd/(2\pi)\}\ge c(1+kd)\).
Together with \(4d/\varrho_k\le1/2\) and \eqref{eq:vertex-profile}, this count implies
\[
 \mathcal H_y(y)\ge \varepsilon^{\fr{N-2}2}(2d)^{2-N}
 \left[1-(4d/\varrho_k)^{N-2}\right]\sum_{|\ell|\le kd/(2\pi)}1
 \ge c\varepsilon^{\fr{N-2}2}(1+kd)d^{2-N}\ge c v_*(y).
\]
We estimate \(\mathcal P_y(y)\) for all \(r_1\le d(y)=o(1)\). On \(B_{d/2}(y)\) we have
\(|x-x^i|\ge |y-x^i|/2\) and hence \(v_*(x)\le Cv_*(y)\).
By \eqref{eq:vertex-profile},
\[
 \min\{d,\varrho_k\}^2 v_*(y)^{\fr2{N-2}}
 \le C\varepsilon\min\{1,(\varrho_k/d)^2\}(1+kd)^{\fr2{N-2}}
 \le C\varepsilon(1+k\varrho_k)^{\fr2{N-2}}.
\]
The last inequality uses \(2/(N-2)<2\).
On \(2^{\ell-1}d\le|x-y|<2^\ell d\), apply \eqref{eq:vertex-mean}
with \(s=2^\ell d\). Summing the constant and geometric terms separately yields
\begin{equation}\label{eq:vertex-potential}
\begin{aligned}
 \mathcal P_y(y)
 \le&\; C \min\{d,\varrho_k\}^2v_*(y)^{\fr2{N-2}}
   +C\varepsilon\sum_{\substack{\ell\ge0\\2^\ell d\le2\varrho_k}}
       (1+k2^\ell d)^{\fr2{N-2}}\\
 \le&\; C\varepsilon\left(1+\Big[\log\fr{\varrho_k}{d}\Big]_+
                         +(k\varrho_k)^{\fr2{N-2}}\right).
\end{aligned}
\end{equation}
By \eqref{eq:tube-spacing}, if \(t\ge t_{\rm loc}\), then
\(k\varrho_k\le C_0\) and
\(\varrho_k^{N-2}=C_0^{N-2}\varepsilon^{(N-4)/2}\).
If \(t\le t_{\rm loc}\), then \(k\varrho_k\ge C_0\) and the second branch of \eqref{eq:outer-radius} yields
\[
 \varrho_k^{N-2-\fr{N-4}{N-2}}
 =\varrho_k^{\fr{N^2-5N+8}{N-2}}
 =C_0^{\fr{N^2-5N+8}{N-2}}k^{\fr{N-4}{N-2}}\varepsilon^{\fr{N-4}2}.
\]
Thus for fixed \(C_0\), uniformly on both intervals,
\begin{equation}\label{eq:vertex-balance}
 \varrho_k^{N-2}\asymp\varepsilon^{\fr{N-4}2}(1+k\varrho_k)^{\fr{N-4}{N-2}}.
\end{equation}
For \(d\le\varrho_k/8\) we now combine \eqref{eq:vertex-profile},
\eqref{eq:vertex-potential} and \eqref{eq:vertex-balance}. Since
\(d(1+k\varrho_k)\le\varrho_k(1+kd)\), we obtain
\[
\begin{aligned}
 \fr{v(y)}{v_*(y)}\ge&\; \fr{w(y)}{v_*(y)}
 \ge c-C\fr{\varepsilon(1+k\varrho_k)^{2/(N-2)}}{v_*(y)}
 \left(1+\log\fr{\varrho_k}{d}\right)\\
 \ge&\; c-C\left(\fr {d}{\varrho_k}\right)^{N-2}\fr{1+k\varrho_k}{1+kd}
 \left(1+\log\fr{\varrho_k}{d}\right)
 \ge c-C\left(\fr {d}{\varrho_k}\right)^{N-3}
           \left(1+\log\fr{\varrho_k}{d}\right)
 \ge c/2
\end{aligned}
\]
for \(d\le c_0\varrho_k\) with \(c_0\) sufficiently small. The last step uses
\(s^{N-3}(1-\log s)\to0\) as \(s\downarrow0\). On \(\partial Q_1\),
\eqref{eq:vertex-lower} follows from \eqref{eq:vertex-boundary}.
\end{proof}

The inclusion \(\operatorname{supp}v\subseteq\{\varrho\le\varrho_k\}\)
in \eqref{eq:outer-radius} controls the distance to the circle.
When \(\varrho_k\ll d_k\), we also need to distinguish the individual
vertices.

\begin{Cor}\label{cor:nonneg-glued}
For all sufficiently large \(k\), the projected pair satisfies
\begin{equation}\label{eq:vertex-support}
 0\le v(y)\le Cv_*(y)\,\mathbf 1_{\{d(y)<C\varrho_k\}}
 \qquad y\in\R^N.
\end{equation}
If \((t-t_{\rm loc})\log k\to+\infty\), then \(v\) vanishes
near the midpoint of every arc of \(M\) between consecutive radial
projections of the vertices.
\end{Cor}

\begin{proof}
By (G6) and (G2), only the
support bound remains. In view of \eqref{eq:outer-radius}, it suffices to consider
\(\varrho(y)<\varrho_k\) and \(d(y)\ge C\varrho_k\).
The nearest point of \(M\) to \(y\) is within arc length \(\pi/k\)
of a radially projected vertex. Since \(1-|x^1|\le\varepsilon^2\),
the triangle inequality and \eqref{eq:dk} imply
\(d(y)\le\varrho(y)+\pi/k+\varepsilon^2\le\varrho_k+d_k+\varepsilon^2=o(1)\).
By \eqref{eq:outer-radius}, \(\sqrt\varepsilon/\varrho_k\le C\varepsilon^{1/(N-2)}\).
For \(z\in\overline{B}_{d(y)/2}(y)\), the two distance functions are
\(1\)-Lipschitz, so
\[
 d(y)/2\le d(z)\le3d(y)/2,\qquad
 \varrho(z)<\varrho_k+d(y)/2<\sigma_0,\qquad
 r_1+Cr_1^2=o(\sqrt\varepsilon)=o(d(y)).
\]
By \eqref{eq:ball-Kelvin-nested}, the closed ball is disjoint from
\(\overline{P_1}\cup\overline{Q_1}\).
Since \(d(z)\ge d(y)/2\gg\sqrt\varepsilon\), we may apply (G4), \eqref{eq:outer-psi-global} and \eqref{eq:outer-sum-far} to the first component and
\eqref{eq:lem1} and \eqref{eq:vertex-profile} to the second. We find
\begin{equation}\label{eq:ball-uv-bounds}
\begin{aligned}
 |u(z)|\ge c,\qquad
 |v(z)|\le&\; C\varepsilon^{\fr{N-2}2}d(y)^{2-N}(1+kd(y))\\
 \le&\; C\left[(\sqrt\varepsilon/d(y))^{N-2}+k\sqrt\varepsilon(\sqrt\varepsilon/d(y))^{N-3}\right]=o(1).
\end{aligned}
\end{equation}
By (G1), (G2) and \eqref{eq:ball-uv-bounds},
\[
 \Delta v=\big[u^{N/(N-2)}
      -v^{N/(N-2)}\big]v^{2/(N-2)}
 \ge c v^{2/(N-2)}\qquad\text{in }B_{d(y)/2}(y).
\]
With the constant in \eqref{eq:ball-uv-bounds}, set
\[
 w(z)=C\varepsilon^{\fr{N-2}2}d(y)^{2-N}(1+kd(y))(2|z-y|/d(y))^{t_{\rm loc}}.
\]
By \(t_{\rm loc}-2=2t_{\rm loc}/(N-2)\), \eqref{eq:vertex-balance}
and \((1+kd(y))/(1+k\varrho_k)\le d(y)/\varrho_k\),
\[
\begin{aligned}
 \Delta w
 =&\; \fr{4t_{\rm loc}(t_{\rm loc}+N-2)}{d(y)^2}
 \left[C\varepsilon^{\fr{N-2}2}d(y)^{2-N}(1+kd(y))\right]^{\fr{N-4}{N-2}}w^{\fr2{N-2}}\\
 \le&\; C\left(\fr{\varrho_k}{d(y)}\right)^{N-2}
       \left(\fr{1+kd(y)}{1+k\varrho_k}\right)^{\fr{N-4}{N-2}}w^{\fr2{N-2}}
 \le C\left(\fr{\varrho_k}{d(y)}\right)^{\fr{N^2-5N+8}{N-2}} w^{\fr2{N-2}}
 \le c w^{\fr2{N-2}}
\end{aligned}
\]
for \(d(y)/\varrho_k\) sufficiently large. Testing the difference with
\((v-w)_{+}\in H^1_0(B_{d(y)/2}(y))\) and integrating by parts, we find
\[
 \int_{B_{d(y)/2}(y)}|\nabla(v-w)_{+}|^2
 \le -c\int_{B_{d(y)/2}(y)}(v^{\fr2{N-2}}-w^{\fr2{N-2}})(v-w)_{+}\le0 .
\]
Thus \(0\le v(y)\le w(y)=0\).
For \(t>t_{\rm loc}\), we deduce from \eqref{eq:dk} and \eqref{eq:tube-spacing} that
\[
 \fr{\varrho_k}{d_k}\asymp k^{1-t/t_{\rm loc}}
 =\exp\left(-\fr{(t-t_{\rm loc})\log k}{t_{\rm loc}}\right).
\]
Hence \(\varrho_k=o(d_k)\) if and only if \((t-t_{\rm loc})\log k\to\infty\).
For \(|\arg y'-\pi/k|\le\pi/(2k)\) and \(\varrho(y)<\varrho_k/4\),
\[
 c k^{-2}\le 2|y'|\sqrt{1-\varepsilon^2}\big(1-\cos(\pi/(2k))\big)
 \le d(y)^2\le(\varrho_k/4+d_k+\varepsilon^2)^2.
\]
If \((t-t_{\rm loc})\log k\to+\infty\), then \(d(y)\asymp d_k\gg\varrho_k\)
in this sector. By \eqref{eq:vertex-support} and rotation invariance,
\(v\) vanishes near every arc midpoint, so
\eqref{eq:vertex-lower} cannot hold throughout the tube.
\end{proof}

\section{Estimates for the coupling projection}\label{sec:6}

We first determine the order of \(\mathcal C\) uniformly over the
full range \eqref{eq:eps-range}. The lower bound uses
\eqref{eq:vertex-lower}, while the upper bound uses the localization
in \eqref{eq:vertex-support}.

\begin{Lem}[Lower bound]\label{lem:coupling-lower}
Let \(\varrho_k\) be defined by \eqref{eq:outer-radius}. Then there is \(c>0\),
independent of \(k\) and \(t\in[t_1,t_2]\), such that
\begin{equation*}
\mathcal C\ge c\varepsilon^{\fr N2-1}
\big[\log k+(k\varrho_k)^{\fr2{N-2}}\big].
\end{equation*}
\end{Lem}

\begin{proof}
Take \(y\) such that \(2\sqrt\varepsilon\le |y-x^1|\le c_0\varrho_k\)
and \(|y''|\ge |y-x^1|/2\). Then \(\sqrt\varepsilon\le |y-x^1|/2\le d(y)\le |y-x^1|\)
and \(\varrho(y)\le |y-x^1|+\varepsilon^2\), so \(y\in(P_1\cup Q_1)^c\).
By \eqref{eq:Lambda-k}, (G4), \eqref{eq:outer-psi-global}
and \eqref{eq:outer-sum-far},
\[
 u\ge u_*-C\left(k^{-\gamma}(\log k)^N+
                   \varepsilon^{1-\bar\tau/(N-2)}\right)\ge c>0.
\]
As \(|y-x^1|\ge2\sqrt\varepsilon\), the relative error in \eqref{eq:Y-far}
is \(O(\varepsilon)\). Thus \eqref{eq:vertex-lower},
\eqref{eq:vertex-profile} and \eqref{eq:Y-far} yield
\[
 v^{\fr2{N-2}}\ge c\varepsilon |y-x^1|^{-2}(1+k|y-x^1|)^{\fr2{N-2}},
 \quad Y_{N+1,\varepsilon}\ge c\varepsilon^{\fr{N-4}2}|y-x^1|^{2-N}.
\]
The angular measure is fixed and positive. Integrating in polar coordinates and using
\(2(1+kr)^{2/(N-2)}\ge1+(kr)^{2/(N-2)}\), we can estimate the contribution of this cone from below.
\[
\begin{aligned}
 \fr{\mathcal C}{\varepsilon^{N/2-1}}
 \ge&\; c\int_{2\sqrt\varepsilon}^{c_0\varrho_k}
             (1+kr)^{\fr2{N-2}}\fr{dr}{r}\\
 \ge&\; c\left[\log\fr{c_0\varrho_k}{2\sqrt\varepsilon}
    +\fr{N-2}2\big[(kc_0\varrho_k)^{\fr2{N-2}}-(2k\sqrt\varepsilon)^{\fr2{N-2}}\big]\right]
 \ge c\left[\log k+(k\varrho_k)^{\fr2{N-2}}\right],
\end{aligned}
\]
where \(\log(\varrho_k/\sqrt\varepsilon)\ge t_1\log k/(N-2)+\log C_0\)
and \(k\sqrt\varepsilon=o(1)\).
\end{proof}

\begin{Lem}[Upper bound]\label{lem:coupling-upper}
There is \(C>0\), independent of \(k\) and \(t\in[t_1,t_2]\), such that
\begin{equation}
\mathcal C
\le
C\,\varepsilon^{\fr N2-1}
\big[\log k+(k\varrho_k)^{\fr2{N-2}}\big].
\end{equation}
\end{Lem}

\begin{proof}
By \eqref{eq:Y-explicit}, \(\varepsilon|Y_{N+1,\varepsilon}|\le (N-2)U_{\varepsilon,x^1}/2\).
Summing over rotations of the kernel on \(Q_1^c\) and applying
Corollary~\ref{cor:nonneg-glued} and \eqref{eq:lem1} on \(\operatorname{supp}v\subset P_1^c\), we obtain
\[
 k\varepsilon\mathcal C
 \le C\int_{Q_1^c}u^{\fr N{N-2}}v^{\fr2{N-2}}v_*
 \le C\int_{\{r_1\le d(y)\le C\varrho_k\}} v_*^{\fr N{N-2}} .
\]
For \(r_1\le s\le C\varrho_k\), the union of the \(k\) balls of
radius \(2s\) lies in \(\Omega_{3s}\). Indeed, the distance of each centre from the circle is \(1-|x^1|\le\varepsilon^2\).
In particular, \(|\{d(y)<2s\}|\le C\min\{ks^N,s^{N-1}\}\le Cks^N/(1+ks)\). With \eqref{eq:vertex-profile}, this implies
\[
 \int_{\{s\le d(y)<2s\}}v_*^{\fr N{N-2}}
 \le C\fr{ks^N}{1+ks}\,\varepsilon^{N/2}s^{-N}(1+ks)^{\fr N{N-2}}
 =Ck\varepsilon^{N/2}(1+ks)^{\fr2{N-2}} .
\]
The dyadic decomposition with \(s=2^\ell r_1\) now yields
\[
 \fr{\mathcal C}{\varepsilon^{N/2-1}}
 \le C\sum_{\substack{\ell\ge0\\2^\ell r_1\le C\varrho_k}}
      \left[1+(k2^\ell r_1)^{\fr2{N-2}}\right]
 \le C\left[\log k+(k\varrho_k)^{\fr2{N-2}}\right].
\]
The logarithmic factor accounts for the number of shells, as \(\log(1/r_1)=(t-\alpha)\log k\le(t_2-\alpha)\log k\).
\end{proof}

Lemmas~\ref{lem:coupling-lower} and~\ref{lem:coupling-upper} establish the two-sided estimate
\begin{equation}\label{eq:coupling-all}
 \mathcal C\asymp
 \varepsilon^{\fr N2-1}\left[\log k+(k\varrho_k)^{\fr2{N-2}}\right],
 \qquad N\ge5,\quad t_1\le t\le t_2 .
\end{equation}

We now separate the logarithmic contribution of the individual
vertices from the contribution of the overlapping tails. This yields
the leading coefficient and the first correction on the scale
\eqref{high:scale}.

\begin{Lem}\label{lem:sharp-coupling}
Let \((u,v)\) be the projected pair of Proposition~\ref{prop:gluing}.
For \(N\ge5\) and \(\varepsilon=k^{-t}\), we have, uniformly in \(t\in[t_1,t_2]\),
\begin{equation}\label{eq:coupling-projection}
 \medmuskip=2mu \thickmuskip=3mu
 \mathcal C=\varepsilon^{\fr{N-2}2}\left[
 D_N\min\left\{\fr{Nt}{2(N-2)}-1,\fr{2t}{N-2}\right\}\log k
 +\mathcal K_v\left(k^{N-2}\varepsilon^{\fr{N-4}2}\right)^{\fr2{N^2-5N+8}}
 +O(1)
 \right].
\end{equation}
In particular, if \(\varepsilon=Lk^{-t_{\rm loc}}(\log k)^{2/(N-4)}\), then
\begin{equation}\label{eq:full-remainder}
 \medmuskip=1.8mu \thickmuskip=3mu \thinmuskip=2mu
 \mathcal C=\varepsilon^{\fr{N-2}2}\left[
 \fr{4D_N}{N-4}\log k
 +\mathcal K_v L^{\fr{N-4}{N^2-5N+8}}(\log k)^{\fr{2}{N^2-5N+8}}
 -\fr{ND_N}{(N\!-\!2)(N\!-\!4)}\log\!\log k+O(1)
 \right]
\end{equation}
uniformly for \(L\) in compact subintervals of \((0,\infty)\).
The constants are
\begin{equation}\label{eq:DN}
\begin{aligned}
 D_N=&\; \fr{(N-2)|S^{N-1}|}{2^{N/2+1}}\,[N(N-2)]^{N/2},\\
 B_{*}=&\; \fr{c_N}{2\pi}\int_{\R}(1+s^2)^{-\fr{N-2}2}\,ds
 =\fr{c_N}{\pi}\int_0^{\pi/2}\cos^{N-4}\theta\,d\theta\\
 =&\; \fr{c_N(N-2)}{\pi(N-3)}\int_0^{\pi/2}\cos^{N-2}\theta\,d\theta
 =\fr{c_N(N-2)|S^{N-1}|}{2\pi(N-3)|S^{N-2}|},\\
 \mathcal K_v=&\; \fr{\pi(N-2)|S^{N-2}|}{2^{N/2}}\,c_N^{\fr N{N-2}} B_{*}
 \int_0^\infty z\Phi(z)^{\fr2{N-2}}\,dz\in(0,\infty),
\end{aligned}
\end{equation}
where \(c_N\) is defined by \eqref{eq:bubble} and \(\Phi\) is the profile
characterized by \eqref{eq:profile} below.
\end{Lem}

\begin{proof}
\textit{Step 1. The contribution near the vertices.}
Choose \(C_0\) large enough for \eqref{eq:outer-radius} and the comparison with \(\Phi_{\rm sup}\) in Step~2. Set
\[
 R=(k\varepsilon^{\fr{N-2}2})^{\fr{N-4}{N^2-5N+8}},
 \qquad \rho=\tfrac18\min\{d_k,\varrho_k\}.
\]
By \eqref{eq:dk}, \eqref{eq:outer-radius} and \eqref{eq:projected-endpoints},
\begin{equation}\label{eq:high-scale-identities}
 kR=(k^{N-2}\varepsilon^{\fr{N-4}2})^{\fr{N-2}{N^2-5N+8}}
 \le k^{\fr{\alpha(N-2)}{2(N^2-5N+8)}}\le k^{\alpha/4},
 \qquad
 \rho\asymp\min\{k^{-1},\varepsilon^{\fr{N-4}{2(N-2)}}\}.
\end{equation}
Indeed, \(kR\) and \(k\varepsilon^{1/t_{\rm loc}}\) are both
at least one for \(t\le t_{\rm loc}\) and at most one for
\(t\ge t_{\rm loc}\). On the first interval
\(\varrho_k=C_0R\), and on the second
\(\varrho_k=C_0\varepsilon^{1/t_{\rm loc}}\).
Since \(2(N-2)\le N^2-5N+8\), the upper
bound for \(kR\) follows from \eqref{eq:t-loc}. Combining \eqref{eq:covering} with
\[
 \fr{r_u}{\sqrt{\varepsilon}}=c_*\varepsilon^{1/(N-2)},\qquad
 \fr{\sqrt{\varepsilon}}{\rho}
 \le C\big(k\sqrt\varepsilon+\varepsilon^{1/(N-2)}\big)=o(1),
\]
we conclude that \(r_1\ll r_u\ll\sqrt\varepsilon\ll\rho\). Also, \(k\rho\le\pi/4\).
For any measurable set \(E\) invariant under rotation by \(2\pi/k\), we average
\eqref{eq:Y-explicit} over the vertices to obtain
\begin{equation}\label{eq:coupling-average}
 \int_E u^{\fr N{N-2}}v^{\fr2{N-2}}Y_{N+1,\varepsilon}\,dy
 =\fr{N-2}{2k\varepsilon}\int_E u^{\fr N{N-2}}v^{\fr2{N-2}}
 v_*(1-\mathcal E_Y)\,dy ,
\end{equation}
where
\[
 0\le\mathcal E_Y=\fr{2\varepsilon^2}{v_*}
 \sum_j\fr{U_{\varepsilon,x^j}}{\varepsilon^2+|y-x^j|^2}
 \le\fr{2\varepsilon^2}{\varepsilon^2+d^2}.
\]
Formula \eqref{eq:coupling-average} also holds for \((u_*,v_*)\).

We estimate \(\psi\) and \(\phi\) on \(r_u\le d\le\rho\).
By \eqref{eq:matching-fixed-Q1}, \eqref{eq:outer-psi-global} and \eqref{eq:outer-sum-far},
\begin{equation}\label{eq:psi-far-vertices}
 |\psi|\le C\left(k\varepsilon^{\fr N2-\fr{2\bar\tau}{N-2}}
                 +\varepsilon^{1-\fr{\bar\tau}{N-2}}\right)
 \le C\varepsilon^{1-\fr{\bar\tau}{N-2}}
 \qquad(d\ge\sqrt\varepsilon,\ \varrho<2\varrho_k).
\end{equation}
On \(r_u\le d\le\rho\), \eqref{eq:ball-Kelvin-nested} and
\(r_1=o(r_u)\) exclude \(Q_1\), while
\(\varrho\le d+\varepsilon^2<\varrho_k\). Since \(k\rho\le\pi/4\),
\eqref{eq:vertex-profile} implies \(v_*^{N/(N-2)}\le C\varepsilon^{N/2}d^{-N}\).
On each of the disjoint annuli, \(d=|y-x^j|\). By (G1), (G6) and
\eqref{eq:bubble-derivatives},
\[
 |\Delta\psi|\le C(1+\varepsilon^{N/2}d^{-N}),\qquad
 -\Delta\left[\left(\fr{r_u}{d}\right)^{N-2}\left(1+\log\fr{d}{r_u}\right)\right]
 =(N-2)r_u^{N-2}d^{-N}.
\]
At \(d=r_u\), \(\psi=-u_*\) by \eqref{eq:micro-u-dead-core} and
continuity. At \(d=\rho\) we use \eqref{eq:psi-far-vertices}.
Since \(r_u^{N-2}=c_*^{N-2}\varepsilon^{N/2}\) and
\(-\Delta(\rho^2-d^2)=2N\), the comparison principle applied to both signs yields
\[
 |\psi|\le C\left[\left(\fr{r_u}{d}\right)^{N-2}
 \left(1+\log\fr{d}{r_u}\right)+\rho^2-d^2+
 \varepsilon^{1-\fr{\bar\tau}{N-2}}\right].
\]

For \(d>\sqrt\varepsilon\) and \(\varrho<\varrho_k\) the projections
vanish and \(u+v_*\le C\) by \eqref{eq:lem1} and \eqref{eq:vertex-profile}.
By (G1), (G2) and (G6),
\[
 |\Delta\phi|\le v^{2^*-1}+\sum_j U_{\varepsilon,x^j}^{2^*-1}
                 +u^{N/(N-2)}v^{2/(N-2)}
 \le C\big(v_*^{2^*-1}+v_*^{2/(N-2)}\big)
 \le Cv_*^{2/(N-2)}.
\]
On \(d=\sqrt\varepsilon\), \(v_*\ge c\), so (G6) implies
\(|\phi|\le Ck^2\varepsilon v_*\).
On \(\varrho=\varrho_k\), we use \eqref{eq:vertex-profile} and \eqref{eq:vertex-balance} to estimate the boundary value
\[
 |\phi|=v_*\le C\varepsilon^{\fr{N-2}2}\varrho_k^{2-N}(1+k\varrho_k)
 \le C\varepsilon(1+k\varrho_k)^{\fr2{N-2}}.
\]
For \(r\ge\varrho_k\), the arc length bound
\(\operatorname{length}(M\cap B_{3r}(y))\le Cr\) allows us to cover
\(\Omega_{\varrho_k}\cap B_{2r}(y)\) with \(Cr/\varrho_k\) balls of radius
\(2\varrho_k\) centred on \(M\). By \eqref{eq:vertex-mean},
\[
\begin{aligned}
 \int_{\Omega_{\varrho_k}\setminus B_{\varrho_k}(y)}
 \fr{v_*(x)^{\fr2{N-2}}}{|x-y|^{N-2}}\,dx
 \le&\; C\sum_{\ell\ge0}\fr{2^\ell}{(2^\ell\varrho_k)^{N-2}}
 \sup_{\xi\in M}\int_{B_{2\varrho_k}(\xi)}v_*^{\fr2{N-2}}\\
 \le&\; C\varepsilon(1+k\varrho_k)^{\fr2{N-2}}
 \sum_{\ell\ge0}2^{(3-N)\ell}
 =\fr{C\varepsilon(1+k\varrho_k)^{\fr2{N-2}}}{1-2^{3-N}}.
\end{aligned}
\]
The sum of \(Ck^2\varepsilon v_*\), the constant
\(C\varepsilon(1+k\varrho_k)^{2/(N-2)}\) and the Newton potential of\linebreak
\(C\mathbf1_{\Omega_{\varrho_k}}v_*^{2/(N-2)}\) dominates both signs
of \(\phi\) on the boundary. Since \(-\Delta v_*\ge0\), we can apply the maximum
principle and invoke \eqref{eq:vertex-potential}. Thus, for
\(d>\sqrt\varepsilon\) and \(\varrho<\varrho_k\),
\begin{equation}\label{eq:tube-phi}
\begin{aligned}
 |\phi(y)|\le&\; Ck^2\varepsilon v_*(y)+C\varepsilon(1+k\varrho_k)^{\fr2{N-2}}
 +C\mathcal P_y(y)\\
 \le&\; Ck^2\varepsilon v_*(y)+C\varepsilon\left[
 (1+k\varrho_k)^{\fr2{N-2}}+\left(\log\fr{\varrho_k}{d}\right)_+\right].
\end{aligned}
\end{equation}
Dividing \eqref{eq:tube-phi} by \(v_*\) and using \eqref{eq:vertex-profile} and \eqref{eq:vertex-balance}, we obtain
\begin{equation}\label{eq:strict-relative-phi}
 \fr{|\phi|}{v_*}\le Ck^2\varepsilon+
 C\left(\fr d{\varrho_k}\right)^{N-3}
 \left(1+\log\fr{\varrho_k}{d}\right)
 \qquad(r_u\le d\le\rho).
\end{equation}
For \(d\le\sqrt\varepsilon\), \eqref{eq:strict-relative-phi} follows from (G6) and \(v_*\ge c\).

In \(B_\rho(x^j)\) we have \(v_*=U_{\varepsilon,x^j}[1+O((kd)^{N-2})]\)
for \(d\ge r_u\) by \eqref{eq:center-distance}.
By \eqref{eq:strict-relative-phi} and \(|a^{2/(N-2)}-1|\le|a-1|\) for \(a\ge0\),
the integrand on the right of \eqref{eq:coupling-average}, multiplied by \(k\), satisfies
\[
\begin{aligned}
 \fr{N-2}{2\varepsilon}u^{\fr N{N-2}}v^{\fr2{N-2}}v_*(1-\mathcal E_Y)
 =&\; \fr{D_N\varepsilon^{\fr{N-2}2}}{|S^{N-1}|d^N}
 \left[1+O\left(\fr{r_u}{d}+\fr d\rho+k^2\varepsilon+
             \rho+\varepsilon^{1-\fr{\bar\tau}{N-2}}\right)\right].
\end{aligned}
\]
Here \(1+|y|^2=2+O(d+\varepsilon^2)\),
\(\varepsilon^2/d^2\le r_u/d\) and
\[
 \begin{aligned}
 (r_u/d)^{N-2}(1+\log(d/r_u))\le&\; C r_u/d,\\
 (kd)^{N-2}+(d/\varrho_k)^{N-3}(1+\log(\varrho_k/d))
 \le&\; C d/\rho .
 \end{aligned}
\]
The constant is \((N-2)2^{-1-N/2}c_N^{2^*}=D_N/|S^{N-1}|\).
The \(k\) identical integrals cancel
the factor \(1/k\) in \eqref{eq:coupling-average}. Since \(u=0\) for \(d<r_u\) and
\[
 \int_{r_u}^{\rho}\left(\fr{r_u}r+\fr r\rho\right)\fr{dr}r\le2,\qquad
 (k^2\varepsilon+\rho+\varepsilon^{1-\bar\tau/(N-2)})\log k=o(1),
\]
we obtain
\begin{equation}\label{eq:local-main}
 \int_{\{d<\rho\}}u^{\fr N{N-2}}v^{\fr2{N-2}}Y_{N+1,\varepsilon}\,dy
 =\varepsilon^{\fr{N-2}2}\left[D_N\log\fr{\rho}{r_u}+O(1)\right].
\end{equation}
For \((u_*,v_*)\), the expansion in \eqref{eq:local-main} holds with integration over \(\{r_u\le d<\rho\}\).

If \(kR\le4\), Corollary~\ref{cor:nonneg-glued} implies \(d\le C\varrho_k\le C\rho\)
on \(\operatorname{supp}v\). If \(kR>4\), then \(\rho=d_k/8\) and
\(d\le\varrho+\pi/k+\varepsilon^2\le C\rho\) for \(\varrho<2/k\).
In either case, for both \((u,v)\) and \((u_*,v_*)\), the contribution from \(\rho\le d\le C\rho\) is bounded by
\[
 \fr C{k\varepsilon}\int_{\{\rho\le d\le C\rho\}}v_*^{\fr N{N-2}}
 \le\fr C{k\varepsilon}\,k\rho^N\varepsilon^{N/2}\rho^{-N}
 =C\varepsilon^{\fr{N-2}2}
\]
by \eqref{eq:vertex-profile} and \eqref{eq:coupling-average}.

\smallskip
\noindent\textit{Step 2. The contribution from the outer tube.}
Suppose \(kR>4\), so that \(\varrho_k=C_0R\).
For \(s=\varrho\ge2/k\) we have \(d\ge s-\varepsilon^2>\rho\).
In the coordinates
\[
 y=((1+s\omega_1)(\cos\theta,\sin\theta),s\omega'),\qquad
 \omega=(\omega_1,\omega')\in S^{N-2},\qquad
 dy=(1+s\omega_1)s^{N-2}\,ds\,d\omega\,d\theta,
\]
we claim that, uniformly for \(2/k\le s=o(1)\),
\begin{equation}\label{eq:first-interaction}
 v_*(y)=B_{*}\varepsilon^{\fr{N-2}2}ks^{3-N}\left[1+O\big(s+(ks)^{-2}\big)\right].
\end{equation}
Indeed, set
\[
 f(\vartheta)=\big[s^2+2(1+s\omega_1)(1-\sqrt{1-\varepsilon^2}\cos\vartheta)\big]^{-\fr{N-2}2}.
\]
Since \(\varepsilon^2/s^3\le k^{3-2t_1}/8=o(1)\) and
\(1-\cos\vartheta\asymp\vartheta^2\) for \(|\vartheta|\le\pi\),
Taylor expansion and differentiation yield
\[
 \left|f(\vartheta)-(s^2+\vartheta^2)^{-\fr{N-2}2}\right|
 \le C\fr{s\vartheta^2+\vartheta^4+\varepsilon^2}{(s^2+\vartheta^2)^{N/2}},
 \qquad |f''(\vartheta)|\le C(s^2+\vartheta^2)^{-N/2}.
\]
The error in replacing \(\int_{-\pi}^{\pi}f\) by the integral of
\((s^2+\vartheta^2)^{-(N-2)/2}\) on \(\R\) is bounded by
\[
 C\left(1+s\int_0^s\fr{\vartheta^2}{s^N}\,d\vartheta
 +\varepsilon^2s^{1-N}
 +\int_s^\pi(s\vartheta^{2-N}+\vartheta^{4-N})\,d\vartheta\right)
 \le Cs^{4-N}.
\]
For \(N=5\), \(\int_s^\pi\vartheta^{4-N}\,d\vartheta=\log(\pi/s)\le C/s\). On each arc centred at a sampling point the linear
Taylor term integrates to zero. The integral remainder is bounded
by \(Ck^{-2}\) times the integral of \(|f''|\) over that arc.
Summing over the arcs and using periodicity, we obtain
\[
\begin{aligned}
 \int_{-\pi}^{\pi} f(\vartheta)\,d\vartheta
 =&\; \fr{2\pi B_*}{c_N}s^{3-N}+O(s^{4-N}),\\
 \left|\fr1k\sum_{j=1}^k f\left(\theta-\fr{2\pi(j-1)}k\right)
  -\fr1{2\pi}\int_{-\pi}^{\pi} f(\vartheta)\,d\vartheta\right|
 \le&\; \fr C{k^2}\int_{-\pi}^{\pi}|f''(\vartheta)|\,d\vartheta
 \le Ck^{-2}s^{1-N}.
\end{aligned}
\]
For \(B_*\), substitute \(s=\tan\theta\) in \eqref{eq:DN}.
Integrating by parts and using spherical coordinates, we find
\[
 (N-3)\int_0^{\pi/2}\cos^{N-4}\theta\,d\theta
 =(N-2)\int_0^{\pi/2}\cos^{N-2}\theta\,d\theta
 =\fr{(N-2)|S^{N-1}|}{2|S^{N-2}|}.
\]
Multiplication by \(c_N k\varepsilon^{(N-2)/2}\) proves \eqref{eq:first-interaction}.

We use the unique nonnegative profile \(\Phi\in C^2(0,\infty)\)
vanishing for large \(z\) and satisfying
\begin{equation}\label{eq:profile}
 \Phi''+\fr{N-2}{z}\Phi'
 =\fr{c_N^{\fr N{N-2}}}{2^{N/2}}\Phi^{\fr2{N-2}},
 \qquad \Phi(z)=B_{*}z^{3-N}+O(1)\quad(z\downarrow0).
\end{equation}
To construct \(\Phi\), minimize the strictly convex functional
\[
 \int_\delta^{C_0}z^{N-2}
 \left[\fr{|w'|^2}{2}
 +\fr{c_N^{\fr N{N-2}}}{2^{N/2}}\fr{N-2}{N}|w|^{\fr N{N-2}}\right]dz
\]
over \(H^1(\delta,C_0)\) with \(w(\delta)=B_*\delta^{3-N}\) and \(w(C_0)=0\),
where \(0<\delta<1\). By coercivity and strict convexity, there is a unique minimizer \(w_\delta\),
which is nonnegative by comparison with \(|w_\delta|\) and solves the
equation in \eqref{eq:profile}. Comparing the minimizer with \(B_*z^{3-N}\), we find
\[
 0\le(z^{N-2}w_\delta')'\le \fr{c_N^{\fr N{N-2}}B_*^{\fr2{N-2}}}{2^{N/2}}z^{N-4+2/(N-2)}
 \le C\big(z^{N-2}(z^{2/(N-2)})'\big)'.
\]
Indeed,
\[
 \big(z^{N-2}(z^{2/(N-2)})'\big)'
 =\fr2{N-2}\left(N-3+\fr2{N-2}\right)z^{N-4+2/(N-2)}.
\]
Thus \(w_\delta-Cz^{2/(N-2)}\) is superharmonic in dimension \(N-1\).
We compare it with the radial harmonic function
\(B_*(z^{3-N}-C_0^{3-N})-CC_0^{2/(N-2)}\) at both endpoints to deduce
\begin{equation}\label{eq:profile-barriers}
 B_*(z^{3-N}-C_0^{3-N})-C(C_0^{\fr2{N-2}}-z^{\fr2{N-2}})
 \le w_\delta(z)\le B_*z^{3-N}.
\end{equation}
By the mean value theorem on \([1,C_0]\),
\begin{equation}\label{eq:profile-derivative}
 \sup_{\delta<z<C_0}z^{N-2}|w_\delta'(z)|
 \le \fr{C_0^{N-2}w_\delta(1)}{C_0-1}
     +C\int_0^{C_0}z^{N-4+2/(N-2)}\,dz\le C .
\end{equation}
On every closed subinterval of \((0,C_0]\), \eqref{eq:profile} and
\eqref{eq:profile-barriers}--\eqref{eq:profile-derivative} bound \(w_\delta''\) uniformly for small \(\delta\). A diagonal
subsequence converges in \(C^1_{\rm loc}((0,C_0])\) to a solution
\(\Phi\). In the limit, \eqref{eq:profile-barriers} implies
\(\Phi(z)-B_*z^{3-N}=O(1)\) at zero. On \([1,C_0]\) the function
\(\Phi_{\rm sup}=B_*((C_0-z)/(C_0-1))^{t_{\rm loc}}\) satisfies
\[
 \Phi_{\rm sup}''+\fr{N-2}z\Phi_{\rm sup}'
 \le\fr{B_*^{\fr{N-4}{N-2}}t_{\rm loc}(t_{\rm loc}-1)}{(C_0-1)^2}
       \Phi_{\rm sup}^{\fr2{N-2}}
 \le\fr{c_N^{\fr N{N-2}}}{2^{N/2}}\Phi_{\rm sup}^{\fr2{N-2}}
\]
by our choice of \(C_0\). Since \(\Phi(1)\le B_*\) and
\(\Phi(C_0)=0\), the comparison principle ensures that \(0\le\Phi\le\Phi_{\rm sup}\).
It follows that \(\Phi'(C_0)=0\) and, by \eqref{eq:profile},
\(\Phi''(C_0)=0\). Thus extension by zero is \(C^2\).
For two such profiles, the difference is subharmonic wherever it is
positive, by monotonicity of the right-hand side of \eqref{eq:profile}.
Harmonic comparison applied to the difference and its negative yields
\[
 |\Phi(z)-\bar\Phi(z)|
 \le|\Phi(\delta)-\bar\Phi(\delta)|(\delta/z)^{N-3}
 \le C(\delta/z)^{N-3}\longrightarrow0
 \qquad(\delta\downarrow0).
\]
This proves uniqueness. Also \(z\Phi^{2/(N-2)}\sim B_*^{2/(N-2)}z^{2/(N-2)-1}\)
at zero, so \(0<\mathcal K_v<\infty\).

By \eqref{eq:projected-endpoints},
\(N\alpha=12/5\) for \(N=5\) and \(N\alpha=2+12/(N^2-16)<3\) for
\(N\ge6\). By the definition of \(R\),
\(R^{t_{\rm loc}+N-3}=k\varepsilon^{(N-2)/2}\).
Since \(t_{\rm loc}-2=2t_{\rm loc}/(N-2)\), we obtain from
\eqref{eq:high-scale-identities}
\[
 R^{t_{\rm loc}}=k\varepsilon^{\fr{N-2}2}R^{3-N}
 =\varepsilon(kR)^{\fr2{N-2}},\qquad
 (kR)(R+k^2\varepsilon)
 \le k^{-1+\alpha/2}+k^{-(16-N\alpha)/[4(N-4)]}=o(1).
\]
For \(2/k\le s\le C_0R\), \(d\ge1/k\) and
\((\log(\varrho_k/d))_+\le\log(C_0kR)\le C(kR)^{2/(N-2)}\).
Combining \eqref{eq:tube-phi}, \eqref{eq:first-interaction} and \eqref{eq:profile}, we infer
\[
\begin{aligned}
 |\phi|\le&\; C(k^2\varepsilon v_*+R^{t_{\rm loc}}),\\
 \left|v-R^{t_{\rm loc}}\Phi(s/R)\right|
 \le&\; |\phi|+\left|v_*-B_* k\varepsilon^{\fr{N-2}2}s^{3-N}\right|+CR^{t_{\rm loc}}\\
 \le&\; Ck\varepsilon^{\fr{N-2}2}s^{3-N}
 \left[(s/R)^{N-3}+(kR)^{-1}+(ks)^{-2}\right].
\end{aligned}
\]
For \(2/k\le s\le\sqrt{R/k}\),
\[
 (s/R)^{N-3}\le(kR)^{-(N-3)/2}\le(kR)^{-1}.
\]
We now prove that for all \(2/k\le s\le C_0R\),
\begin{equation}\label{eq:outer-sharp}
 \left|v-R^{t_{\rm loc}}\Phi(s/R)\right|
 \le Ck\varepsilon^{\fr{N-2}2}s^{3-N}\big[(kR)^{-1}+(ks)^{-2}\big].
\end{equation}

Throughout \(2/k\le s\le C_0R\) we have \(d\ge1/k\gg\sqrt\varepsilon\).
Since \(kR>4\), we have \(t<t_{\rm loc}\) and
\(t\bar\tau/(N-2)\le t_{\rm loc}/[t_1(N-2)]<1\).
By \eqref{eq:psi-far-vertices}, \eqref{eq:first-interaction} and (G6),
\[
 |\psi|\le C\varepsilon k^{t\bar\tau/(N-2)}\le Ck\varepsilon,\quad
 0\le v\le Cv_*\le C(k^2\varepsilon)^{(N-2)/2},\quad
 0\le\mathcal E_Y\le 2(k\varepsilon)^2.
\]
As \(1+|y|^2=2+2s\omega_1+s^2\), it follows that
\[
 \left|u^{\fr N{N-2}}-2^{-N/2}c_N^{\fr N{N-2}}\right|+v^{\fr N{N-2}}
 \le C(R+k^2\varepsilon)\le C(kR)^{-1}.
\]
Since \(t_{\rm loc}-2=2t_{\rm loc}/(N-2)\), (G1), \eqref{eq:tube-rho-lap}
and \eqref{eq:profile} yield
\[
\begin{aligned}
 \Delta_y v=&\; \left(u^{\fr N{N-2}}-v^{\fr N{N-2}}\right)v^{\fr2{N-2}},\\
 \Delta_y\big[R^{t_{\rm loc}}\Phi(s/R)\big]
 =&\; \fr{c_N^{\fr N{N-2}}}{2^{N/2}}
 \big[R^{t_{\rm loc}}\Phi(s/R)\big]^{\fr2{N-2}}
 +\fr{R^{t_{\rm loc}-1}\omega_1}{1+s\omega_1}\Phi'(s/R).
\end{aligned}
\]
Now restrict to \(\sqrt{R/k}<s<C_0R\).
On \(\{\pm(v-R^{t_{\rm loc}}\Phi(s/R))>0\}\) the term
\(\mp(v^{2/(N-2)}-[R^{t_{\rm loc}}\Phi(s/R)]^{2/(N-2)})\)
is nonpositive. By \eqref{eq:profile-derivative} as \(\delta\downarrow0\),
\(|\Phi'(s/R)|\le C(s/R)^{2-N}\). Moreover, (G6) and
\eqref{eq:first-interaction} imply \(v\le CR^{t_{\rm loc}}(s/R)^{3-N}\). Hence
we obtain
\[
\begin{aligned}
 -\Delta_y\big[\pm(v-R^{t_{\rm loc}}\Phi(s/R))\big]
 \le&\; \fr{C R^{t_{\rm loc}-2}}{kR}
 \left[(s/R)^{\fr2{N-2}-2}+kR^2(s/R)^{2-N}\right]\\
 \le&\; \fr{C k\varepsilon^{\fr{N-2}2}}{kR}\,\fr{s^{2-N}}{R},\\
 -\Delta_y\left(s^{3-N}+\fr{s^{4-N}}R\right)
 =&\; \fr{s^{2-N}}R\left[N-4+
 \fr{\omega_1((N-3)R+(N-4)s)}{1+s\omega_1}\right]\\
 \ge&\; \fr{N-4}{2R}s^{2-N}.
\end{aligned}
\]
Estimate \eqref{eq:outer-sharp} holds at \(s=\sqrt{R/k}\), and both functions vanish at \(s=C_0R\).
Comparison with \(Ck\varepsilon^{(N-2)/2}(kR)^{-1}(s^{3-N}+s^{4-N}/R)\)
proves \eqref{eq:outer-sharp} on the remaining interval.

By \eqref{eq:outer-sharp} and \(|a^{2/(N-2)}-b^{2/(N-2)}|\le|a-b|^{2/(N-2)}\) for \(a,b\ge0\),
\begin{equation}\label{eq:outer-power-error}
 \left|v^{\fr2{N-2}}-R^{t_{\rm loc}-2}\Phi(s/R)^{\fr2{N-2}}\right|
 \le C\varepsilon k^{\fr2{N-2}}s^{\fr2{N-2}-2}
 \left[(kR)^{-\fr2{N-2}}+(ks)^{-\fr4{N-2}}\right].
\end{equation}
Inserting \eqref{eq:first-interaction} and \eqref{eq:outer-power-error} into
\eqref{eq:coupling-average}, we obtain
\[
\begin{aligned}
 &\int_{\{2/k\le\varrho<C_0R\}}
 u^{\fr N{N-2}}v^{\fr2{N-2}}Y_{N+1,\varepsilon}\,dy\\
 =&\; \fr{N-2}{2k\varepsilon}
 \int_{\{2/k\le\varrho<C_0R\}}u^{\fr N{N-2}}v^{\fr2{N-2}}v_*(1-\mathcal E_Y)\,dy\\
 =&\; \fr{\pi(N-2)|S^{N-2}|}{2^{N/2}}c_N^{\fr N{N-2}}B_*
 \varepsilon^{\fr{N-4}2}R^{t_{\rm loc}-2}
 \int_0^{C_0R}s\Phi(s/R)^{\fr2{N-2}}\,ds\\
 &\quad+O\left(\varepsilon^{\fr{N-2}2}\left[
 \int_0^2 r^{\fr2{N-2}-1}\,dr+
 (kR)^{-\fr2{N-2}}\int_2^{C_0kR}r^{\fr2{N-2}-1}\,dr+
 \int_2^{C_0kR}r^{-1-\fr2{N-2}}\,dr\right]\right)\\
 =&\; \varepsilon^{\fr{N-2}2}\left[\mathcal K_v(kR)^{\fr2{N-2}}+O(1)\right],
\end{aligned}
\]
where \(r=ks\) in the error terms. Indeed, the relative errors
from \(u^{N/(N-2)},v_*,1+s\omega_1\) and \(1-\mathcal E_Y\)
are \(O((kR)^{-1}+(ks)^{-2})\). Since \(kR,ks>1\) and \(2/(N-2)<1\), the error terms in \eqref{eq:outer-power-error} absorb these contributions.
The contribution of the omitted interval \(0<s<2/k\) is bounded by the first error integral
in view of \(\Phi(z)\le B_*z^{3-N}\).
The other two integrals satisfy
\[
 (kR)^{-\fr2{N-2}}\int_2^{C_0kR} r^{\fr2{N-2}-1}\,dr
 +\int_2^{C_0kR}r^{-1-\fr2{N-2}}\,dr
 \le\fr{N-2}2\big(C_0^{\fr2{N-2}}+2^{-\fr2{N-2}}\big).
\]
In the leading integral put \(z=s/R\) and use
\eqref{eq:DN} and \(R^{t_{\rm loc}}=\varepsilon(kR)^{2/(N-2)}\).
Since \((kR)^{2/(N-2)}=O(1)\) for \(kR\le4\), we can combine \eqref{eq:restricted-coupling}
and \eqref{eq:local-main} with the outer estimate. In both cases,
\begin{equation}\label{eq:final-asymp}
 \mathcal C=\varepsilon^{\fr{N-2}2}
 \left[D_N\log\fr{\rho}{r_u}+\mathcal K_v(kR)^{\fr2{N-2}}+O(1)\right].
\end{equation}
To establish \eqref{eq:coupling-projection}, it remains to evaluate the logarithm. By \eqref{eq:high-scale-identities},
\[
 \log\fr{\rho}{r_u}
 =\min\left\{\fr{Nt}{2(N-2)}-1,\fr{2t}{N-2}\right\}\log k+O(1).
\]

\smallskip
\noindent\textit{Step 3. The concentration scale and the correction term.}
For \(\varepsilon=Lk^{-t_{\rm loc}}(\log k)^{2/(N-4)}\), we have, uniformly for
\(L\) in compact subintervals of \((0,\infty)\),
\[
\begin{aligned}
 (kR)^{\fr2{N-2}}
 =&\; L^{\fr{N-4}{N^2-5N+8}}(\log k)^{\fr2{N^2-5N+8}},\\
 \log\fr{\rho}{r_u}
 =&\; \fr4{N-4}\log k-\fr{N}{(N-2)(N-4)}\log\log k+O(1).
\end{aligned}
\]
This proves \eqref{eq:full-remainder} by \eqref{eq:final-asymp}.

To compare \(\mathcal C\) with the projection of the approximate pair, set
\[
 R_k=k^{-1}\log k,\qquad
 \Omega_{\rm act}=\{\varrho<R_k\}\setminus\bigcup_{j=1}^k
 \big[B_{r_u}(x^j)\cup (B_{r_u}(x^j))^*\big].
\]
Since \(1\ll kR\ll\log k\), we have \(\varrho_k=C_0R<R_k\).
By \eqref{eq:micro-u-dead-core} and Kelvin symmetry, \(uv=0\)
outside \(\Omega_{\rm act}\). Thus
\begin{equation}\label{eq:Istar-act}
\begin{aligned}
 \mathcal C=&\; \underbrace{\int_{\Omega_{\rm act}}u_*^{\fr N{N-2}}v_*^{\fr2{N-2}}Y_{N+1,\varepsilon}\,dy}_{\mathcal I_*}\\
 &\quad+\underbrace{\int_{\Omega_{\rm act}}
 \left(u^{\fr N{N-2}}v^{\fr2{N-2}}-u_*^{\fr N{N-2}}v_*^{\fr2{N-2}}\right)Y_{N+1,\varepsilon}\,dy}_{\mathcal N_1}.
\end{aligned}
\end{equation}
By \eqref{eq:ball-Kelvin-nested},
\(\{r_u\le d<\rho\}\setminus\Omega_{\rm act}
\subset\{r_u\le d\le r_u+Cr_u^2\}\).
By \eqref{eq:vertex-profile} and \eqref{eq:coupling-average}, the contribution of this region satisfies
\[
\begin{aligned}
 0\le\int_{\{r_u\le d<\rho\}\setminus\Omega_{\rm act}}
 u_*^{\fr N{N-2}}v_*^{\fr2{N-2}}Y_{N+1,\varepsilon}\,dy
 \le&\; C\varepsilon^{\fr{N-2}2}\int_{r_u}^{r_u+Cr_u^2}\fr{dr}r\\
 =&\; C\varepsilon^{\fr{N-2}2}\log(1+Cr_u)
 =O(\varepsilon^{\fr{N-2}2}r_u).
\end{aligned}
\]
On \(2/k\le s<R_k\), put \(r=ks\) in \eqref{eq:coupling-average}.
The radial error from \eqref{eq:first-interaction} is controlled by
\[
 \int_2^{\log k}r^{\fr2{N-2}-1}\left(\fr rk+r^{-2}\right)dr
 =\left[\fr{N-2}{Nk}r^{\fr N{N-2}}
 -\fr{N-2}{2(N-3)}r^{-\fr{2(N-3)}{N-2}}\right]_2^{\log k}
 =O(1).
\]
Thus the radial error contributes \(O(\varepsilon^{(N-2)/2})\) to \(\mathcal I_*\).
By \eqref{eq:local-main} and \eqref{eq:DN}, we obtain
\[
\begin{aligned}
 \mathcal I_*
 =&\; \varepsilon^{\fr{N-2}2}\Bigg[D_N\log\fr{\rho}{r_u}
 +\fr{\pi(N-2)|S^{N-2}|}{2^{N/2}}(c_N B_{*})^{\fr N{N-2}}
 \int_2^{\log k}r^{\fr2{N-2}-1}\,dr+O(1)\Bigg]\\
 =&\; D_N\varepsilon^{\fr{N-2}2}\Bigg[\log\fr{\rho}{r_u}
 +\fr{(N-2)^2}{2(N-3)}\left(\fr{B_{*}}{c_N}\right)^{\fr2{N-2}}
 (\log k)^{\fr2{N-2}}+O(1)\Bigg].
\end{aligned}
\]
By \eqref{eq:Istar-act}, the terms containing \(\log(\rho/r_u)\) cancel in \(\mathcal N_1=\mathcal C-\mathcal I_*\).
Since \(kR=o(\log k)\), we deduce from \eqref{eq:final-asymp}, uniformly in \(L\),
\[
 \mathcal N_1=-\varepsilon^{\fr{N-2}2}(\log k)^{\fr2{N-2}}
 \bigg[\fr{D_N(N-2)^2}{2(N-3)}
 \left(\fr{B_{*}}{c_N}\right)^{\fr2{N-2}}+o(1)\bigg]
 =o(\mathcal C).
 \qedhere
\]
\end{proof}

\section{The reduced equation and the remainder terms}\label{sec:7}

\subsection{The projection identity and the interaction of the bubbles}

By Proposition~\ref{prop:gluing}(G3), \eqref{eq:Z-def} and \eqref{eq:c1c2}, the projection against
\(Y_{N+1,\varepsilon}\) has coefficient
\(\widetilde c_2:=c_2\Lambda_{N+1}\), where
\begin{equation}\label{eq:projection-normalization}
 \Lambda_{N+1}:=\int_{\R^N}Y_{N+1,\varepsilon}\sum_{j=1}^k T_1^{1-j}
 \left(Z_{N+1,\varepsilon}
       +\fr{\varepsilon}{\sqrt{1-\varepsilon^2}}Z_{1,\varepsilon}\right)\,dy .
\end{equation}
Set \(f(s):=|s|^{2^{*}-2}s\) for \(s\in\mathbb R\), so that \(f'(s)=(2^*-1)|s|^{2^*-2}\), and put
\begin{align}
\mathcal I:=&\; \int_{\mathbb R^N}\bigl(-\Delta v_*-f(v_*)\bigr)Y_{N+1,\varepsilon}\,dy,
\label{eq:I-def}\\
\mathcal N_2:=&\;
-\int_{\mathbb R^N}
\Bigl[f(v_*+\phi)-f(v_*)-(2^*-1)U_{\varepsilon,x^1}^{2^*-2}\phi\Bigr]
Y_{N+1,\varepsilon}\,dy .
\label{eq:N2-def}
\end{align}

\begin{Lem}\label{lem:c2-corrected}
For the projected pair, \(\Lambda_{N+1}\) is positive and continuous in
\(\varepsilon\), and
\begin{equation}\label{eq:c2-identity}
\widetilde c_2=\mathcal I+\mathcal C+\mathcal N_2 .
\end{equation}
\end{Lem}

\begin{proof}
For fixed \(k\), the indicators in \eqref{eq:projection-normalization}
converge a.e.\ as \(\varepsilon\to\varepsilon_0\) in \eqref{eq:eps-range}
by \eqref{eq:Qij}. The integrands are bounded by \(C(k)\) on a fixed
compact set and vanish elsewhere, so \(\Lambda_{N+1}\) is continuous.
For \(i=1,N+1\), by \eqref{eq:bubble-derivatives} and \eqref{eq:Y-explicit},
\[
 \fr{\varepsilon|Y_{i,\varepsilon}|}{U_{\varepsilon,x^1}}
 =\fr{N-2}{2}
 \begin{cases}
 \dfrac{2\varepsilon|y_1-x_1^1|}{\varepsilon^2+|y-x^1|^2},&i=1,\\[4pt]
 \dfrac{\big||y-x^1|^2-\varepsilon^2\big|}{\varepsilon^2+|y-x^1|^2},&i=N+1
 \end{cases}
 \ \le\fr{N-2}{2}.
\]
In polar coordinates, \eqref{eq:bubble} implies
\begin{equation}\label{eq:bubble-mass}
 \int_{\R^N} U_{\varepsilon,x^j}^{2^*-1}
 =c_N^{2^*-1}|S^{N-1}|\varepsilon^{(N-2)/2}
 \left[\fr{r^N}{N(1+r^2)^{N/2}}\right]_{0}^{\infty}
 =\fr{c_N^{2^*-1}|S^{N-1}|}{N}\varepsilon^{(N-2)/2}.
\end{equation}
For \(j\ne1\) and \(y\in Q_{1,j}\),
\(|y-x^1|\ge|x^j-x^1|-2r_1\ge|x^j-x^1|/2\)
by \eqref{eq:ball-Kelvin-nested} and \(r_1=o(d_k)\).
Thus, by \eqref{eq:zeta-original} and \eqref{eq:bubble-mass},
\[
 \varepsilon^2\sum_{j\ne1}\int_{\R^N}\!
 |Y_{N+1,\varepsilon}T_1^{1-j}Z_{i,\varepsilon}|
 \le C\sum_{j\ne1}\int_{Q_{1,j}}\!U_{\varepsilon,x^j}^{2^*-1}U_{\varepsilon,x^1}
 \le C\varepsilon^{N-2}\sum_{j\ne1}|x^j-x^1|^{2-N}
 \le C(k\varepsilon)^{N-2}.
\]
For \(j=1\), set \(y=x^1+\varepsilon x\).
The centre is held fixed in the partial derivative
\eqref{eq:Y-kernel}. For \(i=1,N+1\),
\[
 Y_{i,\varepsilon}(x^1+\varepsilon x)=\varepsilon^{-N/2}Y_{i,1}(x),
 \qquad U_{\varepsilon,x^1}^{2^*-2}(x^1+\varepsilon x)
 =\varepsilon^{-2}u_*^{2^*-2}(x).
\]
Since \(B_{k^\alpha}(0)\subset(Q_{1,1}-x^1)/\varepsilon\) and
\(u_*^{2^*-2}|Y_{N+1,1}Y_{i,1}|\le C(1+|x|)^{-2N}\),
the omitted tail is bounded by
\(C\int_{k^\alpha}^\infty r^{-N-1}\,dr=Ck^{-\alpha N}/N\).
Thus
\[
 \varepsilon^2\int_{\R^N}Y_{N+1,\varepsilon}Z_{i,\varepsilon}
 = \int_{(Q_{1,1}-x^1)/\varepsilon}u_*^{2^*-2}Y_{N+1,1}Y_{i,1}\,dx
 = \int_{\R^N}u_*^{2^*-2}Y_{N+1,1}Y_{i,1}\,dx
   +O\left(k^{-\alpha N}\right).
\]
For \(i=1\), the integral over \(\R^N\) vanishes
by oddness in \(x_1\). For \(i=N+1\),
we use the divergence identity
\[
 \operatorname{div}\left(xu_*^{2^*}\fr{|x|^2-1}{1+|x|^2}\right)
 =u_*^{2^*}\Bigl[
 \fr{4|x|^2}{(1+|x|^2)^2}-N\left(\fr{|x|^2-1}{1+|x|^2}\right)^2\Bigr]
 =u_*^{2^*}\left[1-(N+1)\left(\fr{|x|^2-1}{1+|x|^2}\right)^2\right].
\]
The flux at radius \(r\) is \(O(r^{-N})\) as \(r\to\infty\).
Integrating and using \eqref{eq:Y-explicit}, we conclude that
\[
 \varepsilon^2\Lambda_{N+1}
 =\fr{(N-2)^2}{4(N+1)}\int_{\R^N}u_*^{2^*}
  +O\big((k\varepsilon)^{N-2}+k^{-\alpha N}\big)>0 .
\]
Since \(N/(N-2)+2/(N-2)=2^*-1\), H\"older's inequality places
the two nonlinear terms of \eqref{eq:projected} in \(L^{2N/(N+2)}(\R^N)\).
The sources in \eqref{eq:Z-def} are bounded
and compactly supported for fixed \(k,\varepsilon\). Thus \eqref{So}
and density allow the test \(Y_{N+1,\varepsilon}\in D^{1,2}(\R^N)\).
Substituting \(v=v_*+\phi\) and invoking \eqref{eq:orth}, we obtain
\[
 \widetilde c_2
 = \int_{\R^N}\left[-\Delta v_*-f(v)
   +(2^*-1)U_{\varepsilon,x^1}^{2^*-2}\phi\right]Y_{N+1,\varepsilon}
   +\mathcal C
 = \mathcal I+\mathcal N_2+\mathcal C
\]
by \eqref{eq:I-def} and \eqref{eq:N2-def}.
\end{proof}

To separate the contribution from the region where \(v\) vanishes,
denote the integral in \eqref{eq:N2-def} over \(D_v^c\) by
\(\mathcal N_2^{\rm tube}\), and set
\begin{equation}\label{eq:D-def}
\mathcal D:=
\int_{D_v}
\Bigl[(2^*-1)U_{\varepsilon,x^1}^{2^*-2}v_*-v_*^{2^*-1}\Bigr]
Y_{N+1,\varepsilon}\,dy .
\end{equation}

By \eqref{eq:dead-core-geometry}, \(\phi=-v_*\) on \(D_v\).
Splitting the integral in \eqref{eq:N2-def} over this set and its complement,
we deduce from \eqref{eq:c2-identity} that
\begin{equation}\label{eq:c2-identity-localized}
 \mathcal N_2=\mathcal N_2^{\rm tube}-\mathcal D,\qquad
 \widetilde c_2=\mathcal I+\mathcal C+\mathcal N_2^{\rm tube}-\mathcal D .
\end{equation}

\begin{Lem}
Uniformly on \eqref{eq:eps-range},
\begin{equation}\label{eq:D-estimate}
 |\mathcal D|\le C k^{(N+2)/(N-2)}
 \varepsilon^{N-1}\varrho_k^{-N}\le Ck^{-1}\varepsilon^{N/2-1}.
\end{equation}
\end{Lem}

\begin{proof}
On \(D_v\), we have \(\varrho(y)>\varrho_k\) by \eqref{eq:dead-core-geometry}.
Since \(\varrho(x^j)\le\varepsilon^2\) by \eqref{eq:polygon},
the triangle inequality and \eqref{eq:outer-radius} imply
\(|y-x^j|\ge\varrho(y)-\varrho(x^j)\ge\varrho_k-\varepsilon^2\ge\varrho_k/2\).
By \eqref{eq:Y-explicit}, for each \(j\),
\(\varepsilon|T_1^{1-j}Y_{N+1,\varepsilon}|\le C U_{\varepsilon,x^j}\).
By \eqref{eq:outer-radius},
\(\varrho_k\ge C_0\varepsilon^{(N-4)/(2(N-2))}\) on both branches.
Rotational invariance of \(D_v\) allows us to average \eqref{eq:D-def}
over the vertices, rotating \(U_{\varepsilon,x^1}\) and \(Y_{N+1,\varepsilon}\)
simultaneously. Using
\(\sum_j U_{\varepsilon,x^j}^{2^*-1}\le v_*^{2^*-1}\) and
\(v_*^{2^*}\le k^{2^*-1}\sum_j U_{\varepsilon,x^j}^{2^*}\), we obtain
\begin{equation}\label{eq:projection-dead-all}
\begin{aligned}
 k\varepsilon|\mathcal D|
 \le&\; C\int_{D_v}\left(v_*\sum_j U_{\varepsilon,x^j}^{2^*-1}
                         +v_*^{2^*}\right)
 \le C\int_{D_v}v_*^{2^*}\\
 \le&\; Ck^{2^*-1}\sum_j\int_{D_v}U_{\varepsilon,x^j}^{2^*}
 \le C k^{2^*}\varepsilon^N\int_{\varrho_k/2}^\infty r^{-N-1}\,dr\\
 \le&\; C k^{2^*}(\varepsilon/\varrho_k)^N
 \le C\varepsilon^{N/2} k^{2^*}\varepsilon^{\fr N{N-2}}
 =C\varepsilon^{N/2} k^{-\fr{N(t-2)}{N-2}}
 \le C\varepsilon^{N/2}.
\end{aligned}
\end{equation}
\end{proof}

It remains to evaluate the interaction term \(\mathcal I\)
in \eqref{eq:c2-identity-localized} and estimate \(\mathcal N_2^{\rm tube}\).
We start with the interaction among the small bubbles.

\begin{Lem}
As \(k\to\infty\), uniformly for \(t\in[t_1,t_2]\),
\begin{equation}\label{eq:I-estimate}
\mathcal I
=-A_N\varepsilon^{N-3}k^{N-2}\bigl(1+o(1)\bigr),
\qquad
A_N:=\fr{N-2}{N}[N(N-2)]^{\fr N2}|S^{N-1}|
\fr{\zeta(N-2)}{(2\pi)^{N-2}}>0 .
\end{equation}
\end{Lem}

\begin{proof}
For \(d(y)\ge d_k/4\), we apply \eqref{eq:outer-count} at \(x=y/\varepsilon\)
to bound \(v_*(y)\le C\varepsilon^{(N-2)/2}d(y)^{2-N}(1+kd(y))
 \le C\varepsilon^{(N-2)/2}kd(y)^{3-N}\).
For \(R\ge d_k/4\), we integrate in polar coordinates on each nearest-vertex region, bounding
the angular measure by \(|S^{N-1}|\). Thus
\begin{equation}\label{eq:projection-tail-all}
\begin{aligned}
 \int_{\{d(y)\ge R\}}v_*^{2^*}
 \le&\; C k^{1+2^*}\varepsilon^N
       \int_R^\infty r^{N-1-(N-3)2^*}\,dr\\
 =&\; \fr{C(N-2)}{N(N-4)}k(k\varepsilon)^N(kR)^{-N(N-4)/(N-2)}
 \le C k(k\varepsilon)^N .
\end{aligned}
\end{equation}
By \eqref{eq:Y-explicit} and rotational symmetry,
\[
 \varepsilon\left|\int_{\{d\ge d_k/4\}}(-\Delta v_*-f(v_*))
                       Y_{N+1,\varepsilon}\right|
 \le\fr Ck\int_{\{d\ge d_k/4\}}v_*^{2^*}
 \le C(k\varepsilon)^N .
\]
On \(B_{d_k/4}(x^j)\), \(|y-x^i|\ge3|x^i-x^j|/4\) for \(i\ne j\).
By \eqref{eq:zeta-original} and \eqref{eq:bubble},
\begin{equation}\label{eq:projection-local-all}
\begin{aligned}
 0\le v_*-U_{\varepsilon,x^j}
 \le&\; C\varepsilon^{\fr{N-2}2}k^{N-2}\le C U_{\varepsilon,x^j},\\
 \int_{B_{d_k/4}(x^j)} U_{\varepsilon,x^j}^{2^*-2}
 \le&\; C\varepsilon^2\int_0^{d_k/4}r^{N-5}\,dr
 \le C\varepsilon^2 d_k^{N-4}.
\end{aligned}
\end{equation}
For \(j\ne1\), \(\varepsilon|Y_{N+1,\varepsilon}|
\le C\varepsilon^{(N-2)/2}|x^j-x^1|^{2-N}\).
The mean value theorem bounds the nonlinear difference on each such ball by
\(C U_{\varepsilon,x^j}^{2^*-2}(v_*-U_{\varepsilon,x^j})\). Hence, by \eqref{eq:projection-local-all},
\[
\begin{aligned}
 &\varepsilon\sum_{j=2}^k\int_{B_{d_k/4}(x^j)}
 \left(v_*^{2^*-1}-\sum_i U_{\varepsilon,x^i}^{2^*-1}\right)
 |Y_{N+1,\varepsilon}|\\
 \le&\; C\varepsilon^{N-2} k^{N-2}\varepsilon^2d_k^{N-4}
    \sum_{j=2}^k |x^j-x^1|^{2-N}\le C(k\varepsilon)^N.
\end{aligned}
\]
On \(B_{d_k/4}(x^1)\) we have
\(U_{\varepsilon,x^1}\le v_*\le C U_{\varepsilon,x^1}\).
Thus \(\sup_{U_{\varepsilon,x^1}\le s\le v_*}|f''(s)|
\le C U_{\varepsilon,x^1}^{2^*-3}\), including \(N\ge7\).
Using \(\varepsilon|Y_{N+1,\varepsilon}|\le C U_{\varepsilon,x^1}\),
we can bound the Taylor remainder and the contributions of the other bubbles together. By
\eqref{eq:projection-local-all} and \(d_k\asymp k^{-1}\),
\[
\begin{aligned}
 &\int_{B_{d_k/4}(x^1)}
 \Big[U_{\varepsilon,x^1}^{2^*-2}(v_*-U_{\varepsilon,x^1})^2
 +U_{\varepsilon,x^1}\sum_{i\ne1}U_{\varepsilon,x^i}^{2^*-1}\Big]\\
 \le&\; C\varepsilon^{N-2}k^{2N-4}\varepsilon^2 d_k^{N-4}
 +C(\varepsilon^{\fr{N-2}2}k^{N-2})^{2^*-1}\varepsilon^{\fr{N-2}2}d_k^2\le C(k\varepsilon)^N.
\end{aligned}
\]
Consequently,
\[
 \varepsilon\mathcal I=-(2^*-1)\int_{B_{d_k/4}(x^1)}
 U_{\varepsilon,x^1}^{2^*-2}(v_*-U_{\varepsilon,x^1})\varepsilon Y_{N+1,\varepsilon}+O((k\varepsilon)^N).
\]
Expand \(v_*-U_{\varepsilon,x^1}\) at \(x^1\) in the linear term.
The gradient contribution vanishes by oddness. By \eqref{eq:bubble-derivatives}
and \eqref{eq:zeta-original},
\begin{equation}\label{eq:interaction-hessian}
 \sup_{B_{d_k/4}(x^1)}|\nabla^2(v_*-U_{\varepsilon,x^1})|
 \le C\varepsilon^{\fr{N-2}2}\sum_{i\ne1}|x^i-x^1|^{-N}\le C\varepsilon^{\fr{N-2}2}k^N.
\end{equation}
To estimate the quadratic remainder and the tail of the constant term,
we integrate in polar coordinates and obtain
\[
\begin{aligned}
 \int_{B_{d_k/4}(x^1)} |y-x^1|^2 U_{\varepsilon,x^1}^{2^*-1}
 \le&\; C\varepsilon^{\fr{N+2}2}
 \int_0^{d_k/4}\fr{r^{N+1}}{(\varepsilon+r)^{N+2}}\,dr
 \le C\varepsilon^{\fr{N+2}2}\log\left(1+\fr{d_k}{4\varepsilon}\right),\\
 \int_{|y-x^1|>d_k/4}U_{\varepsilon,x^1}^{2^*-1}
 \le&\; C\varepsilon^{\fr{N+2}2}
 \int_{d_k/4}^{\infty} r^{-3}\,dr
 \le C\varepsilon^{\fr{N+2}2}d_k^{-2}.
\end{aligned}
\]
We bound the quadratic remainder using \eqref{eq:interaction-hessian}
and the tail using the first bound in \eqref{eq:projection-local-all}.
The combined error is bounded by
\[
 C(k\varepsilon)^N
 \left[\log\left(1+\fr{d_k}{4\varepsilon}\right)+(kd_k)^{-2}\right]
 \le C(k\varepsilon)^N\log\fr1{k\varepsilon}.
\]
For the value at the centre, we use
\(0\le1-(1+s)^{-(N-2)/2}\le (N-2)s/2\)
with \(s=\varepsilon^2/|x^i-x^1|^2\) and
\(\sum_{i\ne1}|x^i-x^1|^{-N}\le Ck^N\).
Thus
\[
 \sum_{i\ne1} U_{\varepsilon,x^i}(x^1)=c_N\varepsilon^{\fr{N-2}2}\sum_{i\ne1}|x^i-x^1|^{2-N}
 +O(\varepsilon^{\fr{N+2}2}k^N).
\]
By \eqref{eq:Y-global-bound} and \eqref{eq:bubble-mass}, the scaling
moment is \(O(\varepsilon^{(N-2)/2})\). Thus the error in the value at
the centre contributes \(O((k\varepsilon)^N)\), and
\begin{equation}\label{eq:interaction-centre}
 \varepsilon\mathcal I
 =-c_N\varepsilon^{\fr{N-2}2}\sum_{i\ne1}|x^i-x^1|^{2-N}\,
 \underbrace{(2^*-1)\int_{\R^N} U_{\varepsilon,x^1}^{2^*-2}\varepsilon Y_{N+1,\varepsilon}\,dy}_{\mathcal M_\varepsilon}
 +O\left((k\varepsilon)^N\log\fr1{k\varepsilon}\right).
\end{equation}
For \(\varepsilon/2<\mu<2\varepsilon\),
\(\mu|\partial_\mu U_{\mu,x^1}^{2^*-1}|
 \le \fr{N+2}2 U_{\mu,x^1}^{2^*-1}\le C U_{\varepsilon,x^1}^{2^*-1}\in L^1\).
Thus we can evaluate the scaling moment by differentiating \eqref{eq:bubble-mass} at fixed centre. We find
\begin{equation}\label{eq:interaction-moment}
 \mathcal M_\varepsilon
 =\left.\mu\partial_\mu\!\int_{\R^N} U_{\mu,x^1}^{2^*-1}\right|_{\mu=\varepsilon}
 =\frac{N-2}{2N}c_N^{2^*-1}|S^{N-1}|\varepsilon^{(N-2)/2}>0 .
\end{equation}
By \eqref{eq:zeta-original} and
\((k\varepsilon)^2\log(1/(k\varepsilon))\le(t_2-1)k^{2-2t_1}\log k=o(1)\),
\[
 \fr{\mathcal I}{\varepsilon^{N-3}k^{N-2}}
 =-\fr{N-2}{2N}c_N^{2^*}|S^{N-1}|\,
 \fr{2\zeta(N-2)}{(2\pi)^{N-2}}+o(1)
 =-A_N+o(1),
\]
as claimed in \eqref{eq:I-estimate}.
\end{proof}

\subsection{Remainder estimates and the reduced equation}

Adding and subtracting \(f'(v_*)\phi\)
in \eqref{eq:N2-def} on \(D_v^c\)
separates the Taylor remainder from the interaction of the bubbles. We write
\(\mathcal N_2^{\rm tube}=\mathcal T_1+\mathcal T_2\), where
\begin{align}
\mathcal T_1:=&\;
-\int_{D_v^{c}}
\Bigl[f(v_*+\phi)-f(v_*)-(2^*-1)v_*^{2^*-2}\phi\Bigr]
Y_{N+1,\varepsilon}\,dy,
\label{eq:T1-def}\\
\mathcal T_2:=&\;
-(2^*-1)\int_{D_v^{c}}
\Bigl[v_*^{2^*-2}-U_{\varepsilon,x^1}^{2^*-2}\Bigr]\phi
Y_{N+1,\varepsilon}\,dy .
\label{eq:T2-def}
\end{align}

\begin{Lem}
Uniformly on \eqref{eq:eps-range},
\begin{equation}\label{eq:N2-tube}
 |\mathcal N_2^{\rm tube}|=o\big(\varepsilon^{N-3}k^{N-2}
       +\varepsilon^{N/2-1}(k\varrho_k)^{2/(N-2)}\big).
\end{equation}
\end{Lem}

\begin{proof}
To estimate \(\mathcal T_1\), we first bound the Taylor remainder.
For \(N\ge5\) and \(b\ne0\),
\begin{equation}\label{eq:Taylor}
 |f(a+b)-f(a)-f'(a)b|
 \le C\begin{cases}
 |a|^{2^*-3}|b|^2,& 2|b|\le |a|,\\
 |b|^{2^*-1},& 2|b|>|a|,
 \end{cases}
 \le C|b|^2(|a|+|b|)^{2^*-3}.
\end{equation}
In the first case, \(|f''(a+sb)|\le C|a|^{2^*-3}\) for \(0\le s\le1\).
In the second, \(|a+b|\le3|b|\) and \(|a|<2|b|\)
bound each term by \(C|b|^{2^*-1}\).
The remainder vanishes for \(b=0\).
By Proposition~\ref{prop:gluing}(G6), \(|\phi|\le Cv_*\).
For any \(h\ge0\) invariant under rotation by \(2\pi/k\), by \eqref{eq:Y-explicit},
\begin{equation}\label{eq:B3-tube}
 k\varepsilon\int_{D_v^c} h|Y_{N+1,\varepsilon}|
 =\varepsilon\int_{D_v^c}h\sum_{j=1}^k |T_1^{1-j}Y_{N+1,\varepsilon}|
 \le C\int_{D_v^c} h v_* .
\end{equation}
Apply \eqref{eq:B3-tube} and \eqref{eq:Taylor} to \eqref{eq:T1-def}.
In \eqref{eq:T2-def} rotate both \(U_{\varepsilon,x^1}\) and
\(Y_{N+1,\varepsilon}\). Using \(\varepsilon|Y_{N+1,\varepsilon}|\le C U_{\varepsilon,x^1}\),
we obtain
\begin{equation}\label{eq:projection-average-all}
\begin{aligned}
 k\varepsilon|\mathcal T_1|
 \le&\; C\int_{\R^N}v_*|\phi|^2(v_*+|\phi|)^{2^*-3}
 \le C\underbrace{\int_{\R^N}v_*^{2^*-2}\phi^2}_{\mathcal J_\phi},\\
 k\varepsilon|\mathcal T_2|
 \le&\; C\int_{\R^N}\sum_j U_{\varepsilon,x^j}
 (v_*^{2^*-2}-U_{\varepsilon,x^j}^{2^*-2})|\phi|
 = C\int_{\R^N}\Big(v_*^{2^*-1}-\sum_j U_{\varepsilon,x^j}^{2^*-1}\Big)|\phi|.
\end{aligned}
\end{equation}
To apply Young's inequality to the integral for \(\mathcal T_2\) in \eqref{eq:projection-average-all}, we estimate the squared residual with reciprocal weight.
On each ball we use the mean value theorem and \eqref{eq:projection-local-all}, and elsewhere we use \eqref{eq:projection-tail-all}. Hence
\begin{equation}\label{eq:projection-residual-all}
\begin{aligned}
 \int_{\R^N}\fr{(v_*^{2^*-1}-\sum_j U_{\varepsilon,x^j}^{2^*-1})^2}
                       {v_*^{2^*-2}}
 \le&\; C\sum_j\int_{B_{d_k/4}(x^j)} U_{\varepsilon,x^j}^{2^*-2}(v_*-U_{\varepsilon,x^j})^2
 +\int_{\{d\ge d_k/4\}} v_*^{2^*}\\
 \le&\; C k\varepsilon^Nk^{2N-4}d_k^{N-4}+C k(k\varepsilon)^N
 \le C k(k\varepsilon)^N .
\end{aligned}
\end{equation}
For \(\mathcal J_\phi\), we split at
\(d=\varepsilon k^{3/4}=o(d_k)\).
On the inner balls, \(|\phi|\le Ck^2\varepsilon=o(1)\) by (G6).
Since
\((N-4)(t/2-3/4)\ge N/4+1-\alpha/2>N/4\),
we infer from \eqref{eq:projection-local-all} that
\[
 \int_{\{d<\varepsilon k^{3/4}\}}v_*^{2^*-2}\phi^2
 \le Ck\varepsilon^2\int_0^{\varepsilon k^{3/4}}r^{N-5}\,dr
 \le Ck\varepsilon^{N/2} k^{-(N-4)(t/2-3/4)}
 \le Ck\varepsilon^{N/2}k^{-N/4}.
\]
For the remaining integral we apply H\"older's inequality,
\eqref{eq:projection-tail-all}, \eqref{eq:projection-local-all},
\eqref{So} and \eqref{eq:glued-dirichlet}. Thus
\[
\begin{aligned}
 \int_{\{d\ge\varepsilon k^{3/4}\}}v_*^{2^*-2}\phi^2
 \le&\; \left(\int_{\{d\ge\varepsilon k^{3/4}\}}v_*^{2^*}\right)^{2/N}
       \|\phi\|_{2^*}^2\\
 \le&\;
 C\Big[k\varepsilon^N\int_{\varepsilon k^{3/4}}^{d_k/4}r^{-N-1}\,dr+k(k\varepsilon)^N\Big]^{2/N}
 \int_{\R^N}|\nabla\phi|^2\\
 \le&\; C k^{\fr2N+\fr2{N-2}-\fr32}\log k\,
       k\big((k\varepsilon)^{N-2}+\varepsilon^{N/2}\big).
\end{aligned}
\]
Here \((k\varepsilon)^N\le k^{-N}\) and the radial integral
multiplied by \(\varepsilon^N\) is bounded by \(k^{-3N/4}/N\).
We separate the interaction residual from the correction using Young's inequality in the form
\[
 2\left(v_*^{2^*-1}-\sum_jU_{\varepsilon,x^j}^{2^*-1}\right)|\phi|
 \le v_*^{2^*-2}\phi^2+
 \fr{(v_*^{2^*-1}-\sum_j U_{\varepsilon,x^j}^{2^*-1})^2}{v_*^{2^*-2}}.
\]
Integrating over \(\R^N\) and using \eqref{eq:projection-average-all},
\eqref{eq:projection-residual-all} and \(2/N+2/(N-2)-3/2\le-13/30\), we obtain
\begin{equation}\label{eq:projection-T-sum}
 \varepsilon\big(|\mathcal T_1|+|\mathcal T_2|\big)
 \le \fr Ck\mathcal J_\phi+C(k\varepsilon)^N
 \le C k^{-13/30}\log k\,\big((k\varepsilon)^{N-2}+\varepsilon^{N/2}\big)
 +C(k\varepsilon)^N.
\end{equation}
As \(k\varepsilon\le k^{-1}\) and
\(k^{-13/30}\log k=o(k^{-1/3})\), \eqref{eq:projection-T-sum} and
\eqref{eq:D-estimate} yield
\begin{equation}\label{eq:projection-error-all}
 \varepsilon\big(|\mathcal T_1|+|\mathcal T_2|+|\mathcal D|\big)
 \le C k^{-1/3}\big((k\varepsilon)^{N-2}+\varepsilon^{N/2}\big).
\end{equation}
For \(t\le t_{\rm loc}+2\), by \eqref{eq:outer-radius},
\[
 (k\varrho_k)^{\fr2{N-2}}
 \ge c k^{-\fr{2(N-4)}{(N-2)^2}}\ge c k^{-1/4},
 \qquad (N-2)^2-8(N-4)=(N-6)^2.
\]
Since \(k^{-1/3}=o(k^{-1/4})\), \eqref{eq:projection-error-all} implies \eqref{eq:N2-tube}.
\end{proof}

To determine the first correction to the scale in
\eqref{high:scale}, we need an absolute error estimate after division
by \(\varepsilon^{(N-2)/2}\).

\begin{Lem}\label{lem:refined-projection}
For the projected pair of Proposition~\ref{prop:gluing}, we have,
uniformly for \(t\in[t_1,t_2]\),
\begin{equation}\label{eq:sharp-projection-balance}
 \fr{\widetilde c_2-\mathcal C}{\varepsilon^{(N-2)/2}}
 +A_N k^{N-2}\varepsilon^{\fr{N-4}2}
 =O\!\left(k^{-2+\alpha/2}\log k+k^{-\fr{N(4-\alpha)}{(N-2)(N-4)}}\right)=o(1).
\end{equation}
\end{Lem}

\begin{proof}
We first sharpen the bound for \(\mathcal J_\phi\) in
\eqref{eq:projection-average-all}. To use both bounds in (G6), we split at
\[
 \delta_{\phi}=\sqrt\varepsilon\,(k^2\varepsilon)^{-1/(N-2)}
 ,\qquad
 \varepsilon^{(N-2)/2}\delta_\phi^{2-N}=k^2\varepsilon.
\]
Then \(\varepsilon=o(\delta_{\phi})\) and
\(k\delta_{\phi}=(k^2\varepsilon)^{(N-4)/(2(N-2))}=o(1)\).
For large \(k\), \(\delta_{\phi}<d_k/4\).
On \(B_{d_k/4}(x^j)\), \eqref{eq:projection-local-all} implies
\[
 v_*^{2^*-2}\le C\varepsilon^2(\varepsilon^2+d^2)^{-2},
 \qquad v_*^{2^*}\le C\varepsilon^N(\varepsilon^2+d^2)^{-N}.
\]
By (G6), \(|\phi|\le Ck^2\varepsilon\) for \(d<\delta_{\phi}\) and
\(|\phi|\le Cv_*\) for \(d\ge\delta_{\phi}\). Integrating over the disjoint
balls and using \eqref{eq:projection-tail-all} elsewhere, we obtain
\begin{equation}\label{eq:sharp-phi-square}
\begin{aligned}
 \fr1k\int_{\R^N}v_*^{2^*-2}\phi^2
 \le&\; C(k^2\varepsilon)^2\varepsilon^2\int_0^{\delta_{\phi}} r^{N-5}\,dr
    +C\varepsilon^N\int_{\delta_{\phi}}^{d_k/4}r^{-N-1}\,dr+C(k\varepsilon)^N\\
 \le&\; C\big[(k^2\varepsilon)^2\varepsilon^2\delta_{\phi}^{N-4}
                  +\varepsilon^N\delta_{\phi}^{-N}+(k\varepsilon)^N\big]
 \le C\varepsilon^{N/2}(k^2\varepsilon)^{\fr N{N-2}}.
\end{aligned}
\end{equation}
For the final inequality in \eqref{eq:sharp-phi-square} we used \(k^2\varepsilon<1\) and \(N/2>N/(N-2)\), so
\[
 (k\varepsilon)^N=\varepsilon^{N/2}(k^2\varepsilon)^{N/2}
 \le\varepsilon^{N/2}(k^2\varepsilon)^{\fr N{N-2}}
 =\varepsilon^N\delta_\phi^{-N}
 =(k^2\varepsilon)^2\varepsilon^2\delta_\phi^{N-4}.
\]
Since \(v_*+|\phi|\asymp v_*\), we can apply \eqref{eq:Taylor}
and the rotation argument of \eqref{eq:projection-average-all}
to the full integral \eqref{eq:N2-def} on \(\R^N\).
Young's inequality with weight \(v_*^{2^*-2}\), together with
\eqref{eq:projection-residual-all} and
\eqref{eq:sharp-phi-square}, yields
\begin{equation}\label{eq:sharp-N2}
\begin{aligned}
 \varepsilon|\mathcal N_2|
 \le&\; \fr Ck\mathcal J_\phi+C(k\varepsilon)^{N}\\
 \le&\; C\varepsilon^{N/2}\big[(k^2\varepsilon)^{\fr N{N-2}}
       +(k^2\varepsilon)^{N/2}\big]
 \le C\varepsilon^{N/2}(k^2\varepsilon)^{\fr N{N-2}} .
\end{aligned}
\end{equation}

To quantify \eqref{eq:zeta-original}, pair the chords in \eqref{eq:polygon}
and use \(\sin s/s=1+O(s^2)\) on \([0,\pi/2]\).
For \(1\le j\le k/2\),
\[
 k^{2-N}|x^{1+j}-x^1|^{2-N}
 =(2\pi j)^{2-N}\big[1+O(\varepsilon^2+j^2/k^2)\big].
\]
The unpaired vertex for even \(k\) contributes \(O(k^{2-N})\),
and \(\sum_{j>k/2}j^{2-N}=O(k^{3-N})\). Thus
\begin{equation}\label{eq:sharp-zeta}
\begin{aligned}
 & k^{2-N}\sum_{i\ne1}|x^1-x^i|^{2-N}
       -\fr{2\zeta(N-2)}{(2\pi)^{N-2}}\\
 =&\; O\left(\varepsilon^2+k^{-2}\sum_{1\le j\le k/2}j^{4-N}+k^{3-N}\right)
 =\begin{cases}O(k^{-2}\log k),&N=5,\\O(k^{-2}),&N\ge6.\end{cases}
\end{aligned}
\end{equation}
Substituting \eqref{eq:interaction-moment} into
\eqref{eq:interaction-centre} and using \(2^{N/2}D_N/N=\fr{N-2}{2N}|S^{N-1}|c_N^{2^*}\) from \eqref{eq:DN}, we have
\begin{equation}\label{eq:verified-interaction}
\begin{aligned}
 &\fr{\mathcal I}{\varepsilon^{(N-2)/2}}
 +\fr{2^{N/2}D_N}N
     \varepsilon^{\fr{N-4}2}\sum_{i\ne1}|x^i-x^1|^{2-N}\\
 =&\; O\big((k^2\varepsilon)^{N/2}\log k\big)
 =o\!\left((k^2\varepsilon)^{N/(N-2)}\right).
\end{aligned}
\end{equation}
Here \(\log(1/(k\varepsilon))\le(t_2-1)\log k\) and
\[
 (k^2\varepsilon)^{N/2-N/(N-2)}\log k
 \le k^{-\fr{N(4-\alpha)}{2(N-2)}}\log k=o(1).
\]
By \eqref{eq:projected-endpoints},
\[
 k^{N-2}\varepsilon^{(N-4)/2}k^{-2}\log k
 \le k^{-2+\alpha/2}\log k,\qquad
 (k^2\varepsilon)^{\fr N{N-2}}\le k^{-\fr{N(4-\alpha)}{(N-2)(N-4)}}.
\]
We substitute \eqref{eq:sharp-N2},
\eqref{eq:sharp-zeta} and \eqref{eq:verified-interaction} into \eqref{eq:c2-identity}.
Since \(\fr{2^{N/2}D_N}{N}\fr{2\zeta(N-2)}{(2\pi)^{N-2}}=A_N\)
by \eqref{eq:I-estimate}, we obtain \eqref{eq:sharp-projection-balance}.
\end{proof}

\section{Sign change and proof of the main theorem}\label{sec:8}

\subsection{The normalized system}\label{subsec:normalized-proof}

\begin{Prop}[Two-scale sign change]\label{prop:sign-change}
Take \(t_1,t_2\) as in \eqref{eq:projected-endpoints}. For all sufficiently large \(k\),
\begin{equation}\label{eq:two-scale}
\widetilde c_2(k^{-t_1})<0<\widetilde c_2(k^{-t_2}).
\end{equation}
\end{Prop}

\begin{proof}
By \eqref{eq:c2-identity-localized} and \eqref{eq:projection-error-all},
\[
 \left|\widetilde c_2-\mathcal I-\mathcal C\right|
 =|\mathcal N_2|
 \le Ck^{-1/3}\left(\varepsilon^{N/2-1}+k^{N-2}\varepsilon^{N-3}\right).
\]
Substituting \eqref{eq:I-estimate}, we find, uniformly for \(t\in[t_1,t_2]\),
\begin{equation}\label{eq:projection-balance-all}
 \fr{\widetilde c_2}{\varepsilon^{N/2-1}}
 =-(A_N+o(1))k^{N-2}\varepsilon^{\fr{N-4}2}
     +\fr{\mathcal C}{\varepsilon^{N/2-1}}+O(k^{-1/3}).
\end{equation}
By \eqref{eq:I-estimate} and \eqref{eq:coupling-all}, \(\mathcal I<0<\mathcal C\).
The endpoint estimates
\eqref{eq:relative-projection-error} and \eqref{eq:endpoint-comparison}
of Lemma~\ref{lem:endpoint-comparison} then imply
\[
 \left.\fr{\mathcal C+|\mathcal N_2|}{|\mathcal I|}\right|_{t=t_1}=o(1),
 \qquad
 \left.\fr{|\mathcal I|+|\mathcal N_2|}{\mathcal C}\right|_{t=t_2}=o(1).
\]
Substituting in \eqref{eq:c2-identity}, we obtain
\[
 \begin{aligned}
  \widetilde c_2(k^{-t_1})=&\; \mathcal I(k^{-t_1})(1+o(1))<0,\\
  \widetilde c_2(k^{-t_2})=&\; \mathcal C(k^{-t_2})(1+o(1))>0.
 \end{aligned}
 \qedhere
\]
\end{proof}

\begin{proof}[Proof of Theorem~\ref{thm:1} under \eqref{eq:1.1.}]
By Proposition~\ref{prop:gluing}(G5) and the continuity of
\(\Lambda_{N+1}>0\) proved in Lemma~\ref{lem:c2-corrected},
\(\widetilde c_2=c_2\Lambda_{N+1}\) is continuous on
\([k^{-t_2},k^{-t_1}]\). By \eqref{eq:two-scale}, there exists
\(\varepsilon_k\in(k^{-t_2},k^{-t_1})\) with \(\widetilde c_2(\varepsilon_k)=0\).
At any such zero take \(t=t(k,\varepsilon_k)\).
By \eqref{eq:projection-balance-all} and \eqref{eq:coupling-all},
\[
 (A_N+o(1))k^{N-2}\varepsilon_k^{\fr{N-4}2}
 =\fr{\mathcal C}{\varepsilon_k^{N/2-1}}+O(k^{-1/3})
 \asymp \log k+(k\varrho_k)^{\fr2{N-2}} .
\]
Hence \(k^{N-2}\varepsilon_k^{(N-4)/2}\ge c\log k>1\), so
\(\varepsilon_k>k^{-t_{\rm loc}}\).
Thus the second radius in \eqref{eq:outer-radius} applies. By \eqref{eq:high-scale-identities},
\[
\begin{aligned}
 \fr{(k\varrho_k)^{2/(N-2)}}{k^{N-2}\varepsilon_k^{(N-4)/2}}
 =&\; C_0^{\fr2{N-2}}
    \left(k^{N-2}\varepsilon_k^{\fr{N-4}2}\right)^{\fr2{N^2-5N+8}-1}\\
 \le&\; C(\log k)^{-1+2/(N^2-5N+8)}\le C(\log k)^{-3/4}=o(1).
\end{aligned}
\]
In particular,
\[
 c\log k\le k^{N-2}\varepsilon_k^{(N-4)/2}
 \le C\log k+C(\log k)^{-3/4} k^{N-2}\varepsilon_k^{(N-4)/2}.
\]
For \(k\) large enough to ensure \(C(\log k)^{-3/4}<1/2\),
we absorb the last term into the left-hand side and conclude that
\(k^{N-2}\varepsilon_k^{(N-4)/2}\asymp\log k\). Thus
\begin{equation}\label{eq:projection-scale-all}
 \varepsilon_k\asymp k^{-\fr{2(N-2)}{N-4}}(\log k)^{\fr2{N-4}},
 \qquad
 k^2\varepsilon_k\asymp k^{-\fr4{N-4}}(\log k)^{\fr2{N-4}}=o(1).
\end{equation}

This establishes \eqref{high:scale} for some \(0<L_-<L_+\).
By \eqref{eq:projection-normalization} and \eqref{eq:c1c2},
\(c_2=\widetilde c_2/\Lambda_{N+1}=0\) and \(c_1=0\).
By Proposition~\ref{prop:gluing}(G2), \(u,v\ge0\). The
gradient bound for \((\psi,\phi)\) in Theorem~\ref{thm:1} follows from (G4).
By \eqref{eq:gluing-interior} and Sobolev embedding, \(u,v\in C^1_{\rm loc}(\R^N)\).
Since both multipliers vanish, the pair solves the unprojected system.
By the inequality
\[
 |a^{2/(N-2)}-b^{2/(N-2)}|\le |a-b|^{2/(N-2)}\qquad (a,b\ge0),
\]
the right-hand sides of \eqref{eq:1.1-equiv} are locally H\"older continuous with exponent
\(2/(N-2)\). Interior Schauder estimates imply that the solution is classical.
By \eqref{C3}, \(u(y)+v(y)=O_k(|y|^{2-N})\) at infinity.
By (G6), \eqref{eq:micro-u-dead-core} and \eqref{C3},
\(u(y/|y|^2)=|y|^{N-2}u(y)=0\) for \(y\in B_{r_u}(x^j)\).
Together with \eqref{eq:outer-radius}, this proves both assertions in
\eqref{high:geometry}.

Finally, by \eqref{So}, (G4), (G6) and \eqref{eq:bubble},
\begin{equation}\label{eq:nonradial-values}
\begin{gathered}
 \|u\|_{L^{2^*}}\ge \|u_*\|_{L^{2^*}}-\mathcal S^{-1/2}\|\nabla\psi\|_2>0,\qquad
 v(x^1)\ge c_N\varepsilon_k^{-(N-2)/2}-Ck^2\varepsilon_k>0,\\
 \varrho(0,0,|x^1|,0,\ldots,0)= \sqrt{2-\varepsilon_k^2}>\varrho_k,
 \qquad v(0,0,|x^1|,0,\ldots,0)=0 .
\end{gathered}
\end{equation}
The composition of reflections about two distinct centres of symmetry
would produce a nonzero translation period, which is impossible for
\(0\ne v\in C_0(\R^N)\).
Any centre of radial symmetry would therefore be unique and fixed by \(G_1\).
Rotation forces its first two coordinates to vanish and the coordinate
reflections force the others to vanish. Thus the centre would be \(0\).
This contradicts \eqref{eq:nonradial-values}, which records distinct values of \(v\)
at two points of equal norm.
\end{proof}

For the normalized system, Lemma~\ref{lem:refined-projection}
allows us to determine the leading coefficient in \eqref{high:scale}.

\begin{Cor}\label{cor:normalized-scale}
Under \eqref{eq:1.1.}, every sequence
\(\varepsilon_k\in[k^{-t_2},k^{-t_1}]\) with \(\widetilde c_2(\varepsilon_k)=0\) satisfies
\begin{equation}\label{eq:sharp-scale-limit}
 \lim_{k\to\infty}\fr{\varepsilon_k}{k^{-t_{\rm loc}}(\log k)^{2/(N-4)}}
 =\left[\fr{N(2\pi)^{N-2}}
 {2^{N/2-1}(N-4)\zeta(N-2)}\right]^{\fr2{N-4}} .
\end{equation}
\end{Cor}

\begin{proof}
Write \(\varepsilon_k=L_k k^{-t_{\rm loc}}(\log k)^{2/(N-4)}\).
By \eqref{eq:projection-scale-all}, \(0<L_-\le L_k\le L_+\). At a zero, we combine
\eqref{eq:sharp-projection-balance} and \eqref{eq:full-remainder} to obtain
\[
 A_N L_k^{(N-4)/2}\log k
 =\fr{4D_N}{N-4}\log k
   +O\!\left((\log k)^{\fr2{N^2-5N+8}}\right).
\]
The mean value theorem now yields
\begin{equation}\label{eq:scale-mean-value}
 \left(L_k^{(N-4)/2}\log k\right)^{\fr2{N^2-5N+8}}
 =\left(\fr{4D_N\log k}{(N-4)A_N}\right)^{\fr2{N^2-5N+8}}
 +O\!\left((\log k)^{\fr4{N^2-5N+8}-1}\right).
\end{equation}
Since \(N^2-5N+8\ge8\), the error in \eqref{eq:scale-mean-value} is \(o(1)\).
Substituting into \eqref{eq:full-remainder} and using \eqref{eq:sharp-projection-balance}, we deduce
\begin{equation}\label{eq:refined-scale}
 A_Nk^{N-2}\varepsilon_k^{\fr{N-4}2}
 = \fr{4D_N\log k}{N-4}
 +\mathcal K_v\left(\fr{4D_N\log k}{(N-4)A_N}\right)^{\fr{2}{N^2-5N+8}}
 -\fr{ND_N\log\log k}{(N-2)(N-4)}+O(1).
\end{equation}
Dividing \eqref{eq:refined-scale} by \(A_N\log k\) and using
\eqref{eq:DN} and \eqref{eq:I-estimate}, we obtain \eqref{eq:sharp-scale-limit} from
\[
 L_k^{(N-4)/2}
 \longrightarrow \fr{4D_N}{(N-4)A_N}
 =\fr{N(2\pi)^{N-2}}{2^{N/2-1}(N-4)\zeta(N-2)}>0 .
 \qedhere
\]
\end{proof}

\subsection{General coefficients}\label{subsec:general-coefficients}

\begin{proof}[Proof of Theorem~\ref{thm:1} for general coefficients]
Fix \(\mu_1,\mu_2>0\) and \(\beta<0\). We seek a solution of
\eqref{eq:1.1} in the form
\[
 (u_k,v_k)=\big(\mu_1^{-(N-2)/4}u,\mu_2^{-(N-2)/4}v\big).
\]
For \(\{i,j\}=\{1,2\}\), we divide the corresponding equation by
\(\mu_i^{-(N-2)/4}\) and simplify the coefficients as follows.
\begin{equation}\label{eq:absorption-pair}
\begin{aligned}
 \mu_i(\mu_i^{-(N-2)/4})^{2^*-2}=&\; 1,\\
 (-\beta)(\mu_i^{-(N-2)/4})^{2^*/2-2}(\mu_j^{-(N-2)/4})^{2^*/2}
 =&\; (-\beta)\mu_i^{(N-4)/4}\mu_j^{-N/4}>0 .
\end{aligned}
\end{equation}

Thus the two scalar nonlinearities have unit coefficients, while the
absorption terms have the respective positive coefficients in
\eqref{eq:absorption-pair}. The coefficients need not coincide.
To recover a variational problem, multiply the two scalar energies in
Proposition~\ref{prop:outer-solvability} by \(\mu_1^{-(N-2)/2}\) and
\(\mu_2^{-(N-2)/2}\), respectively. The mixed energy in that proposition
has to be multiplied by
\[
 \mu_i^{-(N-2)/2}(-\beta)\mu_i^{(N-4)/4}\mu_j^{-N/4}
 =(-\beta)(\mu_1\mu_2)^{-N/4},
\]
which is independent of the order of \(i,j\). By \eqref{eq:mixed-first-variation},
dividing the first variations by the scalar weights recovers the coefficients in
\eqref{eq:absorption-pair}.

Impose the following bound on each component separately,
\begin{equation}\label{eq:weighted-admissibility}
 (2^*-1)\max\left\{\|u\|_{L^{2^*}(P_1^c)}^{2^*-2},
                     \|v\|_{L^{2^*}(Q_1^c)}^{2^*-2}\right\}
 <\fr{\mathcal S}{4}\min\left\{1,\fr{\sqrt{\mu_1\mu_2}}{|\beta|}\right\}.
\end{equation}
The set defined by \eqref{eq:weighted-admissibility} is convex by the triangle inequality in \(L^{2^*}\).
For the trial pair of Step~1 in Proposition~\ref{prop:outer-solvability}
take the closed ball of increments
\[
 \mu_1^{-(N-2)/2}\|\nabla h\|_2^2+
 \mu_2^{-(N-2)/2}\|\nabla g\|_2^2\le R^2.
\]
By \eqref{So}, the sum of the two exterior \(L^{2^*}\) norms on the
ball is bounded by \(C(\sigma_0^{(N-1)/2^*}+R)+o(1)\).
Fix \(R\) small, then \(\sigma_0\) small and \(k\) large.
The whole ball satisfies \eqref{eq:weighted-admissibility}.
By \eqref{eq:trial-energy} and the argument of \eqref{eq:trial-boundary},
the trial energy is bounded above by
\(C\sigma_0^{N-1}+o(1)\), whereas the boundary energy is at least
\[
 R^2/4-CR^{2^*}-C\sigma_0^{N-1}-o(1)
 \ge R^2/8>C\sigma_0^{N-1}+o(1).
\]

For any two admissible endpoints \((u\pm h,v\pm g)\),
we apply \eqref{eq:mixed-difference} with \eqref{eq:weighted-admissibility} in place of \eqref{u} to obtain
\[
 \|\mathfrak d_u(h)\|_2\,\|\mathfrak d_v(g)\|_2
 \le \left(\fr N{N-2}\right)^2
 \fr{\min\{1,\sqrt{\mu_1\mu_2}/|\beta|\}}{4(2^*-1)}
 \|\nabla h\|_2\|\nabla g\|_2.
\]
As in \eqref{eq:mixed-energy}, the mixed contribution to the
average endpoint energy minus the midpoint energy is bounded below by
\[
\begin{aligned}
 &\fr{2(-\beta)(\mu_1\mu_2)^{-N/4}}{2^*}
 \int_{\R^N}\mathfrak d_u(h)\,\mathfrak d_v(g)\\
 \ge&\; -\fr{N(\mu_1\mu_2)^{-(N-2)/4}}{4(N+2)}
 \|\nabla h\|_2\|\nabla g\|_2\\
 \ge&\; -\fr{N}{8(N+2)}
 \left(\mu_1^{-(N-2)/2}\|\nabla h\|_2^2+
       \mu_2^{-(N-2)/2}\|\nabla g\|_2^2\right).
\end{aligned}
\]
By \eqref{eq:trial-hessian} and Taylor's formula, the scalar part
contributes at least \(3/8\) times the weighted sum of squared gradient norms.
Since \(3/8-N/[8(N+2)]=(N+3)/[4(N+2)]>0\), the energy is strictly convex.
As in Steps~3 and~4 of the proof of Proposition~\ref{prop:outer-solvability},
weak compactness ensures the existence of a minimizer. The boundary
energy estimate places it in the interior, and strict convexity ensures uniqueness.

Conversely, any outer solution satisfying \eqref{u} satisfies
\eqref{subsolution} by Kato's inequality and the positivity in
\eqref{eq:absorption-pair}. We may therefore apply Lemma~\ref{lem1} and \eqref{eq:outer-small}
to obtain
\[
 (2^*-1)\left(\|u\|_{L^{2^*}(P_1^c)}^{2^*-2}
                +\|v\|_{L^{2^*}(Q_1^c)}^{2^*-2}\right)
 \le C\sigma_0^{2(N-1)/N}+o(1).
\]
Decreasing \(\sigma_0\) and increasing \(k\) if necessary, we recover
\eqref{eq:weighted-admissibility}. Uniqueness thus holds under \eqref{u},
and the solution inherits all the prescribed symmetries.

The weights in \eqref{eq:absorption-pair} change only the
constants in \eqref{eq:psi-sub} and \eqref{eqss.}. In \eqref{1}--\eqref{2}
they preserve the signs of the terms discarded by monotonicity.
By \eqref{eq:lem1}, the constant in \eqref{3} is independent of small
\(\sigma_0\). We may thus choose \(A\) in \eqref{eq:omega3-super}
larger than the constants in \eqref{3} and \eqref{eq:varpi-size-three}
before fixing \(\sigma_0\).
On the shells of
Proposition~\ref{prop:tubular-dead-core-v} and
Lemma~\ref{lem:dead-core-adapted}, respectively, we obtain
\[
\begin{aligned}
 (-\beta)\mu_2^{(N-4)/4}\mu_1^{-N/4}|u|^{N/(N-2)}
       -|v|^{N/(N-2)}
 \ge&\; \tfrac12(-\beta)\mu_2^{(N-4)/4}\mu_1^{-N/4}c^{N/(N-2)},\\
 r_u^2\left((-\beta)\mu_1^{(N-4)/4}\mu_2^{-N/4}|v|^{N/(N-2)}
       -|u|^{N/(N-2)}\right)
 \ge&\; c(-\beta)\mu_1^{(N-4)/4}\mu_2^{-N/4}c_*^{2-N}.
\end{aligned}
\]
Choosing \(C_0\) sufficiently large and \(c_*\) sufficiently small ensures
\eqref{eq:deadcore}, so both inner problems remain scalar.
The barrier arguments based on \eqref{eq:omega3-super} and
\eqref{eq:Omega-z-super} then establish the trace estimates
\eqref{eq:matching-diff-traces} as in Corollary~\ref{cor:Q-collar-trace-decay}.
Applying \eqref{eq:matching-trace-difference} as in Lemma~\ref{lem13},
we bound the contraction constant, for small fixed \(\sigma\) and large \(k\), by
\[
 C\left[\sigma^{\fr{(N-1)(N-4)}{2N}}
 +(1+\sqrt{k}\,r_3^{(N-2)/2})(\log k)^{-(N-2-\bar\tau)}\right]
 \le \tfrac12 .
\]
The two terms in \eqref{eq:gluing-mixed} acquire fixed
positive factors. Repeating the tests with \(\phi\) and \(\psi\) in Step~4 of
Proposition~\ref{prop:gluing}, we recover the bounds in (G4),
including \eqref{eq:glued-dirichlet}. The moments in \eqref{eq:gluing-moments}
are unchanged, and both mixed powers still have degree \(2^*-1\).
Hence the projection satisfies \eqref{eq:kelvin-consistency} and
its coefficients satisfy \eqref{eq:c1c2}. By \eqref{eq:glued-relative-Q1},
\(v_-=0\) on the support of the projection. Since the absorption weights
are positive, the tests in \eqref{eq:gluing-negative-parts} establish
\eqref{eq:threshold-identity} for \(u_-\) and \(v_-\).
By (G4), \eqref{So} and Lemma~\ref{lem:threshold}, both vanish.
The compactness argument leading to \eqref{eq:limiting-fixed-point}
in Proposition~\ref{prop:gluing} applies with these fixed coefficients, using outer uniqueness
under \eqref{u}. Thus (G1)--(G6) hold with \eqref{eq:absorption-pair}
in the two equations of (G1).

On \((P_1\cup Q_1)^c\), the projected pair satisfies
\[
 \Delta v=\left((-\beta)\mu_2^{(N-4)/4}\mu_1^{-N/4}u^{N/(N-2)}
                  -v^{N/(N-2)}\right)v^{2/(N-2)}.
\]
Thus \(\Delta v\le Cv_*^{2/(N-2)}\) by \eqref{eq:lem1}, while
\(\Delta v\ge c v^{2/(N-2)}\) where \(u\ge c\) and \(v=o(1)\).
The comparisons in the proof of \eqref{eq:vertex-lower} and in
Corollary~\ref{cor:nonneg-glued} therefore apply after adjusting the
constants. The cone and shell integrals in Lemmas~\ref{lem:coupling-lower}
and~\ref{lem:coupling-upper} then establish \eqref{eq:coupling-all}.
Testing the second equation against \(Y_{N+1,\varepsilon}\) as in Lemma~\ref{lem:c2-corrected}, we find
\[
 \widetilde c_2=\mathcal I+
 (-\beta)\mu_2^{(N-4)/4}\mu_1^{-N/4}\mathcal C+\mathcal N_2 .
\]
Here \(\mathcal I\) depends only on \(v_*\) and the scaling mode.
The estimates \eqref{eq:projection-average-all}--\eqref{eq:projection-T-sum}
use (G6), \eqref{eq:glued-dirichlet} and the bubble estimates.
Combining them with \eqref{eq:D-estimate}, we recover \eqref{eq:projection-error-all}
for the rescaled pair. Using \(\mathcal N_2=\mathcal N_2^{\rm tube}-\mathcal D\)
and \eqref{eq:t-loc}, we obtain
\[
 |\mathcal N_2|
 \le C\varepsilon^{(N-2)/2}k^{-1/3}(1+k^{\alpha/2})
 \le C\varepsilon^{(N-2)/2}k^{-1/12}.
\]
At \(t_1\) and \(t_2\), the factor
\(k^{N-2}\varepsilon^{(N-4)/2}\) equals \(k^{\alpha/2}\) and
\(k^{4-N}\), respectively, by \eqref{eq:projected-endpoints}.
At \(t_1\), \eqref{eq:tube-spacing} reduces to
\((k\varrho_k)^{2/(N-2)}=C_0^{2/(N-2)}k^{\alpha/(N^2-5N+8)}
\le C k^{\alpha/8}\).

The estimates \eqref{eq:I-estimate} and \eqref{eq:coupling-all} now imply opposite signs at the endpoints.
\[
\begin{aligned}
 \fr{\widetilde c_2(k^{-t_1})}{(k^{-t_1})^{(N-2)/2}}
 \le&\; -\tfrac12 A_N k^{\alpha/2}+C(\log k+k^{\alpha/8})<0,\\
 \fr{\widetilde c_2(k^{-t_2})}{(k^{-t_2})^{(N-2)/2}}
 \ge&\; c\log k-C(k^{4-N}+k^{-1/12})>0.
\end{aligned}
\]
By (G5) and Lemma~\ref{lem:c2-corrected}, \(\widetilde c_2\) is continuous. Hence for some
\(\varepsilon_k\in(k^{-t_2},k^{-t_1})\),
\[
 \widetilde c_2(\varepsilon_k)=0,\qquad
 k^{N-2}\varepsilon_k^{(N-4)/2}
 \asymp \log k+(k\varrho_k)^{2/(N-2)}\ge\log k.
\]
Since \(\varepsilon_k>k^{-t_{\rm loc}}\), the second term attains the maximum in
\eqref{eq:outer-radius}. Thus
\[
 (k\varrho_k)^{\fr2{N-2}}
 =C_0^{\fr2{N-2}}\left(k^{N-2}\varepsilon_k^{\fr{N-4}2}\right)^{\fr2{N^2-5N+8}}
 \le C(\log k)^{-3/4} k^{N-2}\varepsilon_k^{\fr{N-4}2}.
\]
Absorbing the lower-order term and using \(\Lambda_{N+1}>0\) and \eqref{eq:c1c2}, we conclude that
\[
\begin{aligned}
 k^{N-2}\varepsilon_k^{(N-4)/2}\asymp\log k
 \quad\Longrightarrow&\quad
 \varepsilon_k\asymp k^{-t_{\rm loc}}(\log k)^{2/(N-4)},\\
 c_2=\fr{\widetilde c_2(\varepsilon_k)}{\Lambda_{N+1}}=0
 \quad\Longrightarrow&\quad c_1=\fr{\varepsilon_k c_2}{\sqrt{1-\varepsilon_k^2}}=0.
\end{aligned}
\]
Thus \((u_k,v_k)\) solves \eqref{eq:1.1} with \eqref{high:scale}.
The correction bound follows from (G4), while (G6) and Kelvin symmetry imply
\eqref{high:geometry}. The positive amplitude factors preserve these
zero sets. As in Section~\ref{subsec:normalized-proof}, interior Schauder
estimates ensure that the solution is classical. The inequalities in
\eqref{eq:nonradial-values} for the rescaled pair show that both components
are nontrivial and, by the same symmetry argument, \(v_k\) is nonradial.
\end{proof}

\appendix
\section{Comparison of the exponents in the reduced equation}\label{app:exp}

Using the estimates of Sections~\ref{sec:6} and~\ref{sec:7}, we compare
\(\mathcal I\) and \(\mathcal C\) at the endpoints of \eqref{eq:eps-range}
and bound the relative error in \eqref{eq:c2-identity}.

\begin{Lem}\label{lem:endpoint-comparison}
For the projected pair of Proposition~\ref{prop:gluing}, uniformly
in \(t\in[t_1,t_2]\),
\begin{equation}\label{eq:relative-projection-error}
 |\mathcal N_2|\le C k^{-1/3}(|\mathcal I|+\mathcal C).
\end{equation}
At the endpoints,
\begin{equation}\label{eq:endpoint-comparison}
 \left.\fr{\mathcal C}{|\mathcal I|}\right|_{t=t_1}
 \le C(k^{-3\alpha/8}+k^{-\alpha/2}\log k),\qquad
 \left.\fr{|\mathcal I|}{\mathcal C}\right|_{t=t_2}
 \le C k^{4-N}/\log k.
\end{equation}
\end{Lem}

\begin{proof}
Rewriting \eqref{eq:tube-spacing} in terms of powers of \(k\), we obtain
\begin{equation}\label{eq:eta-cross}
 \varrho_k=C_0 k^{-\eta_{\varrho}(t)},\qquad \eta_{\varrho}(t)=
 \begin{cases}
 \fr{(N-4)((N-2)t-2)}{2(N^2-5N+8)},&t\le t_{\rm loc},\\[2pt]
 \fr{(N-4)t}{2(N-2)},&t\ge t_{\rm loc}.
 \end{cases}
\end{equation}
We compare the two leading terms in \eqref{eq:c2-identity}.
The interaction term and the logarithmic part of the coupling term
have respective powers \(k^{-E_I(t)}\) and \(k^{-E_{Cl}(t)}\log k\), where
\[
 E_I(t)=(N-3)t-(N-2),\qquad E_{Cl}(t)=t\Bigl(\fr N2-1\Bigr).
\]

The other contribution in \eqref{eq:coupling-all} has exponent
\(E_{Cu}(t)=E_{Cl}(t)+2(\eta_{\varrho}(t)-1)/(N-2)\).
By \eqref{eq:t-loc} and \eqref{eq:eta-cross},
\[
\begin{aligned}
 E_{Cl}(t)-E_I(t)=&\; N-2-\fr{N-4}2t=\fr{N-4}2(t_{\rm loc}-t),\\
 E_{Cu}(t)-E_{Cl}(t)=&\;\fr{2(\eta_{\varrho}(t)-1)}{N-2}
 =(t-t_{\rm loc})
 \begin{cases}
 \dfrac{N-4}{N^2-5N+8},& t\le t_{\rm loc},\\[3pt]
 \dfrac{N-4}{(N-2)^2},& t\ge t_{\rm loc}.
 \end{cases}
\end{aligned}
\]
Hence \(E_{Cu}\le E_{Cl}\) for \(t\le t_{\rm loc}\) and
\(E_{Cu}\ge E_{Cl}\) for \(t\ge t_{\rm loc}\), so
\[
 \min\{E_{Cl},E_{Cu}\}-E_I
 =\fr{N-4}2(t_{\rm loc}-t)
 \begin{cases}
 1-\fr2{N^2-5N+8},&t\le t_{\rm loc},\\
 1,&t\ge t_{\rm loc}.
 \end{cases}
\]
At \(t=t_{\rm loc}\), \(k\varrho_k=C_0\) and
\(k^{N-2}\varepsilon^{(N-4)/2}=1\), so
\(\mathcal C/|\mathcal I|\asymp\log k\)
by \eqref{eq:coupling-all} and \eqref{eq:I-estimate}.

Since \(N^2-5N+8=N(N-5)+8\ge8\), substitution of
\eqref{eq:projected-endpoints} leads to the endpoint bounds
\[
\medmuskip=3mu \thickmuskip=4mu
\begin{aligned}
 E_{Cu}(t_1)-E_I(t_1)=&\; \fr{\alpha}{2}\left(1-\fr{2}{N^2-5N+8}\right)
 \ge\fr{3\alpha}{8}>0,
 &E_{Cl}(t_1)-E_I(t_1)=&\; \fr{\alpha}{2},\\
 E_I(t_2)-E_{Cl}(t_2)=&\; N-4>0,
 &E_{Cu}(t_2)-E_{Cl}(t_2)=&\; \fr{2(N-4)}{(N-2)^2}>0 .
\end{aligned}
\]
Evaluating \eqref{eq:I-estimate} and \eqref{eq:coupling-all}
at \(t_1\) and \(t_2\) proves \eqref{eq:endpoint-comparison}.

To control the relative error, we first deduce from \eqref{eq:I-estimate} and
\eqref{eq:coupling-all} that, uniformly on \([t_1,t_2]\),
\[
 |\mathcal I|+\mathcal C
 \ge c\left(k^{N-2}\varepsilon^{N-3}
            +\varepsilon^{N/2-1}\log k\right).
\]
By \eqref{eq:c2-identity-localized}, \eqref{eq:T1-def}--\eqref{eq:T2-def}
and \eqref{eq:projection-error-all},
\[
 \begin{aligned}
  |\mathcal N_2|\le&\;|\mathcal T_1|+|\mathcal T_2|+|\mathcal D|\\
  \le&\;C k^{-1/3}\big(k^{N-2}\varepsilon^{N-3}
                   +\varepsilon^{N/2-1}\big)
  \le C k^{-1/3}(|\mathcal I|+\mathcal C).
 \end{aligned}
 \qedhere
\]
\end{proof}

\section{Linear theory and the gluing scheme}\label{app:linear}

The construction of Proposition~\ref{prop:gluing} requires two
ingredients. We use Lemma~\ref{lem:decomposition} to construct the projected
inverse in Proposition~\ref{pro2.2}. Corollaries~\ref{cor:gradient}
and~\ref{cor:Q-collar-trace-decay} control the boundary
data passed from the outer problem to the inner problems in
Appendices~\ref{sec:inner} and~\ref{sec15}.
With \(\bar\tau=1/t_1\) as in \eqref{eq:eps-range},
the bound \eqref{key3t} holds throughout the parameter interval.

	\begin{Lem}\label{lem:decomposition}
	Let $X$ be a Banach space with $X=W\oplus V$, where $\dim V<\infty$ and $W$ is closed, and let $K:X\to X$ be a compact linear operator. Assume that
	\begin{equation}\label{cond:ast-B}
		\text{if } \phi \in W \text{ and } (I-K)\phi \in V,
		\text{ then } \phi = 0.
	\end{equation}
	Then, for every $h\in X$, there exists a unique pair
	$(\phi,g)\in W\times V$ satisfying
	\begin{equation}\label{eq:decomp-B}
		\phi-K\phi = h+g.
	\end{equation}

	Moreover, let $\mathcal G$ be a group of bounded linear operators on $X$ such that
	$\sup_{T\in\mathcal G}\|T\|<\infty$. If every $T\in\mathcal G$ commutes with $K$ and
	leaves $V$ and $W$ invariant, and if $h$ is $\mathcal G$-invariant, then the
    unique solution satisfies
	\begin{equation}\label{eq:invariance-B}
		T(\phi)=\phi,\qquad T(g)=g
		\qquad\text{for every }T\in\mathcal G.
	\end{equation}
\end{Lem}

	\begin{proof}
Let \(P\) be the bounded projection onto \(V\) along \(W\).
For \(\phi\in W\), the equation \eqref{eq:decomp-B} is equivalent to
\[
 \big[I_W-(I-P)K|_W\big]\phi=(I-P)h,
 \qquad g=(I-K)\phi-h.
\]
By \eqref{cond:ast-B}, \(I_W-(I-P)K|_W\) is injective.
Since \((I-P)K|_W\) is compact, the Fredholm alternative
ensures the existence of a unique \(\phi\in W\). Then \((I-P)g=(I-P)((I-K)\phi-h)=0\), so \(g\in V\).
If \(Th=h\), then \((I-K)T\phi=h+Tg\) with \((T\phi,Tg)\in W\times V\).
Thus \eqref{eq:invariance-B} follows by uniqueness.
	\end{proof}

The dependence of a fixed point on a parameter can be estimated
directly when the underlying set is fixed, even if the metric varies.

\begin{Lem}\label{lem:param-stability}
	Let \(I\subset\mathbb R\) be an interval, let \(X\) be a nonempty set and, for
	\(\theta\in I\), let \(d_\theta\) be a metric on \(X\) for which
	\((X,d_\theta)\) is complete. Assume that \(F_\theta:X\to X\) satisfies
	\begin{equation}\label{eq:param-contraction}
		d_\theta(F_\theta x,F_\theta y)\le q\,d_\theta(x,y)
		\qquad\text{for all }x,y\in X ,
	\end{equation}
	with \(0\le q<1\) independent of \(\theta\), and denote by \(x_\theta\) the
	fixed point of \(F_\theta\). If
	\begin{equation}\label{eq:param-continuity}
		d_\theta(F_\theta x_{\theta_0},F_{\theta_0}x_{\theta_0})
		\longrightarrow0
		\qquad\text{as }\theta\to\theta_0 ,
	\end{equation}
	then
	\[
	d_\theta(x_\theta,x_{\theta_0})\longrightarrow0
	\qquad\text{as }\theta\to\theta_0 .
	\]
	\end{Lem}

	\begin{proof}
By \eqref{eq:param-contraction}, \eqref{eq:param-continuity} and the fixed point identities,
\[
 (1-q)d_\theta(x_\theta,x_{\theta_0})
 \le d_\theta(F_\theta x_{\theta_0},F_{\theta_0}x_{\theta_0})
 \longrightarrow 0.\qedhere
\]
	\end{proof}

In the matching problem, the domains themselves vary with \(\varepsilon\),
so the lemma does not apply directly.
Step~6 of the proof of Proposition~\ref{prop:gluing} establishes (G5)
by compactness. For fixed \(\varepsilon\), the contraction
requires the following estimates near \(\partial P_3\) and \(\partial Q_3\).

	\begin{Cor}\label{cor:gradient}
	Under the assumptions of Lemma~\ref{lem8},
    fix \(0<3\sigma<\sigma_0\) sufficiently small and take
\(k\ge k_0(\sigma)\) so that \(\varrho_k<\sigma\) and
\eqref{eq:deadcore} holds. Then, uniformly in \(\sigma,k,t\),
\begin{equation}\label{eq:matching-outer-traces}
\begin{aligned}
 \|\psi\|_{L^\infty(\partial P_3)}
       +\sigma\|\nabla\psi\|_{L^\infty(\partial P_3)} \le&\; C\|\psi\|_{L^\infty(\partial P_1)}
  +Ck\varepsilon^{\fr N2-\fr{2\bar\tau}{N-2}}
            \sigma^{2-N+\fr{2\bar\tau}{N-2}},\\
 \|\phi\|_{L^\infty(\partial Q_3)}
       +r_3\|\nabla\phi\|_{L^\infty(\partial Q_3)} \le&\; C(\log k)^{2-N}\|\phi\|_{L^\infty(\partial Q_1)}
              +Ck^2\varepsilon .
\end{aligned}
\end{equation}
The left-hand norms in \eqref{eq:matching-outer-traces} may also be
taken over the \(c\sigma\)-neighbourhood of \(\partial P_3\) and the
\(cr_3\)-neighbourhood of \(\partial Q_3\), respectively.
	\end{Cor}

\begin{proof}
By \eqref{eq:Omega-Kelvin-nested} and \eqref{eq:ball-Kelvin-nested},
\(\varrho(y)=2\sigma+O(\sigma^2)\) on \(\partial P_3\)
and \(|y-x^j|=r_3+O(r_3^2)\) on
\(\partial Q_{3,j}\).
By \eqref{eq:ri}, \eqref{eq:covering} and \eqref{eq:outer-radius},
\[
 r_1=o(r_3),\qquad r_4+\varepsilon^2=o(\sqrt\varepsilon),\qquad
 \fr{\sqrt\varepsilon}{\sigma}\le\fr{\sqrt\varepsilon}{\varrho_k}
 \le C\varepsilon^{1/(N-2)}=o(1).
\]
Thus \(Q_4\subset\Omega_{\sigma/2}\) by \eqref{eq:ball-Kelvin-nested}.
Since \(3\sigma<\sigma_0\) and \(r_4=4r_3/3=o(d_k)\), we deduce from
\eqref{eq:deadcore} that, for some sufficiently small fixed \(c>0\),
\[
 B_{2c\sigma}(y)\subset  P_4\setminus P_1\subset\{v=0\},
   \;y\in\partial P_3,\qquad
 B_{2cr_3}(y)\subset  Q_4\setminus Q_1\subset\{u=0\},
   \;y\in\partial Q_{3,j}.
\]
Both families of balls lie in \((P_1\cup Q_1)^c\).
By \eqref{eq17}, \eqref{eq:lem1} and the mean value theorem,
\[
 |\Delta\psi|\le C|\psi|,\qquad
 |\Delta\phi|\le C v_*^{2^*-2}|\phi|+
 v_*^{2^*-1}-\sum_iU_{\varepsilon,x^i}^{2^*-1}.
\]
For fixed \(k,\varepsilon\) the right-hand sides are locally bounded.
Interior estimates in \(W^{2,q}\) for \(q>N\) and Sobolev embedding imply
\(C^1\) regularity. The scalar right-hand sides are then locally H\"older continuous, so
\(\psi\) and \(\phi\) are \(C^2\) on their respective balls.
On the second collar, \(|y-x^j|\asymp r_3\) and \(kr_3=o(1)\).
By \eqref{key3r} and the mean value theorem,
\[
 \begin{aligned}
 v_*-U_{\varepsilon,x^j}
 \le&\; C\varepsilon^{-(N-2)/2}(k\varepsilon)^{N-2}
 =C(\varepsilon k^2)^{(N-2)/2},\\
 r_3^2v_*^{2^*-2}\le&\; C(\varepsilon/r_3)^2[1+(kr_3)^{N-2}]^{4/(N-2)}
 \le C(\varepsilon/r_3)^2,\\
 0\le v_*^{2^*-1}-\sum_iU_{\varepsilon,x^i}^{2^*-1}
 \le&\; (2^*-1)v_*^{2^*-2}(v_*-U_{\varepsilon,x^j}).
 \end{aligned}
\]
Applying the interior gradient estimate of \cite[Theorem~3.9]{GT01},
we obtain
\begin{equation}\label{eq:collar-local-gradients}
\begin{aligned}
 \sigma|\nabla\psi(y)|
 \le&\; C(1+\sigma^2)\sup_{B_{c\sigma}(y)}|\psi|,\\r_3|\nabla\phi(y)|
 \le&\; C\big[1+(\varepsilon/r_3)^2\big]\sup_{B_{cr_3}(y)}|\phi|
 +C(\varepsilon/r_3)^2(\varepsilon k^2)^{(N-2)/2}
 \le  C\sup_{B_{cr_3}(y)}|\phi|+C\varepsilon k^2.
\end{aligned}
\end{equation}
By recentering the smaller balls, we see that \eqref{eq:collar-local-gradients}
holds throughout the respective collars.

On the first collar \(|y-x^i|\ge c\sigma\) for all \(i\).
We sum over the \(k\) vertices on the first collar and use \eqref{key3r} and \eqref{eq:ri} on the second. Thus
\begin{equation}\label{eq:collar-weights}
\begin{aligned}
 \varepsilon^{2-N/2}\Sigma_{N-2-2\bar\tau/(N-2)}
 \le&\; C k\varepsilon^{N/2-2\bar\tau/(N-2)}
       \sigma^{2-N+2\bar\tau/(N-2)},\\
 k^{\alpha(N-2)}\Sigma_{N-2}
 \le&\; C(r_1/r_3)^{N-2}\big[1+(kr_3)^{N-2}\big]
 \le C(\log k)^{2-N}.
\end{aligned}
\end{equation}
Applying \eqref{eq:collar-weights} to
\eqref{eq:outer-psi-global}--\eqref{eq:outer-phi-global}
and substituting in \eqref{eq:collar-local-gradients} proves
\eqref{eq:matching-outer-traces} throughout the stated collars.
\end{proof}

\begin{Rem}
The gradient estimates in \eqref{eq:matching-outer-traces} are local.
Near a vertex, even for zero boundary data, \(|\nabla\psi|\) need not
decay with the weight \(\varepsilon^{2-N/2}\Sigma_{N-2+2\bar\tau/(N-2)}\).
For \(\psi_0=\phi_0=0\) in \eqref{boundary} and
\(|y-x^1|=r_u/2\), we have \(|y|=1+o(1)\), \(kr_u=o(1)\).
By \eqref{eq:micro-u-dead-core} and \eqref{key3r},
\[
\begin{aligned}
 |\nabla\psi|=&\; |\nabla u_*|=(N-2)c_N|y|(1+|y|^2)^{-N/2}\ge c>0,\\
 \varepsilon^{2-N/2}\Sigma_{N-2+2\bar\tau/(N-2)}(y)
 \le&\; C\varepsilon^{2-N/2}(\varepsilon/r_u)^{N-2+2\bar\tau/(N-2)}
 \le C\varepsilon^{(N-4)\bar\tau/(N-2)^2}=o(1).
\end{aligned}
\]
On the other hand, the vanishing of \(v\) on \(P_4\setminus P_1\)
does not force the gradient of its correction to vanish.
Indeed, \(\phi=-v_*\) there and
\(\Delta\phi=\sum_i U_{\varepsilon,x^i}^{2^*-1}>0\), so
\(\nabla_x\widetilde\phi(x)=\varepsilon^{N/2}\nabla_y\phi(\varepsilon x)\)
does not vanish identically.
\end{Rem}

The contraction argument in Appendix~\ref{sec15} requires
a version of \eqref{eq:matching-outer-traces} for differences of outer solutions.

\begin{Lem}\label{lem9}
For two data \((\psi_0,\phi_0),(\bar\psi_0,\bar\phi_0)\in\Lambda_k\)
and the corresponding solutions of Proposition~\ref{prop:outer-solvability}, set
\[
 (w,z)=(u-\bar u,v-\bar v),\qquad
 (w_0,z_0)=(\psi_0-\bar\psi_0,\phi_0-\bar\phi_0).
\]
Set \(\delta=\|w_0\|_{L^\infty(\partial P_1)}
+\|z_0\|_{L^\infty(\partial Q_1)}\).
For \(\sigma,k\) as in Corollary~\ref{cor:gradient}, uniformly in \(k,t,\sigma\),
\begin{equation}\label{3.5.1}
 \|w\|_{L^\infty(P_1^c)}\le C\delta,\qquad w=w_0\quad\text{in }P_1,
\end{equation}
\begin{equation}\label{3.5.2}
 \|z\|_{L^\infty(Q_1^c)}\le C\delta,\qquad z=z_0\quad\text{in }Q_1.
\end{equation}
For sufficiently small \(c>0\), the interior gradient estimates are
\begin{equation}\label{3.5.3}
 \sigma|\nabla w(y)|\le C(1+\sigma^2)\delta,
 \qquad \operatorname{dist}(y,\partial P_3)<c\sigma,
\end{equation}
and, for \(\operatorname{dist}(y,\partial Q_3)<cr_3\),
\begin{equation}\label{3.5.4}
 r_3|\nabla z(y)|\le C(1+\varepsilon^2/r_3^2)
                   \sup_{B_{cr_3}(y)}|z|.
\end{equation}
	\end{Lem}

\begin{proof}
With the signed powers of \eqref{eq:1.1-equiv}, subtract
\eqref{eq15} for the two solutions. Then
\begin{equation}\label{eq19}
	\left\{
	\begin{aligned}
		-\Delta w
		=&\; |u|^{2^*-2}u-|\bar u|^{2^*-2}\bar u
		-|v|^{\fr N{N-2}}|u|^{\fr{4-N}{N-2}}u
		+|\bar v|^{\fr N{N-2}}|\bar u|^{\fr{4-N}{N-2}}\bar u
		&&\text{in }P_1^c,\\
		-\Delta z
		=&\; |v|^{2^*-2}v-|\bar v|^{2^*-2}\bar v
		-|u|^{\fr N{N-2}}|v|^{\fr{4-N}{N-2}}v
		+|\bar u|^{\fr N{N-2}}|\bar v|^{\fr{4-N}{N-2}}\bar v
		&&\text{in }Q_1^c,\\
		w=&\; w_0\quad\text{in }P_1,\qquad z=z_0\quad\text{in }Q_1 .
	\end{aligned}
	\right.
\end{equation}
The signed sublinear power is increasing. In particular,
\[
 |v|^{\fr N{N-2}}\operatorname{sgn}(w)
 \left(|u|^{\fr{4-N}{N-2}}u-|\bar u|^{\fr{4-N}{N-2}}\bar u\right)\ge0.
\]
The same inequality holds with the components interchanged.
Dropping these terms after applying Kato's inequality to \eqref{eq19},
we obtain in distributions on \((P_1\cup Q_1)^c\)
\begin{align}
 -\Delta|w| \le -\operatorname{sgn}(w)\Delta w\le&\; \bigl||u|^{2^*-2}u-|\bar u|^{2^*-2}\bar u\bigr|
  +|\bar u|^{\fr2{N-2}}\bigl||v|^{\fr N{N-2}}-|\bar v|^{\fr N{N-2}}\bigr|\notag\\
 \le&\; C|w|+C v_*^{2/(N-2)}|z|,\label{1}\\
 -\Delta|z| \le -\operatorname{sgn}(z)\Delta z\le&\; \bigl||v|^{2^*-2}v-|\bar v|^{2^*-2}\bar v\bigr|
  +|\bar v|^{\fr2{N-2}}\bigl||u|^{\fr N{N-2}}-|\bar u|^{\fr N{N-2}}\bigr|\notag\\
 \le&\; C v_*^{4/(N-2)}|z|+C v_*^{2/(N-2)}|w|.\label{2}
\end{align}
The final inequalities in \eqref{1} and \eqref{2} use the mean value theorem and the bounds
\(|u|+|\bar u|\le C\) and \(|v|+|\bar v|\le Cv_*\) from \eqref{eq:lem1}.

Set \(\widetilde w(x)=|w(\varepsilon x)|\) and
\(\widetilde z(x)=|z(\varepsilon x)|\).
At \(y=\varepsilon x\) we have
\[
 \varepsilon^2 v_*(\varepsilon x)^{4/(N-2)}
 \le  C\varpi_{N-2}^{4/(N-2)},\qquad
 \varepsilon^2 v_*(\varepsilon x)^{2/(N-2)}
 \le  C\varepsilon\varpi_{N-2}^{2/(N-2)}
 \le \tfrac C2\left(\varepsilon^2+\varpi_{N-2}^{4/(N-2)}\right).
\]
Adding the rescaled versions of \eqref{1} and \eqref{2}, we conclude that
\begin{equation}\label{3}
 -\Delta_x(\widetilde w+\widetilde z)
 \le C(\varepsilon^2+\varpi_{N-2}^{4/(N-2)})(\widetilde w+\widetilde z)
 \quad\text{in }(\widetilde P_1\cup\widetilde Q_1)^c .
\end{equation}
On \(\widetilde P_1^c\), \(\varrho(\varepsilon x)/\sigma_0\le1/(1-\sigma_0)\le8/7\). Hence
\begin{equation*}
 \cos(8/7)\le \chi_2(x):=\cos\Bigl(\frac{\varrho(\varepsilon x)}{\sigma_0}\Bigr)\le1.
\end{equation*}
Since \(\Delta_x=\varepsilon^2\Delta_y\), Lemma~\ref{cos} implies
\begin{equation}\label{k1}
 -\Delta_x\chi_2
 \ge \frac{\varepsilon^2}{2\sigma_0^2}\chi_2
 \qquad (x\notin\widetilde P_1).
\end{equation}
With \(\widetilde d(x)\) as in Lemma~\ref{lem:outer-count}, we infer from \eqref{key3r} that for \(s>1\)
		\begin{equation}\label{eq:varpi-size}
			\varpi_s(x)\le (1+\widetilde d(x))^{-s}+C_s(k\varepsilon)^s .
		\end{equation}
On \(\widetilde Q_1^c\), we have \(1+\widetilde d(x)\ge k^{\alpha}\).
Since \(t\ge t_1>2>1+\alpha\) by \eqref{eq:projected-endpoints}, we
deduce from \eqref{eq:varpi-size} that
\begin{equation}\label{eq:varpi-size-three}
 \varpi_2\le Ck^{-2\alpha},\qquad
 \varpi_{N-2}^{2^*-2}
 \le C\big((1+\widetilde d(x))^{-4}+(k\varepsilon)^4\big)
 \le C\bigl(\varpi_4+\varepsilon^2\bigr).
\end{equation}
In \eqref{Delta1} with \(\tau=2\), the flux across a sphere of
radius \(r\) about each centre is \(O(r^{N-1})\). Thus in distributions
		\begin{equation}\label{eq:varpi2-laplace}
			-\Delta\varpi_2
			\ge 2(N-4)\varpi_4
			\qquad\text{in }\R^N .
		\end{equation}

Take \(A\ge1\) larger than the constants in \eqref{3} and
\eqref{eq:varpi-size-three}. By \eqref{eq:lem1}, \(A\) can be fixed independently of small \(\sigma_0\).
Choose \(\sigma_0\le1/8\) small and then \(k\) large so that
\[
 \fr{\cos(8/7)}{2\sigma_0^2}\ge2A(1+A),\qquad
 \cos(8/7)\le\chi_2+A^2\varpi_2\le 1+A^3 k^{-2\alpha}\le2 .
\]
By \eqref{k1} and \eqref{eq:varpi2-laplace},
\begin{equation}\label{eq:omega3-super}
\begin{aligned}
 -\Delta_x(\chi_2+A^2\varpi_2)
 \ge&\; \fr{\cos(8/7)}{2\sigma_0^2}\varepsilon^2
      +2A^2(N-4)\varpi_4\\\ge&\; 2A\big((1+A)\varepsilon^2+A\varpi_4\big)
 \ge  A(\varepsilon^2+\varpi_{N-2}^{4/(N-2)})(\chi_2+A^2\varpi_2).
\end{aligned}
\end{equation}
On \(\partial\widetilde P_1\) we have \(\widetilde z=0\), and on
\(\partial\widetilde Q_1\) we have \(\widetilde w=0\) by \eqref{eq:deadcore}.
Hence \eqref{boundary} implies \(\widetilde w+\widetilde z\le\delta\)
on the boundary of the common domain.
We test \eqref{3} against the product of \(\chi_2+A^2\varpi_2\)
and a nonnegative smooth function of compact support. In view of
\eqref{eq:omega3-super}, we obtain the distributional inequality
\[
 -\operatorname{div}\bigg((\chi_2+A^2\varpi_2)^2
   \nabla\fr{\widetilde w+\widetilde z}{\chi_2+A^2\varpi_2}\bigg)
 =  (\widetilde w+\widetilde z)\Delta(\chi_2+A^2\varpi_2)
 -(\chi_2+A^2\varpi_2)\Delta(\widetilde w+\widetilde z)
 \le 0 .
\]
For fixed \(k,\varepsilon\), the denominator and its reciprocal
belong to \(W^{1,\infty}\) on this bounded Lipschitz domain.
Since \(\chi_2\ge\cos(8/7)\), the positive part below has zero trace.
We approximate this positive part in \(H^1_0\) by nonnegative smooth tests of compact support
and pass to the limit. This yields
\[
 \int_{(\widetilde P_1\cup\widetilde Q_1)^c}
  (\chi_2+A^2\varpi_2)^2
  \left|\nabla\left(\fr{\widetilde w+\widetilde z}{\chi_2+A^2\varpi_2}
                  -\fr{\delta}{\cos(8/7)}\right)_+\right|^2\le0 .
\]
Thus \(\widetilde w+\widetilde z\le 2\delta/\cos(8/7)\) on the common
exterior. By \eqref{eq:deadcore}, \(w=0\) on \(Q_1\) and \(z=0\) on
\(P_1\), which, together with \eqref{boundary}, proves \eqref{3.5.1}--\eqref{3.5.2}.

On the interior collars of \eqref{eq:matching-outer-traces},
the coupling terms in \eqref{eq19} vanish by \eqref{eq:deadcore}.
The interior gradient estimate for the two scalar equations and \eqref{3.5.1} imply
\[
\begin{aligned}
 \sigma|\nabla w(y)|
 \le&\; C\sup_{B_{c\sigma}(y)}\!\big(|w|+\sigma^2|\Delta w|\big)
 \le C(1+\sigma^2)\delta,\\r_3|\nabla z(y)|
 \le&\; C\sup_{B_{cr_3}(y)}\!\big(|z|+r_3^2|\Delta z|\big)
 \le  C\sup_{B_{cr_3}(y)}\!\Big[ (1+r_3^2 v_*^{2^*-2})|z|\Big]
 \le C\big(1+(\varepsilon/r_3)^2\big)\!\sup_{B_{cr_3}(y)}\!|z|.
\end{aligned}
\]
For \eqref{3.5.4} we used \eqref{key3r} and
\(|y-x^j|\asymp r_3\) on the collar of \(\partial Q_{3,j}\).
\end{proof}

\begin{Cor}\label{cor:Q-collar-trace-decay}
Let \(w,z,\delta\) be as in Lemma~\ref{lem9} and put
\(\tau=N-2-\bar\tau\). For all sufficiently small \(c>0\), the following bounds hold uniformly in \(k\) and \(t\).
\begin{equation}\label{eq:matching-diff-traces}
\begin{aligned}
 \|w\|_{L^\infty(\{\operatorname{dist}(y,\partial P_3)<c\sigma\})}
       +\sigma\|\nabla w\|_{L^\infty(\{\operatorname{dist}(y,\partial P_3)<c\sigma\})}\le&\; C\delta,\\
 \|z\|_{L^\infty(\{\operatorname{dist}(y,\partial Q_3)<cr_3\})}
       +r_3\|\nabla z\|_{L^\infty(\{\operatorname{dist}(y,\partial Q_3)<cr_3\})}
 \le&\; C\delta(\log k)^{-\tau}.
\end{aligned}
\end{equation}
\end{Cor}

\begin{proof}
By the rescaled form of \eqref{2}, \eqref{3.5.1}--\eqref{3.5.2}
and \eqref{eq:varpi-size},
\begin{align*}
 \widetilde w+\widetilde z\le&\; C\delta
 \qquad\text{in }(\widetilde P_1\cup\widetilde Q_1)^c,\\
 -\Delta_x\widetilde z
 \le&\; C\varpi_{N-2}^{4/(N-2)}\widetilde z
 +C\varepsilon\varpi_{N-2}^{2/(N-2)}\widetilde w\\
 \le&\; C\delta\big((1+\widetilde d(x))^{-4}
 +\varepsilon (1+\widetilde d(x))^{-2}+k^2\varepsilon^3(1+k^2\varepsilon)\big)
 \le C\delta\big(\varpi_3+k^2\varepsilon^3\big).
\end{align*}
Here \(\varepsilon (1+\widetilde d(x))\le\varepsilon+|\varepsilon x|
+\sqrt{1-\varepsilon^2}\le C\) in the tube, so
\(\varepsilon (1+\widetilde d(x))^{-2}\le C\varpi_3\),
and \(k^2\varepsilon=o(1)\) by \eqref{eq:covering}.
For \(A\) sufficiently large, set
\begin{equation*}
 \Omega=A\delta(k^{\alpha\tau}\varpi_\tau+\varpi_1+k^2\varepsilon\chi_2).
\end{equation*}
By Lemma~\ref{lem:parameters}, \(0<\bar\tau<1/2\), so
\(1<\tau=N-2-\bar\tau<N-2\). Applying \eqref{Delta1} with exponents
\(\tau\) and \(1\) and using \eqref{k1}, we obtain
\begin{equation}\label{eq:Omega-z-super}
 -\Delta_x\Omega
 \ge A\delta\big((N-3)\varpi_3+c k^2\varepsilon^3\big)
 \ge -\Delta_x\widetilde z.
\end{equation}
On \(\partial\widetilde Q_1\), \(1+\widetilde d(x)\asymp k^\alpha\) by
\eqref{eq:ball-Kelvin-nested}, so \(k^{\alpha\tau}\varpi_\tau\ge k^{\alpha\tau}(1+\widetilde d(x))^{-\tau}\ge c\).
Thus \(\Omega\ge\delta\ge\widetilde z\)
on \(\partial\widetilde Q_1\) for \(A\) sufficiently large. On
\(\partial\widetilde P_1\), \(\widetilde z=0\le\Omega\).
Testing \eqref{eq:Omega-z-super} with \((\widetilde z-\Omega)_+\)
shows that \(\int_{(\widetilde P_1\cup\widetilde Q_1)^c}|\nabla(\widetilde z-\Omega)_+|^2\le0\), hence
\(\widetilde z\le\Omega\).
For \(|y-x^j|\asymp r_3\), \(x=y/\varepsilon\), we use \eqref{key3r}
for \(\varpi_\tau\). For \(\varpi_1\) we sum the reciprocal distances directly using
\eqref{eq:center-distance}. Thus
\[
\begin{aligned}
 k^{\alpha\tau}\varpi_\tau\le&\; C\big((\log k)^{-\tau}
                    +(k^{1+\alpha}\varepsilon)^\tau\big),\\
 \varpi_1+k^2\varepsilon\chi_2
 \le&\; C\left(\fr{\varepsilon}{r_3}
          +k\varepsilon\sum_{1\le i\le k/2}\fr1i+k^2\varepsilon\right)\\
 \le&\; C\big(k^{-\alpha}/\log k+k\varepsilon\log k+k^2\varepsilon\big)
 =o((\log k)^{-\tau}).
\end{aligned}
\]
Since \(k^{1+\alpha}\varepsilon\le k^{1+\alpha-t_1}\)
and \(k^2\varepsilon\le k^{2-t_1}\) with \(t_1>2>1+\alpha\),
both terms decay faster than any negative power of the logarithm.
The comparison \(\widetilde z\le\Omega\) based on \eqref{eq:Omega-z-super}
therefore implies \(|z|\le C\delta(\log k)^{-\tau}\) throughout the collar.
By reducing \(c\), the balls in \eqref{3.5.4} stay in this collar.
We now apply \eqref{3.5.1} and \eqref{3.5.3}--\eqref{3.5.4} to conclude \eqref{eq:matching-diff-traces}.
\end{proof}

	\begin{Rem}\label{UN}
If the traces coincide, \(\delta=0\), so
\eqref{3.5.1}--\eqref{3.5.2} imply \(w=0\) on \(P_1^c\)
and \(z=0\) on \(Q_1^c\).
Thus the outer solution of Proposition~\ref{prop:outer-solvability}
is determined by the restrictions to \(P_1,Q_1\).
	\end{Rem}
	\section{The linearized problems}\label{sec:linear}
We first establish estimates common to the two Dirichlet problems.
On \(P_3\) the symmetries eliminate the kernel of the limiting operator.
On \(Q_3\) we also impose two moment conditions.
In Appendices~\ref{sec:linear} and~\ref{sec:inner}, let
\(s=2N/(N-4)\), so that \(1/2=2/N+1/s\).
We use the interiors of \(P_3\) and \(Q_3\) as Dirichlet domains
and work in the spaces
\[
\begin{aligned}
 X_1:=&\;\{u\in D_0^{1,2}(P_3)\cap L^s(P_3): u\text{ is }G\text{-invariant}\},\\
 X_2:=&\;\{u\in H_0^1(Q_3)\cap L^s(Q_3): u\text{ is }G\text{-invariant}\},
\end{aligned}
\]
with norms
\[
 \|u\|_{X_1}=\|\nabla u\|_{L^2(P_3)}+\|u\|_{L^s(P_3)},\qquad
 \|u\|_{X_2}=\|\nabla u\|_{L^2(Q_3)}+\|u\|_{L^s(Q_3)}.
\]

In either domain the symmetry conditions are closed in the
Dirichlet norm by Lemma~\ref{lem:kelvin-covariance} and zero extension.
A Cauchy sequence in either space has a limit in each of the two ambient spaces.
Since the two limits agree as distributions,
\(X_1\) and \(X_2\) are Banach spaces.

	We consider the restrictions to $P_3$ and $Q_3$ of the linearized operators
	\[
	L_1:=L_{1,1}
	=
	-\Delta-(2^{*}-1)U_{1,0}^{2^{*}-2},
	\qquad
	L_2
	:=
	-\Delta-(2^{*}-1)v_*^{2^{*}-2},
	\]
	where \(L_{1,\varepsilon}\) is the single-bubble linearization
with kernel spanned by the modes in \eqref{eq:Y-kernel}.

Since both potentials belong to \(L^{N/2}\) on their respective domains,
H\"older's inequality and \eqref{So} show that \(L_1\) and \(L_2\)
map \(D_0^{1,2}(P_3)\) and \(H_0^1(Q_3)\) into their respective duals.
We use \(\langle\cdot,\cdot\rangle\) for the dual pairing and for the
Dirichlet inner product.
	For a subspace $Y$ of the ambient space, $L_i|_Y$ denotes the restriction and
	$\ker(L_i|_Y)=\set{\phi\in Y\mid\ L_i\phi=0}$. For $\phi,\psi\in D^{1,2}_0(P_3)$,
	\[
	\langle L_1\phi,\psi\rangle
	=
	\int_{P_3}\nabla\phi\cdot\nabla\psi
	-
	(2^*-1)\int_{P_3}U_{1,0}^{2^*-2}\phi\psi,
	\]
	and analogously for $L_2$ on $H^1_0(Q_3)$.

We write \((-\Delta_D)^{-1}\) for the Dirichlet inverse on an open
set \(D\subseteq\R^N\), with no symmetry imposed on the source.

\begin{Lem}\label{lem:dirichlet-source}
For \(f\in L^{2N/(N+2)}(D)\cap L^2(D)\), the unique weak solution
\(u=(-\Delta_D)^{-1}f\in D_0^{1,2}(D)\) satisfies, with norms over \(D\)
and constants independent of \(D\),
\begin{equation}\label{eq:dirichlet-potential-estimates}
 \|\nabla u\|_{L^2}\le  \mathcal S^{-1/2}\|f\|_{L^{\fr{2N}{N+2}}},\quad
 \|u\|_{L^{s}}
 \le  C\left\|\int_D\fr{|f(y)|}{|x-y|^{N-2}}\,dy\right\|_{L^{s}}
 \le C\|f\|_{L^2} .
\end{equation}
If \(D=P_3\) or \(Q_3\) and \(f\in L^2(D)\) is \(G_1\)-invariant
and satisfies \eqref{eq:kelvin-consistency}, then
\(f\in L^{2N/(N+2)}(D)\) and \(u\) belongs to \(X_1\) or \(X_2\),
respectively.
\end{Lem}

\begin{proof}
By \eqref{So}, the source defines a bounded functional on
\(D_0^{1,2}(D)\). The Lax--Milgram theorem ensures existence and uniqueness.
Testing the equation with \(u\) proves the gradient estimate in \eqref{eq:dirichlet-potential-estimates}.
Set \(w=(-\Delta_{\R^N})^{-1}(\mathbf1_D|f|)\). Taking
\(-w_-\) as a test function, we obtain \(\|\nabla w_-\|_2^2=-\int_D|f|w_-\le0\).
Thus \(w\ge0\). For \(h\in C_c^\infty(D)\), \((\pm h-w)_+\) has compact
support in \(D\) and belongs to \(H^1_0(D)\). Approximating \(u\)
in the Dirichlet norm by such \(h\) and using continuity of truncation,
we conclude that \((\pm u-w)_+\in D^{1,2}_0(D)\), with no boundary regularity
assumption on \(D\). Hence
\[
 \int_D|\nabla(\pm u-w)_{+}|^2
 =\int_D(\pm f-|f|)(\pm u-w)_{+}\le0,\qquad |u|\le w .
\]
The Newton potential of the zero extension of \(|f|\) represents
\(w\) by approximation in \(L^{2N/(N+2)}\cap L^2\).
The \(L^s\) estimate in \eqref{eq:dirichlet-potential-estimates}
now follows from the Hardy--Littlewood--Sobolev inequality.

For \(D=P_3\) or \(Q_3\), inversion preserves \(D\setminus\{0\}\).
If \(f\in L^2(D)\) satisfies \eqref{eq:kelvin-consistency}, then
\begin{equation}\label{eq:kelvin-source-integrability}
\begin{aligned}
 f(J(y))=&\; |y|^{N+2}f(y),\\
 \int_D|f|^{\fr{2N}{N+2}}
 =&\; \int_{D\cap B_1(0)}
 \left(|f(y)|^{\fr{2N}{N+2}}+|y|^{-2N}|f(J(y))|^{\fr{2N}{N+2}}\right)dy\\
 =&\; 2\int_{D\cap B_1(0)}|f|^{\fr{2N}{N+2}}
 \le 2|B_1(0)|^{\fr2{N+2}}\|f\|_{L^2(D)}^{\fr{2N}{N+2}} .
\end{aligned}
\end{equation}
By \eqref{eq:kelvin-dirichlet}, \(T_3\) maps smooth tests
supported in \(D\setminus\{0\}\) isometrically onto the same class.
By density and \eqref{eq:kelvin-cutoff},
\(T_3u\in D_0^{1,2}(D)\), with
\(-\Delta T_3u=|y|^{-4}T_3f=f\) away from the origin.
By \eqref{eq:kelvin-cutoff}, the equation holds across the origin
in \(P_3\). Uniqueness implies \(T_3u=u\). Since \(f\) is
\(G_1\)-invariant, the same argument shows that \(Tu=u\) for every \(T\in G_1\).
Uniqueness for symmetric tests follows by testing the difference of
two symmetric solutions against itself.
\end{proof}

\begin{Rem}
The weight in \eqref{eq:kelvin-consistency} is essential on \(P_3\).
An \(L^2\) source satisfying \(T_3f=f\) alone need not define a bounded
functional on the symmetric energy space equipped with the Dirichlet norm.
Extend \(f(y)=\mathbf1_{\{|y|>2\}}|y|^{-(N+1)/2}\), \(|y|\ge1\),
by \(T_3f=f\). Then \(f(y)=|y|^{(5-N)/2}\) for \(|y|<1/2\) and
\[
 \int_{P_3}|f|^2\le |S^{N-1}|
 \left(\int_0^{1/2}r^4\,dr+\int_2^\infty r^{-2}\,dr\right)=\fr{81}{160}|S^{N-1}|<\infty .
\]
For radial \(0\le\eta\in C_c^\infty(\{1<|y|<2\})\), \(\eta\not\equiv0\),
take \(\psi=R^{(2-N)/2}\eta(y/R)\). For large \(R\),
\(\psi+T_3\psi\in X_1\), but
\[
 \|\nabla(\psi+T_3\psi)\|_{L^2}\le2\|\nabla\eta\|_{L^2},\qquad
 \int_{P_3}f(\psi+T_3\psi)\ge R^{1/2}\int_{\R^N}|y|^{-\fr{N+1}2}\eta(y)\,dy
 \to\infty .
\]
\end{Rem}

We apply Lemma~\ref{lem:dirichlet-source} to the potentials in
the two linearized equations.
For \(\phi\in X_1\), \(\psi\in X_2\), define
\[
 K_1\phi=  (-\Delta_{P_3})^{-1}\bigl((2^*-1)U_{1,0}^{2^*-2}\phi\bigr),\qquad
 K_2\psi=  (-\Delta_{Q_3})^{-1}\bigl((2^*-1)v_*^{2^*-2}\psi\bigr).
\]

	\begin{Lem}\label{lem2.3}
The operators \(K_1,K_2\) have the following properties.
\makeatletter\@beginparpenalty=10000\relax\makeatother
\begin{enumerate}
\item Each \(K_i\) extends to a compact operator on the corresponding
Dirichlet energy space. For $i=1,2$, the operator $K_i:X_i\to X_i$ is bounded, compact, and symmetric with respect to the Dirichlet form, that is, $\langle K_i\phi,\psi\rangle=\langle\phi,K_i\psi\rangle$ for all $\phi,\psi\in X_i$.

 \item On the full Dirichlet energy spaces the
operators \(K_i\) commute with \(G\), and hence preserve \(X_i\).
The operator \(K_{1,\varepsilon}\phi=(-\Delta_{P_3})^{-1}
\big((2^*-1)U_{\varepsilon,x^1}^{2^*-2}\phi\big)\)
commutes with \(G_2\).
 \item \(\ker(L_1|_{X_1})=\ker(I-K_1)\) on \(X_1\).
 On the \(G_2\)-invariant Dirichlet subspace
 of \(D_0^{1,2}(P_3)\) we have
 \(\ker L_{1,\varepsilon}=\ker(I-K_{1,\varepsilon})\).
	\end{enumerate}
\end{Lem}

	\begin{proof}
	Set
	\[
	V_1:=(2^*-1)U_{1,0}^{2^*-2},
	\qquad
	V_2:=(2^*-1)v_*^{2^*-2}.
	\]
For fixed \(k,\varepsilon\), \(V_i\in L^{N/2}\cap L^N\cap L^\infty\).
For each Dirichlet field \(\phi\), by \eqref{eq:dirichlet-potential-estimates}, H\"older's inequality and \eqref{So},
\[
\begin{aligned}
 \|\nabla K_i\phi\|_{L^2}+\|K_i\phi\|_{L^{s}}
 \le&\; C\big(\|V_i\phi\|_{L^{2N/(N+2)}}+\|V_i\phi\|_{L^2}\big)\\
 \le&\; C(\|V_i\|_{L^{N/2}}+\|V_i\|_{L^N})\|\phi\|_{L^{2^*}}
 \le C_{k,\varepsilon}\|\nabla\phi\|_{L^2}.
\end{aligned}
\]

To prove compactness, suppose the zero extensions satisfy
\(\phi_n\rightharpoonup0\) in \(D^{1,2}(\R^N)\).
By H\"older's inequality and \eqref{So},
\[
\begin{aligned}
 & \|V_i\phi_n\|_{L^{\fr{2N}{N+2}}}+\|V_i\phi_n\|_{L^2}\\
 \le&\; C(1+R)\|V_i\|_{L^\infty}\|\phi_n\|_{L^2(B_R)}
 +C\big(\|V_i\|_{L^{N/2}(B_R^c)}+\|V_i\|_{L^N(B_R^c)}\big)
         \|\nabla\phi_n\|_{L^2}.
\end{aligned}
\]
By local Rellich compactness, \(\|\phi_n\|_{L^2(B_R)}\to0\) for fixed \(R\).
Letting \(n\to\infty\) and then \(R\to\infty\), we conclude that
\(\|V_i\phi_n\|_{L^{2N/(N+2)}}+\|V_i\phi_n\|_{L^2}\to0\).
By \eqref{eq:dirichlet-potential-estimates}, \(K_i\phi_n\to0\)
in both the Dirichlet norm and \(L^s\).

Symmetry with respect to the Dirichlet inner product follows
from the weak equation. For \(D=P_3\) if \(i=1\) and \(D=Q_3\) if \(i=2\),
\[
 \langle K_i\phi,\psi\rangle=\int_{D} V_i\phi\psi
 =\langle\phi,K_i\psi\rangle.
\]

To check commutation with \(G\), first take \(T\in G_1\).
Both the domain and the potential are invariant, so
\(-\Delta TK_i\phi=V_i T\phi=-\Delta K_iT\phi\).

By \eqref{eq:Kelvin-bubble-family}, \(V_i(J(y))=|y|^4V_i(y)\).
Applying \eqref{eq:kelvin-dirichlet} away from the origin and
then \eqref{eq:kelvin-cutoff} for \(P_3\), we obtain
\[
 -\Delta T_3K_i\phi
 =|y|^{-4}T_3(V_i\phi)=V_iT_3\phi
 =-\Delta K_iT_3\phi .
\]
By uniqueness, \(TK_i=K_iT\) for all \(T\in G\).
Applying the \(L^s\) estimate in \eqref{eq:dirichlet-potential-estimates}
to \(V_i\phi\) then shows that \(K_i(X_i)\subset X_i\).
For \(K_{1,\varepsilon}\), commutation with \(G_2\) follows from
\eqref{eq:kelvin-bubble}, \eqref{eq:kelvin-dirichlet} and the fact
that each coordinate reflection in \(G_2\) fixes \(x^1\).

Finally, by the definition of the Dirichlet inverse,
		\[
		\phi\in\ker(L_1|_{X_1})
		\quad\Longleftrightarrow\quad
		-\Delta\phi=V_1\phi
		\quad\Longleftrightarrow\quad
		\phi=K_1\phi.
		\]
The same argument with \(U_{\varepsilon,x^1}\) in place of \(U_{1,0}\) establishes
\(\ker L_{1,\varepsilon}=\ker(I-K_{1,\varepsilon})\)
on the \(G_2\)-invariant subspace of \(D_0^{1,2}(P_3)\).
	\end{proof}

\subsection{The linear problem in \texorpdfstring{$P_3$}{P3}}

\begin{Prop}\label{pro2.1}
Equip the closed subspace
\(H_1=\{u\in D^{1,2}_0(P_3):u\text{ is }G\text{-invariant}\}\)
with the Dirichlet inner product.
For all \(k\ge2\) and sufficiently small \(\sigma>0\)
with \(3\sigma<\sigma_0\), \(L_1:H_1\to H_1^*\) is an isomorphism.
For every
\(G_1\)-invariant \(h_1\in L^2(P_3)\) satisfying
\eqref{eq:kelvin-consistency}, the unique
solution in \(H_1\) belongs to \(X_1\) and satisfies
\[
 L_1\phi=h_1\quad\text{weakly in }P_3,
\]
that is,
	\[
	\int_{P_3}\nabla\phi\cdot\nabla\psi
	-
	(2^*-1)
	\int_{P_3}U_{1,0}^{2^*-2}\phi\psi
	=
	\int_{P_3}h_1\psi
	\qquad
	\forall\psi\in X_1 .
	\]
Moreover, uniformly in \(k,\sigma\),
	\begin{equation}\label{eq:pro2.1-X1-estimate}
		\|\phi\|_{X_1}=\|\nabla\phi\|_{L^2(P_3)}+\|\phi\|_{L^{s}(P_3)}
		\leq
		C\|h_1\|_{L^2(P_3)} .
	\end{equation}
\end{Prop}
\begin{proof}
\textit{Step 1. Symmetric tests and the Dirichlet inverse.}
Set \(V_1=(2^*-1)U_{1,0}^{2^*-2}\) and recall the projection
\(\Pi_G\) from Section~\ref{subsec:sym}.
For \(G_1\)-invariant \(g\in L^2(P_3)\) satisfying \eqref{eq:kelvin-consistency} and \(\psi\in D_0^{1,2}(P_3)\),
\[
 \int_{P_3}g\,T_3\psi
 =\int_{P_3}|y|^{-N-2}g(J(y))\psi(y)\,dy
 =\int_{P_3}g\psi=\int_{P_3}g\,\Pi_G\psi .
\]
Since the origin has zero capacity and \(\|\nabla\Pi_G\psi\|_2\le\|\nabla\psi\|_2\),
averaging smooth tests supported away from the origin proves that \(X_1\) is dense in \(H_1\).
For \(\phi\in H_1\), the action of \(L_1\phi\)
on \(\psi\) and on \(\Pi_G\psi\) agrees by the isometry and
Lemma~\ref{lem2.3}. Thus the symmetric weak equation holds for all
energy tests.
For such \(g\), we combine Lemma~\ref{lem:dirichlet-source} and
\eqref{eq:kelvin-source-integrability} to obtain
\begin{equation}\label{eq:uniform-Dirichlet-X1-P3}
	\|(-\Delta_{P_3})^{-1}g\|_{X_1}\leq C\|g\|_{L^2(P_3)}.
\end{equation}

For \(u\in X_1\), suppose the distribution \(f=L_1u\) on \(P_3\)
belongs to \(L^2(P_3)\). By \eqref{eq:kelvin-dirichlet} and
\eqref{eq:Kelvin-bubble-family},
\[
 |y|^{-4}T_3 f=L_1(T_3u)=f,\qquad
 \|V_1u\|_{L^2}\le\|V_1\|_{L^N(\R^N)}\|u\|_{L^{2^*}}
 \le C\|\nabla u\|_{L^2}.
\]
As \(f\) and \(V_1u\) are \(G_1\)-invariant and both obey
\eqref{eq:kelvin-consistency}, \eqref{eq:uniform-Dirichlet-X1-P3}
applied to \(-\Delta u=f+V_1u\) shows that

\begin{equation}\label{eq:Ls-controlled-by-gradient-P3}
 \|u\|_{L^s(P_3)}\le C\|f+V_1u\|_{L^2(P_3)}
 \le C\big(\|f\|_{L^2(P_3)}+\|\nabla u\|_{L^2(P_3)}\big).
\end{equation}

\smallskip
\noindent\textit{Step 2. The uniform a priori estimate.}
We prove
\begin{equation}\label{eq:uniform-apriori-X1-P3}
	\|u\|_{X_1}
	\leq
	C\|L_1u\|_{L^2(P_3)}
\end{equation}
for every \(u\in X_1\) with \(L_1u\in L^2(P_3)\).

Suppose that \eqref{eq:uniform-apriori-X1-P3} fails.
By \eqref{eq:Ls-controlled-by-gradient-P3},
\(\|u\|_{X_1}\le C(\|\nabla u\|_2+\|L_1u\|_2)\).
Thus we can choose \(\sigma_n\downarrow0\), integers \(k_n\ge2\)
and \(u_n\in X_1(P_3(\sigma_n))\) with the symmetries for \(k_n\) such that
\(\|\nabla u_n\|_2>n\|L_1u_n\|_{L^2(P_3(\sigma_n))}\).
Normalizing in the Dirichlet norm and setting \(f_n=L_1u_n\) on
\(P_3(\sigma_n)\), we obtain
\begin{equation*}
	\|\nabla u_n\|_{L^2(P_3(\sigma_n))}=1,
	\qquad
	\sup_n\|u_n\|_{X_1}<\infty,
	\qquad
	\|f_n\|_{L^2(P_3(\sigma_n))}\to0 .
\end{equation*}

Extend \(u_n\) and \(f_n\) separately by zero, using the weak
equation only on \(P_3(\sigma_n)\). Up to a subsequence,
\[
u_n\rightharpoonup u
\quad\text{in }D^{1,2}(\mathbb R^N),
\qquad
u_n\to u
\quad\text{in }L^2_{\rm loc}(\mathbb R^N).
\]

The first two translation pairings form a vector fixed by rotation
through \(2\pi/k_n\), hence vanish. Reflections eliminate the other
translations, and \(T_3Y_{N+1,1}=-Y_{N+1,1}\).
Indeed, the zero extension of \(u_n\) has these symmetries, and
the Dirichlet product on \(\R^N\) is invariant under simultaneous
transformation of both factors.
By Step~1, \(f_n\) satisfies \eqref{eq:kelvin-consistency}
in \(P_3(\sigma_n)\). The symmetry argument in
Lemma~\ref{lem2.4} and the integrability estimate \eqref{eq:kelvin-source-integrability} together yield
\[
 \langle u_n,Y_{i,1}\rangle=0\quad(1\le i\le N+1),\qquad
 \|f_n\|_{L^{2N/(N+2)}}\le C\|f_n\|_{L^2}=o(1).
\]
For \(\varphi\in C_c^\infty(\R^N)\), let \(\eta=0\) on
\(\Omega_{3\sigma_n}\), \(\eta=1\) off \(\Omega_{4\sigma_n}\)
and \(|\nabla\eta|\le C/\sigma_n\). By \eqref{eq:Omega-Kelvin-nested},
\(\varphi_n=\eta\varphi\) is admissible and
\[
\begin{aligned}
 \|\nabla(\varphi_n-\varphi)\|_{L^2}^2
 \le&\; C(1+\sigma_n^{-2})\sigma_n^{N-1}=o(1),\\
 \left|\int_{P_3(\sigma_n)} f_n\varphi_n\right|
 +\left|\int_{P_3(\sigma_n)} f_nu_n\right|
 \le&\; C\|f_n\|_{L^{2N/(N+2)}}
       (\|\nabla\varphi_n\|_{L^2}+1)=o(1).
\end{aligned}
\]
Applying the compactness argument in the proof of Lemma~\ref{lem2.3}
to the zero extensions on \(\R^N\), we find
\[
 \int_{\R^N}V_1|u_n-u|^2
 \le \|V_1(u_n-u)\|_{L^{2N/(N+2)}}
       \|u_n-u\|_{L^{2^*}}=o(1).
\]
We test the equation on \(P_3(\sigma_n)\) with \(u_n\) and \(\varphi_n\) in turn.
By the strong convergence of \(\varphi_n\) in the Dirichlet norm, we obtain
\[
 1=\int_{\R^N} V_1u_n^2+o(1),\qquad
 \int_{\R^N}\nabla u_n\cdot\nabla\varphi
 =\int_{\R^N}V_1u_n\varphi+o(1).
\]
Passing to the limit yields
\begin{equation}\label{eq:nonzero-limit-P3}
	\int_{\mathbb R^N}V_1u^2=1,\qquad
	-\Delta u-(2^*-1)U_{1,0}^{2^*-2}u=0
	\;\text{in }\mathbb R^N .
\end{equation}
By weak convergence \(\langle u,Y_{i,1}\rangle=0\) for every
\(1\le i\le N+1\). Thus \(u=0\) by \eqref{eq:Y-kernel},
contradicting \eqref{eq:nonzero-limit-P3}. This proves
\eqref{eq:uniform-apriori-X1-P3} uniformly in small \(\sigma\)
and \(k\ge2\).

		In particular, $\ker(L_1|_{X_1})=\set{0}$.

\smallskip
\noindent\textit{Step 3. Invertibility of \(L_1\).}
Let \(S_\sigma=(-\Delta_{P_3})^{-1}\) be the
Dirichlet Riesz inverse on \(H_1^*\).
By Lemma~\ref{lem2.3}, \(K_1=S_\sigma V_1\)
is compact on \(H_1\) and maps \(H_1\) into \(X_1\). Hence
\[
 \ker_{H_1}(I-K_1)=\ker_{X_1}(I-K_1)=\{0\},\qquad
 S_\sigma L_1=I-K_1 .
\]
The Fredholm alternative now implies that \(I-K_1\) is invertible on \(H_1\).
For \(u\in H_1\) let \(w=S_\sigma L_1u=u-K_1u\). Then
\(L_1(K_1u)=V_1 w\), so by \eqref{eq:uniform-apriori-X1-P3},
\[
 \|K_1u\|_{X_1}\le C\|V_1w\|_2
 \le C\|V_1\|_{L^N(\R^N)}\|\nabla w\|_2
 \le C\|L_1u\|_{H_1^*} .
\]
Thus \(\|\nabla u\|_2\le\|\nabla w\|_2+\|\nabla K_1u\|_2
\le C\|L_1u\|_{H_1^*}\) uniformly in \(k,\sigma\).
For \(G_1\)-invariant \(h_1\in L^2(P_3)\) satisfying
\eqref{eq:kelvin-consistency}, \(\phi=S_\sigma h_1+K_1\phi\in X_1\)
by \eqref{eq:uniform-Dirichlet-X1-P3}. Thus \eqref{eq:pro2.1-X1-estimate} follows from
\eqref{eq:uniform-apriori-X1-P3}.
\end{proof}

	\subsection{The linear problem in \texorpdfstring{$Q_3$}{Q3}}
We now impose the two moment conditions on \(Q_3\). By
Lemma~\ref{lem:inversion-geometry}, the \(Q_{3,j}\) are disjoint for
large \(k\). We extend functions in \(H_0^1(Q_3)\) by zero and use
the space \(\mathcal H_1\) of Section~\ref{subsec:sym}.

For the sources in \eqref{eq:Z-def}, define
\[
 X=H_0^1(Q_3)\cap\mathcal H_1,\qquad
 V=\operatorname{span}\set{
 (-\Delta_{Q_3})^{-1}\sum_{j=1}^k T_1^{1-j} Z_{i,\varepsilon}
 \ \big|\ i=1,N+1}.
\]

\begin{Lem}\label{lem:V-invariant}
The space \(V\) is a two-dimensional \(G\)-invariant subspace of
\(X\). For \(\phi\in X\), the two conditions
\(\int_{Q_{1,1}}\phi Z_{i,\varepsilon}=0\), \(i=1,N+1\), are equivalent
to \(\phi\perp V\) in the Dirichlet inner product.
\end{Lem}

\begin{proof}
By \eqref{C1} and \eqref{eq:polygon},
\[
 T_1^{1-j}\mathbf1_{Q_{1,1}}=\mathbf1_{Q_{1,j}},\qquad
 \sum_{j=1}^k T_1^{1-j}Z_{i,\varepsilon}
 =\sum_{j=1}^k T_1^j Z_{i,\varepsilon}
 \quad(i=1,N+1).
\]
Thus the term supported on \(Q_{1,j}\) carries the rotation \(T_1^{1-j}\).
Every reflection \(T_{2,\ell}\) fixes
\(Z_{i,\varepsilon}\) for \(i=1,N+1\). For \(\ell=2\) it conjugates
\(T_1\) to \(T_1^{-1}\), while for \(\ell>2\) it commutes with \(T_1\).
Thus the summed sources and their Dirichlet representatives are
\(G_1\)-invariant.
For \(\phi\in X\), rotational invariance implies
\[
 \Big\langle\phi,(-\Delta_{Q_3})^{-1}
           \sum_{j=1}^kT_1^{1-j}Z_{i,\varepsilon}\Big\rangle
 =k\int_{Q_{1,1}}\phi\,Z_{i,\varepsilon}.
\]
On \(B_{r_1}(x^1)\) only \(j=1\) contributes, and the two weights
have opposite parity in \(y_1-x_1^1\).
Neither vanishes identically there, so the sources are
linearly independent. Since the Dirichlet inverse is injective, \(\dim V=2\).
As \(T_3\) commutes with \(T_1\), \eqref{eq:kelvin-dirichlet} implies
\[
 -\Delta T_3\left((-\Delta_{Q_3})^{-1}
           \sum_{j=1}^k T_1^{1-j}Z_{i,\varepsilon}\right)
 =\sum_{j=1}^k T_1^{1-j}\big(|y|^{-4}T_3Z_{i,\varepsilon}\big).
\]
By \eqref{eq:Z-transform}, Lemma~\ref{lem2.4} and Dirichlet uniqueness,
\(T_3\) acts on the two representatives by the same invertible matrix as
on the two modes. Hence \(T_3(V)=V\).
\end{proof}

   \begin{Prop}\label{prop:Q3-invertibility-corrected}
Assume \eqref{eq:eps-range} and
\eqref{eq:projected-endpoints} with \(k\) sufficiently large.
Let \(h_2\in L^2(Q_3)\) be \(G_1\)-invariant,
and let \(\phi\in X\) solve
   	\begin{equation}\label{eq:Q3-projected}
\left\{\begin{aligned}
 L_2\phi=&\; h_2+
 \displaystyle\sum_{j=1}^k T_1^{1-j}
 \big(c_1Z_{1,\varepsilon}+c_2 Z_{N+1,\varepsilon}\big),\\[2mm]
 \displaystyle\int_{Q_{1,1}}\phi\,Z_{i,\varepsilon}=&\; 0,\quad i=1,N+1.
\end{aligned}\right.
   	\end{equation}
   	Then there exists a constant $C>0$, independent
   	of $k$ and $\varepsilon$, such that
   	\begin{equation}\label{eq:Q3-gradient-component}
   		\|\nabla\phi\|_{L^2(Q_{3,1})}
   		\le
 C\varepsilon k^\alpha\log k\,
   		\|h_2\|_{L^2(Q_{3,1})},
   	\end{equation}
   	and
   	\begin{equation}\label{eq:Q3-Ls-component}
 \|\phi\|_{L^{s}(Q_{3,1})}
 +\varepsilon^{-2}(|c_1|+|c_2|)
 \le C\|h_2\|_{L^2(Q_{3,1})}.
   	\end{equation}
The corresponding global estimates are
   	\begin{equation}\label{eq:Q3-gradient-global}
   		\|\nabla\phi\|_{L^2(Q_3)}
   		\le
 C\varepsilon k^\alpha\log k\,
   		\|h_2\|_{L^2(Q_3)},
   	\end{equation}
   	and
   	\begin{equation}\label{eq:Q3-Ls-global}
 \|\phi\|_{L^{s}(Q_3)}
 \le Ck^{-2/N}\|h_2\|_{L^2(Q_3)}.
   	\end{equation}
   \end{Prop}

\begin{proof}
\textit{Step 1. Rescaling and normalization.}
The first equation in \eqref{eq:Q3-projected} can be tested against
arbitrary functions in \(H^1_0(Q_3)\). Even if it is initially imposed
only on \(X\), averaging each test over \(G_1\) leaves both sides
unchanged by Lemma~\ref{lem:V-invariant} and the symmetry of the data.
By \(G_1\)-symmetry it suffices to work on \(Q_{3,1}\).
With the scaling of Section~\ref{subsec:summation}, set
\[
 \widetilde\phi(x)=\varepsilon^{\frac{N-2}{2}}\phi(\varepsilon x),
 \qquad
 \widetilde h_2(x)=\varepsilon^{\frac{N+2}{2}}h_2(\varepsilon x).
\]
With
   	$r_3/\varepsilon=\frac34 k^\alpha\log k$, the rescaled domain has the form
   	\[
   	\widetilde Q_{3,1}
   	=
   	B_{r_3/\varepsilon}(\widetilde x^1)
   	\cup
   	\varepsilon^{-1}
   	\bigl(B_{r_3}(x^1)\bigr)^*.
   	\]

By \eqref{eq:Z-def} and \eqref{eq:Y-kernel}, for
\(i=1,N+1\),
\[
 \varepsilon^{(N+2)/2} Z_{i,\varepsilon}(\varepsilon x)
 =\varepsilon^{-1}\mathbf1_{\widetilde Q_{1,1}}
 U_{1,\widetilde x^1}^{2^*-2}Y_{i,1}(x-\widetilde x^1).
\]
With \(V_k=(2^*-1)\widetilde v_*^{2^*-2}\), the rescaled equation becomes
   	\begin{equation}\label{eq:scaled-eq}
 -\Delta\widetilde\phi-V_k\widetilde\phi
 =\widetilde h_2+
 \underbrace{\varepsilon^{-1}
 \mathbf 1_{\widetilde Q_{1,1}}U_{1,\widetilde x^1}^{2^*-2}
 \big(c_1Y_{1,1}+c_2Y_{N+1,1}\big)(x-\widetilde x^1)}_{P_k}.
   	\end{equation}

By \eqref{eq:projected-endpoints}, \(r_3/\varepsilon\to\infty\) and
\(kr_3\le Ck^{1+\alpha-t_1}\log k=o(1)\).
By \eqref{eq:ri}, \eqref{eq:ball-Kelvin-nested} and
\eqref{eq:center-distance},
\[
 B_{r_3/\varepsilon}(\widetilde x^1)\subset\widetilde Q_{3,1}
 \subset B_{2r_3/\varepsilon}(\widetilde x^1),\qquad
 4r_3/\varepsilon<\min_{j\ne1}|\widetilde x^j-\widetilde x^1|.
\]
Unsubscripted norms in the scaled problem are over
\(\widetilde Q_{3,1}\).
On \(\widetilde Q_{3,1}\), \(\widetilde d(x)=|x-\widetilde x^1|\le2r_3/\varepsilon\).
By \eqref{key3r} and the mean value theorem on \([1,2]\),
\begin{equation}\label{eq:scaled-bubble-comparison}
\begin{aligned}
 0\le \fr{\widetilde v_*}{U_{1,\widetilde x^1}}-1
 \le&\; C(k\varepsilon)^{N-2}(1+\widetilde d(x))^{N-2}
 \le C(kr_3)^{N-2}=o(1),\\
 V_k\le&\; C(1+\widetilde d(x))^{-4},\qquad
 \|V_k-(2^*-1)U_{1,\widetilde x^1}^{2^*-2}\|_{L^{N/2}}
 \le C(kr_3)^{N-2}.
\end{aligned}
\end{equation}
For fixed \(k,\varepsilon\), both \((2^*-1)v_*^{2^*-2}\) and \(Z_{i,\varepsilon}\) belong to \(L^\infty(Q_3)\).
Thus \(\Delta\phi\in L^2(Q_3)\) by \eqref{eq:Q3-projected}, and
\(\phi\in L^s(Q_3)\) by \eqref{eq:dirichlet-potential-estimates}.
Since \((N-2)/2-N/s=1\), the norms scale as follows.
\[
 \|\widetilde\phi\|_{L^s}=\varepsilon\|\phi\|_{L^s(Q_{3,1})},
 \qquad
 \|\widetilde h_2\|_{L^2}=\varepsilon\|h_2\|_{L^2(Q_{3,1})}.
\]
We first prove \eqref{eq:Q3-Ls-component} independently of the
gradient estimate. In Step~4 it will imply
\begin{equation}\label{eq:scaled-energy}
 \|\nabla\widetilde\phi\|_{L^2}\le C\fr{r_3}\varepsilon\|\widetilde h_2\|_{L^2}.
\end{equation}
If \eqref{eq:Q3-Ls-component} fails, normalize a sequence with \(k\to\infty\)
and \(\varepsilon\in[k^{-t_2},k^{-t_1}]\) so that
\begin{equation}\label{eq:contradiction}
 \|\widetilde\phi_k\|_{L^s}
 +\varepsilon^{-1}(|c_{1,k}|+|c_{2,k}|)=1,\qquad
 \|\widetilde h_{2,k}\|_{L^2}=o(1).
\end{equation}

\smallskip
\noindent\textit{Step 2. Projection coefficients.}
Choose \(0\le\eta_k\le1\) smooth, equal to one on
\(B_{k^\alpha}(\widetilde x^1)\), supported in
\(B_{2k^\alpha}(\widetilde x^1)\subset\widetilde Q_{3,1}\), with
\(|\nabla\eta_k|\le Ck^{-\alpha}\) and \(|\Delta\eta_k|\le Ck^{-2\alpha}\).
For \(w=\partial_{x_1}U_{1,\widetilde x^1}\) or
\(w=\partial_\mu U_{\mu,\widetilde x^1}|_{\mu=1}\),
put \(r=|x-\widetilde x^1|\). By \eqref{eq:bubble-derivatives}
and \eqref{eq:Y-explicit},
\(|w|+r|\nabla w|\le C(1+r)^{2-N}\) on \(\R^N\).
Since \(N\ge5\), the square of this bound is integrable at infinity.
In polar coordinates centred at \(\widetilde x^1\), we have
\[
\begin{aligned}
 \|\eta_k w\|_{L^2}^2\le\|w\|_{L^2}^2
 \le&\; C\int_0^\infty r^{N-1}(1+r)^{4-2N}\,dr\\
 \le&\; C\left(\int_0^1 r^{N-1}\,dr+\int_1^\infty r^{3-N}\,dr\right)
 =C\left(\fr1N+\fr1{N-4}\right).
\end{aligned}
\]
On the annulus \(k^\alpha\le r\le2k^\alpha\),
\(|w\Delta\eta_k|+2|\nabla w\cdot\nabla\eta_k|\le Ck^{-N\alpha}\).
Both terms vanish elsewhere, so
\[
 \|w\Delta\eta_k+2\nabla w\cdot\nabla\eta_k\|_{L^{\fr{2N}{N+4}}}
 \le Ck^{-N\alpha}|B_{2k^\alpha}|^{\fr{N+4}{2N}}
 \le Ck^{-\alpha(N-4)/2}.
\]
We test \eqref{eq:scaled-eq} with \(\eta_k w\) and integrate by parts.
The identity \(-\Delta w=(2^*-1)U_{1,\widetilde x^1}^{2^*-2}w\)
cancels the single-bubble potential. Since \(1/s+2/N+1/2=1\), we can apply
H\"older's inequality together with
\eqref{eq:scaled-bubble-comparison} and \eqref{eq:contradiction} to obtain
\begin{equation}\label{eq:scaled-projection-first}
\begin{aligned}
 \Big|\int_{\widetilde Q_{3,1}} P_k\eta_k w\Big|
 =&\; \Big|\int_{\widetilde Q_{3,1}}\widetilde\phi_k(-\Delta-V_k)(\eta_k w)
 -\int_{\widetilde Q_{3,1}}\widetilde h_{2,k}\eta_k w\Big|\\
 \le&\; C(kr_3)^{N-2}\|\widetilde\phi_k\|_{L^s}
 +\|\widetilde h_{2,k}\|_{L^2}\|\eta_kw\|_{L^2} +\|\widetilde\phi_k\|_{L^s}
 \|w\Delta\eta_k+2\nabla w\cdot\nabla\eta_k\|_{L^{\fr{2N}{N+4}}}\\
 \le&\; C\big[(kr_3)^{N-2}+k^{-\alpha(N-4)/2}\big]+o(1)=o(1).
\end{aligned}
\end{equation}
The coefficient matrix for
\(\varepsilon^{-1}(c_{1,k},c_{2,k})\)
is the Gram matrix of the two modes with weight
\(\eta_k\mathbf1_{\widetilde Q_{1,1}}U_{1,\widetilde x^1}^{2^*-2}\).
On \(B_{1}(\widetilde x^1)\) the cutoff equals one. By translation and parity, for all real coefficients we have
\begin{equation}\label{eq:scaled-projection-system}
 \int_{B_1} u_*^{2^*-2}
  \big(c_{1,k}Y_{1,1}+c_{2,k}Y_{N+1,1}\big)^2
  \ge c\big(c_{1,k}^2+c_{2,k}^2\big).
\end{equation}
Hence the smallest eigenvalue of the Gram matrix is bounded away from zero, uniformly in \(k\).
Solving the resulting linear system and invoking \eqref{eq:scaled-projection-first}
and \eqref{eq:scaled-projection-system}, we find
\begin{equation}\label{eq:scaled-coefficient-decay}
 \varepsilon^{-1}(|c_{1,k}|+|c_{2,k}|)
 \le C\sum_{i\in\{1,N+1\}}
 \left|\int_{\widetilde Q_{3,1}}P_k\eta_k Y_{i,1}(x-\widetilde x^1)\,dx\right|
 =o(1).
\end{equation}
Since \(u_*(x)^{2^*-2}|Y_{i,1}(x)|\le C(1+|x|)^{-N-2}\) for both modes,
\eqref{eq:scaled-eq} yields \(\|P_k\|_{L^2}=o(1)\).

\smallskip
\noindent\textit{Step 3. Passage to the limit.}
After translation, extend by zero for the \(L^s(\R^N)\) estimate.
For each fixed \(R\), the ball \(B_{2R}(\widetilde x^1)\)
lies in \(\widetilde Q_{3,1}\) for large \(k\).
By \eqref{eq:scaled-eq}, \eqref{eq:scaled-bubble-comparison},
\eqref{eq:contradiction} and \eqref{eq:scaled-coefficient-decay},
\[
 \|\Delta\widetilde\phi_k\|_{L^2(\widetilde Q_{3,1})}
 \le\|V_k\|_{L^{N/2}}\|\widetilde\phi_k\|_{L^s}
    +\|\widetilde h_{2,k}\|_{L^2}+\|P_k\|_{L^2}\le C .
\]
Since \(\|\widetilde\phi_k\|_{L^2(B_{2R}(\widetilde x^1))}
\le CR^2\|\widetilde\phi_k\|_{L^s}\), interior regularity ensures that
\[
 \|\widetilde\phi_k(\cdot+\widetilde x^1)\|_{W^{2,2}(B_R)}
 \le C_R\big(\|\widetilde\phi_k\|_{L^s}+\|\Delta\widetilde\phi_k\|_{L^2}\big)
 \le C_R .
\]
By reflexivity and local Rellich compactness a subsequence converges to \(\psi\)
weakly in \(L^s\) and strongly in \(L^2_{\rm loc}\). By \eqref{eq:scaled-bubble-comparison}, the translated \(V_k\)
converge locally uniformly to \(V_1=(2^*-1)u_*^{2^*-2}\).
Testing \eqref{eq:scaled-eq} on fixed balls and using
\(1/s+3/N=(N+2)/(2N)\), we obtain
\[
 -\Delta\psi=V_1\psi,\qquad
 \|V_1\psi\|_{L^{\fr{2N}{N+2}}}+\|V_1\psi\|_{L^2}
 \le(\|V_1\|_{L^{N/3}}+\|V_1\|_{L^{N/2}})\|\psi\|_{L^s}.
\]
Here \(V_1\le C(1+|x|)^{-4}\), so both
potential norms are finite. The source \(V_1\psi\) has a Newton
potential in \(D^{1,2}\cap L^s\) by \eqref{eq:dirichlet-potential-estimates} on \(\R^N\).
The difference from \(\psi\) is harmonic in \(L^s(\R^N)\), hence zero.
The scaled moments satisfy
\[
 0=\varepsilon\int_{Q_{1,1}}\phi_k Z_{i,\varepsilon}
 =\int_{\widetilde Q_{1,1}-\widetilde x^1}
       \widetilde\phi_k(x+\widetilde x^1)U_{1,0}^{2^*-2}Y_{i,1}\,dx,
 \qquad i=1,N+1.
\]
By \eqref{eq:ri} and \eqref{eq:Qij}, the translated moment domains
contain \(B_{k^\alpha}(0)\). For \(i=1,N+1\), the omitted part of the weight satisfies
\[
 \left\|\mathbf1_{\R^N\setminus B_{k^\alpha}}
 u_*^{2^*-2}Y_{i,1}\right\|_{L^{2N/(N+4)}}
 \le C(k^\alpha)^{(N+4)/2-(N+2)}=Ck^{-\alpha N/2}.
\]
We can thus pass to the limit in both moments by \eqref{eq:contradiction}
and weak \(L^s\) convergence. In particular,
\(\int_{\R^N}\psi u_*^{2^*-2}Y_{i,1}=0\) for both modes.
Since the reflections in the coordinates \(2,\ldots,N\) fix
\(\widetilde x^1\), the limit is even in these coordinates. Hence
\eqref{eq:Y-kernel} leaves only \(Y_{1,1}\) and \(Y_{N+1,1}\).
Their weighted Gram matrix is positive definite by
\eqref{eq:scaled-projection-system}, so
\(\psi=0\). For \(R\ge1\),
\begin{equation*}
 \|V_k\widetilde\phi_k\|_{L^2}
 \le  C\|\widetilde\phi_k\|_{L^2(B_R(\widetilde x^1))}
 +C\Big(\int_R^\infty r^{N-1}(1+r)^{-2N}\,dr\Big)^{2/N}
 \le  o(1)+CR^{-2}.
\end{equation*}
Letting \(k\to\infty\) and then \(R\to\infty\),
we conclude that \(\|V_k\widetilde\phi_k\|_{L^2}\to0\).
The Dirichlet bound \eqref{eq:dirichlet-potential-estimates}, applied on
\(\widetilde Q_{3,1}\) with its domain-independent constant, leads to the contradiction
\[
 1-o(1)=\|\widetilde\phi_k\|_{L^s}
 \le C\big(\|V_k\widetilde\phi_k\|_{L^2}
      +\|\widetilde h_{2,k}\|_{L^2}+\|P_k\|_{L^2}\big)=o(1).
\]

\smallskip
\noindent\textit{Step 4. Component and global estimates.}
We have proved on \(\widetilde Q_{3,1}\) that
\[
 \|\widetilde\phi\|_{L^s}
 +\varepsilon^{-1}(|c_1|+|c_2|)\le C\|\widetilde h_2\|_{L^2}.
\]
By the moments in \eqref{eq:Q3-projected} and the definition of
\(P_k\) in \eqref{eq:scaled-eq}, \(\int_{\widetilde Q_{3,1}} P_k\widetilde\phi=0\).
Testing \eqref{eq:scaled-eq} with \(\widetilde\phi\) and applying
Poincar\'e's inequality to its zero extension on \(B_{2r_3/\varepsilon}(\widetilde x^1)\),
\[
 \|\nabla\widetilde\phi\|_{L^2}^2
 \le  \big(\|V_k\|_{L^{N/2}}\|\widetilde\phi\|_{L^s}
             +\|\widetilde h_2\|_{L^2}\big)\|\widetilde\phi\|_{L^2}
 \le  C\fr{r_3}\varepsilon\|\widetilde h_2\|_{L^2}\|\nabla\widetilde\phi\|_{L^2}.
\]

This proves \eqref{eq:scaled-energy}. Since
\(\|\nabla\phi\|_{L^2(Q_{3,1})}=\|\nabla\widetilde\phi\|_{L^2}\)
and \(\|h_2\|_{L^2(Q_3)}=\sqrt k\|h_2\|_{L^2(Q_{3,1})}\),
we can rescale and sum over the disjoint components to obtain
\[
\begin{aligned}
 \|\nabla\phi\|_{L^2(Q_3)}
 =&\; \sqrt k\|\nabla\widetilde\phi\|_{L^2}
 \le Cr_3\|h_2\|_{L^2(Q_3)},\\
 \|\phi\|_{L^s(Q_3)}
 =&\; k^{1/s}\|\phi\|_{L^s(Q_{3,1})}
 \le Ck^{1/s-1/2}\|h_2\|_{L^2(Q_3)}
 =Ck^{-2/N}\|h_2\|_{L^2(Q_3)} .
\end{aligned}
\]
These are \eqref{eq:Q3-gradient-global} and \eqref{eq:Q3-Ls-global}.
\end{proof}

	\begin{Prop}\label{pro2.2}
Under the parameter assumptions of Proposition~\ref{prop:Q3-invertibility-corrected},
let \(h_2\in L^2(Q_3)\) be \(G_1\)-invariant with
\(T_3h_2=|y|^4h_2\). Then there is a unique triple
	$(\phi,c_1,c_2)\in X_2\times\mathbb R\times\mathbb R$
		satisfying \eqref{eq:Q3-projected}.
		Moreover, \eqref{eq:Q3-gradient-component}--\eqref{eq:Q3-Ls-global}
hold for this solution.

The projection term \(g=L_2\phi-h_2\) is \(G_1\)-invariant
and satisfies \eqref{eq:kelvin-consistency}.
Its coefficients satisfy \eqref{eq:c1c2}, hence \(c_1=0\) if and only if \(c_2=0\).
	\end{Prop}

\begin{proof}
Split \(X=W\oplus V\) with \(W=V^\perp\cap X\) before imposing
Kelvin symmetry. By Lemma~\ref{lem2.3}, \(K_2\) is compact on \(X\)
and preserves \(X\). For \(\phi\in W\),
\((I-K_2)\phi\in V\) implies \eqref{eq:Q3-projected} with \(h_2=0\).
By \eqref{eq:Q3-gradient-component}, \(\phi=0\), which verifies \eqref{cond:ast-B}.
For \(G_1\)-invariant \(h_2\), apply Lemma~\ref{lem:decomposition}
to \(h=(-\Delta_{Q_3})^{-1}h_2\). The linear independence proved in Lemma~\ref{lem:V-invariant}
ensures uniqueness of the triple, and averaging over \(G_1\) permits
arbitrary tests.

By \eqref{eq:kelvin-consistency} and
Lemma~\ref{lem:dirichlet-source}, \(T_3h=h\).
By Lemma~\ref{lem:V-invariant}, the Kelvin isometry preserves \(V\)
and thus \(W\). It follows from \eqref{eq:invariance-B} that \(T_3\phi=\phi\).
By \eqref{eq:Q3-Ls-global}, \(\phi\in X_2\).
For \(g=L_2\phi-h_2\), \eqref{eq:kelvin-dirichlet} and
\eqref{eq:kelvin-bubble} yield
\[
 |y|^{-4}T_3g=L_2(T_3\phi)-|y|^{-4}T_3h_2=L_2\phi-h_2=g .
\]
For the projected source in \eqref{eq:Q3-projected}, this is equivalent
to \eqref{eq:c1c2} by \eqref{eq:Z-transform} and Lemma~\ref{lem2.4}.
\end{proof}

	\section{The inner problems}\label{sec:inner}

Fix \(0<3\sigma<\sigma_0\) with \(\sigma\) sufficiently small.
For each outer pair of Proposition~\ref{prop:outer-solvability},
\eqref{eq:deadcore} implies that \(v=0\) on \(P_3\) and \(u=0\) on \(Q_3\)
once \(k\) is large. Hence the coupling vanishes in both domains.
We construct the two components of the inner solution map \(T\)
separately, starting with the harmonic extensions and trace estimates.

\begin{Lem}[Harmonic extensions]\label{lem:inner-harmonic}
For \(D=P_3\) or \(D=Q_3\), every trace in \(H^{1/2}(\partial D)\)
has a unique harmonic extension in \(D^{1,2}(D)\). It minimizes the
Dirichlet integral among all functions in this space with the prescribed trace.
If the trace is \(G\)-invariant, so is its harmonic extension.
\end{Lem}

\begin{proof}
Both domains have compact Lipschitz boundaries. Indeed, by \eqref{eq:distance-inversion},
on each normal ray from \(M\), the radial coordinate of \(\partial P_3\)
is the larger of the radii determined by \(\varrho=2\sigma\)
and \(\varrho=2\sigma|y|\). The second equation has a unique root because
\(\partial_\varrho(\varrho-2\sigma|y|)\ge1-2\sigma\).
By \eqref{eq:Qij} and \eqref{eq:inverted-ball},
each \(Q_{3,j}\) is a union of two balls of radii comparable to \(r_3\)
whose centres are \(O(r_3^2)\) apart. Its boundary is the maximum of
their radial graphs about \(x^j\).

The trace theorem provides an \(H^1\) extension supported in a bounded collar.
The kernel of the trace on \(D^{1,2}(D)\) is \(D_0^{1,2}(D)\).
For \(Q_3\) this is the bounded-domain trace theorem.
On \(P_3\), consider a function \(h\in D^{1,2}(P_3)\) with zero trace.
For a cutoff at infinity, H\"older's inequality yields
\[
 R^{-2}\!\int_{B_{2R}\setminus B_R}|h|^2
 \le C\|h\|_{L^{2^*}(B_{2R}\setminus B_R)}^2\longrightarrow0 .
\]
This reduces the approximation to the bounded case.
On the affine space obtained by translating
\(D_0^{1,2}(D)\) by the extension, the Dirichlet integral has a unique minimizer \(h\), characterized by
\[
 \int_D\nabla h\cdot\nabla\eta=0
 \qquad\text{for all }\eta\in D_0^{1,2}(D).
\]

Suppose now that the trace is \(G\)-invariant.
Extend \(h\) to \(\R^N\) by matching its trace from the other side
of \(\partial D\) with an \(H^1\) extension supported in a bounded collar.
The resulting function belongs to \(D^{1,2}(\R^N)\), as does its Kelvin
transform by Lemma~\ref{lem:kelvin-covariance}. Since \(J\) preserves
\(D\setminus\{0\}\) and its boundary away from the origin,
\[
 -\Delta(T_3h)=|y|^{-4}T_3(-\Delta h)=0\quad\text{in }D\setminus\{0\},
 \qquad T_3h=h\quad\text{on }\partial D .
\]
The cutoff estimate \eqref{eq:kelvin-cutoff} extends
the weak equation across the origin in \(P_3\).
Uniqueness implies \(T_3h=h\) in \(D\) and, similarly, \(G_1\)-invariance.
\end{proof}

\begin{Lem}[Uniform trace estimate]\label{lem:inner-trace}
Let \((D,R)=(P_3,\sigma)\) or \((Q_3,r_3)\). Then
\[
 |B_r(x)\cap\partial D|\le Cr^{N-1}\quad (x\in\partial D,\ r>0),\qquad
 |\partial P_3|\le C\sigma^{N-2},\quad
 |\partial Q_3|\le Ckr_3^{N-1}.
\]
Fix \(0<c<1\). Suppose that \(h\) is of class \(C^1\) in the collar
\(\{y:\operatorname{dist}(y,\partial D)<cR\}\), with \(h\) and \(\nabla h\) bounded.
Then, with \(C\) independent of \(\sigma,k,\varepsilon\),
\begin{equation}\label{H12}
\begin{aligned}
 \sup_{x\in\partial D}\int_{\partial D}
 \fr{\min\{1,|x-y|^2/R^2\}}{|x-y|^N}\,dS_y
 \le&\; \fr C R,\\
 \|h\|_{H^{1/2}(\partial D)}
 \le&\; C\left(\fr{|\partial D|}{R}\right)^{1/2}
       \sup_{\operatorname{dist}(y,\partial D)<cR}
                (|h(y)|+R|\nabla h(y)|).
\end{aligned}
\end{equation}
\end{Lem}

\begin{proof}
The graphs in the proof of Lemma~\ref{lem:inner-harmonic}
have uniformly bounded Lipschitz constants after dilation by \(1/R\).
For \(Q_3\), distinct components are separated by distances
\(\ge d_k-4r_3\gg r_3\) by \eqref{eq:ball-Kelvin-nested} and \eqref{eq:dk}.
By the scaled boundary charts, \(|B_r(x)\cap\partial D|\le Cr^{N-1}\)
for \(r\le R\). For \(r>R\), the portion of the circle within
distance \(r+CR\) of \(x\) has length \(O(r)\) and contains
\(O(1+kr)\) vertex directions. Thus
\[
\begin{aligned}
 |B_r(x)\cap\partial P_3|\le&\; C r\sigma^{N-2}
 \le Cr^{N-1},\\
 |B_r(x)\cap\partial Q_3|\le&\; C(1+kr)r_3^{N-1}
 \le C(1+kr_3)r^{N-1}\le Cr^{N-1}.
\end{aligned}
\]
The two total area bounds follow by setting \(r=4\).
For \(r=2^\ell R\), \(\ell\in\mathbb Z\), we use \(|B_r(x)\cap\partial D|\le Cr^{N-1}\) to estimate
\[
 \int_{\partial D\cap\{r/2<|x-y|\le r\}}
 \frac{\min\{1,|x-y|^2/R^2\}}{|x-y|^N}\,dS_y
 \le C\min\{r/R^2,1/r\}=\frac C R\,2^{-|\ell|}.
\]
Summing over \(\ell\) proves the first inequality in \eqref{H12}.
For \(|x-y|<cR\) the entire segment from \(x\) to \(y\) lies in the collar.
The mean value theorem for these pairs and the supremum bound
for the remaining pairs yield, for \(x,y\in\partial D\),
\[
 |h(x)-h(y)|\le C\min\{1,|x-y|/R\}
 \sup_{\operatorname{dist}(z,\partial D)<cR}(|h(z)|+R|\nabla h(z)|).
\]
Using the first inequality in \eqref{H12} and \(R<1\), we obtain
\[
\begin{aligned}
 \|h\|_{H^{1/2}(\partial D)}^2
 =&\; \int_{\partial D}|h|^2\,dS+
 \iint_{\partial D\times\partial D}
 \fr{|h(x)-h(y)|^2}{|x-y|^N}\,dS_x\,dS_y\\
 \le&\; \fr{C|\partial D|}{R}
 \sup_{\operatorname{dist}(z,\partial D)<cR}(|h(z)|+R|\nabla h(z)|)^2.
\end{aligned}
\]
\end{proof}

	\subsection{The inner problem in \texorpdfstring{$P_3$}{P3}}
For \(G\)-invariant \(\psi_0\in H^{1/2}(\partial P_3)\cap L^\infty(\partial P_3)\),
consider
	\begin{equation}\label{in1eq15-P3}
		\left\{\begin{aligned}
			- \Delta (u_* + \psi) =&\; |u_* + \psi|^{2^*- 2}(u_* + \psi) , &&~\text{in}~ P_3,
			\\[3mm]
\psi=&\; \psi_0, &&~\text{on}~ \partial P_3.
		\end{aligned}\right.
	\end{equation}

	By Lemma~\ref{lem:inner-harmonic}, the harmonic extension of $\psi_0$ into $P_3$
is the unique \(\psi_0^*\in D^{1,2}(P_3)\) satisfying
	\begin{equation}\label{psi_0^*}
	\left\{\begin{aligned}
		\Delta \psi_0^* =&\; 0, && \text{in } P_3, \\[3mm]
		\psi_0^* =&\; \psi_0, && \text{on } \partial P_3.
	\end{aligned}\right.
\end{equation}

Writing \(\psi=\psi_0^*+\psi_1\), we reduce \eqref{in1eq15-P3} to
	\begin{equation}\label{eq:inner_tilde_phi}
		\left\{\begin{aligned}
			L_1\psi_1=&\; R_{1}(\psi_0^* + \psi_1)-L_1\psi_0^*, && \text{in } P_3, \\[3mm]
\psi_1 =&\; 0, && \text{on } \partial P_3,
		\end{aligned}\right.
	\end{equation}
where
\[
 R_1(\eta)=|u_*+\eta|^{2^*-2}(u_*+\eta)
       -u_*^{2^*-1}-(2^*-1)u_*^{2^*-2}\eta .
\]

To apply the inverse in Proposition~\ref{pro2.1} to
\eqref{eq:inner_tilde_phi}, we first estimate \(\psi_0^*\) and \(R_1\).

\begin{Lem}\label{lem:psi0*-estimates}
	Let $\psi_0^*$ be the harmonic extension defined by
	\eqref{psi_0^*}. There exists a constant $C>0$, independent of
	$\sigma$, such that
	\begin{align}
		\|\nabla\psi_0^*\|_{L^2(P_3)}
		\le&\;
        C\|\psi_0\|_{H^{1/2}(\partial P_3)}
        +C\sigma^{(N-3)/2}\|\psi_0\|_{L^\infty(\partial P_3)},
		\label{eq:psi0*-grad}\\
		\|\psi_0^*\|_{L^{2^*}(P_3)}
		\le&\;
        C\sigma^{(N-1)/2^*}\|\psi_0\|_{L^\infty(\partial P_3)},
		\label{eq:psi0*-2star}\\
		\|\psi_0^*\|_{L^\infty(P_3)}
		\le&\;
		\|\psi_0\|_{L^\infty(\partial P_3)}.
		\label{eq:psi0*-Linfty}
	\end{align}
	Moreover, for every $r>2^*$, in particular for \(r=s\),
	\begin{equation}\label{eq:psi0*-Lr-sigma}
		\|\psi_0^*\|_{L^r(P_3)}
		\leq
        \|\psi_0\|_{L^\infty(\partial P_3)}^{1-2^*/r}
          \|\psi_0^*\|_{L^{2^*}(P_3)}^{2^*/r}
		\leq
		C\sigma^{\frac{N-1}{r}}
		\|\psi_0\|_{L^\infty(\partial P_3)} .
	\end{equation}
The power \((N-3)/2\) in \eqref{eq:psi0*-grad} is optimal.
\end{Lem}

\begin{proof}

We use the uniform Lipschitz charts at scale \(\sigma\) from the proof of
Lemma~\ref{lem:inner-trace}, which also establishes the area bound \(|\partial P_3|\le C\sigma^{N-2}\).
Under dilation by \(\sigma\), the squared trace
seminorm and the Dirichlet integral scale by \(\sigma^{N-2}\).
The squared boundary \(L^2\) norm scales by \(\sigma^{N-1}\).
Choose a partition of unity with cutoffs \(\chi\) supported in
these charts, bounded overlap and \(|\nabla\chi|\le C/\sigma\).
Only a bounded number of cutoffs are nonzero at either \(x\) or \(y\).
By \eqref{H12}, the following bound holds uniformly in \(x\in\partial P_3\).
\[
 \sum_\chi\int_{\partial P_3}\frac{|\chi(x)-\chi(y)|^2}{|x-y|^N}\,dS_y
 \le C\int_{\partial P_3}\frac{\min\{1,|x-y|^2/\sigma^2\}}{|x-y|^N}\,dS_y
 \le C/\sigma .
\]
Extend each \(\chi\psi_0\) on the rescaled unit chart and localize
the extension in a slightly larger chart, still with bounded overlap.
The trace extension theorem, rescaling and Dirichlet minimality yield
\[
\begin{aligned}
 \|\nabla\psi_0^*\|_{L^2(P_3)}^2
 \le&\; C\iint_{\partial P_3\times\partial P_3}
       \fr{|\psi_0(x)-\psi_0(y)|^2}{|x-y|^N}\,dS_x\,dS_y
       +\fr C\sigma\int_{\partial P_3}|\psi_0|^2\\
 \le&\; C\|\psi_0\|_{H^{1/2}(\partial P_3)}^2
       +C\sigma^{N-3}\|\psi_0\|_{L^\infty(\partial P_3)}^2 .
\end{aligned}
\]
On the unbounded domain \(P_3\), test the harmonic equation with
\(z=(\pm\psi_0^*-\|\psi_0\|_{L^\infty(\partial P_3)})_{+}\).
Since \(z\) has zero trace and \(0\le z\le|\psi_0^*|\in L^{2^*}\),
\(z\in D_0^{1,2}(P_3)\). Thus \(\int_{P_3}|\nabla z|^2=0\),
which proves \eqref{eq:psi0*-Linfty}.

To prove \eqref{eq:psi0*-2star}, define
	\[
	\Phi_\sigma(y)
	=
	\sigma^{N-3}
	\int_M|y-\xi|^{2-N}\,d\mathcal H^1(\xi).
	\]
	For $N\geq5$, $\Phi_\sigma$ is harmonic in
$\mathbb R^N\setminus M$, as the kernel is harmonic away from its pole.
Measuring the angle \(t\) from the nearest point of \(M\), we find for small \(\varrho(y)\) that
\begin{equation}\label{eq:Phi-sigma-local}
 \sigma^{3-N}\Phi_\sigma(y)
 \asymp \int_{-\pi}^{\pi}(\varrho^2+t^2)^{(2-N)/2}\,dt
 = \varrho^{3-N}\int_{-\pi/\varrho}^{\pi/\varrho}(1+t^2)^{(2-N)/2}\,dt
 \asymp \varrho^{3-N}.
\end{equation}

Since \(\varrho\asymp\sigma\) on \(\partial P_3\), we have
\(\Phi_\sigma\ge c\) there. For \(|y|\ge2\), differentiation under the integral shows that
\[
 |\Phi_\sigma(y)|+|y||\nabla\Phi_\sigma(y)|
 \le C\sigma^{N-3}|y|^{2-N},
 \qquad \Phi_\sigma\in D^{1,2}(P_3).
\]
Test the harmonic difference with
\((\pm\psi_0^*-C\|\psi_0\|_{L^\infty(\partial P_3)}\Phi_\sigma)_{+}
 \in D^{1,2}_0(P_3)\) to obtain
	\begin{equation}\label{eq:psi0*-barrier}
		|\psi_0^*(y)|
		\leq
		C\|\psi_0\|_{L^\infty(\partial P_3)}
		\Phi_\sigma(y),
		\qquad y\in P_3 .
	\end{equation}

In normal coordinates about \(M\), \(t=\varrho\) and
\(dy=(1+t\omega_1)t^{N-2}\,dt\,d\omega\,d\theta\) for \(0<t<\sigma_0\).
On \(\{|y|\le2,\ \varrho\ge\sigma_0\}\) we have
\(\Phi_\sigma\le 2\pi\sigma_0^{2-N}\sigma^{N-3}\).
By \eqref{eq:psi0*-barrier}, \eqref{eq:Phi-sigma-local} and the decay at infinity,
\[
 \int_{P_3}|\psi_0^*|^{2^*}
 \le  C\|\psi_0\|_{L^\infty(\partial P_3)}^{2^*}
 \sigma^{2^*(N-3)}
 \left(1+\int_{2\sigma}^{\sigma_0}t^{N-2-2^*(N-3)}\,dt\right)
 \le  C\sigma^{N-1}\|\psi_0\|_{L^\infty(\partial P_3)}^{2^*},
\]
where the last inequality uses \(2^*(N-3)-(N-1)=(N^2-3N-2)/(N-2)>0\).
Interpolating \eqref{eq:psi0*-2star} with \eqref{eq:psi0*-Linfty} proves \eqref{eq:psi0*-Lr-sigma}.

Finally, for \(\psi_0=u_*\), the boundary term in \eqref{eq:psi0*-grad}
has optimal order. By Lipschitz continuity of \(u_*\) and the area bounds
in Lemma~\ref{lem:inner-trace},
\[
 \|\psi_0\|_{H^{1/2}(\partial P_3)}^2
 \le C|\partial P_3|\left(1+\sup_{x\in\partial P_3}
           \int_{\partial P_3}|x-y|^{2-N}\,dS_y\right)
 \le C\sigma^{N-2}.
\]
On almost every normal ray write \(b\) for the boundary radius.
By \eqref{eq:psi0*-barrier}, for a fixed sufficiently large \(C\),
\(\psi_0^*(C\sigma)\le\tfrac12\inf_{\partial P_3}u_*\).
Since \(2\sigma\le b\le2\sigma+C'\sigma^2\), the Cauchy--Schwarz inequality along the ray implies
\[
 0<c\le |\psi_0^*(b)-\psi_0^*(C\sigma)|^2
 \le \int_b^{C\sigma}|\partial_t\psi_0^*|^2t^{N-2}\,dt
     \int_{2\sigma}^{C\sigma} t^{2-N}\,dt .
\]
Integrating over \(M\times S^{N-2}\), we find
\[
 \int_{P_3}|\nabla\psi_0^*|^2
 \ge c\left(\int_{2\sigma}^{C\sigma}t^{2-N}\,dt\right)^{-1}
 =c\,\fr{N-3}{2^{3-N}-C^{3-N}}\sigma^{N-3}.\qedhere
\]
\end{proof}

	\begin{Lem}\label{lem:R1-Lq-estimate}

Let \(\eta=\psi_0^*+\psi_1\), with \(\psi_1\in X_1\).
Uniformly in \(\sigma\),
\[
 \|R_1(\eta)\|_{L^2(P_3)}
 \le C\left(\|\nabla\eta\|_{L^2(P_3)}^{4/(N-2)}
       +\mathbf1_{\{N=5\}}\|\nabla\eta\|_{L^2(P_3)}\right)
       \|\eta\|_{L^s(P_3)} .
\]

	\end{Lem}

	\begin{proof}

In tubular coordinates \((\theta,t,\omega)\), \(t=\varrho\), write
\(t=b(\omega)\) for the boundary graph of \(P_3\).
By \eqref{eq:distance-inversion} and \eqref{eq:Omega-Kelvin-nested},
\[
 b=2\sigma\max\{1,(1+2b\omega_1+b^2)^{1/2}\}\asymp\sigma,\qquad
 (1-2\sigma)|\nabla_\omega b|\le C\sigma b\le C\sigma^2
 \quad\text{a.e.}
\]
Set \(\widetilde\eta=\eta\) on \(P_3\)
and \(\widetilde\eta(\theta,t,\omega)=\eta(\theta,r,\omega)\)
for \(0<t<b\), where \(r=2b-t\).
Since \(t\le r\asymp\sigma\), the chain rule implies
\[
 t^{N-2}|\nabla\widetilde\eta|^2
 \le  C t^{N-2}
   \left[(1+\sigma^4/t^2)|\partial_r\eta|^2
      +|\partial_\theta\eta|^2+t^{-2}|\nabla_\omega\eta|^2\right]
 \le  C r^{N-2}|\nabla\eta(\theta,r,\omega)|^2 .
\]
Also,
\(t^{N-2}|\widetilde\eta|^{2^*}\le r^{N-2}|\eta(\theta,r,\omega)|^{2^*}\).
The traces agree at \(t=b\). To verify the weak derivative across
\(M\), multiply each test function by \(1-\chi(\varrho/\sigma_n)\), using
\(\chi\) from the proof of Lemma~\ref{lem8} and \(\sigma_n\downarrow0\).
Since \(|\Omega_{\sigma_n}|\le C\sigma_n^{N-1}\), the cutoff error satisfies
\[
 \int_{\Omega_{\sigma_n}}|\widetilde\eta|\,|\nabla(\chi(\varrho/\sigma_n))|
 \le C\sigma_n^{-1}|\Omega_{\sigma_n}|^{1/2}\|\widetilde\eta\|_{L^2(\Omega_{\sigma_n})}
 \le C\sigma_n^{(N-3)/2}\|\widetilde\eta\|_{L^2(\Omega_{\sigma_n})}=o(1).
\]
Thus \(\widetilde\eta\in D^{1,2}(\R^N)\). The Sobolev inequality \eqref{So} now yields
\[
 \mathcal S\|\eta\|_{L^{2^*}(P_3)}^2
 \le \int_{\R^N}|\nabla\widetilde\eta|^2
 \le C\int_{P_3}|\nabla\eta|^2 .
\]

For \(N\ge6\), \(4/(N-2)\le1\), so the derivative of
\(t\mapsto |t|^{2^*-2}t\) is \(4/(N-2)\)-H\"older.
For \(N=5\), \(\big||u_*+\eta|^{4/3}-u_*^{4/3}\big|
\le C(u_*^{1/3}|\eta|+|\eta|^{4/3})\).
We integrate along the segment from \(u_*\) to
\(u_*+\eta\) and apply H\"older's inequality on \(P_3\). Consequently,
\[
\begin{aligned}
 \|R_1(\eta)\|_{L^2}
 \le&\; C\||\eta|^{1+4/(N-2)}\|_{L^2}
       +C\|\mathbf1_{\{N=5\}}u_*^{1/3}\eta^2\|_{L^2}\\
 \le&\; C\big(\|\eta\|_{L^{2^*}}^{4/(N-2)}
 +\mathbf1_{\{N=5\}}\|u_*\|_{L^{2^*}}^{1/3}
    \|\eta\|_{L^{2^*}}\big)\|\eta\|_{L^s}.
\end{aligned}
\]
Substituting \(\|\eta\|_{L^{2^*}(P_3)}\le C\|\nabla\eta\|_{L^2(P_3)}\) completes the proof.
	\end{proof}

	\begin{Prop}\label{prop:inner-P3}
Let \(\psi_0\in H^{1/2}(\partial P_3)\cap L^\infty(\partial P_3)\)
be \(G\)-invariant.
Suppose that
\begin{equation}\label{eq:smallness-P3}
 \|\psi_0\|_{L^\infty(\partial P_3)}
 +\|\psi_0\|_{H^{1/2}(\partial P_3)}
 \le c
\end{equation}
for a sufficiently small constant \(c>0\) independent of \(\sigma\).
Then \eqref{eq:inner_tilde_phi} has a unique small
\(G\)-invariant solution \(\psi_1\in X_1\) satisfying
		\begin{equation}\label{eq:psi1-estimate}
 \|\psi_1\|_{X_1}\le C\big(\|\psi_0\|_{L^\infty(\partial P_3)}+\|\psi_0\|_{H^{1/2}(\partial P_3)}\big) .
		\end{equation}
		The constant $C>0$ is independent of $\sigma$.
	\end{Prop}

	\begin{proof}
For \(\psi_1\in X_1\), Lemmas~\ref{lem:psi0*-estimates}
and~\ref{lem:R1-Lq-estimate} ensure that \(R_1(\psi_0^*+\psi_1)\in L^2(P_3)\).
Since \(\psi_0^*\) is harmonic and \(1/2=2/N+1/s\), H\"older's inequality implies
\[
 \|L_1\psi_0^*\|_{L^2(P_3)}
 \le (2^*-1)\|u_*^{2^*-2}\|_{L^{N/2}(P_3)}\|\psi_0^*\|_{L^s(P_3)}.
\]
Both source terms are \(G_1\)-invariant and satisfy
\eqref{eq:kelvin-consistency} by critical homogeneity.
Thus Proposition~\ref{pro2.1} identifies solutions of
\eqref{eq:inner_tilde_phi} in \(X_1\) with fixed points of
\[
 \psi_1\longmapsto L_1^{-1}\big[R_1(\psi_0^*+\psi_1)-L_1\psi_0^*\big].
\]
Choose a small radius \(\rho>0\) independent of \(\sigma\)
and take \(c\le\rho\) in \eqref{eq:smallness-P3}. By Lemma~\ref{lem:psi0*-estimates},
\begin{equation}\label{eq:step1-prep}
 \|\nabla\psi_0^*\|_{L^2(P_3)}
 +\|\psi_0^*\|_{L^{2^*}(P_3)}
 +\|\psi_0^*\|_{L^{s}(P_3)}
 \leq  C\big(\|\psi_0\|_{L^\infty(\partial P_3)}+\|\psi_0\|_{H^{1/2}(\partial P_3)}\big)\le C\rho.
\end{equation}
For \(\|\psi_1\|_{X_1},\|\bar\psi_1\|_{X_1}\le\rho\), set
\(\eta_1=\psi_0^*+\psi_1\) and \(\eta_2=\psi_0^*+\bar\psi_1\).
By \eqref{eq:step1-prep} and \eqref{So} for the zero extension of \(\psi_1\),
\begin{equation}\label{eq:eta-bounds}
 \|\nabla\eta_{1}\|_{L^2(P_3)}
 +\|\eta_{1}\|_{L^{2^*}(P_3)}
 +\|\eta_{1}\|_{L^{s}(P_3)}
 \leq C\rho.
\end{equation}
With \(\psi_1\) replaced by \(\bar\psi_1\), \eqref{eq:eta-bounds} holds for \(\eta_2\) as well.
More generally, let both fields satisfy \eqref{eq:eta-bounds},
allowing different traces. We integrate the derivative along the segment
joining the fields and apply the pointwise bounds in the proof of
Lemma~\ref{lem:R1-Lq-estimate} to obtain
\[
\begin{aligned}
 |R_1(\eta_1)-R_1(\eta_2)|
 \le&\; C|\eta_1-\eta_2|\sum_{i=1}^2
 \big(|\eta_i|^{4/(N-2)}+\mathbf1_{\{N=5\}}u_*^{1/3}|\eta_i|\big).
\end{aligned}
\]
H\"older's inequality and \eqref{eq:eta-bounds} yield
\begin{equation}\label{eq:inner-p3-nonlinear-difference}
\begin{aligned}
 \|R_1(\eta_1)-R_1(\eta_2)\|_{L^2}
 \le&\; C\sum_{i=1}^2\left(\|\eta_i\|_{L^{2^*}}^{4/(N-2)}
       +\mathbf1_{\{N=5\}}\|\eta_i\|_{L^{2^*}}\right)\|\eta_1-\eta_2\|_{L^s}\\
 \le&\; C\big(\rho^{4/(N-2)}+\rho\big)
         \|\eta_1-\eta_2\|_{L^s}.
\end{aligned}
\end{equation}
By \eqref{eq:pro2.1-X1-estimate} and \eqref{eq:inner-p3-nonlinear-difference}, we may choose \(\rho\)
so small that
\[
\begin{aligned}
 \|L_1^{-1}[R_1(\eta_1)-R_1(\eta_2)]\|_{X_1}
 \le&\; C(\rho^{4/(N-2)}+\rho)\|\eta_1-\eta_2\|_{L^s}
 \le\tfrac12\|\psi_1-\bar\psi_1\|_{X_1}.
\end{aligned}
\]
At \(\psi_1=0\), apply \eqref{eq:pro2.1-X1-estimate},
Lemma~\ref{lem:R1-Lq-estimate} and \eqref{eq:step1-prep} to obtain
\[
\begin{aligned}
 \|L_1^{-1}[R_1(\psi_0^*)-L_1\psi_0^*]\|_{X_1}
 \le&\; C(1+\rho^{4/(N-2)}+\rho)\|\psi_0^*\|_{L^s(P_3)}\\
 \le&\; C\big(\|\psi_0\|_{L^\infty(\partial P_3)}+\|\psi_0\|_{H^{1/2}(\partial P_3)}\big)\le\rho/2,
\end{aligned}
\]
after reducing \(c\) if necessary. Thus the map is a contraction
of the closed ball of radius \(\rho\) in \(X_1\) into itself. Its unique
fixed point satisfies
\[
 \|\psi_1\|_{X_1}
 \le \tfrac12\|\psi_1\|_{X_1}
 +\|L_1^{-1}[R_1(\psi_0^*)-L_1\psi_0^*]\|_{X_1},
\]
which implies \eqref{eq:psi1-estimate} upon absorption.
\end{proof}

For the matching argument in Appendix~\ref{sec15}, we extend
the solution constructed in Proposition~\ref{prop:inner-P3} to \(\R^N\)
by retaining the prescribed exterior data.

\begin{Def}\label{the Inner Operator}
Let \(\mathcal D_{1,\varepsilon}\) consist of the functions
\(\psi_0\in H\cap L^\infty(P_3^c)\) whose traces on \(\partial P_3\)
satisfy \eqref{eq:smallness-P3}. For \(\psi_0\in\mathcal D_{1,\varepsilon}\),
let \(\psi=\psi_0^*+\psi_1\) solve \eqref{in1eq15-P3} as in
Proposition~\ref{prop:inner-P3}. Define the first component of \(T\) by
\[
 (T(\psi_0,\phi_0))_1(y):=
 \begin{cases}
 \psi(y),&y\in P_3,\\
 \psi_0(y),&y\in P_3^c.
 \end{cases}
\]
\end{Def}

The two pieces have the same trace on \(\partial P_3\) and are
\(G\)-invariant. Hence the extension belongs to \(H\) and depends
only on \(\psi_0|_{P_3^c}\).

\begin{Lem}
The solution \(\psi=\psi_0^*+\psi_1\) from
Proposition~\ref{prop:inner-P3} satisfies
\begin{equation}\label{eq:cor-psi-Ls}
 \|\nabla\psi\|_{L^2(P_3)}+\|\psi\|_{L^{s}(P_3)}
 \le C\big(\|\psi_0\|_{L^\infty(\partial P_3)}+\|\psi_0\|_{H^{1/2}(\partial P_3)}\big).
		\end{equation}
	\end{Lem}

\begin{proof}
Apply the triangle inequality to \(\psi=\psi_0^*+\psi_1\)
and use \eqref{eq:step1-prep} and \eqref{eq:psi1-estimate}.
\end{proof}

To estimate the trace of \(\psi\) on \(\partial P_1\) in terms of
its \(L^s\) norm, we use the two collars
\[
 \mathcal A_{\partial P_1}
 =  \{y:\operatorname{dist}(y,\partial P_1)<\sigma_0/16\},\qquad
 \bar{\mathcal A}
 =  \{y:\operatorname{dist}(y,\partial P_1)<\sigma_0/8\}.
\]

\begin{Lem}
For the solution \(\psi\) of Proposition~\ref{prop:inner-P3},
there is a constant \(C>0\), independent of \(\sigma\), such that
		\begin{equation}\label{eq:psi-Linfty-BK}
			\|\psi\|_{L^\infty(\mathcal{A}_{\partial P_1})}
			\leq C\left(1 + \|\psi\|_{L^{s}(\bar{\mathcal{A}})}^{\frac{4}{N-2}}\right)
			\|\psi\|_{L^{s}(\bar{\mathcal{A}})}.
		\end{equation}
	\end{Lem}

\begin{proof}

For the fixed collar, \(\inf_{\bar{\mathcal A}}\varrho\ge7\sigma_0/8>
2\sigma+C\sigma^2\) by \(3\sigma<\sigma_0\) and small \(\sigma_0\).
Hence \(\mathcal A_{\partial P_1}\Subset\bar{\mathcal A}\Subset P_3\)
by \eqref{eq:Omega-Kelvin-nested}.

By \eqref{in1eq15-P3}, \(-\Delta u_*=u_*^{2^*-1}\) and Kato's inequality,
\[
 -\Delta|\psi|\le|\Delta\psi|
 \le C(u_*^{2^*-2}+|\psi|^{2^*-2})|\psi|
 \le\underbrace{C(1+|\psi|^{\frac4{N-2}})}_{V(y)}|\psi|.
\]
For \(r=s(N-2)/4>N/2\), \eqref{eq:cor-psi-Ls} implies
\(\|V\|_{L^r(\bar{\mathcal A})}\le C(1+\|\psi\|_{L^s(P_3)}^{4/(N-2)})\le C\).
We next derive a local bound by iteration.
For \(0\le w\in L^{2^*}(B_{2R})\), \(0\le V\in L^r(B_{2R})\) and \(r>N/2\),
\begin{equation}\label{eq:local-potential-bound}
 -\Delta w\le Vw\ \text{ in distributions}
 \quad\Longrightarrow\quad
 \|w\|_{L^\infty(B_R)}\le C\|w\|_{L^{2^*}(B_{2R})},
\end{equation}
with \(C\) depending only on \(N,r,R\) and an upper bound for \(\|V\|_{L^r(B_{2R})}\).
Let \(R<\rho\le2R\) and \(w\in L^q(B_\rho)\), \(2^*\le q<\infty\). Then
\[
 \fr1q+\fr1r\le\fr{N-2}{2N}+\fr1r<\fr12+\fr1N<1,\qquad
 \|Vw\|_{L^{(1/q+1/r)^{-1}}(B_\rho)}\le\|V\|_{L^r(B_{2R})}\|w\|_{L^q(B_\rho)}.
\]
Since \(Vw\in L^1(B_\rho)\) and
\(|\,\cdot\,|^{2-N}\in L^1(B_{4R})\), the Newton potential of
\(Vw\mathbf1_{B_\rho}\) is locally integrable. Subtracting it from
\(w\) leaves a subharmonic function in \(B_\rho\).
By the mean value inequality, for a.e.\ \(x\in B_{(\rho+R)/2}\),
\[
 w(x)-\fr1{(N-2)|S^{N-1}|}\int_{B_\rho}\fr{V(y)w(y)}{|x-y|^{N-2}}\,dy
 \le  \fr{\int_{B_{(\rho-R)/2}(x)} w}{|B_{(\rho-R)/2}|}
 \le  C(\rho-R)^{-N/q}\|w\|_{L^q(B_\rho)} .
\]
With \(1/p=(1/q-1/N+1/(2r))_+\),
\[
 1\ge1+\fr1p-\fr1q-\fr1r
 \ge1-\fr1N-\fr1{2r}>\fr{N-2}N,\qquad
 \int_0^{4R}t^{N-1-\fr{N-2}{1+1/p-1/q-1/r}}\,dt<\infty .
\]
Extend \(Vw\) by zero off \(B_\rho\). By Young's inequality on \(\R^N\)
and H\"older's inequality,
\[
\begin{aligned}
 \|w\|_{L^p(B_{(\rho+R)/2})}
 \le&\; C |B_{2R}|^{1/p}(\rho-R)^{-N/q}\|w\|_{L^q(B_\rho)}\\
 &\quad+C\big\||x|^{2-N}\big\|_{L^{(1+1/p-1/q-1/r)^{-1}}(B_{4R})}
       \|Vw\|_{L^{(1/q+1/r)^{-1}}(B_\rho)}\\
 \le&\; C\big((\rho-R)^{-N/q}+\|V\|_{L^r(B_{2R})}\big)\|w\|_{L^q(B_\rho)} .
\end{aligned}
\]
For \(p=\infty\) the two convolution exponents are conjugate.
After \(j\) iterations of \((q,\rho)\mapsto(p,(\rho+R)/2)\) starting from \((2^*,2R)\),
\[
 \rho=R+2^{-j}R,\qquad
 \fr1q=\left(\fr1{2^*}-j\left(\fr1N-\fr1{2r}\right)\right)_+=0
 \quad\text{at the first }j\ge\fr1{2^*}\left(\fr1N-\fr1{2r}\right)^{-1}.
\]
This proves \eqref{eq:local-potential-bound}.
Take \(w=|\psi|\), \(R=\sigma_0/32\). For \(x\in\overline{\mathcal A_{\partial P_1}}\),
\(B_{2R}(x)\subset\bar{\mathcal A}\). Applying H\"older's inequality with \(1/2^*-1/s=1/N\), we obtain
\[
 \|\psi\|_{L^\infty(B_R(x))}
 \le C\|\psi\|_{L^{2^*}(B_{2R}(x))}
 \le C|B_{2R}|^{1/N}\|\psi\|_{L^s(\bar{\mathcal A})}.
\]
Covering the closed collar by finitely many such balls proves
\eqref{eq:psi-Linfty-BK}.
\end{proof}

\begin{Lem}\label{lem:P3-difference}
Let \(\psi,\bar\psi\) solve \eqref{in1eq15-P3} as in
Proposition~\ref{prop:inner-P3} with data \(\psi_0,\bar\psi_0\),
respectively. Then, with \(C\) independent of \(\sigma\),
		\begin{equation}\label{eq:grad-diff-psi}
			\|\nabla(\psi-\bar{\psi})\|_{L^2(P_3)}
			\leq
			C\|\psi_0-\bar{\psi}_0\|_{H^{1/2}(\partial P_3)}
			+
			C\sigma^{\fr{(N-1)(N-4)}{2N}}
			\|\psi_0-\bar{\psi}_0\|_{L^\infty(\partial P_3)},
		\end{equation}
		and
		\begin{equation}\label{eq:Lq-diff-psi}
			\|\psi-\bar{\psi}\|_{L^{s}(P_3)}
			\leq
			C\sigma^{\fr{(N-1)(N-4)}{2N}}
\|\psi_0-\bar{\psi}_0\|_{L^\infty(\partial P_3)}.
  \end{equation}
	\end{Lem}

	\begin{proof}
Write \(\psi-\bar\psi=(\psi_0^*-\bar\psi_0^*)+(\psi_1-\bar\psi_1)\).
For the harmonic difference, \eqref{eq:psi0*-grad} and \eqref{eq:psi0*-Lr-sigma} with \(r=s\) imply
\begin{equation}\label{eq:psi*-diff}
 \|\nabla(\psi_{0}^*-\bar\psi_0^*)\|_{L^2(P_3)}
 \le C\|\psi_0-\bar\psi_0\|_{H^{1/2}(\partial P_3)}
 +C\sigma^{(N-3)/2}\|\psi_0-\bar\psi_0\|_{L^\infty(\partial P_3)}
\end{equation}

and
		\begin{equation}\label{eq:psi*-Lq-diff}
			\|\psi_{0}^{*}-\bar\psi_{0}^*\|_{L^{s}(P_3)}
			\leq
			C\sigma^{\fr{(N-1)(N-4)}{2N}}
			\|\psi_0-\bar{\psi}_0\|_{L^\infty(\partial P_3)} .
		\end{equation}

Subtract the two equations in \eqref{eq:inner_tilde_phi}. Since
\(\psi_{0}^*-\bar\psi_{0}^*\) is harmonic,
\eqref{eq:pro2.1-X1-estimate} and \eqref{eq:inner-p3-nonlinear-difference}
imply, for sufficiently small traces,
\[
\begin{aligned}
 \|\psi_1-\bar\psi_1\|_{X_1}
 \le&\; C\|R_1(\psi)-R_1(\bar\psi)\|_{L^2(P_3)}
 +C\|u_*^{2^*-2}\|_{L^{N/2}(P_3)}\|\psi_{0}^*-\bar\psi_{0}^*\|_{L^s(P_3)}\\
 \le&\; C\|\psi_{0}^{*}-\bar\psi_{0}^*\|_{L^s(P_3)}
                  +\tfrac12\|\psi-\bar\psi\|_{L^s(P_3)}\\
 \le&\; (C+\tfrac12)\|\psi_{0}^{*}-\bar\psi_{0}^*\|_{L^s(P_3)}
                  +\tfrac12\|\psi_1-\bar\psi_1\|_{X_1}.
\end{aligned}
\]
Moving \(\tfrac12\|\psi_1-\bar\psi_1\|_{X_1}\) to the left and applying
\eqref{eq:psi*-Lq-diff}, we find
		\begin{equation}\label{eq:psi1-diff}
			\|\psi_1-\bar{\psi}_1\|_{X_1}
			\leq
			C\sigma^{\fr{(N-1)(N-4)}{2N}}
			\|\psi_0-\bar{\psi}_0\|_{L^\infty(\partial P_3)} .
		\end{equation}

Since \((N-3)/2-(N-1)(N-4)/(2N)=(N-2)/N>0\), adding \eqref{eq:psi1-diff}
to \eqref{eq:psi*-diff} and \eqref{eq:psi*-Lq-diff} proves
\eqref{eq:grad-diff-psi} and \eqref{eq:Lq-diff-psi}.
\end{proof}

	\begin{Lem}
For the solutions in Lemma~\ref{lem:P3-difference}, there exists
\(C=C(N,\sigma_0)>0\) such that
		\begin{align}
 \|\psi-\bar\psi\|_{L^\infty(\mathcal A_{\partial P_1})}
 \le&\; C\left(1+\|\psi\|_{L^s(\bar{\mathcal A})}^{\fr4{N-2}}
 +\|\bar\psi\|_{L^s(\bar{\mathcal A})}^{\fr4{N-2}}\right)
 \|\psi-\bar\psi\|_{L^s(\bar{\mathcal A})},\label{eq:diff-Linfty-P1}\\
 \|\psi-\bar\psi\|_{L^\infty(\mathcal A_{\partial P_1})}
 \le&\; C\sigma^{\fr{(N-1)(N-4)}{2N}}
 \|\psi_0-\bar\psi_0\|_{L^\infty(\partial P_3)}.\label{eq:inner-P3-sup-corrected}
\end{align}
\end{Lem}

	\begin{proof}
We subtract the two equations in \eqref{in1eq15-P3} and integrate the derivative along
the segment with endpoints \(u_*+\bar\psi,u_*+\psi\). Thus
\begin{equation*}
 -\Delta(\psi-\bar\psi)
 =\underbrace{(2^*-1)\int_0^1|u_*+t\psi+(1-t)\bar\psi|^{2^*-2}\,dt}_{a(y)}
 (\psi-\bar\psi)
 \quad\text{in }\bar{\mathcal A}.
\end{equation*}
Kato's inequality and \eqref{eq:cor-psi-Ls} imply
\[
 -\Delta|\psi-\bar\psi|\leq |a(y)|\,|\psi-\bar\psi|,\qquad
 \|a\|_{L^{s(N-2)/4}(\bar{\mathcal A})}\le
 C(1+\|\psi\|_{L^s}^{4/(N-2)}+\|\bar\psi\|_{L^s}^{4/(N-2)})\le C.
\]
Apply \eqref{eq:local-potential-bound} with \(w=|\psi-\bar\psi|\),
\(V=|a|\), \(r=s(N-2)/4>N/2\) and \(R=\sigma_0/32\) on the balls
used to prove \eqref{eq:psi-Linfty-BK}. A finite covering then establishes \eqref{eq:diff-Linfty-P1}.
Substituting \eqref{eq:cor-psi-Ls} and \eqref{eq:Lq-diff-psi}
into \eqref{eq:diff-Linfty-P1} yields
\eqref{eq:inner-P3-sup-corrected}.
\end{proof}

	\subsection{The inner problem in \texorpdfstring{$Q_3$}{Q3}}
For \(G\)-invariant \(\phi_0\in H^{1/2}(\partial Q_3)\cap L^\infty(\partial Q_3)\)
and \(Z_{i,\varepsilon}\) as in \eqref{eq:Z-def},
consider
	\begin{equation}\label{in2eq15-Q3}
		\left\{\begin{aligned}
 -\Delta(v_*+\phi)=&\; |v_*+\phi|^{2^*-2}(v_*+\phi)
 +\sum_{i=1}^k T_1^{1-i}
 \bigl(c_1Z_{1,\varepsilon}+c_2Z_{N+1,\varepsilon}\bigr),\quad\text{in }Q_3,\\[2pt]
 \phi=&\; \phi_0,\quad\text{on }\partial Q_3,\\[2pt]
 \int_{Q_{1,1}} \phi Z_{i,\varepsilon}=&\; 0,\qquad i=1,N+1.
\end{aligned}\right.
	\end{equation}

As in \eqref{psi_0^*}--\eqref{eq:inner_tilde_phi}, we first lift the boundary data.
By Lemma~\ref{lem:inner-harmonic}, there is a unique
\(\phi_0^*\in H^1(Q_3)\) satisfying
	\begin{equation}\label{phi_0^*}
		\left\{\begin{aligned}
			\Delta \phi_0^* =&\; 0, && \text{in } Q_3, \\[3mm]
			\phi_0^* =&\; \phi_0, && \text{on } \partial Q_3.
		\end{aligned}\right.
	\end{equation}

Writing \(\phi=\phi_0^*+\phi_1\), we reduce \eqref{in2eq15-Q3} to
\begin{equation}\label{eq:inner_tilde_phi0}
\left\{\begin{aligned}
 L_2\phi_1=&\; l+R_2(\phi_0^*+\phi_1)-L_2\phi_0^*\\
 &\quad+\sum_{i=1}^k T_1^{1-i}
 \bigl(c_1Z_{1,\varepsilon}+c_2Z_{N+1,\varepsilon}\bigr),\quad\text{in }Q_3,\\[2pt]
 \phi_1=&\; 0,\quad\text{on }\partial Q_3,\\[2pt]
\int_{Q_{1,1}} Z_{i,\varepsilon}(\phi_0^*+\phi_1)=&\; 0,\qquad i=1,N+1,
\end{aligned}\right.
\end{equation}
where
\[
 l:=  v_*^{2^*-1}-\sum_{i=1}^k U_{\varepsilon,x^i}^{2^*-1},\qquad
 R_2(\phi):=  |v_*+\phi|^{2^*-2}(v_*+\phi)-v_*^{2^*-1}
                  -(2^*-1)v_*^{2^*-2}\phi .
\]

The next three lemmas estimate the harmonic extension \(\phi_0^*\),
the interaction term \(l\) and the nonlinear remainder \(R_2\)
in \eqref{eq:inner_tilde_phi0}.
\begin{Lem}
	For the harmonic extension in \eqref{phi_0^*}, uniformly in \(k,\varepsilon\),
\begin{align}
 \|\nabla\phi_0^*\|_{L^2(Q_3)}
 \le&\; C\|\phi_0\|_{H^{1/2}(\partial Q_3)},\label{eq:phi0*-grad}\\
 \|\phi_0^*\|_{L^\infty(Q_3)}
 \le&\; \|\phi_0\|_{L^\infty(\partial Q_3)},\label{eq:phi0*-Linfty}\\
 \|\phi_0^*\|_{L^r(Q_3)}
 \le&\; |Q_3|^{1/r}\|\phi_0\|_{L^\infty(\partial Q_3)}
                 \quad(1\le r<\infty),\label{eq:phi0*-volume-refined}\\
 \|\phi_0^*\|_{L^s(Q_3)}
 \le&\; Ck^{\fr{N-4}{2N}}\big(\varepsilon k^\alpha\log k\big)^{\fr{N-4}2}
 \|\phi_0\|_{L^\infty(\partial Q_3)}.\label{eq:phi0*-critical-refined}
\end{align}
For \(r=2^*\), the \(H^{1/2}\) norm of the trace alone does not
control \(\|\phi_0^*\|_{L^{2^*}(Q_3)}\) uniformly in \(k\).
\end{Lem}

\begin{proof}
Recall from \eqref{eq:ri} that \(r_4=\varepsilon k^\alpha\log k=4r_3/3\).
After rescaling by \(r_4\), the two balls forming \(Q_{3,j}\)
have radii comparable to one and centres \(O(r_4)\) apart by
\eqref{eq:inverted-ball}. On each component we subtract the boundary
mean before extending the trace. Since \(|\partial Q_{3,j}|\asymp r_4^{N-1}\)
and \(\operatorname{diam} Q_{3,j}\le Cr_4\), the variance identity implies
\begin{equation}\label{eq:Q3-trace-mean}
\begin{aligned}
 \inf_{a\in\R}\int_{\partial Q_{3,j}}|\phi_0-a|^2
 =&\; \frac{1}{2|\partial Q_{3,j}|}
 \iint_{\partial Q_{3,j}\times\partial Q_{3,j}}|\phi_0(x)-\phi_0(y)|^2\,dS_x\,dS_y\\
 \le&\; Cr_4\iint_{\partial Q_{3,j}\times\partial Q_{3,j}}
 \frac{|\phi_0(x)-\phi_0(y)|^2}{|x-y|^N}\,dS_x\,dS_y .
\end{aligned}
\end{equation}
The rescaled domains are uniformly Lipschitz by the proof of
Lemma~\ref{lem:inner-harmonic}. On returning to \(Q_{3,j}\), both the Dirichlet
integral and the squared trace seminorm scale by \(r_4^{N-2}\).
The squared boundary \(L^2\) norm scales by \(r_4^{N-1}\), so the
factor \(r_4\) in \eqref{eq:Q3-trace-mean} cancels the factor \(r_4^{-1}\)
in the extension estimate. Restoring the mean
does not change the gradient. By Lemma~\ref{lem:inner-harmonic},
\[
 \int_{Q_3}|\nabla\phi_0^*|^2
 \le C\sum_{j=1}^k\iint_{\partial Q_{3,j}\times\partial Q_{3,j}}
 \fr{|\phi_0(x)-\phi_0(y)|^2}{|x-y|^N}\,dS_x\,dS_y
 \le C\|\phi_0\|_{H^{1/2}(\partial Q_3)}^2 .
\]
This proves \eqref{eq:phi0*-grad}.

The maximum principle establishes \eqref{eq:phi0*-Linfty}, from which
\eqref{eq:phi0*-volume-refined} follows by integration. Since
\(|\det DJ(y)|=|y|^{-2N}\asymp1\) on each defining ball, a change of variables yields
	\begin{equation}\label{eq:phi0*-volume-bound-proof}
		|Q_3|
		\leq Ck\big(\varepsilon k^\alpha\log k\big)^N
		= Ck^{1+\alpha N}(\log k)^N\varepsilon^N.
	\end{equation}

Taking \(r=s\) in \eqref{eq:phi0*-volume-refined} and using
\eqref{eq:phi0*-volume-bound-proof} proves \eqref{eq:phi0*-critical-refined}.
For the counterexample at \(r=2^*\), set
\(\phi_0=u_*\) on \(\partial Q_3\).
By the minimum principle, \(\inf_{Q_3}\phi_0^*\ge c\).
Since \(u_*\) is uniformly Lipschitz, the area bounds in
Lemma~\ref{lem:inner-trace} imply
\(\|\phi_0\|_{H^{1/2}(\partial Q_3)}\le C\sqrt k\,r_4^{(N-1)/2}\).
By \eqref{eq:ri}, \eqref{eq:Qij} and Lemma~\ref{lem:inversion-geometry},
\(kr_4=o(1)\) and \(|Q_3|\ge k|B_{r_3}|\). Hence
\[
 \fr{\|\phi_0^*\|_{L^{2^*}(Q_3)}}{\|\phi_0\|_{H^{1/2}(\partial Q_3)}}
 \ge c\,\fr{(k r_{4}^N)^{1/2^*}}{\sqrt{k}r_{4}^{(N-1)/2}}
 =c k^{-1/N}r_{4}^{-1/2}\longrightarrow\infty .\qedhere
\]
\end{proof}

	\begin{Lem}

For \(l\) in \eqref{eq:inner_tilde_phi0},
\[
 \fr{\|l\|_{L^2(Q_3)}^2}{k^{2N-3}\varepsilon^{2N-6}}
 \asymp
 \begin{cases}
  1,&5\le N<8,\\
  \log(r_3/\varepsilon),&N=8,\\
  (r_3/\varepsilon)^{N-8},&N>8 .
 \end{cases}
\]

	\end{Lem}

\begin{proof}
By \eqref{eq:ri}, \eqref{eq:dk} and Lemma~\ref{lem:parameters},
\(r_3=o(d_k)\). For \(y\in Q_{3,j}\) and \(i\ne j\), we deduce from \eqref{eq:ball-Kelvin-nested} that
\[
 \left|\fr{\varepsilon^2+|y-x^i|^2}{|x^j-x^i|^2}-1\right|
 \le \fr{4r_3}{d_k}+\fr{\varepsilon^2+4r_3^2}{d_k^2}=o(1).
\]
By \eqref{eq:bubble}, rotation and \eqref{eq:zeta-original} with \(\tau=N-2\),
\[
 v_*-U_{\varepsilon,x^j}\asymp\varepsilon^{(N-2)/2}k^{N-2},
 \qquad
 \frac{v_*-U_{\varepsilon,x^j}}{U_{\varepsilon,x^j}}\le C(kr_3)^{N-2}=o(1).
\]
Since \(\sum_{i\ne j}U_{\varepsilon,x^i}^{2^*-1}\le (v_*-U_{\varepsilon,x^j})^{2^*-1}\), a first-order Taylor expansion at \(U_{\varepsilon,x^j}\) shows that
\[
 l=  (2^*-1+o(1))U_{\varepsilon,x^j}^{2^*-2}
   (v_*-U_{\varepsilon,x^j})
   -\sum_{i\ne j}U_{\varepsilon,x^i}^{2^*-1}
 =  (2^*-1+o(1))U_{\varepsilon,x^j}^{2^*-2}(v_*-U_{\varepsilon,x^j}).
\]
Thus
\begin{equation}\label{eq:inner-l-sharp}
 \varepsilon^{\fr{N+2}{2}}l(\varepsilon x)\asymp
 (k\varepsilon)^{N-2}(1+|x-\widetilde x^j|)^{-4},
 \qquad \varepsilon x\in Q_{3,j}.
\end{equation}
Changing variables on each component and using \(B_{r_3}(x^j)\subset Q_{3,j}\subset B_{2r_3}(x^j)\), we find
\[
\begin{aligned}
 \|l\|_{L^2(Q_3)}^2
 \asymp&\; k\varepsilon^{-2}(k\varepsilon)^{2(N-2)}
 \int_0^{r_3/\varepsilon}r^{N-1}(1+r)^{-8}\,dr
 \asymp  k^{2N-3}\varepsilon^{2N-6}
 \Big(1+\int_1^{r_3/\varepsilon}r^{N-9}\,dr\Big)\\
 \asymp&\; k^{2N-3}\varepsilon^{2N-6}
 \begin{cases}
 1+((r_3/\varepsilon)^{N-8}-1)/(N-8),& N\ne8,\\
 1+\log(r_3/\varepsilon),&N=8.
 \end{cases}
\end{aligned}\qedhere
\]
\end{proof}

	\begin{Lem}
		Let $\phi_0^*$ be defined by \eqref{phi_0^*}, and let $\phi_1 \in X_2$. Then, for $N\geq6$,
		\[
		\|R_2(\phi_0^*+\phi_1)\|_{L^2(Q_3)}
		\leq C|Q_3|^{\frac12-\frac{(2^*-1)(N-4)}{2N}}
		\|\phi_0^*+\phi_1\|_{L^{s}(Q_3)}^{2^*-1}.
		\]

For \(N=5\), write \(\phi=\phi_0^*+\phi_1\)
and take all interior norms over \(Q_3\). Then
\[
\begin{aligned}
 \|R_2(\phi)\|_{L^2}
 \le&\; Ck^{1/10}\|\phi\|_{L^{10}}
 \big(\|\nabla\phi_1\|_{L^2}
          +k^{3/10}r_{4}^{3/2}\|\phi_0\|_{L^\infty(\partial Q_3)}\big)
 +C|Q_3|^{4/15}\|\phi\|_{L^{10}}^{7/3}.
\end{aligned}
\]

	\end{Lem}

	\begin{proof}
For \(N\ge6\), the derivative of \(t\mapsto |t|^{2^*-2}t\)
is H\"older continuous of order \(2^*-2\). Hence
\(|R_2(\phi)|\le C|\phi|^{2^*-1}\) with \(\phi=\phi_0^*+\phi_1\).
Apply H\"older's inequality, obtaining
\[
 \|R_2(\phi)\|_{L^2(Q_3)}
 \le C\|\phi\|_{L^{2(2^*-1)}(Q_3)}^{2^*-1}
 \le C|Q_3|^{4/[N(N-2)]}\|\phi\|_{L^{s}(Q_3)}^{2^*-1}.
\]
Here \(1/2-(2^*-1)(N-4)/(2N)=4/[N(N-2)]>0\).
For \(N=5\), by \eqref{eq:scaled-bubble-comparison},
\(\int_{Q_3}v_*^{10/3}\le Ck\int_{\R^5}u_*^{10/3}\le Ck\).
The derivative bound in the proof of Lemma~\ref{lem:R1-Lq-estimate},
with \(v_*\) in place of \(u_*\), implies
\(
 |R_2(\phi)|\le C(v_*^{1/3}|\phi|^2+|\phi|^{7/3}).
\)
By H\"older's inequality, \eqref{So} for the zero extension of \(\phi_1\)
and the volume bounds \eqref{eq:phi0*-volume-refined} and \eqref{eq:phi0*-volume-bound-proof},
\begin{equation*}
\begin{aligned}
 \|R_2(\phi)\|_{L^2}
 \le&\; C\|v_*^{1/3}\|_{L^{10}}\|\phi\|_{L^{10}}\|\phi\|_{L^{10/3}}
 +C\|\phi\|_{L^{14/3}}^{7/3}\\
 \le&\; C k^{1/10}\|\phi\|_{L^{10}}
 \big(\|\nabla\phi_1\|_{L^2}
       + k^{3/10}r_4^{3/2}\|\phi_0\|_{L^\infty(\partial Q_3)}\big)
 +C|Q_3|^{4/15}\|\phi\|_{L^{10}}^{7/3}.
\end{aligned}\qedhere
\end{equation*}
	\end{proof}

	\begin{Prop}\label{prop:inner-Q3-splitted}
Let \(\phi_0\in H^{1/2}(\partial Q_3)\cap L^\infty(\partial Q_3)\)
be \(G\)-invariant with uniformly bounded \(L^\infty(\partial Q_3)\) norm.
Under \eqref{eq:eps-range} and \eqref{eq:projected-endpoints}, there is
a constant \(C>0\), independent of \(k,\varepsilon\), such that for all
sufficiently large \(k\) exactly one triple
\((\phi,c_1,c_2)\in H^1(Q_3)\times\R^2\) with \(G\)-invariant \(\phi\)
solves \eqref{in2eq15-Q3} and satisfies
\begin{equation}\label{eq:inner-Q3-sup-corrected}
 \|\phi\|_{L^\infty(Q_3)}
 +\varepsilon^{-N/2}(|c_1|+|c_2|)
 \le C\left((\varepsilon k^2)^{\fr{N-2}{2}}
                 +\|\phi_0\|_{L^\infty(\partial Q_3)}\right).
\end{equation}
The correction \(\phi_1=\phi-\phi_0^*\in X_2\) solves
\eqref{eq:inner_tilde_phi0}.
	\end{Prop}

\begin{proof}
\textit{Step 1. A lifting with zero moments.}
To apply Proposition~\ref{pro2.2}, we extend
\(\phi_0\) so that both moments in \eqref{eq:inner_tilde_phi0} vanish.
For Kelvin-invariant \(h\in L^{2^*}(Q_{1,1})\), substitute \(y=J(x)\)
and use \eqref{eq:Z-transform} to obtain, for \(i=1,N+1\),
\[
\begin{aligned}
 \int_{Q_{1,1}} h Z_{i,\varepsilon}
 =&\; \int_{Q_{1,1}}|x|^{-2N}h(J(x))Z_{i,\varepsilon}(J(x))\,dx\\
 =&\; \int_{Q_{1,1}}h(x)|x|^{-4}T_3 Z_{i,\varepsilon}(x)\,dx
 =  \int_{Q_{1,1}}U_{\varepsilon,x^1}^{2^*-2}h\,T_3Y_{i,\varepsilon}.
\end{aligned}
\]
Thus the moment against the Kelvin-odd mode
\(\sqrt{1-\varepsilon^2}Y_{1,\varepsilon}-\varepsilon Y_{N+1,\varepsilon}\)
vanishes. Differentiating along the curve of centres in \eqref{eq:polygon} yields the tangent mode
\begin{equation}\label{eq:all-tangent-mode}
 w:=\varepsilon\fr{d U_{\varepsilon,x^1}}{d\varepsilon}
 =\varepsilon Y_{N+1,\varepsilon}
   +\fr{\varepsilon^2}{\sqrt{1-\varepsilon^2}}Y_{1,\varepsilon}.
\end{equation}
By Lemma~\ref{lem2.4}, \(w\) spans the fixed subspace of \(T_3\) in
\(\mathrm{span}\{Y_{1,\varepsilon},Y_{N+1,\varepsilon}\}\).

With \(\chi\) from the proof of Lemma~\ref{lem8}, set on \(Q_{3,1}\)
\[
 \eta(y)=\chi\left(\fr{\varepsilon^2+|y-x^1|^2}{16\varepsilon^2|y|}\right),
 \qquad \mathbf1_{B_\varepsilon(x^1)}\le\eta\le\mathbf1_{B_{4\varepsilon}(x^1)}.
\]
Here \(\eta\circ J=\eta\) by \eqref{eq:kelvin-bubble}.
Since \(|y|=1+o(1)\) on \(Q_{3,1}\), the argument of \(\chi\) is bounded by \(1/(8|y|)<1/4\) on \(B_\varepsilon(x^1)\) and exceeds \(1/2\)
outside \(B_{4\varepsilon}(x^1)\).

Define the lifting \(b\) on \(Q_{3,1}\) by
\[
 b=\phi_0^*-\eta w\,
 \fr{\int_{Q_{1,1}}U_{\varepsilon,x^1}^{2^*-2}w\phi_0^*}
      {\int_{Q_{1,1}}U_{\varepsilon,x^1}^{2^*-2}\eta w^2}.
\]
By dilation, \eqref{eq:all-tangent-mode} and parity,
\[
\begin{aligned}
 \int_{Q_{1,1}}U_{\varepsilon,x^1}^{2^*-2}\eta w^2
 \ge&\; \int_{B_1(0)}u_*^{2^*-2}
  \big(\varepsilon^{(N-2)/2}w(x^1+\varepsilon x)\big)^2\\
 =&\; \int_{B_1(0)}u_*^{2^*-2}
 \left(Y_{N+1,1}+\fr{\varepsilon}{\sqrt{1-\varepsilon^2}}Y_{1,1}\right)^2
 \ge \int_{B_1(0)}u_*^{2^*-2}Y_{N+1,1}^2>0.
\end{aligned}\]
Extend \(b\) by rotation. Since the reflections fix \(\eta w\)
and \(T_3(\eta w)=\eta w\), this extension is \(G\)-invariant.
It has trace \(\phi_0\) because \(\operatorname{supp}(\eta w)\subset Q_{1,1}\).
By \eqref{eq:all-tangent-mode} the moments against
\(\sqrt{1-\varepsilon^2}\,w/\varepsilon\) and the Kelvin-odd mode are
\[
 \begin{pmatrix}
 \varepsilon&\sqrt{1-\varepsilon^2}\\
 \sqrt{1-\varepsilon^2}&-\varepsilon
 \end{pmatrix}
 \begin{pmatrix}
 \int_{Q_{1,1}} b Z_{1,\varepsilon}\\
 \int_{Q_{1,1}} b Z_{N+1,\varepsilon}
 \end{pmatrix}=0.
\]
The determinant is \(-\varepsilon^2-(1-\varepsilon^2)=-1\), so both moments vanish.

We next check that the lifting contributes an \(L^2\) source to
the projected problem.
By the comparison \(v_*\asymp U_{\varepsilon,x^j}\) on \(Q_{3,j}\) in \eqref{eq:scaled-bubble-comparison},
we can rescale each component separately. For \(a>N/4\), the radial integral converges and
\[
 \|v_*^{2^*-2}\|_{L^a(Q_3)}
 \le C\bigg(k\varepsilon^{N-2a}\int_0^\infty
 \frac{r^{N-1}}{(1+r^2)^{2a}}\,dr\bigg)^{1/a}
 \leq Ck^{\frac1a}\varepsilon^{\frac Na-2}.
\]
For the harmonic part of the lifting, \(L_2\phi_0^*=-(2^*-1)v_*^{2^*-2}\phi_0^*\).
H\"older's inequality with \(a=N\) and \eqref{eq:phi0*-volume-refined} then imply
\begin{equation*}
 \|L_2\phi_0^*\|_{L^2(Q_3)}
 \le  C\|v_*^{2^*-2}\|_{L^{N}(Q_3)}
 \|\phi_0^*\|_{L^{2^*}(Q_3)}
 \le  Ck^{1/N}\varepsilon^{-1}|Q_3|^{1/2^*}
            \|\phi_0\|_{L^\infty(\partial Q_3)}.
\end{equation*}
For the other part of the lifting, use \(y=x^1+\varepsilon x\)
in \eqref{eq:all-tangent-mode} and apply \eqref{eq:phi0*-Linfty} to obtain
\[
\begin{aligned}
 \left|\int_{Q_{1,1}} U_{\varepsilon,x^1}^{2^*-2}w\phi_0^*\right|
 \le&\; C\varepsilon^{(N-2)/2}\|\phi_0\|_{L^\infty(\partial Q_3)}
       \int_0^\infty\fr{r^{N-1}}{(1+r)^{N+2}}\,dr
       =\frac{C\varepsilon^{(N-2)/2}}{N(N+1)}\|\phi_0\|_{L^\infty(\partial Q_3)},\\
 \sum_{i=0}^2\varepsilon^i|\nabla^i(\eta w)|
 \le&\; C\varepsilon^{-(N-2)/2}\mathbf1_{B_{4\varepsilon}(x^1)}.
\end{aligned}
\]
Since \(\varepsilon^2 v_*^{2^*-2}\le C\) and the denominator in the definition of \(b\)
is bounded away from zero, summing over all \(k\) components shows that
\[
 \|L_2(b-\phi_0^*)\|_{L^2(Q_3)}
 \le C\varepsilon^{-2}(k\varepsilon^N)^{1/2}
          \|\phi_0\|_{L^\infty(\partial Q_3)} .
\]

Consequently \(L_2b\in L^2(Q_3)\). Since \(T_3b=b\) and
\(v_*\) is Kelvin invariant, \eqref{eq:kelvin-dirichlet} implies
\(T_3(L_2b)=|y|^4L_2b\).

\smallskip
\noindent\textit{Step 2. A uniform supremum estimate.}
To see why we work in \(L^\infty\), fix \(k,\varepsilon\) and take
\(\varphi=\Pi_G[\chi(|\,\cdot-x^1|/r)]\).
The distinct orbit points have disjoint neighbourhoods for small \(r\).
Rescaling on each neighbourhood, we find that
\(\|\varphi\|_{L^s}/\|\nabla\varphi\|_2
\asymp_{k,\varepsilon}r^{N/s-N/2+1}=r^{-1}\to\infty\).
We therefore estimate the linear solution directly in \(L^\infty\).
Let \(h_2\in L^\infty(Q_3)\) be \(G_1\)-invariant and satisfy
\eqref{eq:kelvin-consistency}.
Since \(L_2b\) also satisfies \eqref{eq:kelvin-consistency}, we may apply
Proposition~\ref{pro2.2} with source
\(h_2-L_2b\) and unknown \(\phi-b\). Adding the lifting \(b\), we recover a \(G\)-invariant
solution of \eqref{eq:Q3-projected} with trace \(\phi_0\) and zero moments.
Conversely, for any such \(H^1(Q_3)\) solution,
\(\phi-b\in H_0^1(Q_3)\) has zero moments and satisfies
\(\Delta(\phi-b)\in L^2(Q_3)\). For the latter assertion, note that \(v_*\) and the projection sources
are bounded for fixed \(k,\varepsilon\). By \eqref{eq:dirichlet-potential-estimates},
\(\phi-b\in X_2\), so uniqueness follows from Proposition~\ref{pro2.2}.
Also, \(b-\phi_0^*\) is smooth, \(G\)-invariant and compactly supported in
\(Q_1\), whence \(\phi_1=(\phi-b)+(b-\phi_0^*)\in X_2\).
After rescaling, \(\widetilde\phi\) satisfies \eqref{eq:scaled-eq}
with boundary values \(\varepsilon^{(N-2)/2}\phi_0(\varepsilon x)\).
We claim that
\begin{equation}\label{eq:inner-linear-sup}
\medmuskip=2mu \thickmuskip=3mu
\begin{aligned}
 \|\widetilde\phi\|_{L^\infty(\widetilde Q_{3,1})}
 +\varepsilon^{-1}(|c_1|+|c_2|)
 \le&\; C\varepsilon^{\fr{N-2}{2}}\|\phi_0\|_{L^\infty(\partial Q_3)}
 +C\|(1+|x-\widetilde x^1|)^4
          \widetilde h_2\|_{L^\infty(\widetilde Q_{3,1})}.
\end{aligned}
\end{equation}
First fix \(k,\varepsilon\). By linearity we may normalize the sum of
the two data norms and \(\varepsilon^{-1}(|c_1|+|c_2|)\) to one,
the zero case following from Proposition~\ref{pro2.2}.
The scaled domain is bounded and \(\Delta\widetilde\phi\in L^2\)
by \eqref{eq:scaled-eq}. The Newton potential of the zero extension of
\(|\Delta\widetilde\phi|\) is nonnegative and has finite Dirichlet integral
by Lemma~\ref{lem:dirichlet-source}. Subtracting this potential and the
trace bound from \(\pm\widetilde\phi\) leaves a subharmonic function with
nonpositive trace. Testing with its positive part yields
\[
 |\widetilde\phi(x)|\le 1+C\int_{\widetilde Q_{3,1}}
 \frac{1+|\widetilde\phi(z)|}{|x-z|^{N-2}}\,dz .
\]
Since \(|x|^{2-N}\in L^{N/(N-1)}_{\rm loc}\), Young's inequality implies
\[
 \|\widetilde\phi\|_{L^{Nq/(N-q)}}
 \le C_{k,\varepsilon}\big(1+\|\widetilde\phi\|_{L^q}\big),
 \qquad 2^*\le q\le N/2.
\]
Starting at \(q=2^*\), we reduce \(1/q\) by \(1/N\) at each step. Once \(q>N/2\),
the kernel is locally integrable to the conjugate power because \((N-2)q/(q-1)<N\).
H\"older's inequality then establishes boundedness.

If \eqref{eq:inner-linear-sup} fails, normalize a sequence with
\(k\to\infty\) and \(\varepsilon\in[k^{-t_2},k^{-t_1}]\) so that the left side equals one and both data terms tend to zero.
On \(\widetilde Q_{3,1}\) the nearest centre is \(\widetilde x^1\), so by \eqref{eq:scaled-eq} and \eqref{eq:scaled-bubble-comparison},
\begin{equation}\label{eq:inner-radial-barrier}
\begin{aligned}
 |\Delta\widetilde\phi|\le&\; C\big[(1+\widetilde d(x))^{-4}+(1+\widetilde d(x))^{-N-2}\big],\\
 -\Delta_x(1+\widetilde d(x)^2)^{-1}
 =&\; \fr{2N+2(N-4)\widetilde d(x)^2}{(1+\widetilde d(x)^2)^3}
 \ge\fr{2(N-4)}{(1+\widetilde d(x))^4}.
\end{aligned}
\end{equation}
The trace is \(o(1)\) in \(L^\infty\). Testing with
\((\pm\widetilde\phi-\|\widetilde\phi\|_{L^\infty(\partial\widetilde Q_{3,1})}
-C/(1+\widetilde d(x)^2))_{+}\) shows that
\begin{equation}\label{eq:Q3-normalized-decay}
 |\widetilde\phi(x)|\le o(1)+C/(1+\widetilde d(x)^2).
\end{equation}
After translation by \(\widetilde x^1\), the domains contain
\(B_{r_3/\varepsilon}\), and \(\widetilde v_*(\,\cdot+\widetilde x^1)\to u_*\) locally uniformly.
Take a subsequence with \(\varepsilon^{-1}c_i\) convergent.
By interior \(W^{2,q}\) estimates with \(q>N\) and compact embedding, along a further subsequence \(\widetilde\phi(\,\cdot+\widetilde x^1)\to\psi\)
locally uniformly. Hence
\[
 |\psi(x)|\le C(1+|x|)^{-2},\qquad
 L_1\psi=u_*^{2^*-2}\big[
   (\lim \varepsilon^{-1}c_1)Y_{1,1}
  +(\lim \varepsilon^{-1}c_2)Y_{N+1,1}\big] .
\]
Test with the two modes times a smooth nonnegative radial cutoff equal to one on \(B_R\)
and zero off \(B_{2R}\), obtained by dilating a fixed cutoff by
\(R\ge1\). By parity and \eqref{eq:scaled-projection-system}, the Gram matrix is uniformly positive definite.
Transferring \(L_1\) to the tests, we find
\[
 \lim_{k\to\infty}\varepsilon^{-1}(|c_1|+|c_2|)
 \le C R^N R^{-2}(R^{-1}R^{1-N}+R^{-2}R^{2-N})
 =O(R^{-2}) .
\]
Letting \(R\to\infty\), we conclude that \(L_1\psi=0\) on \(\R^N\).

By inversion, \(T_3\psi=O(|x|^{4-N})\) near zero.
For a test \(\varphi\in C_c^\infty(\R^N)\), use
\((1-\chi(|x|/r))\varphi\) away from zero, with \(\chi\) from the proof of Lemma~\ref{lem8}.
Since \(L_1(T_3\psi)=0\) away from the origin, the cutoff error satisfies
\[
 \left|\int_{\R^N}T_3\psi\, L_1\varphi\right|
 \le C_\varphi r^{-2}\int_{B_r} |x|^{4-N}\,dx
 \le C_\varphi r^2\longrightarrow0 .
\]
Thus \(L_1(T_3\psi)=0\) in distributions on \(\R^N\).
By elliptic regularity \(T_3\psi\) is smooth near zero, so
\(|\psi(x)|+|x||\nabla\psi(x)|=O(|x|^{2-N})\) at infinity.
Hence \(\psi\in D^{1,2}(\R^N)\).
Rescaling the moments in \eqref{eq:Q3-projected} and applying the dominated convergence theorem, we find, for \(i=1,N+1\),
\[
 0=\lim_{k\to\infty}
 \int_{\widetilde Q_{1,1}-\widetilde x^1}
 u_*^{2^*-2}Y_{i,1}(x)\widetilde\phi(x+\widetilde x^1)\,dx
 =\int_{\R^N}u_*^{2^*-2}Y_{i,1}\psi.
\]
Indeed, the domains contain \(B_{k^\alpha}\) and the integrands are bounded
by \(C(1+|x|)^{-N-2}\).
By Lemma~\ref{lem2.4}, reflection symmetry and the vanishing moments
exclude every kernel mode, so \(\psi=0\). Local uniform convergence on \(B_R\) and
\eqref{eq:Q3-normalized-decay} outside \(B_R\) in translated coordinates yield
\(\limsup_{k\to\infty}\|\widetilde\phi\|_\infty\le C/(1+R^2)\to0\)
as \(R\to\infty\).
Together with \(\varepsilon^{-1}(|c_1|+|c_2|)\to0\), this contradicts the normalization.

\smallskip
\noindent\textit{Step 3. The nonlinear fixed point.}
For each \(G\)-invariant \(\varphi\in L^\infty(Q_3)\), let \((\phi,c_1,c_2)\)
solve \eqref{eq:Q3-projected} with trace \(\phi_0\), zero moments and source
\(h_2=l+R_2(\varphi)\). By critical homogeneity \(T_3h_2=|y|^4h_2\).
Since \(|y|\asymp1\) on \(Q_3\), every element of \(G\)
is a bounded operator on \(L^\infty(Q_3)\). The subspace of invariant functions is therefore closed.
We define \(\varphi\mapsto\phi\) on this subspace.
Divide \eqref{eq:inner-linear-sup} by \(\varepsilon^{(N-2)/2}\)
and use \eqref{eq:inner-l-sharp}. Then for \(\varphi=0\),
\begin{equation}\label{eq:Q3-map-zero}
 \|\phi\|_{L^\infty}
 +\varepsilon^{-N/2}(|c_1|+|c_2|)
 \le C\Big(\|\phi_0\|_{L^\infty(\partial Q_3)}
           +(k^2\varepsilon)^{(N-2)/2}\Big).
\end{equation}
Take the closed ball about zero in the invariant subspace with radius
twice the right-hand side of \eqref{eq:Q3-map-zero}. For \(\varphi,\bar\varphi\) in this ball,
\[
\begin{aligned}
 \inf_{Q_3} v_*\ge&\; c\,\varepsilon^{(N-2)/2}r_3^{2-N},\\
 \operatorname*{ess\,sup}_{Q_3}\fr{|\varphi|+|\bar\varphi|}{v_*}
 \le&\; C\left((kr_3)^{N-2}
       +(\sqrt{\varepsilon}\,k^\alpha\log k)^{N-2}
          \|\phi_0\|_{L^\infty(\partial Q_3)}\right)=o(1).
\end{aligned}
\]
By \eqref{eq:ri} and Lemma~\ref{lem:parameters},
\(k r_3=o(1)\) and \(k^\alpha\sqrt\varepsilon\log k=o(1)\).
Thus \(v_*+\varphi,v_*+\bar{\varphi}\ge v_*/2\).
By \eqref{eq:scaled-bubble-comparison},
\(\varepsilon^2v_*^{2^*-2}(\varepsilon x)\le C(1+\widetilde d(x))^{-4}\)
on \(\widetilde Q_{3,1}\).

Taylor's formula and
\eqref{eq:inner-linear-sup} applied to the zero-trace difference imply
\begin{equation}\label{eq:inner-q3-nonlinear-difference}
\begin{aligned}
 & |R_2(\varphi)-R_2(\bar{\varphi})|
 \le C v_*^{2^*-3}(|\varphi|+|\bar{\varphi}|)|\varphi-\bar{\varphi}| \le o(1)v_*^{2^*-2}|\varphi-\bar{\varphi}|,\\
 & \|\phi-\bar\phi\|_{L^\infty}
 +\varepsilon^{-N/2}\sum_{i=1}^2|c_i-\bar c_i| \le\; C\varepsilon^2\operatorname*{ess\,sup}_{\widetilde Q_{3,1}}
       (1+\widetilde d(x))^4\big|(R_2(\varphi)-R_2(\bar{\varphi}))(\varepsilon x)\big|\\
 \le&\; C(k^{\alpha-t_1/2}\log k)^{N-2}\|\varphi-\bar{\varphi}\|_{L^\infty}
 \le\tfrac12\|\varphi-\bar{\varphi}\|_{L^\infty}
\end{aligned}
\end{equation}
for all sufficiently large \(k\). The last two inequalities use
\(1+\alpha-t\le\alpha-t_1/2<0\) and the uniform bound on the traces.
Setting \(\bar\varphi=0\) in \eqref{eq:inner-q3-nonlinear-difference} and invoking
\eqref{eq:Q3-map-zero}, we obtain
\[
\begin{aligned}
 \|\phi\|_{L^\infty(Q_3)}+\varepsilon^{-N/2}(|c_1|+|c_2|)
 \le&\; \tfrac12\|\varphi\|_{L^\infty(Q_3)}
  +C\Big(\|\phi_0\|_{L^\infty(\partial Q_3)}+(k^2\varepsilon)^{(N-2)/2}\Big)\\
 \le&\; 2C\Big(\|\phi_0\|_{L^\infty(\partial Q_3)}+(k^2\varepsilon)^{(N-2)/2}\Big).
\end{aligned}
\]
Thus the ball is invariant and the map is contractive by \eqref{eq:inner-q3-nonlinear-difference}.
The unique fixed point satisfies \eqref{eq:inner-Q3-sup-corrected}
and \(\phi-\phi_0^*\in X_2\). Conversely, \eqref{eq:inner-Q3-sup-corrected}
places any such solution in the contraction ball.
The linear independence in Lemma~\ref{lem:V-invariant} then
determines both coefficients uniquely.
\end{proof}

To complete the definition of \(T\), we extend the correction
\(\phi\) from Proposition~\ref{prop:inner-Q3-splitted} to \(\R^N\)
using the prescribed values on \(Q_3^c\).

\begin{Def}\label{2the Inner Operator}
Let \(\mathcal D_{2,\varepsilon}\) consist of the functions
\(\phi_0\in H\cap L^\infty(Q_3^c)\) whose traces on \(\partial Q_3\)
satisfy the following bound for a fixed sufficiently large \(C\),
\[
 \|\phi_0\|_{L^\infty(\partial Q_3)}
 +k^{-1/2}r_3^{-(N-2)/2}\|\phi_0\|_{H^{1/2}(\partial Q_3)}
 \le C\big(k^{-\gamma}(\log k)^2+k^2\varepsilon\big).
\]
For \(\phi_0\in\mathcal D_{2,\varepsilon}\), let
\((\phi,c_1,c_2)\) solve \eqref{in2eq15-Q3} as in
Proposition~\ref{prop:inner-Q3-splitted}. Define
\[
 (T(\psi_0,\phi_0))_2(y):=
 \begin{cases}
 \phi(y),&y\in Q_3,\\
 \phi_0(y),&y\in Q_3^c.
 \end{cases}
\]
\end{Def}

As in Definition~\ref{the Inner Operator}, the extension belongs
to \(H\) and depends only on \(\phi_0|_{Q_3^c}\). To match the inner
and outer solutions, we complement the pointwise bound
\eqref{eq:inner-Q3-sup-corrected} with estimates for
\(\|\nabla\phi\|_{L^2(Q_3)}\) and \(\|\phi\|_{L^s(Q_3)}\).

\begin{Lem}
The solution \(\phi=\phi_0^*+\phi_1\) from
Proposition~\ref{prop:inner-Q3-splitted} satisfies
\begin{equation}\label{eq:cor-phi-grad-Q3}
\begin{aligned}
 \|\nabla\phi\|_{L^2(Q_3)}
 \le&\; C\|\phi_0\|_{H^{1/2}(\partial Q_3)}+C\sqrt{k}\,\varepsilon r_{4}^{\fr{N-4}{2}}
 \left((\varepsilon k^2)^{\fr{N-2}{2}}
           +\|\phi_0\|_{L^\infty(\partial Q_3)}\right).
\end{aligned}
\end{equation}
\begin{equation}\label{eq:cor-phi-Ls-Q3}
 \|\phi\|_{L^s(Q_3)}
 \le Ck^{1/s} r_{4}^{(N-4)/2}
 \left((\varepsilon k^2)^{\fr{N-2}{2}}
           +\|\phi_0\|_{L^\infty(\partial Q_3)}\right).
\end{equation}

	\end{Lem}

\begin{proof}
The bound \eqref{eq:cor-phi-Ls-Q3} follows from
\eqref{eq:inner-Q3-sup-corrected} and \eqref{eq:phi0*-volume-bound-proof}.
To prove \eqref{eq:cor-phi-grad-Q3}, first consider the projection in \eqref{eq:inner_tilde_phi0}.
On \(Q_{3,j}\) only the rotation indexed by \(j\) can contribute, by \eqref{eq:Z-def}.
For \(i=1,N+1\), \eqref{eq:bubble}, \eqref{eq:bubble-derivatives} and \eqref{eq:Y-explicit} imply
\[
 \varepsilon^2 U_{\varepsilon,x^j}^{2^*-2}(y)
 \le C(1+|y-x^j|/\varepsilon)^{-4},\quad
 |T_1^{1-j}Y_{i,\varepsilon}(y)|
 \le C\varepsilon^{-N/2}(1+|y-x^j|/\varepsilon)^{2-N}.
\]
Their product controls the rotated source in \eqref{eq:Z-def}. In fact,
\begin{equation}\label{eq:inner-rotated-projection}
 \varepsilon^2|T_1^{1-j}(c_1Z_{1,\varepsilon}+c_2Z_{N+1,\varepsilon})(y)|
 \le C(1+|y-x^j|/\varepsilon)^{-N-2}\varepsilon^{-N/2}(|c_1|+|c_2|).
\end{equation}
Since \(\Delta\phi_1=\Delta\phi\), we can estimate the Laplacian of the correction using
\eqref{eq:inner-l-sharp} and \eqref{eq:inner-q3-nonlinear-difference}
at \(\varphi=\phi,\ \bar\varphi=0\). Combining these bounds
with \eqref{eq:inner-Q3-sup-corrected}, we find
\begin{equation}\label{eq:inner-poisson-point}
\begin{aligned}
 \varepsilon^2|\Delta\phi_1(y)|
 \le&\; C(1+|y-x^j|/\varepsilon)^{-4}
 \left[(k^2\varepsilon)^{\fr{N-2}{2}}+|\phi(y)|\right]\\
 &\quad+C(1+|y-x^j|/\varepsilon)^{-N-2}\varepsilon^{-N/2}(|c_1|+|c_2|)\\
 \le&\; \fr{C}{(1+|y-x^j|/\varepsilon)^4}
 \left((\varepsilon k^2)^{\fr{N-2}{2}}
              +\|\phi_0\|_{L^\infty(\partial Q_3)}\right).
\end{aligned}
\end{equation}
By \eqref{eq:phi0*-Linfty},
\(\|\phi_1\|_\infty\le\|\phi\|_\infty+\|\phi_0\|_{L^\infty(\partial Q_3)}\).
Testing \eqref{eq:inner_tilde_phi0} with \(\phi_1\in H^1_0(Q_3)\)
and applying \eqref{eq:inner-poisson-point} and \eqref{eq:inner-Q3-sup-corrected}, we use \(r^{N-1}(1+r)^{-4}\le r^{N-5}\) in polar coordinates. Thus
\[
\begin{aligned}
 \int_{Q_3}|\nabla\phi_1|^2
 \le&\; \|\phi_1\|_{L^\infty}\int_{Q_3}|\Delta\phi_1|
 \le  Ck\varepsilon^{N-2}
 \left((\varepsilon k^2)^{\fr{N-2}{2}}+\|\phi_0\|_{L^\infty(\partial Q_3)}\right)^2
 \int_0^{2r_4/\varepsilon}r^{N-5}\,dr\\
 \le&\; Ck\varepsilon^2 r_4^{N-4}
 \left((\varepsilon k^2)^{\fr{N-2}{2}}+\|\phi_0\|_{L^\infty(\partial Q_3)}\right)^2 .
\end{aligned}
\]
Taking square roots and adding \eqref{eq:phi0*-grad} proves \eqref{eq:cor-phi-grad-Q3}.
\end{proof}

	\begin{Cor}
		Assume the hypotheses of Proposition
		\ref{prop:inner-Q3-splitted}, and let
		$\phi=\phi_0^*+\phi_1$
		be the corresponding decomposition in $Q_3$.
Uniformly in \(j,k,\varepsilon\),
\begin{equation}\label{eq:cor-phi-local-Ls-Q3}
\begin{aligned}
 &\|\phi\|_{L^s(Q_{3,j})}
 \le  C r_{4}^{(N-4)/2}\|\phi_0\|_{L^\infty(\partial Q_3)}\\
 &\quad+C\varepsilon^{(N-4)/2}
 \left((\varepsilon k^2)^{(N-2)/2}+\|\phi_0\|_{L^\infty(\partial Q_3)}\right)
 \begin{cases}
 1,&5\le N<8,\\
 (\log(r_3/\varepsilon))^{1/4},&N=8,\\
 (r_3/\varepsilon)^{(N-8)/2},&N>8.
 \end{cases}
\end{aligned}
\end{equation}

	\end{Cor}

	\begin{proof}
Since \(\phi_1=0\) on \(\partial Q_{3,j}\), the radial barrier in \eqref{eq:inner-radial-barrier}
applied to \eqref{eq:inner-poisson-point} implies
\begin{equation}\label{eq:inner-pointwise-phi1}
 |\phi_1(y)|
 \le C(1+|y-x^j|/\varepsilon)^{-2}
 \left((\varepsilon k^2)^{\fr{N-2}{2}}
               +\|\phi_0\|_{L^\infty(\partial Q_3)}\right).
\end{equation}
We use \eqref{eq:phi0*-Linfty} for the harmonic part and integrate
\eqref{eq:inner-pointwise-phi1} in polar coordinates about \(x^j\). With \(N/s=(N-4)/2\), we obtain
\begin{equation*}
\begin{aligned}
 \|\phi\|_{L^s(Q_{3,j})}
 \le&\; C\,r_4^{(N-4)/2}\|\phi_0\|_{L^\infty(\partial Q_3)}
 +\|\phi_1\|_{L^s(Q_{3,j})},\\
 \|\phi_1\|_{L^s(Q_{3,j})}
 \le&\; C\varepsilon^{N/s}
 \left((\varepsilon k^2)^{(N-2)/2}+\|\phi_0\|_{L^\infty(\partial Q_3)}\right)
 \Big(1+\int_1^{2r_3/\varepsilon}r^{N-2s-1}\,dr\Big)^{1/s}.
\end{aligned}
\end{equation*}
As \(N/s-2=(N-8)/2\), the radial integral raised to \(1/s\)
is bounded for \(N<8\), of order
\((\log(2r_3/\varepsilon))^{1/4}\) for \(N=8\)
and of order \((r_3/\varepsilon)^{(N-8)/2}\) for \(N>8\). This proves \eqref{eq:cor-phi-local-Ls-Q3}.
\end{proof}

To control the traces on \(\partial Q_1\), we use the following
neighbourhoods of the vertices. For \(j=1,\ldots,k\), set
\[
 \mathcal A_{Q,j}=\set{y\mid \tfrac34 r_1<|y-x^j|<\tfrac54r_1},\qquad
 \bar{\mathcal A}_{Q,j}=\mathcal A_{Q,j}\cup J(\mathcal A_{Q,j}).
\]
Set \(\bar{\mathcal A}_Q=\bigcup_{j=1}^k\bar{\mathcal A}_{Q,j}\).

	\begin{Lem}
For each fixed \(p>N/2\), uniformly in \(j,k,\varepsilon\),
		\begin{equation}\label{eq:l-Lp-collar-local}
 \|l\|_{L^p(\bar{\mathcal A}_{Q,j})}
 \asymp  k^{N-2-4\alpha}\varepsilon^{(N-6)/2}
        |\bar{\mathcal A}_{Q,j}|^{1/p}
 \leq  C k^{N-2-4\alpha+\frac{\alpha N}{p}}
			\varepsilon^{\frac{N-6}{2}+\frac Np}.
\end{equation}
	\end{Lem}

\begin{proof}
For \(y\in\mathcal A_{Q,j}\), we have \(|y-x^j|\asymp r_1\) by definition. Since \(|x^j|=\sqrt{1-\varepsilon^2}\),
\[
 |J(y)-J(x^j)|=\fr{|y-x^j|}{|y||x^j|}\asymp r_1,\qquad
 |J(x^j)-x^j|=\fr{\varepsilon^2}{\sqrt{1-\varepsilon^2}}=o(r_1).
\]
By the triangle inequality, \(|J(y)-x^j|\asymp r_1\).
Using the Jacobian bound \(|\det DJ(y)|=|y|^{-2N}\asymp1\) and \eqref{eq:ri}, we conclude that
\begin{equation}\label{eq:collar-distance-Qj}
 |y-x^j|\asymp k^\alpha\varepsilon
 \quad\text{for }y\in\bar{\mathcal A}_{Q,j}\subset Q_{3,j},\qquad
 |\bar{\mathcal A}_{Q,j}|\asymp(k^\alpha\varepsilon)^N .
\end{equation}
By \eqref{eq:inner-l-sharp} and \eqref{eq:collar-distance-Qj},
for \(y\in\bar{\mathcal A}_{Q,j}\),
\[
 l(y)
 \asymp \varepsilon^{-(N+2)/2}(k\varepsilon)^{N-2}k^{-4\alpha}
 = k^{N-2-4\alpha}\varepsilon^{(N-6)/2},
\]
so integration over \(\bar{\mathcal A}_{Q,j}\) proves \eqref{eq:l-Lp-collar-local}.
\end{proof}

	\begin{Lem}

The solution in Proposition~\ref{prop:inner-Q3-splitted}
satisfies, uniformly for \(1\le j\le k\),
\begin{equation}\label{eq:phi-Linfty-near-Q1-collar-rescaled}
 \|\phi\|_{L^\infty(\bar{\mathcal A}_{Q,j})}
 \le (1+C k^{-2\alpha})\|\phi_0\|_{L^\infty(\partial Q_3)}
             +C k^{-2\alpha}(\varepsilon k^2)^{\fr{N-2}{2}} .
\end{equation}

	\end{Lem}

\begin{proof}
On \(\bar{\mathcal A}_{Q,j}\), \eqref{eq:collar-distance-Qj} bounds the
factor \((1+|y-x^j|/\varepsilon)^{-2}\) in \eqref{eq:inner-pointwise-phi1}
by \(Ck^{-2\alpha}\). Adding the harmonic part estimated in
\eqref{eq:phi0*-Linfty} yields \eqref{eq:phi-Linfty-near-Q1-collar-rescaled}.
\end{proof}

\begin{Lem}\label{lem:Q3-difference}
For the solutions \(\phi,\bar\phi\) of Proposition~\ref{prop:inner-Q3-splitted}
with traces \(\phi_0,\bar\phi_0\), uniformly in \(k,\varepsilon\),
\begin{align}
 \|\nabla(\phi-\bar\phi)\|_{L^2(Q_3)}
 \le&\; C\|\phi_0-\bar\phi_0\|_{H^{1/2}(\partial Q_3)}
 +Ck^{\fr12-\fr2N}r_4^{(N-2)/2}\|\phi_0-\bar\phi_0\|_{L^\infty(\partial Q_3)},\label{eq:grad-diff-phi-Q3}\\
 \|\phi-\bar\phi\|_{L^s(Q_3)}
 \le&\; Ck^{1/s}r_4^{(N-4)/2}\|\phi_0-\bar\phi_0\|_{L^\infty(\partial Q_3)}.\notag
\end{align}
\end{Lem}

\begin{proof}

By \eqref{eq:phi0*-grad} applied to the harmonic difference,
	\begin{equation}\label{eq:phi*-diff-grad-Q3}
		\|\nabla(\phi_{0}^*-\bar\phi_0^*)\|_{L^2(Q_3)}
		\leq C\|\phi_0-\bar\phi_0\|_{H^{1/2}(\partial Q_3)}.
	\end{equation}

Subtract \eqref{eq:inner_tilde_phi0} for the two data. Both moments of \(\phi-\bar\phi\) vanish and
\(l\) cancels. On \(Q_{3,j}\),
\[
\begin{aligned}
 -\Delta(\phi_{1}-\bar\phi_{1})
 =&\; (2^*-1)v_*^{2^*-2}(\phi-\bar\phi)+R_2(\phi)-R_2(\bar\phi)\\
 &\quad+T_1^{1-j}\big[(c_1-\bar c_1)Z_{1,\varepsilon}
              +(c_2-\bar c_2)Z_{N+1,\varepsilon}\big].
\end{aligned}
\]
As in the proof of \eqref{eq:inner-q3-nonlinear-difference},
\(\|(|\phi|+|\bar\phi|)/v_*\|_\infty=o(1)\) by \eqref{eq:inner-Q3-sup-corrected}.
Apply \eqref{eq:inner-linear-sup} with trace \(\phi_0-\bar\phi_0\) and
source \(R_2(\phi)-R_2(\bar\phi)\). By the first inequality in \eqref{eq:inner-q3-nonlinear-difference},
\begin{equation}\label{eq:Q3-sup-difference}
 \|\phi-\bar\phi\|_{L^\infty}
 +\varepsilon^{-N/2}\sum_{i=1}^2|c_i-\bar c_i|
 \le  C\|\phi_0-\bar\phi_0\|_{L^\infty(\partial Q_3)}
      +o(1)\|\phi-\bar\phi\|_{L^\infty}.
\end{equation}
Absorb \(o(1)\|\phi-\bar\phi\|_\infty\) into the left-hand side of
\eqref{eq:Q3-sup-difference}. The \(L^s\) estimate follows from
\(\|\phi-\bar\phi\|_{L^s}\le|Q_3|^{1/s}\|\phi-\bar\phi\|_\infty\)
and \eqref{eq:phi0*-volume-bound-proof}. For the gradient bound, apply \eqref{eq:scaled-bubble-comparison}
and \eqref{eq:inner-rotated-projection} to the difference equation
to obtain
\begin{equation}\label{eq:inner-difference-poisson}
\begin{aligned}
 \varepsilon^2(1+|y-x^j|/\varepsilon)^4|\Delta(\phi_1-\bar\phi_1)(y)|
 \le&\; C\left(\|\phi-\bar\phi\|_{L^\infty}
   +\varepsilon^{-N/2}\sum_{i=1}^2|c_i-\bar c_i|\right)\\
 \le&\; C\|\phi_0-\bar\phi_0\|_{L^\infty(\partial Q_3)}
 \qquad(\text{a.e. }y\in Q_{3,j}).
\end{aligned}
\end{equation}
By \eqref{eq:phi0*-Linfty} and \eqref{eq:Q3-sup-difference},
\(\|\phi_1-\bar\phi_1\|_\infty\le C\|\phi_0-\bar\phi_0\|_{L^\infty(\partial Q_3)}\).
Testing with \(\phi_1-\bar\phi_1\in H_0^1(Q_3)\) and integrating
\eqref{eq:inner-difference-poisson} in polar coordinates as in the
proof of \eqref{eq:cor-phi-grad-Q3}, we obtain
\[
 \int_{Q_3}|\nabla(\phi_1-\bar\phi_1)|^2
 \le  \|\phi_1-\bar\phi_1\|_\infty\int_{Q_3}|\Delta(\phi_1-\bar\phi_1)|
 \le  Ck\varepsilon^2 r_{4}^{N-4}
       \|\phi_0-\bar\phi_0\|_{L^\infty(\partial Q_3)}^{2}.
\]
Since \(\varepsilon/r_4=k^{-\alpha}/\log k=o(k^{-2/N})\)
by Lemma~\ref{lem:parameters}, the estimate
\eqref{eq:grad-diff-phi-Q3} follows on taking square roots and applying
\eqref{eq:phi*-diff-grad-Q3}.
\end{proof}

\begin{Lem}
For the solutions of Lemma~\ref{lem:Q3-difference}, uniformly in
\(j=1,\ldots,k\),
\begin{equation}\label{eq:inner-difference-Linfty-collar-propagation}
 \|\phi-\bar\phi\|_{L^\infty(\bar{\mathcal A}_{Q,j})}
 \le(1+Ck^{-2\alpha})\|\phi_0-\bar\phi_0\|_{L^\infty(\partial Q_3)}.
	\end{equation}
\end{Lem}

\begin{proof}
Since \(\phi_{1}-\bar\phi_{1}\) has zero trace, comparison in \eqref{eq:inner-difference-poisson}
with the barrier in \eqref{eq:inner-radial-barrier} implies, for
\(y\in\bar{\mathcal A}_{Q,j}\),
\[
 |(\phi_1-\bar\phi_1)(y)|\le  C(1+|y-x^j|/\varepsilon)^{-2}
        \|\phi_0-\bar\phi_0\|_{L^\infty(\partial Q_3)}
 \le  Ck^{-2\alpha}\|\phi_0-\bar\phi_0\|_{L^\infty(\partial Q_3)} .
\]
The second inequality follows from \eqref{eq:collar-distance-Qj}.
The maximum principle for \(\phi_{0}^{*}-\bar\phi_{0}^*\) now proves \eqref{eq:inner-difference-Linfty-collar-propagation}.
\end{proof}

	\section{Matching the inner and outer operators}\label{sec15}

Let \(T:\mathcal D_{1,\varepsilon}\times\mathcal D_{2,\varepsilon}\to H\times H\) be the inner solution map
from Definitions~\ref{the Inner Operator} and~\ref{2the Inner Operator}.
For each \((\psi_0,\phi_0)\in\Lambda_k\) in
\eqref{eq:Lambda-k}, define \(S(\psi_0,\phi_0)=(u-u_*,v-v_*)\)
using Proposition~\ref{prop:outer-solvability}.
By \eqref{boundary}, \(S\) preserves the restrictions to \(P_1\)
and \(Q_1\), respectively. In particular \(S\Lambda_k\subset\Lambda_k\)
and \(S\circ S=S\) by outer uniqueness.

\begin{Def}
We identify two pairs in \(\Lambda_k\) if their respective restrictions
to \(P_1\) and \(Q_1\) agree. By \eqref{boundary} and Remark~\ref{UN},
\(S\) assigns a unique outer representative to each class.
We equip \(S\Lambda_k\) with the distance
		\begin{align*}
			d\big((\psi, \phi),(\bar\psi, \bar\phi)\big)
			=&\; \|\nabla(\psi-\bar\psi)\|_{L^{2}(P_1)}+\|\psi-\bar\psi\|_{L^{\infty}(\partial P_1)}\\
			&\quad+ \|\nabla(\phi-\bar\phi)\|_{L^{2}(Q_1)}
			+\|\phi-\bar\phi\|_{L^{\infty}(\partial Q_1)}.
		\end{align*}
	\end{Def}

\begin{Lem}\label{lem:matching-complete}
The metric space \((S\Lambda_k,d)\) is complete.
\end{Lem}

\begin{proof}
If \(d=0\), each difference has zero gradient and zero trace on
the corresponding domain. Each difference vanishes on every connected component.
By Remark~\ref{UN}, the outer representatives coincide.
For \(D=P_1,Q_1\), extend the restriction \(h\) by the linear reflection
and cutoff in Step~1 of the proof of Proposition~\ref{prop:outer-solvability},
using the same notation for the extension. Since \(D\) is invariant and
\(h|_D\) is \(G\)-invariant, \(\Pi_G h=h\) on \(D\).
For fixed \(k,\varepsilon\), \eqref{eq:trial-Q1-extension},
\eqref{eq:trial-P1-extension} and the Dirichlet isometry
\eqref{eq:kelvin-dirichlet} yield the extension bound
\begin{equation}\label{eq:metric-extension}
 \|\nabla\Pi_G h\|_{L^2(\R^N)}
 \le C_{k,\varepsilon}\big(\|\nabla h\|_{L^2(D)}
                     +\|h\|_{L^\infty(\partial D)}\big).
\end{equation}
Applying \eqref{eq:metric-extension} to differences lifts a \(d\)-Cauchy sequence to
a Cauchy sequence in \(H\times H\). By \eqref{So}, convergence holds in
\(H^1\) on bounded collars. Trace continuity identifies the \(L^2\) trace
limits with the limits in \(L^\infty\), which exist by completeness.
The limiting pair satisfies \eqref{eq:Lambda-k}. Since \(S\)
preserves its restrictions, the image of this pair is the limit in \(d\).
\end{proof}

\begin{Lem}\label{lem:matching-self}
For \(\sigma_0\) fixed as in Proposition~\ref{prop:outer-solvability}
and Lemma~\ref{lem9}, sufficiently small
\(\sigma\) and sufficiently large \(k\),
\(S\circ T\) maps \(S\Lambda_k\) into itself.
\end{Lem}

\begin{proof}
Take \((\psi_0,\phi_0)\in S\Lambda_k\).
By \eqref{eq:lem1}, \(\psi_0|_{P_3^c}\) and \(\phi_0|_{Q_3^c}\) are
bounded for fixed \(k,\varepsilon\). The area estimates in Lemma~\ref{lem:inner-trace} imply
\[
 \left(\fr{|\partial P_3|}{\sigma}\right)^{1/2}\le C\sigma^{(N-3)/2},
 \qquad
 \left(\fr{|\partial Q_3|}{r_3}\right)^{1/2}\le C\sqrt{k}\,r_3^{(N-2)/2}.
\]
Consequently \eqref{H12} and \eqref{eq:matching-outer-traces} imply
\begin{align}
 \|\psi_0\|_{L^\infty(\partial P_3)}
 +\sigma^{-\fr{N-3}2}\|\psi_0\|_{H^{1/2}(\partial P_3)}
 \le&\; C\big(\|\psi_0\|_{L^\infty(\partial P_1)}
 +k\varepsilon^{\fr N2-\fr{2\bar\tau}{N-2}}
 \sigma^{2-N+\fr{2\bar\tau}{N-2}}\big),\label{out1u}\\
 \|\phi_0\|_{L^\infty(\partial Q_3)}
 +k^{-1/2}r_3^{-\fr{N-2}2}\|\phi_0\|_{H^{1/2}(\partial Q_3)}
 \le&\; C\big((\log k)^{2-N}\|\phi_0\|_{L^\infty(\partial Q_1)}
 + k^2\varepsilon\big).\label{out1v}
\end{align}
By Lemma~\ref{lem:parameters} and \eqref{eq:covering},
\[
 \fr N2-\fr{2\bar\tau}{N-2}-2>\fr{N-4}2-\fr1{N-2}>0,\qquad
 k\varepsilon^{N/2-2\bar\tau/(N-2)}\le k\varepsilon^2\le k^2\varepsilon=o(k^{-\gamma}).
\]
For fixed \(\sigma\), \eqref{eq:Lambda-k} thus bounds the right-hand
sides of \eqref{out1u} and \eqref{out1v} by \(C_\sigma k^{-\gamma}(\log k)^N\)
and \(C k^{-\gamma}(\log k)^2\), respectively. Both tend to zero.
In particular, \eqref{eq:smallness-P3} holds and the data belong to
\(\mathcal D_{1,\varepsilon}\times\mathcal D_{2,\varepsilon}\).

Write \((\psi,\phi)=T(\psi_0,\phi_0)\). Since
\((N-3)/2-(N-1)(N-4)/(2N)=(N-2)/N>0\), we may combine \eqref{out1u}
with \eqref{eq:grad-diff-psi} and \eqref{eq:inner-P3-sup-corrected}, both applied
with zero comparison datum, to obtain
\begin{equation}\label{eq:matching-inner-p1}
 \|\nabla\psi\|_{L^2(P_1)}+\|\psi\|_{L^\infty(\partial P_1)}
 \le  C\sigma^{\fr{(N-1)(N-4)}{2N}}
 \left(\|\psi_{0}\|_{L^\infty(\partial P_1)}
         + k\varepsilon^{\fr N2-\fr{2\bar\tau}{N-2}}
                   \sigma^{2-N+\fr{2\bar\tau}{N-2}}\right).
\end{equation}
By \eqref{eq:inner-Q3-sup-corrected}, \eqref{eq:cor-phi-grad-Q3}
and \eqref{out1v}, with \(r_4=4r_3/3\), \(\varepsilon/r_3=o(1)\) and \(k^2\varepsilon=o(1)\),
\begin{equation}\label{eq:phi1-Linfty-boundary-final}
\begin{aligned}
 & \|\phi\|_{L^\infty(Q_3)}
   +k^{-1/2}r_3^{-\fr{N-2}{2}}\|\nabla\phi\|_{L^2(Q_3)}\\
 \le&\; C(1+\varepsilon/r_3)\big((k^2\varepsilon)^{\fr{N-2}2}+
           \|\phi_0\|_{L^\infty(\partial Q_3)}\big)
       +Ck^{-1/2}r_3^{-\fr{N-2}{2}}\|\phi_0\|_{H^{1/2}(\partial Q_3)}\\
 \le&\; C\big((\log k)^{2-N}\|\phi_{0}\|_{L^\infty(\partial Q_1)}
                        +k^2\varepsilon\big).
\end{aligned}
\end{equation}
Choose \(\sigma\) small and then \(k\) large so that
\(C\sigma^{(N-1)(N-4)/(2N)}<1/4\) and \(C(\log k)^{2-N}<1/4\).
The inhomogeneous terms are \(o(k^{-\gamma})\) by \eqref{eq:covering}.
Since \(t-\alpha\ge t_1-\alpha>3/2\),
\[
 \sqrt k\,r_3^{(N-2)/2}
 =\big(\tfrac34\log k\big)^{(N-2)/2} k^{[1-(N-2)(t-\alpha)]/2}=o(1).
\]
Thus the coefficient of the gradient norm in \eqref{eq:phi1-Linfty-boundary-final}
exceeds one. Since \(\partial Q_1\subset Q_3\), taking traces of the truncations bounds the trace norm by
\(\|\phi\|_{L^\infty(Q_3)}\).
By \eqref{eq:Lambda-k} we obtain
\[
 \max\left\{
 \|\nabla\psi\|_{L^2(P_1)}+\|\psi\|_{L^\infty(\partial P_1)},
 \|\nabla\phi\|_{L^2(Q_1)}+\|\phi\|_{L^\infty(\partial Q_1)}
 \right\}\le \tfrac12 k^{-\gamma}(\log k)^N .
\]
By Definitions~\ref{the Inner Operator} and~\ref{2the Inner Operator},
the extensions belong to \(H\times H\). It follows from \eqref{eq:Lambda-k} that
\(T(\psi_0,\phi_0)=(\psi,\phi)\in\Lambda_k\), so
\((S\circ T)(\psi_0,\phi_0)\in S\Lambda_k\).
\end{proof}

	\begin{Lem}\label{lem13}
Fix \(\sigma_0\) as in Lemma~\ref{lem:matching-self}. For
sufficiently small \(\sigma\) and all sufficiently large \(k\), the map
\(S\circ T:S\Lambda_k\to S\Lambda_k\) satisfies, for all
\((\psi_0,\phi_0),(\bar\psi_0,\bar\phi_0)\in S\Lambda_k\),
		\begin{equation*}
			d\big((S\circ T)(\psi_{0},\phi_{0}),
			(S\circ T)(\bar\psi_{0},\bar\phi_{0})\big)
			\leq
			\frac12
			d\big((\psi_{0},\phi_{0}),(\bar\psi_{0},\bar\phi_{0})\big).
		\end{equation*}
It has a unique fixed point \((\psi_0,\phi_0)\).
At this point the inner
corrections \((\psi,\phi)=T(\psi_0,\phi_0)\) agree with the outer corrections
on \(P_1\) and \(Q_1\), respectively, and satisfy
\begin{equation}\label{eq:matching-fixed-Q1}
\begin{aligned}
 \|\nabla\psi\|_{L^2(P_1)}+\|\psi\|_{L^\infty(\partial P_1)}
 \le&\; C k\varepsilon^{\fr N2-\fr{2\bar\tau}{N-2}}
                   \sigma^{\fr{(N-1)(N-4)}{2N}+2-N+\fr{2\bar\tau}{N-2}},\\
 \|\phi\|_{L^\infty(Q_1)}
   +k^{-1/2}r_3^{-\fr{N-2}{2}}\|\nabla\phi\|_{L^2(Q_1)}
 \le&\; C k^2\varepsilon .
\end{aligned}
\end{equation}
\end{Lem}

\begin{proof}
Take \((\psi_{0},\phi_{0}),(\bar\psi_{0},\bar\phi_{0})\in S\Lambda_k\)
and use \(w,z,\delta,\tau\) from Corollary~\ref{cor:Q-collar-trace-decay}.
On the first collar, \eqref{3.5.1} and \eqref{3.5.3}
imply \(|w|+\sigma|\nabla w|\le C\delta\) with \(C\) independent of
\(\sigma\). On the second, use the bound for \(z\) in
\eqref{eq:matching-diff-traces}. Lemma~\ref{lem:inner-trace} and
\eqref{H12} now yield
\begin{equation}\label{eq:matching-trace-difference}
\begin{aligned}
 \|w\|_{H^{1/2}(\partial P_3)}
 \le&\; C\left(\fr{|\partial P_3|}{\sigma}\right)^{1/2}\delta
 \le C\sigma^{\fr{N-3}{2}}\delta,\\
 \|z\|_{H^{1/2}(\partial Q_3)}
 \le&\; C\left(\fr{|\partial Q_3|}{r_3}\right)^{1/2}(\log k)^{-\tau}\delta\le Ck^{1/2}r_3^{\fr{N-2}{2}}(\log k)^{-\tau}\delta .
\end{aligned}
\end{equation}
By \eqref{eq:ball-Kelvin-nested}, \(\partial Q_1\subset\bar{\mathcal A}_Q\).
For \((\psi,\phi)=T(\psi_0,\phi_0)\) and
\((\bar\psi,\bar\phi)=T(\bar\psi_0,\bar\phi_0)\), we substitute \eqref{eq:matching-diff-traces}
and \eqref{eq:matching-trace-difference} into \eqref{eq:grad-diff-psi},
\eqref{eq:inner-P3-sup-corrected}, \eqref{eq:grad-diff-phi-Q3}
and \eqref{eq:inner-difference-Linfty-collar-propagation} to obtain
\[
\begin{aligned}
 \|\nabla(\psi-\bar\psi)\|_{L^2(P_1)}
       +\|\psi-\bar\psi\|_{L^\infty(\partial P_1)}
 \le&\; C\big(\sigma^{(N-3)/2}+\sigma^{\fr{(N-1)(N-4)}{2N}}\big)\delta,\\
 \|\nabla(\phi-\bar\phi)\|_{L^2(Q_1)}
 \le&\; C(1+k^{-2/N})\,k^{1/2}r_3^{(N-2)/2}(\log k)^{-\tau}\delta,\\
 \|\phi-\bar\phi\|_{L^\infty(\partial Q_1)}
 \le&\; C(1+k^{-2\alpha})(\log k)^{-\tau}\delta .
\end{aligned}
\]
The map \(S\) preserves both restrictions by \eqref{boundary}.
Since
\(\delta\le d((\psi_{0},\phi_{0}),(\bar\psi_{0},\bar\phi_{0}))\), we deduce that
\[
\begin{aligned}
 & d\big((S\circ T)(\psi_{0},\phi_{0}),(S\circ T)(\bar\psi_{0},\bar\phi_{0})\big)\\
 \le&\; C\big[\sigma^{\fr{(N-1)(N-4)}{2N}}+
 (1+k^{1/2}r_3^{(N-2)/2})(\log k)^{-\tau}\big]\delta\\
 \le&\; \tfrac12d\big((\psi_{0},\phi_{0}),(\bar\psi_{0},\bar\phi_{0})\big)
\end{aligned}
\]
if we first choose \(\sigma\) sufficiently small and then take \(k\) large.
This choice is possible because \(\tau>1\) and
\(\sqrt{k}\,r_3^{(N-2)/2}=o(1)\) uniformly in \(t\).

By Lemmas~\ref{lem:matching-complete} and~\ref{lem:matching-self},
\(S\circ T\) is a contraction on a complete space containing \(S(0,0)\).
At its unique fixed point, \eqref{boundary} implies that \(\psi_0=\psi\) on
\(P_1\) and \(\phi_0=\phi\) on \(Q_1\). Thus
\(\|\phi_0\|_{L^\infty(\partial Q_1)}\le\|\phi\|_{L^\infty(Q_3)}\).
Each trace coefficient in \eqref{eq:matching-inner-p1} and
\eqref{eq:phi1-Linfty-boundary-final} is bounded by \(1/4\).
Absorbing the trace terms proves~\eqref{eq:matching-fixed-Q1}.
\end{proof}

\bigskip
\noindent\textbf{Acknowledgments.}
This research was supported by the National Natural Science Foundation of China
(Grant Nos.~12271539 and 12371107). The authors acknowledge the use of
ChatGPT (OpenAI) to assist with selected calculations. They have independently
verified all mathematical arguments and calculations and take full
responsibility for the content of the paper.

\medskip
\noindent\textbf{Data availability.}
No data were used for the research described in this article.

\begingroup
\setlength{\bibsep}{1.5pt plus 0.7pt minus 0.6pt}

\endgroup

\end{document}